%% file: DLsquare_arXiv.tex
\documentclass[11pt]{amsart} 
\usepackage[english]{babel}
\usepackage{graphicx,epsfig}
\usepackage{parskip}
\usepackage{bbm}
\usepackage{listings}
\usepackage{amsthm}
\usepackage{comment}
\usepackage{enumerate}
\usepackage{esvect}
\usepackage{amsmath,amssymb,latexsym, amsfonts, amscd, amsthm, xy}
\input{xy}
\xyoption{all}

\usepackage{mathrsfs}
\usepackage{appendix}

\usepackage{mathtools}

\usepackage[margin=1in]{geometry}

\usepackage[dvipsnames]{xcolor}

\makeindex 

\usepackage{hyperref}
\hypersetup{pdftoolbar=true, pdftitle={GKform}, pdffitwindow=true, colorlinks=true, citecolor=blue, filecolor=black, linkcolor=purple, urlcolor=red, hypertexnames=false}

\input{commands}

\makeatletter
\newcommand{\hathat}[1]{%
\begingroup%
  \let\macc@kerna\z@%
  \let\macc@kernb\z@%
  \let\macc@nucleus\@empty%
  \hat{\mathchoice%
    {\raisebox{.2ex}{\vphantom{\ensuremath{\displaystyle #1}}}}%
    {\raisebox{.2ex}{\vphantom{\ensuremath{\textstyle #1}}}}%
    {\raisebox{.16ex}{\vphantom{\ensuremath{\scriptstyle #1}}}}%
    {\raisebox{.14ex}{\vphantom{\ensuremath{\scriptscriptstyle #1}}}}%
    \smash{\hat{#1}}}%
\endgroup%
}
\makeatother
\usepackage[capitalise]{cleveref}
\newcommand\crefproppart[2]{\namecref{#1}~\labelcref{#1}~(\ref{#2})}
\usepackage{color,soul}
\usepackage{aligned-overset}

\newcommand{\rad}{\mathrm{rad}}
\newcommand{\pdiv}[2]{#1_{[#2]}}
\newcommand{\ndiv}[2]{#1^{[#2]}}
\newcommand{\gbd}{\gamma} 
\newcommand{\gdbd}{\gamma_\rho} 
\newcommand{\intvar}{\varepsilon} 
\newcommand{\Res}{\mathrm{Res}}

\makeatletter 
\def\gchar{%
  \@ifnextchar_{%
    \gchar@sub%
  }{%
    \epsilon_g%
  }%
}
\def\gchar@sub_#1{%
  \epsilon_{g,#1}%
}
\makeatother

\makeatletter 
\def\fchar{%
  \@ifnextchar_{%
    \fchar@sub%
  }{%
    \epsilon%
  }%
}
\def\fchar@sub_#1{%
  \epsilon_{#1}%
}
\makeatother

\makeatletter 
\def\Kchar{%
  \@ifnextchar_{%
    \Kchar@sub%
  }{%
    \epsilon_K%
  }%
}
\def\Kchar@sub_#1{%
  \epsilon_{K,#1}%
}
\makeatother

\newcommand{\indchar}{\xi} 

\newcommand{\smat}[4]{\begin{psmallmatrix} #1 & #2 \\ #3 & #4 \end{psmallmatrix}}

\newcommand{\hchar}{\psi} 
\newcommand{\Js}{\sigma} 
\newcommand{\conj}[1]{\bar{#1}}
\newcommand{\lconj}[1]{\overline{#1}}

\newcommand{\ssum}[1]{\sum_{\substack{#1}}}
\newcommand{\Ec}{\mathcal{E}}

\theoremstyle{plain}
\newtheorem{iassumption}{Assumption}
\newtheorem{theorem}{Theorem}[section]

\newtheorem{proposition}[theorem]{Proposition}
\newtheorem{corollary}[theorem]{Corollary}

\newtheorem*{assumption*}{Assumption}
\newtheorem{lemma}[theorem]{Lemma}

\theoremstyle{definition}
\newtheorem{definition}[theorem]{Definition}
\newtheorem{remark}[theorem]{Remark}

\newtheorem*{goal*}{Goal}
\newtheorem*{problem*}{Comment}

\newtheorem{notation}[theorem]{Notation}
\newtheorem{defnot}[theorem]{Notation/Definition}

\usepackage{tikz}
\usetikzlibrary{positioning} 
\usepackage{tikz-cd}
\usetikzlibrary{arrows,graphs,decorations.pathmorphing,decorations.markings}

\tikzset{
commutative diagrams/.cd,
arrow style=tikz,
diagrams={>=latex}}

\makeatletter
\let\@wraptoccontribs\wraptoccontribs
\makeatother

\begin{document} 

 \title[Derivatives of Rankin--Selberg $L$-functions via the Goldfeld--Zhang method]{Derivatives of Rankin--Selberg $L$-functions via the Goldfeld--Zhang method: ramified Hecke characters}
\author[Dominique Lawson and David Lilienfeldt]{Dominique Lawson and David T.-B. G. Lilienfeldt}
\email{d.r.lawson@outlook.com}
\email{david.lilienfeldt@polytechnique.edu}
\address{DTBGL: Centre de Mathématiques Laurent Schwartz (CMLS), CNRS, École polytechnique, Institut Polytechnique de Paris, Palaiseau, France.}
\date{\today}
\subjclass[2020]{11F11, 11F27, 11F30, 14G10}
\keywords{$L$-functions, modular forms, Hecke characters, Beilinson--Bloch conjecture}

\begin{abstract}
    Let $f$ be a newform of weight $k\geq 4 $, level $N$, and nebentype $\epsilon$. Let $\psi$ be an imaginary quadratic Hecke character of infinity type $(\ell-1,0)$ with $1\leq \ell \leq k$ and central character $\epsilon^{-1}$. Under the assumption that $\Nm(\mathrm{cond}(\psi))$ is square-free and divides $N$, we obtain explicit formulas for the Fourier coefficients of the Rankin--Selberg holomorphic kernel of $f$ and the theta series $\theta_\psi$. When the root number is $-1$, we derive an explicit formula for the central value of the first derivative of the Rankin--Selberg $L$-function $L(\pi_f\times \pi_\psi,s)$. This generalizes the analytic formulas of Gross--Zagier and Lilienfeldt--Shnidman when $\mathrm{cond}(\psi)=1$. We use a method of Goldfeld--Zhang, suitably generalized to cuspforms of arbitrary weights with nebentype, for computing Rankin--Selberg holomorphic kernels. This approach avoids the computation of traces and holomorphic projections required by the Rankin--Selberg method. Our central derivative formula is the analytic half of a future extension of the height formula for generalized Heegner cycles of Lilienfeldt--Shnidman to a ramified setting.  
\end{abstract}

\maketitle

\tableofcontents

\section{Introduction}

\subsection{Main results}

Let $K$ be an imaginary quadratic field with square-free discriminant $-D$ and associated quadratic Dirichlet character $\epsilon_K$ modulo $D$. Denote by $\oh$ its ring of integers, by $h$ its class number, and by $w=\vert \oh^\times \vert$ the number of units. Fix a level $N$ coprime to $D$ and fix weights $1\leq \ell \leq k$ with $k\geq 4$ such that $k\equiv \ell-1 \pmod 2$. 

Let $\psi$ be a primitive Gr\"ossencharacter of $K$ of infinity type $(\ell-1,0)$ and conductor $\fm$ whose norm $M=\Nm(\fm)$ is square-free and coprime to $D$. Denote by $\epsilon_\psi$ its central character, which is a Dirichlet character modulo $M$. Attached to $\psi$ is a binary CM theta series $\theta_\psi \in M_\ell(\Gamma_0(DM), \epsilon_K \epsilon_\psi)$, which is a modular form of weight $\ell$, level $DM$, and nebentype $\epsilon_K\epsilon_\psi$ of modulus $DM$ (\cref{rem:modularity}). Its Fourier expansion at infinity is given by the formula
\[
\theta_\psi(z) = \sum_{n\geq 0} r_{\psi}(n) q^n, \quad z\in \cH, \quad q:=e^{2\pi i z},
\]
where $r_\psi(0)=h/w$ if $\psi=1$, $r_\psi(0)=0$ otherwise, and for $n\geq 1$,
\[
r_\psi(n)=
    \sum_{\substack{\fa \trianglelefteq \oh \\ \Nm(\fa)=n}} \psi(\fa).
\]
Let $f\in S_k(\Gamma_0(N),\epsilon)$ be a newform of weight $k$, level $N$, nebentype $\epsilon$, and with Fourier expansion at infinity given by 
\[ 
f(z)=\sum_{n\geq 1} a_f(n) q^n.
\]
Let $\pi_f$ and $\pi_\psi$ denote the unitary automorphic representations of $\GL_2(\mathbb{A}_\Q)$ associated with $f$ and $\theta_\psi$. We consider the associated automorphic Rankin--Selberg $L$-function $L(\pi_f \times \pi_{\psi},s)$ defined, for instance, in \cite{JacquetLanglands1970,Jacquet1972:automorphicfromsII}. It is equal in the half-plane $\{ s\in \C \mid \Re(s)>1 \}$, up to multiplication by finitely many Euler factors at bad primes (\Cref{prop:Lcompare}), to the convolution $L$-series 
\[
L(\epsilon \epsilon_K\epsilon_\psi, 2s) \cdot \sum_{n\geq 1} a_f(n)r_{\psi}(n) n^{-\left(s+\frac{k+\ell}{2}-1\right)}.
\]
Assume from now on that $\epsilon=\epsilon_\psi^{-1}$, the equality being between Dirichlet characters modulo $\lcm(N,M)$. This condition implies that $L(\pi_f \times \pi_\psi,s)$ is self-dual and satisfies (after suitable completion by archimedean Euler factors) a functional equation relating its values at $s$ with its values at $1-s$. Given our various assumptions, the sign of this functional equation is $-\epsilon_K(N)$ (\cref{prop:As}). When $\epsilon_K(N)=1$ (Heegner hypothesis), $L(\pi_f \times \pi_\psi,s)$ vanishes to odd order at its center $s=1/2$ and it becomes natural to inquire about the central value of its first derivative. Under the above assumptions, our main theorem is an explicit analytic formula for this value when $M\mid N$:

\begin{theorem}\label{thm:intro_main}
There exists an explicit cuspform $\Xi_\psi\in S_k(\Gamma_0(N),\epsilon)$ (whose Fourier coefficients shall be described shortly in \Cref{thm:intro_main2}) such that for all newforms $f\in S_k(\Gamma_0(N), \epsilon)$ we have
\[
L'(\pi_f\times \pi_\psi,1/2)= \frac{(-1)^{\ell-1}(2\pi)^{k}2^{k-1}}{(k-2)! \sqrt{D} D^{\ell-1}} \cdot \prod_{\substack{p\Vert N \\ p\mid N_{\epsilon}}} \left( 1-\frac{\overline{a_f(p)}\overline{r_\psi(p)}}{p^{\frac{k+\ell-1}{2}}} \right)^{-1} \cdot
            \left\langle f, \Xi_\psi \right\rangle,
\]
where $\langle \, , \, \rangle$ denotes the Petersson inner product on the space $S_k(\Gamma_0(N),\epsilon)$.
\end{theorem}

We now give formulas for the Fourier coefficients of the cuspform $\Xi_\psi \in S_k(\Gamma_0(N),\epsilon)$ that appears in \Cref{thm:intro_main}. We need some definitions.

The theta series $\theta_\psi$ can be decomposed as a sum of partial theta series $\theta_{\cA, \psi}$ indexed by ideal classes $\cA\in \Cl_K$. These partial series belong to $M_\ell(\Gamma_0(DM), \epsilon_K \epsilon_\psi)$ with Fourier coefficients given by
$r_{\cA,\psi}(0)=\psi(\cA)/w$ if $\ell=1$ and $\fm= 1$, by $r_{\cA,\psi}(0)=0$ otherwise, and for $n\geq 1$ by
\[
r_{\cA,\psi}(n)=
    \sum_{\substack{\fa \in \cA \\ \Nm(\fa)=n}} \psi(\fa).
\]
Given a non-zero integer $t\in \Z$ and a divisor $d\mid t$, define \footnote{For $n,m\in \Z$ with $\vert n\vert=\prod_p p^{v_p(n)}$, define $n_{[m]}:=\prod_{p\mid m} p^{v_p(n)}$ and $n^{[m]}:=\mathrm{sign}(n)\prod_{p\nmid m} p^{v_p(n)}$ (see \cref{notation:n_m}).}
\[
\kappa(t,d):=\sum_{a\mid \gcd(\pdiv{N}{M},t/d)} \mu_{\mathrm{Mob}}\left( \frac{\pdiv{N}{M}}{a} \right)\frac{a}{\pdiv{N}{M}},
\]
and
\[
\eta_\cA(t,d):=
\begin{cases}
    0 & \text{ if } \gcd(d, t/d, D)\neq 1, \\
    \Kchar_{\delta_1}(d)\Kchar_{\delta_2}(-N^{[M]}\frac{t}{d})\chi_{D_1\cdot D_2}(\cA) & \text{ if } \gcd(d, t/d, D) = 1,
\end{cases}
\]
where $-D=D_1 D_2$ is a decomposition of discriminants with $\vert D_2\vert=\gcd(d,D)$ and $\chi_{D_1\cdot D_2}$ is the associated genus character (\cref{defnot:decompositions}).
We further define 
\[
\sigma_{\cA}(t):=
        \sum_{d\mid t} \kappa(t,d^{[D]})\eta_\cA(t,d) \quad \text{ and } \quad \tilde{\sigma}_\cA(t):=\sum_{d\mid t} \kappa(t,d^{[D]}) \eta_\cA(t,d) \log(t/d^2).
\]

\begin{theorem}\label{thm:intro_main2}
    Assume that $M\mid N$. For $m\geq 1$, the $m$-th Fourier coefficient of the cuspform $\Xi_{\psi}=\sum_{m\geq 1} a_{m} q^m \in S_k(\Gamma_0(N),\epsilon)$ in \cref{thm:intro_main} is given by the formula
    {\small
\begin{align*}
 &a_{m} m^{-\frac{k-\ell-1}{2}}= \\
    &(-1)^{\ell} \psi(\fd) \sum_{1 \leq t \leq \frac{mD}{N^{[M]}}} 
    \sum_{\cA \in \Cl_K} r_{\cA,\bar\psi}(mD-tN^{[M]})
    \left(\log\left( \frac{N^{[M]}}{D} \right)\sigma_{\cA}\left(t\right) + \tilde\sigma_\cA(t) \right)
    P_{\frac{k-\ell-1}{2}}^{(0,\ell-1)}\left( 1-\frac{2tN^{[M]}}{mD} \right) \\
    &+(-D)^{\ell-1}  \frac{2\varphi(M)h}{M w} r_{\bar\psi}(m)  
                 \left( 2\frac{L'(\epsilon_K,1)}{L(\epsilon_K,1)}+\log\left(\frac{DN}{4\pi^2 m}\right) + \frac{\Gamma'}{\Gamma}\left( \frac{k+\ell-1}{2} \right)+\frac{\Gamma'}{\Gamma}\left( \frac{k-\ell+1}{2}  \right) +\sum_{p\mid M} \frac{\log(p)}{p-1} \right) \\
    & +(-1)^\ell \psi(\fd)
    \sum_{t\geq 1} 
    \sum_{\cA \in \Cl_K} r_{\cA,\bar\psi}(mD+tN^{[M]})
    \sigma_{\cA}\left(-t\right)
    2Q_{\frac{k-\ell-1}{2}}^{(0,\ell-1)}\left(1+\frac{2tN^{[M]}}{mD}\right),
\end{align*}}
where $P_{\frac{k-\ell-1}{2}}^{(0,\ell-1)}$ is a Jacobi polynomial (\cref{def:jacobi_polynomial}) and $Q_{\frac{k-\ell-1}{2}}^{(0,\ell-1)}$ is a Jacobi function of the second kind (\cref{def:jacobi_function}).
\end{theorem}

\subsection{Method}

The main tool in the proof of Theorems \ref{thm:intro_main} and \ref{thm:intro_main2} is a method due to Goldfeld--Zhang \cite{Goldfeld1999:holomorphic} for computing the Fourier coefficients of holomorphic kernel functions. When $\psi$ is unramified, Theorems \ref{thm:intro_main} and \ref{thm:intro_main2} were originally obtained by Gross--Zagier \cite{Gross1986:Heegner} when $\ell=1$ and by Shnidman and the second-named author \cite{Lilienfeldt2024:Derivatives} when $\ell>1$ by using the Rankin--Selberg method, which is based on properties of non-holomorphic Eisenstein series and requires the computation of traces and holomorphic projections. The Goldfeld--Zhang method on the other hand is based on properties of Poincaré series and avoids these steps. 

\subsubsection{The Goldfeld--Zhang method revisited}

The ramified situation considered in this paper requires us to extend the Goldfeld--Zhang method to the setting of cuspforms with non-trivial nebentypes and odd weights. This extension is of independent interest, and we therefore include a precise statement in this introduction. We take the opportunity to clarify and correct in this paper some of the proofs and formulas of Goldfeld--Zhang: \cref{as:changes_to_gz} compares our formulas with the ones of Goldfeld--Zhang and includes a list of corrections. We now describe our extension of their method.

Let $k, \ell, R$ and $N$ be positive integers with $R$ square-free.
Let $\epsilon$ and $\gchar$ be two Dirichlet character modulo $N$ and $R$ respectively.
We will assume that $k \geq 4$.
Let $f \in S_k(\Gamma_0(N), \epsilon)$ and $g \in M_\ell(\Gamma_0(R), \gchar)$ be modular forms with Fourier expansions
\begin{equation*}
f(z) = \sum_{n = 1}^\infty
        a(n)
        n^{\frac{k - 1}{2}}
        q^n
\quad \text{ and } \quad
    g(z) = b(0) + \sum_{n = 1}^\infty
        b(n)
        n^{\frac{\ell - 1}{2}}
        q^n.
\end{equation*}
We define a Dirichlet series for $\Re(s) > \frac{\ell+1}{2}$
by
\[
L(f \otimes g, s):=\sum_{n=1}^\infty \frac{a(n)b(n)}{n^s}.
\] 
The association $f \mapsto L(f \otimes g, s)$ defines a linear form on the space $S_k(\Gamma_0(N), \epsilon)$ which is equipped with the Petersson product $\langle \,, \, \rangle$. The latter being a perfect pairing implies the existence of a unique cuspform $\Phi_{\conj{s}, g}:=\Phi_{\conj{s}, g, k, N, \epsilon} \in S_k(\Gamma_0(N), \epsilon)$, called the holomorphic kernel function attached to $g$, satisfying
\[
L(f \otimes g, s) = \langle f, \Phi_{\conj{s}, g} \rangle, \qquad \text{for all } f \in S_k(\Gamma_0(N), \epsilon).
\]
The name of the game is to explicitly compute the Fourier coefficients of the holomorphic kernel function. This is achieved by interpreting the $m$-th Fourier coefficient in terms of $L(P_{m} \otimes g, s)$ where $P_m\in S_k(\Gamma_0(N), \epsilon)$ is the $m$-th Poincaré series (\Cref{thm:main_result_for_coefficients}). 

It turns out that cleaner formulas can be obtained when restricting attention to $f\in S_k^{\mathrm{new}}(\Gamma_0(N),\epsilon)$ by modifying the holomorphic kernel by appropriate linear combinations of oldforms. To state the result, we need some notation.

Consider a decomposition $R = \rho  \rho'$. Since $R$ is square-free, $\gcd(\rho,\rho')=1$ and there is a corresponding decomposition of Dirichlet characters $\epsilon_g=\epsilon_{g,\rho}\epsilon_{g,\rho'}$ of respective moduli $\rho$ and $\rho'$.
Let $q$ be the conductor of $\epsilon \gchar_{\rho'}$ and let $\indchar_{\rho'}$ be the corresponding primitive character modulo $q$.
Let $X_\rho := \ndiv{\lcm(N, \rho')}{q}$.
For any divisor $e | X_\rho$, we define
\begin{equation*}
    A_s^\rho(e) := \frac{
        \Gamma(\frac{\ell + k}{2} - s)
        (2 \pi)^{2s}
        \gchar_{\rho} 
        \xi_{\rho'}(e)
        }{
            \Gamma(\frac{k-\ell}{2} + s)
            L^{(e)}(\gchar_{\rho} \xi_{\rho'}, 2s)
            e^{2s - 1}
        }.
\end{equation*}
Moreover, with $\rho$ and $e$ as above and $m > 0$, we define
\begin{equation*}
    T^\rho_{m, e}(s) =
    \frac{\rho^{\frac{1}{2} - s} i^\ell}{2 \pi}
    \epsilon(\rho)
    \sum_{n = 0}^\infty
        b^\rho(n)
        S^\rho_e(s, m\rho - n)
        \tilde{V}_s(n, \rho m),
\end{equation*}
with $S^\rho_e(s, m\rho - n)$ a Ramanujan sum (\Cref{prop:sum_of_generalized_ramanujan_sum}) and
\begin{equation*}
    \tilde{V}_s(n, m) = \begin{cases}
        \Gamma(\ell)^{-1} m^{s - \frac{\ell + 1}{2}}
        & \text{if } n = 0, \\
        \tilde{I}_s \left( \frac{m}{n} \right)
        n^{s - 1} & \text{if } n > 0,
    \end{cases}
\end{equation*}
with $\tilde I_s$ a Mellin--Barnes type integral (\cref{def:mellin_barnes} and \cref{prop:mellin_barnes_func_eq}). In the above formula for $T_{m,e}^\rho(s)$, the quantity $b^\rho(n)$ with $n\geq 0$ is the $n$-th Fourier coefficient of the Atkin--Lehner translate $g^\rho$, see \eqref{def_eq:atkin_lehner_involution} and \eqref{eq:g_delta_fourier_expansion}. 

We prove the following generalization of \cite[Proposition 9.1]{Goldfeld1999:holomorphic}: 

\begin{theorem}\label{thm:intro_GZ2}
    Let $R$ be square-free and $k\geq 4$. Set $P:=\gcd(N,R)$ and $D:=R/P$. Then $R=DP$ with $P | N$ and $\gcd(N, D)=1$.
    Let $\fchar$ and $\gchar$ be Dirichlet characters modulo $N$ and $R$. Write $\fchar':=\fchar_{N^{[P]}}$ and $\fchar_P:=\fchar_{N_{[P]}}$ so that $\fchar = \fchar' \fchar_P$. Similarly, write $\gchar':=\gchar_{R/P}$ so that $\gchar = \gchar' \gchar_P$. Assume that $\gchar'$ is primitive.
    Write $C'$ for the conductor of $\fchar'$, $C_P$ for the conductor of $\fchar_P \gchar_P$ and $C = C' C_P$ .
    Let $\gbd$ be a bound on the coefficients of $g$ and its Atkin--Lehner translates as in \eqref{def_eq:g_coefficient_bound}.
    For $s \in \C$, define the modified holomorphic kernel by
    \begin{equation*}
        \tilde{\Phi}_{s, g}(z)
        := \frac{(k-2)!}{(4\pi)^{k-1}}
            \sum_{\pdiv{N}{C' P} | e|N}
            \frac{\ndiv{e}{C}}{\ndiv{N}{C}}
            \lconj{A^1_{\conj{s}}(\ndiv{e}{C})^{-1}}
            \Phi_{s, g, e}(z),
    \end{equation*}
    where $\Phi_{s, g, e}$ is the holomorphic kernel of level $e$.
    Then $\tilde{\Phi}_{\conj{s}, g} \in S_k(\Gamma_0(N), \epsilon)$, and for all $f \in S^\mathrm{new}_k(\Gamma_0(N), \epsilon)$, we have
    \begin{equation*}
        L(f \otimes g, s) = 
            \frac{(4\pi)^{k-1}}{(k-2)!}
            \frac{
                \Gamma(\frac{k+\ell}{2} - s)
                (2\pi)^{2s}
                \xi_R(\ndiv{N}{C})
            }{
                \Gamma(\frac{k-\ell}{2} + s)
                L^{(N)}(\xi_R, 2s)
                (\ndiv{N}{C})^{2s - 1}
            }
            \langle f, \tilde{\Phi}_{\conj{s}, g} \rangle,
    \end{equation*}
    where $\xi_R$ is the primitive character modulo $C D$ that induces the character $\epsilon \gchar$ modulo $N D P$.
    Moreover, $\tilde{\Phi}_{\conj{s}, g}$ has Fourier expansion
    \begin{equation*}
        \tilde{\Phi}_{\conj{s}, g}(z) = \sum_{m = 1}^\infty
            \tilde{\phi}_{\conj{s}, g}(m)
            m^{\frac{k-1}{2}}
            q^m,
    \end{equation*}
    with coefficients $\tilde{\phi}_{\conj{s}, g}(m)$ for $1 < \Re(s) < \frac{k-1}{2} - \gbd$ given by
    \begin{equation*}
        \lconj{\tilde{\phi}_{\conj{s}, g}(m)} =
        \frac{b(m)}{m^s}
            \sum_{\pdiv{N}{C' P} | e|N}
            \frac{\ndiv{e}{C}}{\ndiv{N}{C}}
            A^1_s(\ndiv{e}{C})^{-1}
            +
            2 \pi i^{-k}
            \sum_{a | \tilde{N}}
            \mu_{\mathrm{Mob}} \left( \frac{\tilde{N}}{a} \right)
            \frac{a\ndiv{N}{C' P}}{\ndiv{N}{C}}
            T_{m, a\ndiv{N}{C' P}}(s).
    \end{equation*}
    where $\tilde{N} := \ndiv{(\pdiv{N}{P})}{C}$ and $T_{m, e}(s) := \sum_{\rho | R} T^\rho_{m, e}(s)$ for all $e | \ndiv{N}{C}$.
\end{theorem}

\begin{remark}
    It should be noted that Nelson \cite{Nelson2013:Stable} previously extended the work of Goldfeld--Zhang \cite{Goldfeld1999:holomorphic} on the Rankin--Selberg holomorphic kernel to deal with cuspforms $f$ of arbitrary weight $k$ and nebentype $\epsilon$ while requiring $g$ to be cuspidal \cite[Theorem 2.4]{Nelson2013:Stable}. Nelson did not extend the notion of modified holomorphic kernel that we crucially need in this paper, but gave a corrected version of the modified holomorphic kernel when $k$ is even, $\epsilon=1$, and $g$ is cuspidal \cite[Theorem 2.5]{Nelson2013:Stable}. Moreover, he gave a list \cite[(1)-(7), p. 2602-2603]{Nelson2013:Stable} of discrepancies found in \cite{Goldfeld1999:holomorphic}, which forms a subset of our list in \cref{as:changes_to_gz}.
\end{remark}

\subsubsection{Outline of proof}\label{s:outlineproof}

The proof of Theorems \ref{thm:intro_main} and \ref{thm:intro_main2} proceeds by applying \Cref{thm:intro_GZ2} in the case where $g=\theta_{\cA, \psi}$ is a partial theta series. Computing the factors $T_{m, e}$ that appear in \Cref{thm:intro_GZ2} requires knowing explicit formulas for the Fourier coefficients of the Atkin--Lehner translates of $\theta_{\cA,\psi}$. In order to gain access to these coefficients, we prove a general $\SL_2(\Z)$-transformation law for $\theta_{\cA,\psi}$, generalizing \cite[Lemma IV (2.3)]{Gross1986:Heegner}. The precise formula is \Cref{cor:full_SL2_transf}, which might be of independent interest. Combining \Cref{thm:intro_GZ2} and \Cref{cor:full_SL2_transf} allows us to obtain explicit formulas for the Fourier coefficients of the modified holomorphic kernel $\tilde{\Phi}_{\bar s, \theta_{\cA, \psi}}$ attached to $\theta_{\cA, \psi}$. This is \Cref{thm:hk_theta_coefficients}, which generalizes \cite[Theorem 11.5]{Goldfeld1999:holomorphic}. 
Theorems \ref{thm:intro_main} and \ref{thm:intro_main2} are then obtained by taking the derivative with respect to $s$ of the explicit Fourier coefficients of $\tilde{\Phi}_{\bar s, \theta_{\cA, \psi}}$ obtained in \Cref{thm:hk_theta_coefficients} and evaluating at $s=1/2$. This is done in \Cref{thm:central_derivative}. Note that the assumption $M\mid N$ is only assumed starting from Section \ref{ss:MHK_theta}.

\subsection{The Beilinson--Bloch conjecture}\label{s:bb}
Let $Y$ be a smooth and proper variety over a number field $F$. For any integer $0\leq j \leq \dim(Y)$, let $\CH^{j}(Y)_0$ denote the Chow group of null-homologous algebraic cycles of codimension $j$ modulo rational equivalence. The Beilinson--Bloch conjecture \cite{beilinsonheight, Bloch1984:cycle1} predicts the equality
\[
\dim_\Q \CH^{j}(Y)_0 \otimes \Q = \ord_{s = j} L(H^{2j-1}(Y),s),
\]
where $L(H^{2j-1}(Y),s)$ denotes the $L$-function attached to the compatible system of $\ell$-adic $\Gal_F$-representations $\{ H^{2j -1}_{\mathrm{et}}(Y_{\bar F}, \Q_\ell(j)) \}_\ell$. 

In our setting, the shifted $L$-function 
\begin{equation}\label{eq:Lfct_intro}
L(f,\psi,s):=L\left(\pi_f \times \pi_{\psi}, s-\frac{k+\ell}{2} +1\right)
\end{equation}
is a factor of $L(H^{k+\ell-2}(X),s)$, where $X = W_{k-2} \times A^{\ell-1}$ is a generalized Kuga--Sato variety defined over some abelian extension of $K$. Here, $W_{k-2} \longrightarrow X(N)$ is the Kuga--Sato variety realizing the motive of $f$ \cite{Scholl1990:Inventiones} and $A$ is some elliptic curve with CM by $K$. Let $c:=\frac{k+\ell-1}{2}$ be the center of the functional equation of $L(f,\psi,s)$. Note that the condition $k\equiv \ell-1 \pmod 2$ implies that $c$ is an integer.
The Beilinson--Bloch conjecture predicts in this case that
\[
\ord_{s=c} L(f,\psi,s)=1 \implies \dim_{\Q} \CH^{c}(X)_{0}\otimes_\Z \Q \geq 1.
\]
Under the strong Heegner hypothesis (i.e., every prime dividing $N$ splits in $K$), and when $\ell\leq k$ as in this paper, natural candidates for a non-torsion element in $\CH^{c}(X)_{0}$ were constructed by Bertolini--Darmon--Prasanna \cite{BDP:DukeGHC,BDP:CrelleConiveau} in the form of so-called generalized Heegner cycles. 

We expect there to exist an algebraic cycle $\Delta_\psi \in \CH^{c}(X)_0 \otimes \C$ defined by some $\C$-linear combination of generalized Heegner cycles such that the Fourier coefficients $a_m$ described in \Cref{thm:intro_main2} satisfy
\begin{equation}\label{eq:am}
a_m \doteq \langle \Delta_\psi, T_m\Delta_\psi \rangle^{\mathrm{BB}}, \qquad \forall (m,N)=1,
\end{equation}
where $\doteq$ means equality up to an explicit non-zero constant independent of $m$. Here, $T_m$ is the $m$-th Hecke correspondence on $X$ and
\[
\langle \, , \, \rangle^{\mathrm{BB}} \colon \CH^{c}(X)_0  \times \CH^{c}(X)_0  \to \R
\]
denotes the (conjecturally defined) height pairing of Beilinson--Bloch \cite{beilinsonheight, Bloch1984:heightpairing} in arithmetic middle degree, which is known to be well defined for generalized Heegner cycles. Equation \eqref{eq:am} is known to hold when $\psi$ is unramified by \cite[Theorem 13.1]{Lilienfeldt2024:Derivatives} and leads by standard arguments to the height formula \cite[Theorem 13.4]{Lilienfeldt2024:Derivatives}  
\begin{equation}\label{thm:LS24}
L'(f,\psi,c) \doteq \langle \Delta_{\psi,f}, \Delta_{\psi,f} \rangle^{\mathrm{BB}},
\end{equation}
which generalizes the famous Gross--Zagier height formula for Heegner points \cite{Gross1986:Heegner}, as well as Zhang's height formula for Heegner cycles \cite{Zhang1997:heightsHC}. 

A height formula similar to \eqref{thm:LS24} is expected to hold in the ramified case. Theorems \ref{thm:intro_main} and \ref{thm:intro_main2} provide the analytic half of the argument for such a height formula in a ramified setting. The arithmetic step (i.e., the height calculation) remains to be done, but one can already use \Cref{thm:intro_main2} to plausibly distinguish the archimedean contribution of the height from the non-archimedean one. In fact, it seems likely that  
{\small
\begin{multline*}
   m^{-\frac{k-\ell-1}{2}}\langle \Delta_\psi, T_m\Delta_\psi \rangle^{\mathrm{BB}}_{\mathrm{non-arch}} \doteq (-D)^{\ell-1}  \frac{2\varphi(M)h}{M w} r_{\bar\psi}(m)  
                 \log\left(\frac{N}{m}\right)   
                 \\ + (-1)^{\ell} \psi(\fd) \sum_{1 \leq t \leq \frac{mD}{N^{[M]}}} 
    \sum_{\cA \in \Cl_K} r_{\cA,\bar\psi}(mD-tN^{[M]})
    \left(\log\left( \frac{N^{[M]}}{D} \right)\sigma_{\cA}\left(t\right) + \tilde\sigma_\cA(t) \right)
    P_{\frac{k-\ell-1}{2}}^{(0,\ell-1)}\left( 1-\frac{2tN^{[M]}}{mD} \right)
\end{multline*}}
and
{\small
\begin{multline*}
   m^{-\frac{k-\ell-1}{2}}\langle \Delta_\psi, T_m\Delta_\psi \rangle^{\mathrm{BB}}_{\mathrm{arch}}  \doteq (-1)^\ell \psi(\fd)
    \sum_{t\geq 1} 
    \sum_{\cA \in \Cl_K} r_{\cA,\bar\psi}(mD+tN^{[M]})
    \sigma_{\cA}\left(-t\right)
    2Q_{\frac{k-\ell-1}{2}}^{(0,\ell-1)}\left(1+\frac{2tN^{[M]}}{mD}\right) \\
+(-D)^{\ell-1}  \frac{2\varphi(M)h}{M w} r_{\bar\psi}(m)  
                 \left( 2\frac{L'(\epsilon_K,1)}{L(\epsilon_K,1)}+\log\left(\frac{D}{4\pi^2}\right) + \frac{\Gamma'}{\Gamma}\left( \frac{k+\ell-1}{2} \right)+\frac{\Gamma'}{\Gamma}\left( \frac{k-\ell+1}{2}  \right) +\sum_{p\mid M} \frac{\log(p)}{p-1} \right). 
\end{multline*}}

These predictions should be used as guidelines for future height calculations in the ramified case with the goal of generalizing the results of \cite{Lilienfeldt2024:Derivatives}. Among other things, this would entail re-doing Gross and Zagier’s deformation theoretic computations on the modular curve $X_1(N)$.

\subsection{Assumptions}

We have compiled a list (with comments) of the various assumptions needed in Theorems \ref{thm:intro_main} and \ref{thm:intro_main2}:
\begin{enumerate}
    \item $N\geq 1$ and $0\leq \ell-1 \leq k-1$ are integers; \\
    \emph{The assumption $\ell\leq k$ forces the archimedean local root number to be $-1$, which explains the minus sign in the global root number $-\epsilon_K(N)$. It also places us in a geometric situation where generalized Heegner cycles on generalized Kuga--Sato varieties are available. The geometric situation when $\ell > k$ is vastly different and is the subject of recent work of Ichino--Prasanna \cite{IchinoPrasanna2026}.}
    \item $k\equiv \ell-1 \pmod 2$;  \\
    \emph{This ensures that the center $c=\frac{k+\ell-1}{2}$ of $L(f,\psi,s)$ defined in \eqref{eq:Lfct_intro} is an integer.}
    \item $k\geq 4$; \\
    \emph{The condition $k\geq 4$ is needed to ensure good convergence properties in the Goldfeld--Zhang method. In the original Goldfeld--Zhang paper \cite{Goldfeld1999:holomorphic}, the case $k=2$ requires modifications that are not taken into account there. These modifications are akin to those dealt with in the original Gross--Zagier paper \cite{Gross1986:Heegner} when $k=2$.} 
    \item $f\in S_k(\Gamma_0(N), \epsilon)$ is a newform with nebentype $\epsilon$ of conductor $N_{\epsilon} \mid N$; \\
    \emph{This assumption on $f$ being a newform is needed to define the automorphic $L$-function and ensure it satisfies a nice symmetric functional equation. This assumption is not needed in the unramified case where the naive Rankin--Selberg convolution $L$-series already satisfies the desired functional equation.} 
    \item $K$ is an imaginary quadratic field with odd discriminant $-D$; \\
    \emph{The discriminant being odd is equivalent to it being square-free, which is a standard simplifying assumption in the subject and is assumed in both \cite{Gross1986:Heegner} and \cite{Goldfeld1999:holomorphic}.}
    \item $(N,D)=1$; \\
    \emph{This is a standard simplifying assumption in the subject that is also assumed in \cite{Gross1986:Heegner}.}
    \item $\psi$ is a primitive Gr\"ossencharacter of $K$ of type $(\ell-1, 0)$ and conductor $\fm$ of norm $M$; \\
    \emph{There is no loss of generality in assuming the infinity type of $\psi$ is of this shape as we can always multiply it by suitable powers of the norm characters with the effect of shifting the parameter $s$ of the various $L$-functions.}
    \item $\epsilon\epsilon_\psi=1$ ; \\
    \emph{This ensures the self-duality of the Rankin--Selberg $L$-function $L(\pi_f\times \pi_\psi, s)$ (\cref{rmk:self-dual}). Note that it forces the divisibility condition $N_{\epsilon} \mid M$.}
    \item $M$ is square-free and coprime to $D$; \\
    \emph{This is a sort of Heegner hypothesis. In fact, since $M$ is the norm of an ideal $\fm$ by $(7)$ and coprime to $D$, $M$ is square-free implies that any prime dividing $M$ splits in $K$. This is a simplifying hypothesis that is needed in the proof of \Cref{thm:intro_GZ2}. In their work \cite{Goldfeld1999:holomorphic}, Goldfeld--Zhang similarly only work with modular forms $g$ whose level $R$ is square-free.}
    \item $M\mid N$; \\
    \emph{The assumption $M\mid N$ is equivalent to $\gchar'$ being primitive when $g=\theta_{\cA, \psi}$ (\cref{lem:MmidNiff}), a crucial condition needed to apply \cref{thm:intro_GZ2}. It should be possible to remove this assumption at the cost of generalizing \cref{thm:intro_GZ2} (at least in the case where $g$ is a partial theta series), but the resulting formulas will likely be quite complicated.}
    \item $(K,N)$ satisfies the Heegner hypothesis $\epsilon_K(N)=1$; \\
    \emph{Under this assumption, the $L$-function $L(\pi_f\times \pi_\psi, s)$ has global root number $-1$, so that $\ord_{s=1/2} L(\pi_f\times \pi_\psi, s) \equiv 1 \pmod 2$.}
\end{enumerate}

In certain results and sections, some of these assumptions can be relaxed. The assumptions will always be made precise in the statements of the results.

\subsection{Outline}

\Cref{s:prelim} contains preliminaries such as functional equations for additive twists of $L$-functions of modular forms (\cref{ss:l_series_modular_form}) and a collection of definitions and properties of various special functions (\cref{s:special_functions}) including Mellin--Barnes type integrals, Ramanujan type series, Jacobi polynomials and Jacobi functions of the second kind.
\Cref{ss:hk_basics} contains the generalization of the Goldfeld--Zhang method (Theorems \ref{thm:main_result_for_coefficients} and \ref{prop:hk_coefficients_2}). \Cref{s:theta} is concerned with theta series attached to Hecke character of imaginary quadratic fields. \Cref{ss:hecke} recalls properties of Hecke characters and \Cref{ss:CMtheta} introduces the associated theta series and proves the  $\SL_2(\Z)$-transformation properties (\Cref{cor:full_SL2_transf}) mentioned in \Cref{s:outlineproof}. \Cref{s:RSLfct} introduces the Rankin--Selberg $L$-function $L(\pi_f\times \pi_\psi, s)$. The Euler factors are explicitly described (\Cref{prop:Lcompare}) and the functional equation of Li is stated in this context (\Cref{coro:FELi}). \Cref{s:derivative} contains the proof of Theorems \ref{thm:intro_main} and \ref{thm:intro_main2}. \Cref{ss:MHK_theta} computes the modified holomorphic kernel of a partial CM theta series under the assumption $M\mid N$ (\Cref{thm:hk_theta_coefficients}). \Cref{ss:central_derivative} uses this modified holomorphic kernel to obtain the central derivative formula (\Cref{thm:central_derivative}).

\subsection{Notation and conventions}

Given $z\in \cH$, $q:=q(z)=e^{2\pi i z}=:e(z)$. If $\fa \trianglelefteq \cO$, the absolute norm of $\fa$ is denoted $\Nm(\fa)$. If $\fb\trianglelefteq \cO$, then $(\fa,\fb):=\gcd(\fa,\fb)$. For integers $n,m$ with $0\neq \vert n\vert=\prod_p p^{v_p(n)}$, define $n_{[m]}:=\prod_{p\mid m} p^{v_p(n)}$ and $n^{[m]}:=\mathrm{sign}(n)\prod_{p\nmid m} p^{v_p(n)}$. For $n = 0$, we define $\pdiv{n}{m} = 0$ and $\ndiv{n}{m} = 1$. If $R=\rho_1\rho_2$ is a decomposition of a square-free integer, we sometimes interchangeably use the notation $\rho=\rho_1$ and $\rho'=\rho_2$ to increase readability. Given an ideal class $\cA\in \Cl_K$, $\cA^+$ denotes the set of non-zero integral ideals in $\cA$. We use the notation $\mu_{\mathrm{Mob}}$ to denote the M\"obius function and to avoid conflicts of notation with $\mu$, which is sometimes used for variables. A newform is by definition an element $f\in S_k^{\mathrm{new}}(\Gamma_0(N), \epsilon)$ that is an eigenform for all Hecke operators $T_p$ with $p\nmid N$ and is normalized in the sense that $a_1(f)=1$.

{\bf AI statement.}
This paper contains no AI-generated text. 
Gemini 3.1 Pro and GPT-5 were used as enhanced search engines during the project, but not for ideation. For instance, these tools proved useful for identifying and checking some of the identities in Appendix B.
Code was written by the first-named author in SageMath \cite{sagemath}, with assistance from GPT-5, to numerically verify many of our calculations. Claude Opus 5.5 was used to proofread the mathematical content of the paper just before the arXiv submission, resulting in a few minor fixes (e.g., a sign error in \Cref{cor:full_SL2_transf}).

{\bf Acknowledgements.} 
The unramified case (i.e., $M=1$) was worked out using the Goldfeld--Zhang method in the first-named author's 2025 Leiden University MSc Thesis \cite{Lawson:thesis} written under the supervision of the second-named author. The thesis served as the starting point for the current project. \Cref{s:prelim} and \Cref{as:changes_to_gz} were extracted almost verbatim from \cite{Lawson:thesis}. The authors are grateful to the Mathematical Institute of Leiden University where their collaboration began.   

\section{Preliminaries}\label{s:prelim}

\subsection{Additively twisted $L$-series of modular forms}\label{ss:l_series_modular_form}

We shall define the twisted $L$-series $L_g(s, \frac{a}{c})$ associated to a modular form $g \in M_\ell(\Gamma_0(R), \gchar)$ of weight $\ell \geq 1$, square-free level $R$, and nebentype $\epsilon_g$ modulo $R$.
We will see that $L_g(s, \frac{a}{c})$ can be extended meromorphically to the complex plane (holomorphically if $g$ is a cuspform) and that it satisfies a functional equation relating $L_g(s, \frac{a}{c})$ to the twisted $L$-series of an Atkin--Lehner translate of $g$ (\Cref{prop:twisted_L_func_equation}).
We end the section by giving a bound for $L_g(s, \frac{a}{c})$ in certain vertical strips of the complex plane that is polynomial in $\Im(s)$ (\Cref{prop:L_function_bound}).

\subsubsection{Definition}
Let $g \in M_\ell(\Gamma_0(R), \gchar)$ be a modular form with $R$ a square-free integer.
Consider its Fourier expansion given by
\begin{equation*}
    g(z) = b(0) + \sum_{n = 1}^\infty
        b(n)
        n^{\frac{\ell - 1}{2}}
        q^n,
\end{equation*}
where $z\in \cH$ and $q:=q(z)=e^{2 \pi i z}$.

\begin{lemma}\label{lemma:fourier_coefficients_bound}
    If $g \in \Ec_\ell(\Gamma_0(R), \gchar)$ is in the Eisenstein subspace, then $b(n) = O(n^{\frac{\ell-1}{2} + \varepsilon})$ as $n \to \infty$, for any $\varepsilon > 0$.
    If $g \in S_\ell(\Gamma_0(R), \gchar)$, then $b(n) = O(n^\varepsilon)$ as $n \to \infty$, for any $\varepsilon > 0$.
    In particular, for general $g \in M_\ell(\Gamma_0(R), \gchar)$, one has $b(n) = O(n^\gamma)$ as $n \to \infty$, for any $\gamma > \frac{\ell-1}{2}$.
\end{lemma}

\begin{proof}
    In the case $g \in \Ec_\ell(\Gamma_0(R), \gchar)$, we use the explicit Fourier expansion of a basis for $\Ec_\ell(\Gamma(R))$ given by \cite[Theorem 4.2.3]{Diamond2005:FirstCourse}.
    In the case $g \in S_\ell(\Gamma_0(R), \gchar)$, this is a consequence of Deligne's proof of the Weil conjectures, see also \cite[Section 14.9]{Iwaniec2004:analytic}.
\end{proof}

We can associate an $L$-series to $g$ given by
\begin{equation}\label{def_eq:modular_form_L_series}
    L_g(s) = \sum_{n = 1}^\infty \frac{b(n)}{n^s}.
\end{equation}
If we have a bound of the form $b(n) = O(n^\gbd)$ as $n \to \infty$ for some $\gbd > 0$, then the sum converges absolutely for $\Re(s) > 1 + \gbd$ and defines an analytic function there.
By \Cref{lemma:fourier_coefficients_bound}, we can always take any $\gbd > \frac{\ell - 1}{2}$.
More generally, given integers $a$ and $c$ with $\gcd(a, c) = 1$, we can consider the twisted $L$-series
\begin{equation}\label{def_eq:twisted_L_series}
    L_g(s, \tfrac{a}{c}) = \sum_{n = 1}^\infty
        \frac{b(n)}{n^s} e^{2 \pi i n \frac{a}{c}}.
\end{equation}
This also defines an analytic function on $\Re(s) > 1 + \gbd$ and only depends on the class of $a \pmod{c}$.

\subsubsection{Functional equations}

Fix a decomposition $R = \rho  \rho'$.
As $R$ is assumed to be square-free, we have $\gcd(\rho, \rho') = 1$. We can thus find integers $x, y \in \Z$ with $x \rho - y \rho' = 1$ and define the matrix
\begin{equation*}
    \omega_{\rho} = \mat{x}{y}{\rho'}{\rho} \mat{\rho}{0}{0}{1} =
        \mat{x \rho}{y}{R}{\rho}.
\end{equation*}
Note that $\omega_{\rho}$ has determinant $\rho$.
We now define
\begin{equation}\label{def_eq:atkin_lehner_involution}
    g^\rho := g|_\ell \omega_\rho \qquad \text{ and } \qquad \gchar^\rho := \gchar_{\rho}^{-1}  \gchar_{\rho'}.
\end{equation}
Here $\gchar_\rho$ and $\gchar_{\rho'}$ denote the unique Dirichlet characters modulo $\rho$ and $\rho'$, respectively, such that $\gchar = \gchar_{\rho}  \gchar_{\rho'}$.
We note that $\omega_\rho^2 = \rho  \gamma$ for some $\gamma \in \Gamma_0(R)$, so $(g^\rho)^\rho$ is again equal to $g$ up to multiplication by its nebentype.
Slashing with $\omega_\rho$ is an example of an Atkin--Lehner operator.
It is not difficult to see that $g^\rho \in M_\ell(\Gamma_0(R), \gchar^\rho)$ and that $g^\rho$ is a cuspform if and only if $g$ is a cuspform. As a consequence, $g^\rho$ has a Fourier expansion that we express as
\begin{equation}\label{eq:g_delta_fourier_expansion}
    g^\rho(z) = b^\rho(0) + \sum_{n = 1}^\infty b^\rho(n) n^{\frac{\ell - 1}{2}} q^n.
\end{equation}

\begin{remark}
    The modular form $g^\rho$ is related to the behavior of $g$ at the cusps of $\Gamma_1(R)$ of the form $\frac{a}{c}$ with $\rho' = \gcd(R, c)$.
\end{remark}

\begin{proposition}\label{prop:twisted_L_func_equation}
    Let $g \in M_\ell(\Gamma_0(R), \gchar)$ with $R$ square-free.
    Let $a, c \in \Z$ with $\gcd(a, c) = 1$.
    Decompose $R$ as $R = \rho  \rho'$, where $\rho' = \gcd(R, c)$.
    Then:
    \begin{enumerate}
        \item The function $L_g(s, \frac{a}{c})$ can be extended meromorphically to the complex plane and its only possible pole is a simple pole at $s = \frac{\ell + 1}{2}$ with residue
        \begin{equation*}
            \Res_{s=\frac{\ell + 1}{2}}\left(L_g\left(s, \frac{a}{c}\right) \right) =
            \frac{(2\pi)^\ell}{\Gamma(\ell)} \gchar_\rho\left(\frac{c}{\rho'}\right)
            \gchar_{\rho'}^{-1}(a\rho)
            \rho^{-\frac{\ell}{2}}
            i^\ell
            c^{-\ell}
            b^\rho(0).
        \end{equation*}

        \item The function $L_g(s, \frac{a}{c})$ satisfies the functional equation
    \begin{equation*}
        L_g \left( s, \frac{a}{c} \right)
         = i^\ell
            \gchar_\rho \left( \frac{c}{\rho'} \right)
            \epsilon^{-1}_{g,\rho'} (a \rho)
            \left( \frac{\rho c^2}{4 \pi^2} \right)^{\frac{1}{2} - s}
            \frac{\Gamma(\frac{\ell + 1}{2} - s)}{\Gamma(\frac{\ell - 1}{2} + s)}
            L_{g^\rho} \left( 1 - s, - \frac{\lconj{a \rho}}{c} \right),
    \end{equation*}
    where we let $\lconj{a \rho}$ denote the inverse of $a \rho \pmod c$.
    \end{enumerate}
\end{proposition}

We shall follow the approach in \cite[Proposition 4.2]{Goldfeld1999:holomorphic}.
The proof of the proposition involves the Mellin transform
\begin{equation*}
    \int_0^\infty
            \left[ g \left( \frac{a}{c} + iy \right) - b(0) \right]
            y^{\frac{\ell-1}{2}+s}
            \frac{dy}{y}.
\end{equation*}
In order to manipulate this integral, we will need the following lemma.

\begin{lemma}\label{lemma:g_inversion}
    Let $g \in M_\ell(\Gamma_0(R), \gchar)$ with $R$ square-free.
    Let $a, c \in \Z$ with $\gcd(a, c) = 1$ and decompose $R = \rho  \rho'$ where $\gcd(c, R) = \rho'$.
    Then for all real $y > 0$, we have
    \begin{equation*}
        g \left( \frac{a}{c} + iy \right)
        =
        i^{\ell}
        (cy)^{-\ell}
        \gchar_\rho \left( \frac{c}{\rho'} \right) \gchar_{\rho'}^{-1}(a \rho)
        \rho^{-\frac{\ell}{2}}
        g^\rho \left( \frac{-\lconj{a \rho}}{c} + \frac{i}{c^2 \rho y}\right),
    \end{equation*}
    where we let $\lconj{a \rho}$ denote the inverse of $a \rho \pmod{c}$.
\end{lemma}
\begin{proof}
    Let $x, y \in \Z$ be integers such that $x \rho - y \rho' = 1$.
    Let $\gamma = \smat{a}{b}{c}{d} \in \SL_2(\Z)$ with $\rho|d$ and set
    \begin{equation*}
        \gamma'
        = \gamma
            \mat{x}{y}{\rho'}{\rho}^{-1}
        = \begin{pmatrix}
            a \rho - b \rho' & -a y + bx \\
            c \rho - d \rho' & -cy + dx
          \end{pmatrix} \in \Gamma_0(R).
    \end{equation*}
    Now observe that
    \begin{equation*}
        \gamma
        = \gamma'
            \mat{x}{y}{\rho'}{\rho}
        = \gamma' \omega_\rho \mat{\rho^{-1}}{0}{0}{1}.
    \end{equation*}
    If we use $\rho|d$, $\rho'|c$, $-y\rho' \equiv 1 \pmod{\rho}$, $x\rho \equiv 1 \pmod{\rho'}$ and $ad \equiv 1 \pmod c$, we find that
    \begin{equation*}
        \gchar(-cy + dx)
        = \gchar_{\rho}(-cy + dx)
        \gchar_{\rho'}(-cy + dx)
        = \gchar_{\rho}(-cy)
            \gchar_{\rho'}(dx)
        = \gchar_{\rho}\left( \frac{c}{\rho'} \right)
            \gchar_{\rho'}^{-1}(a \rho),
    \end{equation*}
    and thus
    \begin{multline}\label{eq:gamma_z_to_gamma_delta_z}
        (g|_\ell \gamma)(z)
        = \Big(g|_\ell  {\gamma'} {\omega_\rho} {\smat{\rho^{-1}}{0}{0}{1}}\Big)(z)
        = \rho^{-\frac{\ell}{2}}
            \gchar(-cy + dx)  (g|_\ell {\omega_\rho}) \left( \frac{z}{\rho} \right) \\
        = \gchar(-cy + dx)
            \rho^{-\frac{\ell}{2}}
            g^\rho \left( \frac{z}{\rho} \right)
        = \gchar_\rho \left(\frac{c}{\rho'} \right)
            \gchar_{\rho'}^{-1}(a\rho)
            \rho^{-\frac{\ell}{2}}
            g^\rho \left( \frac{z}{\rho} \right).
    \end{multline}
    Next, note that $\gamma z = \frac{a}{c} - \frac{1}{c(cz + d)}$.
    Combined with \eqref{eq:gamma_z_to_gamma_delta_z}, this yields the following equality:
    \begin{equation*}
        (cz + d)^{-\ell} g\left( \frac{a}{c} - \frac{1}{c(cz + d)} \right)
        = \gchar_\rho \left(\frac{c}{\rho'} \right)
            \gchar_{\rho'}^{-1}(a\rho)
            \rho^{-\frac{\ell}{2}}
            g^\rho \left( \frac{z}{\rho} \right).
    \end{equation*}
    We substitute $z = -\frac{1}{c^2 w} - \frac{d}{c}$, and thus $w = -\frac{1}{c(cz + d)}$, to obtain
    \begin{equation*}
        (-cw)^\ell g \left( \frac{a}{c} + w \right)
        = \gchar_\rho \left(\frac{c}{\rho'} \right)
            \gchar_{\rho'}^{-1}(a\rho)
            \rho^{-\frac{\ell}{2}}
            g^\rho \left( -\frac{1}{c^2 \rho w} - \frac{d}{c \rho} \right).
    \end{equation*}
    Taking $w = iy$ and noting that $\frac{d}{\rho} \equiv (a \rho)^{-1} \pmod{c}$ completes the proof.
\end{proof}

We can now prove \Cref{prop:twisted_L_func_equation}.

\begin{proof}[Proof of \Cref{prop:twisted_L_func_equation}]
    Consider the integral
    \begin{equation*}
        L_g^*\left( s, \frac{a}{c} \right)
        = \int_0^\infty
            \left[ g \left( \frac{a}{c} + iy \right) - b(0) \right]
            y^{\frac{\ell-1}{2}+s}
            \frac{dy}{y}.
    \end{equation*}
    This is the Mellin transform of the function $y \mapsto (g(\tfrac{a}{c} + iy) - b(0))y^{\frac{\ell-1}{2}}$.
    Using \Cref{lemma:g_inversion} and the bound $|g(\frac{a}{c} + iy) - b(0)| = O(\exp(-2\pi y))$ as $y \to \infty$, it follows that the integral converges absolutely and uniformly on compact subsets of $\{ s \in \C \mid \Re(s) > \frac{\ell + 1}{2} \}$.
    For such $s$, we have
    \begin{equation}\label{eq:L_g_star_to_L_g}
        L_g^* \left( s, \frac{a}{c} \right)
        = \sum_{n = 1}^\infty
            b(n)
            n^{\frac{\ell-1}{2}}
            e^{2 \pi i n \frac{a}{c}}
            \int_0^\infty
            e^{-2\pi n y}
            y^{\frac{\ell-1}{2} + s}
            \frac{dy}{y} = \frac{\Gamma(\frac{\ell-1}{2} + s)}{(2\pi)^{\frac{\ell-1}{2} + s}}
            L_g\left(s , \frac{a}{c}\right).
    \end{equation}
    Therefore, if we can show that $L_g^*(s, \frac{a}{c})$ can be extended meromorphically and has a functional equation, the corresponding properties for $L_g(s, \frac{a}{c})$ will follow.
    We can rewrite the integral defining $L^*_g \left(s, \frac{a}{c}\right)$ as
    \begin{equation*}
        \int_0^{\frac{1}{c\sqrt{\rho}}}
            \left[ g \left( \frac{a}{c} + iy \right) - b(0) \right]
            y^{\frac{\ell-1}{2}+s}
            \frac{dy}{y} +
        \int_{\frac{1}{c\sqrt{\rho}}}^\infty
            \left[ g \left( \frac{a}{c} + iy \right) - b(0) \right]
            y^{\frac{\ell-1}{2}+s}
            \frac{dy}{y}.
    \end{equation*}
    We compute the left integral:
    \begin{multline*}
        \int_0^{\frac{1}{c\sqrt{\rho}}}
            \left[ g \left( \frac{a}{c} + iy \right) - b(0) \right]
            y^{\frac{\ell-1}{2}+s}
            \frac{dy}{y} =
        \int_0^{\frac{1}{c\sqrt{\rho}}}
            g \left( \frac{a}{c} + iy \right)
            y^{\frac{\ell-1}{2}+s}
            \frac{dy}{y}
        - b(0)
            (c \sqrt{\rho})^{-s - \frac{\ell-1}{2}}
            \frac{1}{s + \frac{\ell-1}{2}},
    \end{multline*}
    and using \Cref{lemma:g_inversion}, and abbreviating $a' = - \lconj{a \rho}$ and $A = \gchar_\rho \left( \frac{c}{\rho'} \right) \gchar_{\rho'}^{-1}(a \rho) \rho^{-\frac{\ell}{2}}$, we obtain
    \begin{multline*}
        \int_0^{\frac{1}{c \sqrt{\rho}}}
            g \left( \frac{a}{c} + iy \right)
            y^{\frac{\ell-1}{2}+s}
            \frac{dy}{y}
        = \int_0^{\frac{1}{c \sqrt{\rho}}}
            \left[
                i^\ell
                (cy)^{-\ell}
                A
                g^\rho \left(
                    \frac{a'}{c} +
                    \frac{i}{c^2 \rho y}
                \right)
            \right]
            y^{s+\frac{\ell-1}{2}}
            \frac{dy}{y} \\
        = A i^\ell c^{-\ell}
            \int_{\frac{1}{c \sqrt{\rho}}}^\infty
            \left[
                g^\rho \left(
                    \frac{a'}{c} +
                    iy
                \right)
                - b^\rho(0)
            \right]
            (c^2 \rho y)^{\frac{\ell+1}{2} - s}
        \frac{dy}{y} + A i^\ell c^{-\ell}
            b^\rho(0)
            (c \sqrt{\rho})^{ - s + \frac{\ell+1}{2}}
            \frac{1}{s - \frac{\ell+1}{2}}.
    \end{multline*}
    Here we used the substitution $y \to \frac{1}{c^2 \rho y}$ for the last equality.
    We conclude that
    \begin{align}\label{eq:L_star_integral}
        L_g^* \left( s, \frac{a}{c} \right)
        =\int_{\frac{1}{c \sqrt{\rho}}}^\infty
            & \left[
                g \left( \frac{a}{c} + iy \right) - b(0)
            \right]
            y^{\frac{\ell-1}{2}+s}
            \frac{dy}{y}
            \nonumber \\
        &+ A i^\ell c^{1 - 2s} \rho^{\frac{\ell + 1}{2} - s}
            \int_{\frac{1}{c \sqrt{\rho}}}^\infty
            \left[
                g^\rho \left(
                    \frac{a'}{c} +
                    iy
                \right)
                - b^\rho(0)
            \right]
            y^{\frac{\ell+1}{2} - s}
            \frac{dy}{y} \\
        &+ A i^\ell c^{-\ell}
            b^\rho(0)
            (c \sqrt{\rho})^{ - s + \frac{\ell+1}{2}}
            \frac{1}{s - \frac{\ell+1}{2}}
         - b(0)
            (c \sqrt{\rho})^{-s - \frac{\ell-1}{2}}
            \frac{1}{s + \frac{\ell-1}{2}}\nonumber.
    \end{align}
    These integrals converge absolutely and uniformly on compact subsets of $\C$, as we have bounds of the form $\left| g \left( \frac{a}{c} + iy \right) - b(0) \right| = O\left( \exp(-2 \pi y) \right)$ as $y \to \infty$.
    It follows immediately that $L^*_g\left(s, \frac{a}{c}\right)$ defines a meromorphic function on $\C$, with simple poles at $s = \frac{\ell+1}{2}$ and $s = \frac{1 - \ell}{2}$ if $g$ is not a cusp form.
    As $\Gamma(\frac{\ell - 1}{2} + s)$ has a simple pole at $s = \frac{1 - \ell}{2}$, we find by \eqref{eq:L_g_star_to_L_g} that $L_g \left( s, \frac{a}{c} \right)$ will not have a pole at $s = \frac{1 - \ell}{2}$.
    This proves (1).

    A similar computation for $L^*_{g^\rho}(1 - s, \frac{a'}{c})$ shows that
    \begin{align*}
        L_{g^\rho}^* \big(1 - s, & \tfrac{a'}{c} \big)
        = \int_{\frac{1}{c \sqrt{\rho}}}^\infty
            \left[
                g^\rho \left( \frac{a'}{c} + iy \right) - b^\rho(0)
            \right]
            y^{\frac{\ell+1}{2}-s}
            \frac{dy}{y} \\
        &+ A^{-1}i^{-\ell} c^{2s - 1} \rho^{s - \frac{\ell+1}{2}}
            \int_{\frac{1}{c\sqrt{\rho}}}^\infty
            \left[
                g \left(\frac{a}{c} + iy \right)-
                b(0)
            \right]
            y^{s + \frac{\ell-1}{2}}
            \frac{dy}{y} \\
        &- A^{-1} i^{-\ell} c^\ell b(0)
            (c \sqrt{\rho})^{s - \frac{3\ell+1}{2}}
             \frac{1}{s + \frac{\ell-1}{2}}
         + b^\rho(0)
            (c \sqrt{\rho})^{s - \frac{\ell+1}{2}}
             \frac{1}{s - \frac{\ell+1}{2}}.
    \end{align*}
    We conclude that
    \begin{equation*}
        L_g^* \left( s , \frac{a}{c} \right) =
        i^\ell
        \gchar_\rho \left( \frac{c}{\rho'} \right)
        \epsilon^{-1}_{g,\rho'} (a \rho)
        (\rho c^2)^{\frac{1}{2} - s}
        L_{g^\rho}^* \left( 1 - s, \frac{a'}{c} \right),
    \end{equation*}
    and from this the functional equation for $L_g(s, \frac{a}{c})$ follows.
\end{proof}

\subsubsection{Polynomial bounds}

Using the functional equation, we can now prove that the $L$-function attached to $g$ is polynomially bounded on certain vertical strips of the complex plane.
We will make use of the Phragmen--Lindelöf principle:

\begin{theorem}[Phragmen--Lindelöf Principle]\label{thm:phragmen_lindelof}
    Let $a < b$ be real numbers and $f$ be a function that is holomorphic on an open neighborhood of a strip $a \le \sigma \le b$.
    Suppose that $|f(\sigma + it)| \ll \exp(|\sigma + it|^A)$ for some $A \geq 0$ and all $a \le \sigma \le b$, and that there are suitable real constants $M_a, M_b, \alpha$ and $\beta$ such that
    \begin{align*}
        |f(a + it)| &\le M_a ( 1 + |t|)^\alpha, \\
        |f(b + it)| &\le M_b ( 1 + |t|)^\beta,
    \end{align*}
    for all $t \in \R$.
    Then
    \begin{equation*}
        |f(\sigma + it)| \le M_a^{\lambda(\sigma)} M_b^{1 - \lambda(\sigma)}
            (1 + |t|)^{\alpha \lambda(\sigma) + \beta (1 - \lambda(\sigma))},
    \end{equation*}
    for all $s = \sigma + it$ in the strip, where $\lambda$ is the linear function such that $\lambda(a) = 1$ and $\lambda(b) = 0$.
    \qed
\end{theorem}

\begin{proof}
    See \cite[Theorem 5.53]{Iwaniec2004:analytic} or \cite[Section 5.65]{Titchmarsh1939:functions}.
\end{proof}

In other words, given a mild bound on $f$ on the strip and a polynomial bound on the boundaries of the strip, a polynomial bound on the entire strip is obtained.
We will apply this theorem to $L_g(s, \frac{r}{c})$, but we have to deal with the fact that the $L$-function might have a pole at $s = \frac{\ell + 1}{2}$.

\begin{proposition}\label{prop:L_function_bound}
    Let $g \in M_\ell(\Gamma_0(R), \gchar)$ and let $r, c \in \Z$ with $\gcd(r, c) = 1$.
    Decompose $R = \rho  \rho'$ with $\rho' = \gcd(c,R)$.
    Let $a, b \in \R$ such that $L_{g^\rho}(1 - s)$ converges absolutely for $\Re(s) < a$ and such that $L_{g}(s)$ converges absolutely for $\Re(s) > b$.
    Let $q$ denote the residue, which may be zero, of $L_g(s, \frac{r}{c})$ at $s = \frac{\ell + 1}{2}$.
    Then there exists some constant $M$ such that for all $s = \sigma + it \in \C$ with $a \le \sigma \le b$, we have the bound
    \begin{equation*}
        \left|L_g\left(s, \frac{r}{c}\right) - \frac{q}{s - \frac{\ell + 1}{2}} \right| \le M  (1 + |t|)^{(1 - 2a)  \lambda(\sigma)},
    \end{equation*}
    where $\lambda$ is the linear function with $\lambda(a) = 1$ and $\lambda(b) = 0$.
\end{proposition}
\begin{proof}
    Write
    \begin{equation*}
        f(s) = L_g \left(s, \frac{r}{c} \right) - \frac{q}{s - \frac{\ell + 1}{2}}.
    \end{equation*}
    This is a holomorphic function on the entire complex plane.
    We will apply the Phragmen--Lindelöf principle (\Cref{thm:phragmen_lindelof}) to $f$.
    We first note that $|L_g(b + it, \frac{r}{c})| \ll 1$ as $|t| \to \infty$, because the $L$-series converges absolutely there by assumption.
    As the quotient $q/(s - \frac{\ell + 1}{2})$ is bounded away from its pole, it follows that $|f(b + it)| \ll 1$ as $|t| \to \infty$.
    We similarly have that $|L_{g^\rho}(1 - a - it, - \frac{\lconj{r\rho}}{c})| \ll 1$ as $|t| \to \infty$,
    and so by the functional equation (\Cref{prop:twisted_L_func_equation}) and Stirling's approximation
    \begin{equation}\label{eq:sterling_approx}
    |\Gamma(\sigma + it)| = \sqrt{2 \pi} |t|^{\sigma - \frac{1}{2}} e^{-\frac{1}{2}\pi |t|}(1 + o(1)) \qquad     \text{as} \quad |t| \to \infty, \qquad (\sigma\in \R \text{ fixed })
\end{equation}
we see that
    \begin{equation*}
        | L_g (a + it, \tfrac{r}{c}) | \ll
        \left( \frac{\rho c^2}{4 \pi^2} \right)^{\frac{1}{2} - a}
        \frac{\sqrt{2\pi} e^{-|t| \pi / 2} |t|^{\frac{\ell}{2} - a}(1 + o(1))}{\sqrt{2 \pi} e^{-|t| \pi/2} |t|^{\frac{\ell}{2} + a - 1}(1 + o(1))} \ll
        |t|^{1 - 2a} \qquad \text{as} \quad |t| \to \infty.
    \end{equation*}
    It follows that $|f(a + it)| \ll |t|^{1 - 2a}$ as $|t| \to \infty$.
    We can thus find a constant $M$ such that for all $t \in \R$:
    \begin{align*}
        |f(a + it)| &\leq M (1 + |t|)^{1 - 2a}, \\
        |f(b + it)| &\leq M.
    \end{align*}
    Lastly, we need to show that $|f(\sigma + it)| \ll \exp(|\sigma + it|^A)$ for all $a \le \sigma \le b$ for some constant $A$.
    As $q/(s - \frac{\ell + 1}{2})$ is bounded for $|s|$ large, it suffices to give such a bound for $L_g(s, \frac{r}{c})$ for $|s|$ large.
    Recall that
    \begin{equation*}
        L_g\left(s , \frac{r}{c}\right) =
        \frac{(2\pi)^{\frac{\ell-1}{2} + s}}{\Gamma(\frac{\ell-1}{2} + s)}
        L^*_g\left(s , \frac{r}{c}\right).
    \end{equation*}
    By the integral representation \eqref{eq:L_star_integral} for $L^*_g(s, \frac{r}{c})$ and Stirling's approximation \eqref{eq:sterling_approx} for $\Gamma(s)$, we conclude that $L_g(\sigma + it, \frac{r}{c}) \ll \exp(|\sigma + it|^A)$ for a suitable constant $A$.
    We can now apply the Phragmen--Lindelöf principle to conclude that $|f(\sigma + it)| \le M (1 + |t|)^{(1 - 2a) \lambda(\sigma)}$ for all $a \leq \sigma \leq b$ and $t \in \R$.
\end{proof}

\begin{remark}
    In general, one may take any $a < \frac{1 - \ell}{2}$ and $b > \frac{\ell + 1}{2}$ by \Cref{lemma:fourier_coefficients_bound}.
    In the specific case that $g$ is a theta series, we can use
    \crefproppart{prop:theta_series_coefficient_properties}{prop:theta_series_coefficient_properties_asymp} and take any $a < 0$ and $b > 1$.
\end{remark}

\subsection{Special functions}\label{s:special_functions}

We define and collect useful properties of various special functions.

\subsubsection{Mellin--Barnes type integrals}\label{ss:mellin_barnes}

Let $k, \ell$ be positive integers satisfying $1\leq \ell \leq k$.

\begin{definition}\label{def:mellin_barnes}
    Let $s \in \C$ with $\Re(s) > \frac{1}{2}$ and fix some $0 < \varepsilon < \frac{k-1}{2}$.
    Then for $x > 0$, we define
    \begin{equation*}
        I_s\left( x \right) := \frac{1}{2\pi i}
        \int\displaylimits_{\varepsilon - \frac{k-1}{2} - i \infty}^{\varepsilon - \frac{k-1}{2} + i \infty}
            \frac{\Gamma(\frac{k-1}{2} + w)}{\Gamma(\frac{k + 1}{2} - w)}
            \frac{\Gamma(\frac{\ell+1}{2} - s - w)}{\Gamma(\frac{\ell - 1}{2} + s + w)}
            x^{-w} dw.
    \end{equation*}
    This integral converges absolutely, and the value of $I_s(x)$ does not depend on the choice of $\varepsilon$.
\end{definition}

Convergence conditions of these types of integrals are discussed in \cite[p. 49-50]{Bateman1953:higher1}.
We define a completed version of $I_s(x)$, which has a nice functional equation.

\begin{proposition}\label{prop:mellin_barnes_func_eq}
    Let $x > 0$ and $s \in \C$.
    Define
    \begin{equation}\label{def_eq:completed_mellin_barnes}
        \tilde{I}_s(x) = \frac{\Gamma(\frac{k - \ell}{2} + s)}{\Gamma(\frac{k + \ell}{2} - s)} I_s(x).
    \end{equation}
    Then for $x > 0$ with $x \neq 1$, we have a functional equation
    \begin{equation*}
        \frac{\tilde{I}_{1 - s}(x)}{|x - 1|^{1 - s}} =
        \sgn(x - 1)^{k - \ell}
        \frac{\tilde{I}_s(x)}{|x - 1|^s}.
    \end{equation*}
\end{proposition}
\begin{proof}
    See \cite[Proposition 8.6]{Goldfeld1999:holomorphic}.
\end{proof}

We now give an explicit expression for the value of $\tilde{I}_s(x)$ in terms of the Gaussian hypergeometric function $F(a, b; c; z)$ defined by
\begin{equation}\label{def_eq:gaussian_hypergeometric_function}
    F(a, b; c; z) =
        \frac{\Gamma(c)}{\Gamma(a)\Gamma(b)}
        \sum_{n = 0}^\infty
            \frac{
                \Gamma(a + n)
                \Gamma(b + n)
            }{
                \Gamma(c + n)
            }
            \frac{z^n}{n!}.
\end{equation}

By taking a contour integral and using the residue theorem, Goldfeld and Zhang show that $I_s(x)$ naturally relates to the Gaussian hypergeometric function \cite[Proposition 8.3]{Goldfeld1999:holomorphic}.
For the completed function, we can give the following formula.

\begin{proposition}\label{prop:completed_mellin_barnes_values}
    Assume that $\Re(s) < \frac{k+\ell}{2}$.
    Then $\tilde{I}_s(x)$ is given by
    \begin{equation*}
        \tilde{I}_s(x) = \begin{cases}
            \begin{aligned}
            &x^{\frac{k-1}{2}}
            \frac{
                \Gamma(\frac{k - \ell}{2} + s)
            }{
                \Gamma(k)
                \Gamma(\frac{\ell-k}{2} + s)
            }
            (1 - x)^{\frac{\ell - k}{2} - 1 + s}
            F \left(
                \tfrac{k - \ell}{2} + s,
                \tfrac{k - \ell}{2} + 1 - s;
                k;
                \tfrac{x}{x-1}
            \right)
            & &
            \text{if } 0 < x < 1,
            &
        \\[2ex]
            &\frac{
                \Gamma(2s - 1)
            }{
                \Gamma(\frac{\ell - k}{2} + s)
                \Gamma(\frac{\ell + k}{2} + s - 1)
            }
            & &
            \text{if } x = 1,
            &
        \\[2ex]
            &x^{\frac{1 - k}{2}}
            \frac{
                1
            }{
                \Gamma(\ell)
            }
            (x - 1)^{\frac{k-\ell}{2} - 1 + s}
            F \left(
                \tfrac{\ell - k}{2} + 1 - s,
                \tfrac{\ell - k}{2} + s;
                \ell;
                \tfrac{1}{1 - x}
            \right)
            & &
            \text{if } x > 1.
            &
        \end{aligned}
        \end{cases}
    \end{equation*}
\end{proposition}
\begin{proof}
    This follows from \cite[Proposition 8.3]{Goldfeld1999:holomorphic}. 
\end{proof}

By evaluating $I_s(x)$ or its derivative at special points, we can relate it to Jacobi polynomials $P^{(\alpha, \beta)}_n(x)$ and to Jacobi functions of the second kind $Q^{(\alpha, \beta)}_n(x)$.

\begin{definition}[{{\cite[10.8 (12)]{Bateman1953:higher2}}}]\label{def:jacobi_polynomial}
    Let $\alpha, \beta \in \R$ and $n \in \Z_{\geq 0}$.
    The Jacobi polynomial $P^{(\alpha, \beta)}_n$ is defined by
    \begin{equation*}
        P^{(\alpha, \beta)}_n(x) =
                \frac{1}{2^n}
                \sum_{m = 0}^n
                    \binom{n + \alpha}{m}
                    \binom{n + \beta}{n-m}
                    (x - 1)^{n - m}
                    (x + 1)^m.
    \end{equation*}
\end{definition}
It is immediate that
\begin{equation}\label{eq:Jacobi_polynomial_eval_one}
    P^{(\alpha, \beta)}_n(1) = \binom{n + \alpha}{n},
\end{equation}
and that
\begin{equation}\label{eq:Jacobi_polynomial_eval_neg_one}
    P^{(\alpha, \beta)}_n(-1) = (-1)^n \binom{n + \beta}{n}.
\end{equation}
Moreover, as stated in \cite[10.8 (16)]{Bateman1953:higher2}, one can relate $P^{(\alpha, \beta)}_n$ to the Gaussian hypergeometric function \eqref{def_eq:gaussian_hypergeometric_function} via the formula
\begin{equation}\label{eq:jacobi_polynomial_to_hypergeo}
    P^{(\alpha, \beta)}_n(x) =
    \frac{
        \Gamma(n + \beta + 1)
    }{
        \Gamma(n + 1)
        \Gamma(\beta + 1)
    }
    \left(\frac{x-1}{2}\right)^n
    F \left(
        -n - \alpha,
        -n;
        \beta + 1;
        \frac{x + 1}{x - 1}
    \right).
\end{equation}

\begin{definition}\label{def:jacobi_function}
    Let $\alpha, \beta \in \R$ and $n \in \Z_{\geq 0}$.
    The Jacobi function of the second kind $Q^{(\alpha, \beta)}_n$ is defined for $x \in \C$ outside of the real segment $[-1, 1]$ by
    \begin{equation*}
        Q^{(\alpha, \beta)}_n(x) =
            \frac{2^{-n-1}}{(x-1)^\alpha (x + 1)^\beta}
            \int_{-1}^1
                \frac{
                    (1 - u)^{n + \alpha}
                    (1 + u)^{n + \beta}
                }{
                    (x - u)^{n+1}
                } du.
    \end{equation*}
\end{definition}
As proven in \cite[Theorem 4.61.2]{Szego1975:Orthogonal}, we have the relation
\begin{multline}\label{eq:jacobi_function_to_hypergeo}
    Q^{(\alpha, \beta)}_n(x) = 2^{n + \alpha + \beta}
        \frac{\Gamma(n + \alpha + 1)\Gamma(n + \beta + 1)}{\Gamma(2n + \alpha + \beta + 2)}
    (x-1)^{-n - \alpha - 1}
    (x + 1)^{-\beta} \\
    \cdot F \left(
        n + \alpha + 1,
        n + 1;
        2n + \alpha + \beta + 2;
        \frac{2}{1 - x}
    \right).
\end{multline}

\begin{lemma}\label{lemma:I_tilde_eval_at_points}
    Let $0 < \ell < k$ be integers such that $k\equiv \ell-1 \pmod 2$.
    Let $0 \leq r \leq \frac{k - \ell - 1}{2}$ be an integer and
    let $x \in \R\setminus \{ 1 \}$.
    \begin{itemize}
        \item[$(i)$] If $0 < x < 1$, then $\tilde{I}_{\frac{k-\ell}{2} - r}(x) = 0$.
        \item[$(ii)$] If $x > 1$, then
    \begin{equation*}
        \tilde{I}_{\frac{k - \ell}{2} - r}(x) =
            (-1)^r
            x^{\frac{1-k}{2} + r}
            (x - 1)^{k - \ell - 1 - 2r}
            \frac{\Gamma(r + 1)}{\Gamma(r + \ell)}
            P^{(k - \ell - 1 - 2r, \ell - 1)}_r(\tfrac{2}{x} - 1).
    \end{equation*}
    \end{itemize}
\end{lemma}
\begin{proof}
    The case $0 < x < 1$ follows from \Cref{prop:completed_mellin_barnes_values} and the fact that $\Gamma(\frac{\ell - k}{2} + s)$ has a pole at $s = \frac{k-\ell}{2} - r$.
    In the case where $x > 1$, we find by \Cref{prop:completed_mellin_barnes_values} that
    \begin{equation*}
        \tilde{I}_{\frac{k - \ell}{2} - r}(x) = x^{\frac{1 - k}{2}}
            \frac{1}{\Gamma(\ell)}
            (x - 1)^{k - \ell - 1 - r}
            F \left(
                \ell - k + 1 + r,
                -r;
                \ell;
                \frac{1}{1 - x}
            \right).
    \end{equation*}
    Using \eqref{eq:jacobi_polynomial_to_hypergeo} with $\alpha = k - \ell - 1 -2r$, $\beta = \ell - 1$ and $n = r$, and then substituting $x \mapsto \frac{2}{x} - 1$, we see that
    \begin{equation*}
        P^{(k - \ell - 1 - 2r, \ell - 1)}_r(\tfrac{2}{x} - 1) =
        \frac{
            \Gamma(r + \ell)
        }{
            \Gamma(r + 1)
            \Gamma(\ell)
        }
        \left( \frac{1 - x}{x} \right)^r
        F \left(
            \ell - k + 1 + r,
            -r;
            \ell;
            \frac{1}{1 - x}
        \right).
    \end{equation*}
    We conclude that
    \begin{equation*}
        \tilde{I}_{\frac{k - \ell}{2} - r}(x) =
            (-1)^r
            x^{\frac{1-k}{2} + r}
            (x - 1)^{k - \ell - 1 - 2r}
            \frac{\Gamma(r + 1)}{\Gamma(r + \ell)}
            P^{(k - \ell - 1 - 2r, \ell - 1)}_r(\tfrac{2}{x} - 1).
    \end{equation*}
\end{proof}
For the derivative at $s = 1/2$, we have the following formulas.

\begin{lemma}\label{lemma:I_tilde_derivative_eval_at_half}
    Let $0 < \ell < k$ be integers such that $k\equiv \ell-1 \pmod 2$, and let $x \in \R \setminus \{ 1 \}$.
    \begin{itemize}
        \item[$(i)$] If $0 < x < 1$, then
    \begin{equation*}
         \frac{\partial}{\partial s} \tilde{I}_s(x) \bigg|_{s = 1/2} = (-1)^{\frac{k-\ell-1}{2}}
         x^{-\frac{\ell}{2}}
         \frac{\Gamma(\frac{k - \ell + 1}{2})}{\Gamma(\frac{k + \ell - 1}{2})}
         2
         Q^{(0, \ell - 1)}_{\frac{k - \ell - 1}{2}} \left( \frac{2}{x} - 1 \right).
    \end{equation*}
    \item[$(ii)$] If $x > 1$, then
    \begin{equation*}
        \frac{\partial}{\partial s} \tilde{I}_s(x) \bigg|_{s = 1/2} = (-1)^{\frac{k-\ell-1}{2}}
            \log(x - 1)
            x^{-\frac{\ell}{2}}
            \frac{\Gamma(\frac{k - \ell + 1}{2})}{\Gamma(\frac{k + \ell - 1}{2})}
            P^{(0, \ell - 1)}_{\frac{k - \ell - 1}{2}}(\tfrac{2}{x}-1).
    \end{equation*}
    \end{itemize}
\end{lemma}
\begin{proof}
    For $0 < x < 1$, recall the formula for $\tilde I_s(x)$ given in \Cref{prop:completed_mellin_barnes_values}:
    \begin{equation*}
        \tilde{I}_s(x) = x^{\frac{k-1}{2}}
            \frac{
                \Gamma(\frac{k - \ell}{2} + s)
            }{
                \Gamma(k)
                \Gamma(\frac{\ell - k}{2} + s)
            }
            (1 - x)^{\frac{\ell-k}{2} - 1 + s}
            F \left(
                \frac{k-\ell}{2} + s,
                \frac{k-\ell}{2} + 1 - s;
                k;
                \frac{x}{x-1}
            \right).
    \end{equation*}
    Note that $\Gamma(\frac{\ell - k}{2} + s)$ has a simple pole at $s = 1/2$ and that
    \begin{equation*}
        \frac{d}{ds} \Gamma(\tfrac{\ell - k}{2} + s)^{-1} \big|_{s = 1/2}
        = \left(\Res_{s=1/2}(\Gamma(\tfrac{\ell - k}{2} + s))\right)^{-1}
        = (-1)^{\frac{k - \ell - 1}{2}} \Gamma (\tfrac{k - \ell + 1}{2}).
    \end{equation*}
    It follows that
    \begin{equation*}
        \tilde{I}'_{1/2}(x) =
            (-1)^{\frac{k-\ell-1}{2}}
            x^{\frac{k-1}{2}}
            \frac{
                \Gamma(\frac{k - \ell + 1}{2})^2
            }{
                \Gamma(k)
            }
            (1 - x)^{\frac{\ell - k - 1}{2}}
            F \left(
                \frac{k - \ell + 1}{2},
                \frac{k - \ell + 1}{2};
                k;
                \frac{x}{x-1}
            \right).
    \end{equation*}
    Using \eqref{eq:jacobi_function_to_hypergeo} with $\alpha = 0$, $\beta = \ell - 1$ and $n = \frac{k - \ell - 1}{2}$, and substituting $x \mapsto \frac{2}{x} - 1$ yields
    \begin{equation*}
        Q^{(0, \ell - 1)}_{\frac{k - \ell - 1}{2}} \left( \frac{2}{x} - 1 \right) =
        \frac{
            2^{\frac{k + \ell - 3}{2}}
            \Gamma(\frac{k - \ell + 1}{2})
            \Gamma(\frac{k + \ell - 1}{2})
        }{
            \Gamma(k)
            (\frac{2}{x} - 2)^{\frac{k - \ell + 1}{2}}
            (\frac{2}{x})^{\ell - 1}
        }
        F \left(
            \frac{k - \ell + 1}{2},
            \frac{k - \ell + 1}{2};
            k;
            \frac{x}{x - 1}
        \right).
    \end{equation*}
    We conclude for $0 < x < 1$, that
    \begin{align*}
        \frac{\partial}{\partial s} \tilde{I}_s(x) \bigg|_{s = 1/2} &=
            (-1)^{\frac{k-\ell-1}{2}}
            x^{\frac{k-1}{2}}
            (1 - x)^{\frac{\ell - k - 1}{2}}
            2^{\frac{-k - \ell + 3}{2}}
            (\tfrac{2}{x} - 2)^{\frac{k - \ell + 1}{2}}
            \left( \tfrac{2}{x} \right)^{\ell - 1}
            \frac{\Gamma(\frac{k - \ell + 1}{2})}{\Gamma(\frac{k + \ell - 1}{2})}
            Q^{(0, \ell - 1)}_{\frac{k - \ell - 1}{2}} \left( \frac{2}{x} - 1 \right) \\
        &= (-1)^{\frac{k-\ell-1}{2}}
            x^{-\frac{\ell}{2}}
            \frac{\Gamma(\frac{k - \ell + 1}{2})}{\Gamma(\frac{k + \ell - 1}{2})}
            2
            Q^{(0, \ell - 1)}_{\frac{k - \ell - 1}{2}} \left( \frac{2}{x} - 1 \right).
    \end{align*}
    For $x > 1$, we know by \Cref{prop:completed_mellin_barnes_values} that
    \begin{equation*}
        \tilde{I}_s(x) = x^{\frac{1 - k}{2}} 
        \frac{
                1
            }{
                \Gamma(\ell)
            }
            (x - 1)^{\frac{k - \ell}{2} - 1 + s}
            F \left(
                \frac{\ell - k}{2} + 1 - s,
                \frac{\ell - k}{2} + s;
                \ell;
                \frac{1}{1-x}
            \right).
    \end{equation*}
    As $F (\frac{\ell - k}{2} + 1 - s, \frac{\ell - k}{2} + s; \ell; \frac{1}{1-x})$ is invariant under $s \leftrightarrow 1 - s$, its derivative with relation to $s$ vanishes at $s = 1/2$.
    Using \Cref{lemma:I_tilde_eval_at_points} with $r = \frac{k - \ell - 1}{2}$, we deduce that
    \begin{equation*}
        \frac{\partial}{\partial s} \tilde{I}_s(x) \bigg|_{s = 1/2}
        = \log(x - 1)  \tilde{I}_{1/2}(x)
        = (-1)^{\frac{k-\ell-1}{2}}\log(x - 1)
            x^{-\frac{\ell}{2}}
            \frac{\Gamma(\frac{k - \ell + 1}{2})}{\Gamma(\frac{k + \ell - 1}{2})}
            P^{(0, \ell - 1)}_{\frac{k - \ell - 1}{2}}(\tfrac{2}{x}-1).
    \end{equation*}
\end{proof}

\subsubsection{Ramanujan type series}\label{ss:ramanujan_sums}

Let $N$ and $R$ be positive integers with $R$ square-free. Let $\epsilon$ and $\eta$ be Dirichlet characters modulo $N$ and $R$ respectively.

\begin{definition}\label{def:ramanujan_sum}
    Consider a decomposition $R = \rho  \rho'$.
    For $s \in \C$ with $\Re(s) > 1$ and any integer $B$, we define
    \begin{equation*}
        S^\rho(s, B) := S^\rho(s, B ; \epsilon, \eta) =  \ssum{c = 1 \\ N | c \\ (c, R) = \rho'}^\infty
        \frac{\eta_\rho \left(\frac{c}{\rho'}\right)}{c^{2s}}
        \sum_{r \in (\Z/c\Z)^\times}
        \epsilon(r)
        \eta_{\rho'}(r)
        e^{2 \pi i \frac{Br}{c}}.
    \end{equation*}
    Here, $\eta$ has been factorized as $\eta_\rho  \eta_{\rho'}$, a product of Dirichlet characters modulo $\rho$ and $\rho'$.
\end{definition}

\begin{remark}
    The factor
\begin{equation*}
    \sum_{r \in (\Z/c\Z)^\times} \fchar(r) \eta_{\rho'}(r) e^{2 \pi i \frac{Br}{c}},
\end{equation*}
is a twisted Ramanujan sum, hence the name of this section.
\end{remark} 

We will write $\indchar_{\rho'}$ for the primitive character that induces the character $\fchar  \eta_{\rho'}$ of modulus $\lcm(N,\rho')$. Denote by $q_{\rho'} \mid \lcm(N, \rho')$ the conductor of $\indchar_{\rho'}$.
The infinite sum in the definition of $S^\rho$ ranges over integers $c \geq 1$ divisible by $N$ and $\rho'$.
As a result $q_{\rho'}$ divides $c$ and 
\begin{equation*}
    \sum_{r \in (\Z/c\Z)^\times} \fchar(r) \eta_{\rho'}(r) e^{2 \pi i \frac{Br}{c}} =
    \sum_{r \in (\Z/c\Z)^\times} \indchar_{\rho'}(r) e^{2 \pi i \frac{Br}{c}}.
\end{equation*}
Before stating the next lemma, we record some notations that will be used throughout the paper.
\begin{notation}\label{notation:n_m}
    Given integers $n,m$ such that $n\neq 0$, we write $n=\sgn(n) \prod_p p^{v_p(n)}$ and define 
    \[
    n_{[m]}:=\prod_{p\mid m} p^{v_p(n)} \qquad \text{ and } \qquad n^{[m]}:=\sgn(n)\prod_{p\nmid m} p^{v_p(n)}.
    \]
    Note that $\pdiv{n}{m}  \ndiv{n}{m} = n$.
For $n = 0$, we define $\pdiv{n}{m} = 0$ and $\ndiv{n}{m} = 1$.
\end{notation}

\begin{lemma}\label{lemma:generalized_ramanujan_sum}
    Let $q$ be an integer and $\indchar$ a primitive character modulo $q$.
    Let $c$ and $B$ be non-zero integers with $c \geq 1$ and $q|c$.
    Then
    \begin{equation*}
        \sum_{r \in (\Z/c\Z)^\times}
            \indchar(r)
            e^{2 \pi i \frac{B r}{c}}
        = \begin{cases}
            \tau(\indchar)
            \pdiv{B}{q}
            \indchar \left( \frac{\ndiv{c}{q}}{\ndiv{B}{q}} \right)
            \sum_{d|(\ndiv{c}{q}, \ndiv{B}{q})}
            \mu_{\mathrm{Mob}} \left( \frac{\ndiv{c}{q}}{d} \right)
            d & \text{if } \pdiv{c}{q} = \pdiv{B}{q}  q, \\
            0 & \text{otherwise,}
            \end{cases}
    \end{equation*}
    where we recall that the Gauss sum associated to a Dirichlet character $\chi$ modulo $M$ is defined as
\begin{equation}\label{def:Gauss_sum_Derichlet_character}
    \tau(\chi) := \sum_{r \in (\Z/M\Z)^\times}
        \chi(r)
        e^{2 \pi i \frac{r}{M}}.
\end{equation}
\end{lemma}

\begin{proof}
    See \cite[Lemma 2.7]{Nelson2013:Stable}.
\end{proof}

\Cref{lemma:generalized_ramanujan_sum} enables us to derive a different expression for the series $S^\rho(s, B)$ of \Cref{def:ramanujan_sum}.
For an integer $e$ and character $\epsilon$, we define the Dirichlet $L$-function $L^{(e)}(\epsilon, s)$ by
\begin{equation*}
    L^{(e)}(\epsilon, s) = \ssum{n = 1 \\ (n, e) = 1}^\infty \frac{\epsilon(n)}{n^s}.
\end{equation*}

\begin{proposition}\label{prop:sum_of_generalized_ramanujan_sum}
    Let $R = \rho  \rho'$ a decomposition.
    Let $\fchar$ and $\eta$ be Dirichlet characters modulo $N$ and $R$.
    Let $\indchar_{\rho'}$ be a Dirichlet character of conductor $q | \lcm(N, \rho')$ that induces $\fchar  \eta_{\rho'}$.
    Let $B \in \Z$ be an integer and define
    \begin{equation*}
        S^\rho_e(s, B) := \begin{cases}
        \frac{\tau(\indchar_{\rho'}) \eta_{\rho}(q\pdiv{B}{q})}
            {q^{2s}\pdiv{B}{q}^{2s-1} \eta_{\rho}(\rho') \indchar_{\rho'}(\ndiv{B}{q})}
        \sum_{d | \tfrac{\ndiv{B}{q}}{e}}
        \eta_\rho(d)  \xi_{\rho'}(d)
        d^{1 - 2s}
            & \text{if }
                B \neq 0,\
                \pdiv{N}{q}|\pdiv{B}{q} q,\
                e|B,\
                (N, \rho) = 1, \\
        \bar\eta_\rho(\rho')L(\eta_\rho, 2s - 1)
            & \text{if }
            B = 0,\
            (N, \rho) = 1,\
            q = 1, \\
        0 & \text{otherwise.}
        \end{cases}
    \end{equation*}
    Then for $\Re(s) > 1$, the series $S^\rho(s, B)$ of \Cref{def:ramanujan_sum} satisfies
    \begin{equation*}
        S^\rho(s, B)
            = \frac{
                \eta_\rho(X)\indchar_{\rho'}(X)
            }{
                L^{(X)}(\eta_\rho  \xi_{\rho'}, 2s) X^{2s - 1}
            }
            \sum_{e|X}
            \mu_{\mathrm{Mob}} \left( \frac{X}{e} \right)
            \frac{e}{X}
            S^\rho_e(s, B),
    \end{equation*}
    with $X := \lcm(\ndiv{N}{q}, \ndiv{\rho'}{q}) = \ndiv{\lcm(N, \rho')}{q}$.
\end{proposition}

\begin{proof}
    We first note that we may assume that $\gcd(N, \rho) = 1$.
    Otherwise, we know that $S^\rho_e(s, B) = 0$ for any integer $e$ by definition and that  $S^\rho(s, B) = 0$ due to the sum being empty (there are no integers $c$ with $N|c$ and $\gcd(c, R) = \rho'$), and so the result follows.
    As a result, we may and will assume that $\gcd(\ndiv{N}{\rho'}, R) = 1$ and $\ndiv{N}{R} = \ndiv{N}{\rho'}$.

    We now consider the case $B \neq 0$.
    We find by \Cref{lemma:generalized_ramanujan_sum} that
    \begin{equation*}
        S^\rho(s, B) =
        \tau(\indchar_{\rho'})
        \pdiv{B}{q}
        \sum_{
            \substack{c = 1 \\ N | c \\ (c, R) = \rho' \\
            \pdiv{c}{q} = \pdiv{B}{q} q}
        }^\infty
        \frac{\eta_\rho(\frac{c}{\rho'})}{c^{2s}}
        \indchar_{\rho'} \left( \frac{\ndiv{c}{q}}{\ndiv{B}{q}} \right)
        \sum_{d|(\ndiv{c}{q}, \ndiv{B}{q})}
        \mu_{\mathrm{Mob}} \left( \frac{\ndiv{c}{q}}{d} \right)
        d.
    \end{equation*}
    As $N|c$ implies that $\pdiv{N}{q} | \pdiv{c}{q}$, we may assume that $\pdiv{N}{q} | \pdiv{B}{q} q$ (otherwise the sum would be empty), in which case the proposition follows trivially.
    As any integer $c$ can be decomposed as $c = \pdiv{c}{q}  \ndiv{c}{q}$, we can replace $c$ by $\pdiv{B}{q}q c$ in the sum and interchange the summations to find that
    \begin{multline}\label{eq:Nelson54}
        S^\rho(s, B)
    =
        \frac{\tau(\indchar_{\rho'}) \eta_{\rho}(q\pdiv{B}{q})}
            {q^{2s}\pdiv{B}{q}^{2s-1} \eta_{\rho}(\rho') \indchar_{\rho'}(\ndiv{B}{q})}
        \sum_{\substack{c = 1 \\ \ndiv{N}{q} | c \\ (c, R) = \ndiv{\rho'}{q}}} ^\infty
        \frac{\eta_\rho(c) \indchar_{\rho'}(c)}{c^{2s}}
        \sum_{d|(c, \ndiv{B}{q})}
        \mu_{\mathrm{Mob}} \left( \frac{c}{d} \right)
        d \\
    =
        \frac{\tau(\indchar_{\rho'}) \eta_{\rho}(q\pdiv{B}{q})}
            {q^{2s}\pdiv{B}{q}^{2s-1} \eta_{\rho}(\rho') \indchar_{\rho'}(\ndiv{B}{q})}
        \sum_{\substack{c = 1 \\ X | c}} ^\infty
        \frac{\eta_\rho(c) \indchar_{\rho'}(c)}{c^{2s}}
        \sum_{d|(c, \ndiv{B}{q})}
        \mu_{\mathrm{Mob}} \left( \frac{c}{d} \right)
        d.
    \end{multline}
    Here $X := \lcm(\ndiv{N}{q}, \ndiv{\rho'}{q})$ and $[X, d] := \lcm(X, d)$.
    In \cite[Lemma 2.8]{Nelson2013:Stable}, it is shown that
    \begin{multline*}
        \sum_{\substack{c = 1 \\ X | c}} ^\infty
        \frac{\eta_\rho(c) \indchar_{\rho'}(c)}{c^{2s}}
        \sum_{d|(c, \ndiv{B}{q})}
        \mu_{\mathrm{Mob}} \left( \frac{c}{d} \right)
        d \\ =
        \frac{\eta_\rho(X) \indchar_{\rho'}(X)}{L^{(X)}(\eta_\rho  \xi_{\rho'}, 2s) X^{2s - 1}}
        \sum_{e | (X, \ndiv{B}{q})}
        \mu_{\mathrm{Mob}}\left(\frac{X}{e}\right) \frac{e}{X}
        \sum_{d | \tfrac{\ndiv{B}{q}}{e}}
        \eta_\rho(d)  \xi_{\rho'}(d)
        d.
    \end{multline*}
    Using this, we obtain
    \begin{align*}
    S^\rho(s, B)
    &= \frac{
        \eta_\rho(X)\indchar_{\rho'}(X)
    }{
        L^{(X)}(\eta_\rho  \xi_{\rho'}, 2s) X^{2s - 1}
    }
        \sum_{e | (X, \ndiv{B}{q})}
        \mu_{\mathrm{Mob}}\left(\frac{X}{e}\right) \frac{e}{X}
        \frac{\tau(\indchar_{\rho'}) \eta_{\rho}(q\pdiv{B}{q})}
            {q^{2s}\pdiv{B}{q}^{2s-1} \eta_{\rho}(\rho') \indchar_{\rho'}(\ndiv{B}{q})}
        \sum_{d | \tfrac{\ndiv{B}{q}}{e}}
        \eta_\rho(d)  \xi_{\rho'}(d)
        d.
    \end{align*}
    Now we consider the case $B = 0$.
    Note that:
    \begin{equation*}
        S^\rho(s, 0)
        = \sum_{\substack{c = 1 \\ N|c \\  (c, R) = \rho'}}^\infty
            \frac{\eta_\rho(\frac{c}{\rho'})}{c^{2s}}
            \sum_{r \in (\Z/c\Z)^\times} \xi_{\rho'}(r).
    \end{equation*}
    The second sum vanishes if $\xi_{\rho'}$ is non-principal, and thus if $q \neq 1$.
    We will assume that $q = 1$.
    In this case, the sum $\sum_{r \in (\Z/c\Z)^\times} \xi_{\rho'}(r)$ reduces to $\varphi(c) = \sum_{d|c} \mu_{\mathrm{Mob}}(\frac{c}{d}) d$.
    Using the bijection from \cite[p. 2611]{Nelson2013:Stable}, we conclude that
    \begin{align*}
        \eta_\rho(\rho')S^\rho(s, 0)
        &= \sum_{\substack{d = 1 \\ (d, \rho) = 1}}^\infty
            \sum_{\substack{c = 1 \\ N|c \\ d|c \\ (c, R) = \rho'}}^\infty
            \frac{\eta_\rho(c)}{c^{2s}}
            \mu_{\mathrm{Mob}} \left( \frac{c}{d} \right)
            d 
            = \sum_{\substack{d = 1 \\ (d, \rho) = 1}}^\infty
            \sum_{\substack{c = 1 \\ X|c \\ d|c}}^\infty
            \frac{\eta_\rho(c)}{c^{2s}}
            \mu_{\mathrm{Mob}} \left( \frac{c}{d} \right)
            d \\
        &= \sum_{\substack{d = 1 \\ (d, \rho) = 1}}^\infty
            \sum_{\substack{e|(X, d)}}
            \frac{}{}
            \sum_{\substack{k = 1 \\ (k, e) = 1}}^\infty
            \frac{\eta_\rho(dXk/e)}{(dXk/e)^{2s}}
            \mu_{\mathrm{Mob}} \left( \frac{Xk}{e} \right)
            d \\
        &= \sum_{\substack{d = 1 \\ (d, \rho) = 1}}^\infty
            \sum_{\substack{e|(X, d)}}
            \frac{\eta_\rho(dX/e)}{(dX/e)^{2s}}
            \mu_{\mathrm{Mob}} \left( \frac{X}{e} \right)
            d
            \sum_{\substack{k = 1 \\ (k, X) = 1}}^\infty
            \frac{\eta_\rho(k)}{k^{2s}}
            \mu_{\mathrm{Mob}}(k) \\
        &= \frac{\eta_\rho(X) (X)^{1 - 2s}}{L^{(X)}(\eta_\rho, 2s)}
            \sum_{\substack{d = 1 \\ (d, \rho) = 1}}^\infty
            \sum_{\substack{e|(X, d)}}
            \frac{\eta_\rho(d/e)}{(d/e)^{2s}}
            \mu_{\mathrm{Mob}} \left( \frac{X}{e} \right)
            \frac{d}{X} \\
        &= \frac{\eta_\rho(X) (X)^{1 - 2s}}{L^{(X)}(\eta_\rho, 2s)}
            \sum_{\substack{e|X}}
            \sum_{\substack{d = 1 \\ (d, \rho) = 1 \\ e|d}}^\infty
            \frac{\eta_\rho(d/e)}{(d/e)^{2s}}
            \mu_{\mathrm{Mob}} \left( \frac{X}{e} \right)
            \frac{d}{X} \\
        &= \frac{\eta_\rho(X) (X)^{1 - 2s}}{L^{(X)}(\eta_\rho, 2s)}
            \sum_{\substack{e|X}}
            \sum_{\substack{d = 1 \\ (de, \rho) = 1}}^\infty
            \frac{\eta_\rho(d)}{d^{2s}}
            \mu_{\mathrm{Mob}} \left( \frac{X}{e} \right)
            \frac{de}{X} \\
        &=\frac{\eta_\rho(X) (X)^{1 - 2s}}{L^{(X)}(\eta_\rho, 2s)}
            \sum_{e|X}
            \mu_{\mathrm{Mob}} \left( \frac{X}{e} \right)
            \frac{e}{X}
            \sum_{\substack{d = 1 \\ (d, \rho) = 1}}^\infty
            \frac{\eta_\rho(d)}{d^{2s - 1}} \\
        &=\frac{\eta_\rho(X) (X)^{1 - 2s}}{L^{(X)}(\eta_\rho, 2s)}
            \sum_{e|X}
            \mu_{\mathrm{Mob}} \left( \frac{X}{e} \right)
            \frac{e}{X}
            L(\eta_\rho, 2s - 1).
    \end{align*}
\end{proof}

\begin{remark}
    Equation \eqref{eq:Nelson54} is \cite[(54)]{Nelson2013:Stable} except for a power of $\eta_{\rho'}(\rho)^2$, which appears to be a mistake in \cite{Nelson2013:Stable} inherited from \cite{Goldfeld1999:holomorphic}.
\end{remark}

\section{The Goldfeld--Zhang method revisited}\label{ss:hk_basics}
Let $k, \ell, R$ and $N$ be positive integers with $R$ square-free.
Let $\fchar$ and $\gchar$ be two Dirichlet characters modulo $N$ and $R$ respectively.
We will assume that $k \geq 4$.
Let $f \in S_k(\Gamma_0(N), \fchar)$ and $g \in M_\ell(\Gamma_0(R), \gchar)$ be modular forms with Fourier expansions
\begin{equation*}
f(z) = \sum_{n = 1}^\infty
        a(n)
        n^{\frac{k - 1}{2}}
        q^{n}
\quad \text{ and } \quad
    g(z) = b(0) + \sum_{n = 1}^\infty
        b(n)
        n^{\frac{\ell - 1}{2}}
        q^n,
\end{equation*}
where $z\in \cH$ and $q=q(z)=e^{2 \pi i z}$.
We define a Dirichlet series for $\Re(s) > \frac{\ell+1}{2}$
by
\begin{equation}\label{RSconvolutionL}
L(f \otimes g, s):=\sum_{n=1}^\infty \frac{a(n)b(n)}{n^s}.
\end{equation}
We have the bounds $a(n) = O(n^\varepsilon)$ and $b(n) = O(n^{\frac{\ell-1}{2} +\varepsilon})$ for any $\varepsilon>0$ by \Cref{lemma:fourier_coefficients_bound}, and it follows
that $L(f \otimes g, s)$ converges absolutely and uniformly on compact subsets of $\{s \in \C \mid \Re(s) > \frac{\ell+1}{2}\}$
and defines a holomorphic function there. This $L$-series admits a meromorphic continuation to the
entire complex plane and satisfies (when suitably completed by Euler factors at bad places and the archimedean place) a functional equation \cite{Li1979:L_series}.

Fix a Dirichlet character $\epsilon$ modulo $N$. Fix a point $s \in \C$ such that $L(f \otimes g, s)$
does not have a pole at $s$ for all $f \in S_k(\Gamma_0(N), \epsilon)$.
As $S_k(\Gamma_0(N), \epsilon)$ is finite-dimensional and the set of poles of each $L$-function is discrete, we only exclude a discrete set of points in this way.
Throughout the remainder of this section, we will implicitly exclude such ``bad" values.

\subsection{Holomorphic kernel}

For fixed $g \in M_\ell(\Gamma_0(R), \gchar)$, the assignment $f\mapsto L(f\otimes g,s)$ is linear in $f\in S_k(\Gamma_0(N), \epsilon)$ by linearity of Fourier coefficients, and thus defines an element of the dual space $S_k(\Gamma_0(N), \epsilon)^\vee$. The space $S_k(\Gamma_0(N), \epsilon)$ is equipped with the Petersson product $\langle \,, \, \rangle$. The latter being a perfect pairing leads to the following definition: 

\begin{definition}
    The holomorphic kernel $\Phi_{\conj{s}, g}:=\Phi_{\conj{s}, g, k, N, \epsilon} \in S_k(\Gamma_0(N), \epsilon)$ attached to the modular form $g\in M_\ell(\Gamma_0(R), \gchar)$ is the unique cusp form that satisfies
\begin{equation}\label{def_eq:holomorphic_kernel}
    L(f \otimes g, s) = \langle f, \Phi_{\conj{s}, g} \rangle, \qquad \text{for all } f \in S_k(\Gamma_0(N), \epsilon).
\end{equation}
We denote by $\phi_{\conj{s}, g}(n):=\phi_{\conj{s}, g, k, N, \epsilon}(n)$ the normalized Fourier coefficients of $\Phi_{\conj{s}, g}$, so that
\begin{equation*}
    \Phi_{\conj{s}, g}(z) =
        \sum_{n = 1}^\infty \phi_{\conj{s}, g}(n)
        n^{\frac{k-1}{2}}
        q^n.
\end{equation*}
\end{definition}

In the case where $f=P_{m,\epsilon}$ is the $m$-th Poincaré series with $m\geq 1$ defined by 
\[
P_{m,\epsilon}(z):=m^{\frac{k-1}{2}} \sum_{\gamma \in \Gamma_\infty \backslash \Gamma_0(N)} \bar\epsilon(\gamma) j(\gamma,z)^{-k} e^{2\pi i m \gamma z} \in S_k(\Gamma_0(N), \epsilon)
\]
(see \cite[bottom of p. 357]{Iwaniec2004:analytic} and \cite[Proposition 14.1]{Iwaniec2004:analytic}),
we find by the Petersson formula \cite[Lemma 14.3]{Iwaniec2004:analytic} that
\begin{equation*}
    L(P_{m, \epsilon} \otimes g, s) = \langle P_{m, \epsilon}, \Phi_{\conj{s}, g} \rangle
        = \lconj{\langle \Phi_{\conj{s}, g}, P_{m, \epsilon} \rangle}
        = \frac{\Gamma(k-1)}{(4\pi)^{k-1}} \lconj{\phi_{\conj{s}, g}(m)},
\end{equation*}
and thus
\begin{equation}\label{eq:phi_conj_to_L_Pm_g}
    \phi_{s, g}(m) = \frac{(4\pi)^{k-1}}{(k-2)!} \lconj{L(P_{m, \epsilon} \otimes g, \conj{s})}.
\end{equation}
As $L(P_{m, \epsilon} \otimes g, s)$ can be extended meromorphically to the complex plane, we see that $\phi_{s, g}(m)$ is meromorphic in $s$.
Using the explicit formula for the Fourier coefficients of the Poincaré series $P_{m, \epsilon}$ of \cite[Lemma 14.2]{Iwaniec2004:analytic}, we find that, for $\Re(s) > \frac{\ell + 1}{2}$, we have \footnote{Note that it is $2 \pi i^{-k}$ and not $2 \pi i^k$ as in \cite[Lemma 14.2]{Iwaniec2004:analytic}. This distinction is important because $k$ is allowed to be odd.}
\begin{equation}\label{eq:RS_poincare}
    L(P_{m, \epsilon} \otimes g, s) = \frac{b(m)}{m^s} +
            2 \pi i^{-k} \sum_{n = 1}^\infty
                \frac{b(n)}{n^s}
                \ssum{c = 1 \\ N|c}^\infty
                \frac{K_{\epsilon}(m, n; c)}{c}
                J_{k - 1} \left( \frac{4 \pi \sqrt{mn}}{c} \right).
\end{equation}
Here
\begin{equation}\label{def:kloosterman_sum}
     K_{\epsilon}(m, n; c) = \sum_{r \in (\Z/c\Z)^\times} \epsilon(r) e \left( \frac{mr + n \bar r}{c}\right)
\end{equation}
is a twisted Kloosterman sum and $J_{k-1}(x)$ is the Bessel function of the first kind defined, for $x>0$, by 
    \begin{equation}\label{def:bessel_function_first_kind}
        J_{k-1}(x) =
        \frac{1}{2\pi i}
        \int\displaylimits_{\varepsilon - \frac{k-1}{2} - i \infty}^{\varepsilon - \frac{k-1}{2} + i \infty}
        \frac{\Gamma(\frac{k-1}{2} + w)}{\Gamma(\frac{k+1}{2} - w)}
        \left( \frac{x}{2} \right)^{-2w} dw,
    \end{equation}
    where $0 < \varepsilon < \frac{k-1}{2}$ is any real number.
The integral converges absolutely for all $x > 0$ by Stirling's approximation for the gamma function \eqref{eq:sterling_approx}: indeed, for $w = \varepsilon - \frac{k-1}{2} + it$ the integrand is $O(|t|^{2 \varepsilon - k})$ as $|t| \to \infty$. The integral is moreover independent of the choice of $\varepsilon$. 

\begin{remark}
    One can also express $J_{k-1}(x)$ as an infinite sum \cite[Equation 7.2 (2)]{Bateman1953:higher2}:
    \begin{equation}\label{eq:bessel_function_as_series}
        J_{k-1}(x) = \sum_{n = 0}^\infty \frac{(-1)^n}{n!} \frac{1}{\Gamma(n + k)} \left( \frac{x}{2} \right)^{2n + k - 1}.
    \end{equation}
    This expression can be obtained from the integral representation in \eqref{def:bessel_function_first_kind} by applying the residue theorem and taking a contour integral consisting of a vertical line at $\Re(w) = \varepsilon - \frac{k-1}{2}$ and a large semicircle to the left of this line.
    In the limit, this contour will pick up all poles of the integrand, which correspond to the poles of $\Gamma(\frac{k-1}{2} + w)$ at $w = -n - \frac{k-1}{2}$ for $n \in \Z_{\geq 0}$.
    One can show that the integral over the semicircle vanishes as the radius increases and by taking the limit one obtains the above equality.
\end{remark}

We will write $T_m(s)$ for the double sum in \eqref{eq:RS_poincare}:
\begin{equation}\label{def:Tms}
    T_m(s) := \sum_{n = 1}^\infty
                \frac{b(n)}{n^s}
                \ssum{c = 1 \\ N|c}^\infty
                \frac{K_{\epsilon}(m, n; c)}{c}
                J_{k - 1} \left( \frac{4 \pi \sqrt{mn}}{c} \right)
\end{equation}
so that 
\begin{equation}\label{eq:RS_poincare2}
    L(P_{m, \epsilon} \otimes g, s) = \frac{b(m)}{m^s} +
            2 \pi i^{-k} T_m(s).
\end{equation}
As $L(P_{m, \epsilon} \otimes g, s)$ has a meromorphic extension to the complex plane, it follows that $T_m(s)$ also extends meromorphically.
In the next section, we will manipulate the expression for $T_m(s)$ and thereby derive a formula for the Fourier coefficients of the holomorphic kernel.

\subsection{Fourier coefficients}\label{ss:hk_fourier_coefficients}

The goal of this section is to obtain a formula for the Fourier coefficients of the holomorphic kernel $\Phi_{s, g}$ that is valid for $s$ lying in a vertical strip to the right of $\Re(s) = 1$.
We will need a different representation of $T_m(s)$. We begin by introducing some notation.

For every $\rho | R$, let $\gdbd > 0$ such that we have a bound of the form
\begin{equation*}
    b^\rho(n) = O(n^{\gdbd}) \qquad \text{as } n \to \infty,
\end{equation*}
where the Fourier coefficients $b^\rho(n)$ were defined in \eqref{eq:g_delta_fourier_expansion},
and let
\begin{equation}\label{def_eq:g_coefficient_bound}
    \gbd := \max_{\rho | R} \gdbd.
\end{equation}
In particular, for any divisor $\rho | R$, it holds that the $L$-function $L_{g^\rho}(s)$ defined as in \eqref{def_eq:modular_form_L_series}
converges absolutely for $\Re(s) > 1 + \gbd$.
For a general modular form $g$, we will be able to take $\gdbd$, and hence $\gbd$, to be any real number greater than $\frac{\ell - 1}{2}$ by \Cref{lemma:fourier_coefficients_bound}.
In the case that $g$ is a theta series, we have a sharper bound (see \crefproppart{prop:theta_series_coefficient_properties}{prop:theta_series_coefficient_properties_asymp}) and can take $\gdbd > 0$ arbitrarily small.
In the following lemma, we will need to fix $0 < \varepsilon < \frac{k}{2} - \gamma - 1$.
As a result, we cannot apply the following lemma when $k = 2$, or when $\gamma > \frac{\ell - 1}{2}$ and $\ell \geq k - 1$.

\begin{lemma}\label{lemma:T_m_s_representation_strip}
    Fix some $0 < \varepsilon < \frac{k}{2} - \gbd - 1$.
    Then for all $1 < \Re(s) < \frac{k + \ell}{2} - \varepsilon$, we have
\begin{multline*}
    T_m(s) = \ssum{c = 1 \\ N | c}^\infty
        \sum_{r \in (\Z/c\Z)^\times}
            \epsilon(r)
            e^{2 \pi i m \frac{r}{c}}
        \left(
            \frac{1}{2\pi i}
        \int\displaylimits_{\varepsilon - \frac{k-1}{2} - i \infty}^{\varepsilon - \frac{k-1}{2} + i \infty}
            \frac{\Gamma(\frac{k-1}{2} + w)}{\Gamma(\frac{k + 1}{2} - w)}
            \frac{(2\pi \sqrt{m})^{-2w}}{c^{1 - 2w}}
            L_g(s + w, \tfrac{\conj{r}}{c})dw \right. \\
    + \left.
            \frac{\Gamma(\frac{k+\ell}{2} - s)}{\Gamma(\frac{k - \ell}{2} + s)}
            \frac{(2\pi \sqrt{m})^{2s - \ell - 1}}{c^{2s - \ell}}
            \Res_{s=\tfrac{\ell + 1}{2}}(L_g(s, \tfrac{\conj{r}}{c}))
        \right).
\end{multline*}
Here, $r\conj{r}\equiv 1 \pmod c$ and $L_g(s, \frac{\conj{r}}{c})$ is the twisted $L$-series associated to $g$ defined by \eqref{def_eq:twisted_L_series}.
\end{lemma}

\begin{proof}
By the definition \eqref{def:bessel_function_first_kind} of $J_{k-1}(x)$, we have
\begin{equation*}
    T_m(s) = \sum_{n = 1}^\infty
                \ssum{c = 1 \\ N|c}^\infty
                \frac{b(n)}{n^s}
                \frac{K_{\epsilon}(m, n; c)}{c}
                \frac{1}{2 \pi i}
                \int\displaylimits_{\varepsilon - \frac{k-1}{2} - i \infty}^{\varepsilon - \frac{k-1}{2} + i \infty}
                \frac{\Gamma(\frac{k-1}{2} + w)}{\Gamma(\frac{k + 1}{2} - w)}
                \left( \frac{2\pi \sqrt{mn}}{c} \right)^{-2w}
                dw.
\end{equation*}
We will first show that this representation of $T_m(s)$ converges absolutely and uniformly on closed compact subsets of $\{ s \in \C \mid \Re(s) > \frac{k + 1}{2} + \gbd - \varepsilon \}$, so that it defines an analytic function there.
Let $U$ be such a compact subset and let $\sigma > \frac{k + 1}{2} + \gbd - \varepsilon$ such that $\Re(s) \geq \sigma$ for all $s \in U$.
By \cite[Theorem 9.2]{Knightly2013}, we have the following Weil type bound for twisted Kloosterman sums when $N\mid c$:
\[
\vert K_\epsilon(m,n;c) \vert \leq \sigma_0(c) \sqrt{\gcd(m,n,c)} \sqrt{c} \sqrt{\mathrm{cond}(\epsilon)}\ll_\alpha c^\alpha \sqrt{m} \sqrt{c} \sqrt{N} = c^{\frac{1}{2}+\alpha} \sqrt{mN},
\]
where $\sigma_0(c)$ is the number of divisors of $c$ and $\alpha>0$ is arbitrary.
Thus, for fixed $m$, we have $K_{\epsilon}(m, n; c) = O(c^{\frac{1}{2} + \alpha})$ as $n, c \to \infty$, for all $\alpha > 0$.
In this case, we choose some $\alpha$ with $0 < \alpha < k - 2 \varepsilon - 2$.
It now follows that $T_m(s)$ converges absolutely and uniformly on $U$, as it is absolutely bounded, for some constant $C$, by
\begin{equation*}
    |T_m(s)| \leq C 
    \sum_{n = 1}^\infty
    n^{\gbd + \frac{k-1}{2} - \varepsilon - \sigma}
    \ssum{c = 1 \\ N|c}^\infty
    c^{\alpha + \frac{1}{2} + 2 \varepsilon - k}
    \int\displaylimits_{\varepsilon - \frac{k-1}{2} - i \infty}^{\varepsilon - \frac{k-1}{2} + i \infty}
    \left| \frac{\Gamma(\frac{k-1}{2} + w)}{\Gamma(\frac{k + 1}{2} - w)} \right|
    dw.
\end{equation*}
These sums converge as the exponents of $n$ and $c$ are smaller than $-1$, and because the integral defining $J_{k-1}(2)$ converges absolutely.
The fact that $T_m(s)$ converges absolutely allows us to change the order of the sums and integral.
Using the definition \eqref{def:kloosterman_sum} of the Kloosterman sum, we find for $\Re(s) > \frac{k + 1}{2} + \gbd - \varepsilon$, that
\begin{align}
    T_m(s) &=
        \ssum{c = 1 \\ N | c}^\infty
        \sum_{r \in (\Z/c\Z)^\times}
            \epsilon(r) e^{2 \pi i m \frac{r}{c}}
        \frac{1}{2\pi i c}
        \int\displaylimits_{\varepsilon - \frac{k-1}{2} - i \infty}^{\varepsilon - \frac{k-1}{2} + i \infty}
            \frac{\Gamma(\frac{k-1}{2} + w)}{\Gamma(\frac{k + 1}{2} - w)}
        \sum_{n = 1}^\infty
            e^{\frac{2 \pi i n \conj{r}}{c}}
            \frac{b(n)}{n^s}
            \left( \frac{2\pi \sqrt{mn}}{c} \right)^{-2w} dw \nonumber \\
    &= \ssum{c = 1 \\ N | c}^\infty
        \sum_{r \in (\Z/c\Z)^\times}
            \epsilon(r) e^{2 \pi i m \frac{r}{c}}
            \frac{1}{2\pi i}
        \int\displaylimits_{\varepsilon - \frac{k-1}{2} - i \infty}^{\varepsilon - \frac{k-1}{2} + i \infty}
            \frac{\Gamma(\frac{k-1}{2} + w)}{\Gamma(\frac{k + 1}{2} - w)}
            \frac{(2\pi \sqrt{m})^{-2w}}{c^{1 - 2w}}
            L_g(s + w, \tfrac{\conj{r}}{c})dw.
        \label{eq:Tms_for_large_s}
\end{align}
This expression converges absolutely and uniformly on compact subsets of $\{ s \in \C \mid \frac{1}{2} < \Re(s) < \frac{k + \ell}{2} - \varepsilon \}$, but that does not mean that we can take this expression as a representation of $T_m(s)$ there.
In fact, if $g$ is not a cusp form, the expression converges to a different meromorphic function there, and a correct representation of $T_m(s)$ is obtained by adding a correction term stemming from the pole of $L_g(s + w, \frac{\conj{r}}{c})$ at $w = \frac{\ell + 1}{2} - s$, as we shall see.
We first split the integral into two integrals:
\begin{multline*}
    \int\displaylimits_{\varepsilon - \frac{k-1}{2} - i \infty}^{\varepsilon - \frac{k-1}{2} + i \infty}
    \frac{\Gamma(\frac{k-1}{2} + w)}{\Gamma(\frac{k + 1}{2} - w)}
    \frac{(2\pi \sqrt{m})^{-2w}}{c^{1 - 2w}}
    \left(
        L_g(s + w, \tfrac{\conj{r}}{c})
        - \frac{
            \Res_{s=\frac{\ell + 1}{2}}(L_g(s, \tfrac{\conj{r}}{c}))
        }{
            s + w - \frac{\ell + 1}{2}
        }
    \right)dw \\
    + \Res_{s=\tfrac{\ell + 1}{2}}(L_g(s, \tfrac{\conj{r}}{c}))
    \int\displaylimits_{\varepsilon - \frac{k-1}{2} - i \infty}^{\varepsilon - \frac{k-1}{2} + i \infty}
    \frac{\Gamma(\frac{k-1}{2} + w)}{\Gamma(\frac{k + 1}{2} - w)}
    \frac{(2\pi \sqrt{m})^{-2w}}{c^{1 - 2w}}
    \frac{
        1
    }{
        s + w - \frac{\ell + 1}{2}
    }
    dw.
\end{multline*}
The first integral converges absolutely and uniformly on compact subsets of $\{ s \in \C \mid \Re(s) > \frac{1}{2} \}$.
This can be proved using \Cref{prop:L_function_bound} as follows.
Given a compact subset $U$ of $\{ s \in \C \mid \Re(s) > \frac{1}{2} \}$, we can choose an $\frac{1}{2} < a < \frac{k-1}{2} - \varepsilon - \gbd$ and an $b > \frac{k + 1}{2} - \varepsilon + \gbd$ such that $a \leq \Re(s) \leq b$ for all $s \in U$.
Using \Cref{prop:L_function_bound} with the bounds $a + \varepsilon - \frac{k-1}{2}$ and $b + \varepsilon - \frac{k-1}{2}$, we obtain a bound
\begin{equation*}
    \left|L_g\left(s + w, \frac{\conj{r}}{c} \right) - \frac{
            \Res_{s=\frac{\ell + 1}{2}}(L_g(s, \tfrac{\conj{r}}{c}))
        }{
            s + w - \frac{\ell + 1}{2}
        } \right| \leq M  (1 + |\Im(s) + \Im(w)|)^{k - 2a - 2\varepsilon}.
\end{equation*}
Here we used that $k - 2a - 2\varepsilon > 1 + \gamma > 0$ and hence we omitted the linear function $\lambda(\sigma)$ in the exponent.
Together with Stirling's approximation \eqref{eq:sterling_approx}, it follows that the integrand of the first integral is $O(|t|^{-2a})$ as $|t| \to \infty$ where $t = \Im(w)$, and so the integral converges absolutely.

The second integral converges absolutely on both $\{ s \in \C \mid \Re(s) > \frac{k + \ell}{2} - \varepsilon \}$ and $\{ s \in \C \mid \Re(s) < \frac{k + \ell}{2} - \varepsilon \}$.
However, it converges to different meromorphic functions on these regions.
To see this, we can compute the integral using the residue theorem.
We first consider $\Re(s) > \frac{k + \ell}{2} - \varepsilon$.
The poles of the integrand that lie to the left of the line $\Re(w) = \varepsilon - \frac{k-1}{2}$ are the poles of $\Gamma(\frac{k-1}{2} + w)$ at $w = -n - \frac{k-1}{2}$ for $n \in \Z_{\geq 0}$, and the pole of $(s + w - \frac{\ell + 1}{2})^{-1}$ at $w = \frac{\ell + 1}{2} - s$.
Similarly to how one can express $J_{k-1}(x)$ as a series, see \eqref{eq:bessel_function_as_series}, we obtain for $\Re(s) > \frac{k + \ell}{2} - \varepsilon$:
\begin{multline*}
\frac{1}{2\pi i}
    \int\displaylimits_{\varepsilon - \frac{k-1}{2} - i \infty}^{\varepsilon - \frac{k-1}{2} + i \infty}
    \frac{\Gamma(\frac{k-1}{2} + w)}{\Gamma(\frac{k + 1}{2} - w)}
    \frac{(2\pi \sqrt{m})^{-2w}}{c^{1 - 2w}}
    \frac{
        1
    }{
        s + w - \frac{\ell + 1}{2}
    }
    dw \\
    =
    \frac{\Gamma(\frac{k+\ell}{2} - s)}{\Gamma(\frac{k - \ell}{2} + s)}
    \frac{(2\pi \sqrt{m})^{2s - \ell - 1}}{c^{2s - \ell}}
    + \sum_{n = 0}^\infty
        \frac{(-1)^n}{n!}
        \frac{(2 \pi \sqrt{m})^{2n + k - 1}}{\Gamma(k + n)c^{2n + k}}
        \frac{1}{s - n - \frac{k + \ell}{2}}.
\end{multline*}
Here we assume for simplicity that $s$ is not of the form $n + \frac{k + \ell}{2}$.
It is clear that this infinite sum converges absolutely and locally uniformly for all $s \in \C$ (excluding obvious poles) and thus defines a meromorphic function on the entire complex plane.
When we consider $\Re(s) < \frac{k + \ell}{2} - \varepsilon$, the pole of $(s + w - \frac{\ell + 1}{2})^{-1}$ at $w = \frac{\ell + 1}{2} - s$ has been moved to the right of the line $\Re(w) = \varepsilon - \frac{k-1}{2}$.
Thus, it follows for $\Re(s) < \frac{k + \ell}{2} - \varepsilon$ that
\begin{equation*}
\frac{1}{2\pi i}
\int\displaylimits_{\varepsilon - \frac{k-1}{2} - i \infty}^{\varepsilon - \frac{k-1}{2} + i \infty}
    \frac{\Gamma(\frac{k-1}{2} + w)}{\Gamma(\frac{k + 1}{2} - w)}
    \frac{(2\pi \sqrt{m})^{-2w}}{c^{1 - 2w}}
    \frac{
        1
    }{
        s + w - \frac{\ell + 1}{2}
    }
    dw
    =
    \sum_{n = 0}^\infty
        \frac{(-1)^n}{n!}
        \frac{(2 \pi \sqrt{m})^{2n + k - 1}}{\Gamma(k + n)c^{2n + k}}
        \frac{1}{s - n - \frac{k + \ell}{2}}.
\end{equation*}
We see that the two integrals both define meromorphic functions, and that they differ by one term.
As a result, in order to obtain a correct representation of $T_m(s)$ on $1 < \Re(s) < \frac{k + \ell}{2} - \varepsilon$, we will have to add the difference to \eqref{eq:Tms_for_large_s}:
\begin{multline*}
    T_m(s) = \ssum{c = 1 \\ N | c}^\infty
        \sum_{r \in (\Z/c\Z)^\times}
            \epsilon(r) e^{2 \pi i m \frac{r}{c}}
        \left(
            \frac{1}{2\pi i}
        \int\displaylimits_{\varepsilon - \frac{k-1}{2} - i \infty}^{\varepsilon - \frac{k-1}{2} + i \infty}
            \frac{\Gamma(\frac{k-1}{2} + w)}{\Gamma(\frac{k + 1}{2} - w)}
            \frac{(2\pi \sqrt{m})^{-2w}}{c^{1 - 2w}}
            L_g(s + w, \tfrac{\conj{r}}{c})dw \right. \\
    + \left.
            \frac{\Gamma(\frac{k+\ell}{2} - s)}{\Gamma(\frac{k - \ell}{2} + s)}
            \frac{(2\pi \sqrt{m})^{2s - \ell - 1}}{c^{2s - \ell}}
            \Res_{s=\tfrac{\ell + 1}{2}}(L_g(s, \tfrac{\conj{r}}{c}))
        \right).
\end{multline*}
Using the formula for the residue of $L_g(s, \frac{\conj{r}}{c})$ at $\frac{\ell + 1}{2}$ given by \Cref{prop:twisted_L_func_equation}, it follows that this representation converges absolutely and uniformly on compact subsets of the vertical strip $\{ s \in \C \mid 1 < \Re(s) < \frac{k + \ell}{2} - \varepsilon \}$ and thus defines a holomorphic function there.
\end{proof}

\begin{remark}
    The additional term in \cref{lemma:T_m_s_representation_strip} corresponding to the residues of $L_g(s, \frac{\conj{r}}{c})$ appears to have been overlooked in \cite[Equation (6.2)]{Goldfeld1999:holomorphic}.
\end{remark}

We will use \cref{lemma:T_m_s_representation_strip} to obtain a formula for the Fourier coefficients of the holomorphic kernel.
Two functions that will appear are the Mellin--Barnes type integrals $I_s(x)$ of \cref{def:mellin_barnes} and the Ramanujan type series $S^\rho(s,B)=S^\rho(s, B; \epsilon, \gchar)$ of \cref{def:ramanujan_sum}.
We give an explicit expression for the Fourier coefficients of $\Phi_{s, g}(z)$ in some vertical strip to the right of $\Re(s) = 1$.

\begin{theorem}\label{thm:main_result_for_coefficients}
    Let $k, \ell, N$ and $R$ be positive integers with $R$ square-free and $k \geq 4$.
    Let $\fchar$ and $\gchar$ be Dirichlet characters modulo $N$ and $R$ respectively.
    Let $g \in M_\ell(\Gamma_0(R), \gchar)$ be a modular form with normalized Fourier expansion
    \begin{equation*}
        g(z) = b(0) + \sum_{n = 1}^\infty b(n) n^{\frac{\ell-1}{2}} q^n.
    \end{equation*}
    Let $\gbd$ be a bound on the coefficients of $g$ and its Atkin--Lehner translates as in \eqref{def_eq:g_coefficient_bound}.
    Then:
    \begin{itemize}
        \item[(a)] The Fourier expansion of the holomorphic kernel $\Phi_{s, g}(z)$ is given by
        \begin{equation*}
            \Phi_{s, g}(z)
            = \frac{(4\pi)^{k-1}}{(k-2)!}
                \sum_{m = 1}^\infty
                \lconj{L(P_{m,\epsilon} \otimes g, \conj{s})}
                m^{\frac{k-1}{2}}
                e^{2 \pi i m z}.
        \end{equation*}
        \item[(b)]
            For $1 < \Re(s) < \frac{k-1}{2} - \gbd$, the $L$-series $L(P_{m,\epsilon} \otimes g, s)$ is given by
            \begin{equation*}
                L(P_{m,\epsilon} \otimes g, s) = \frac{b(m)}{m^s} + 2 \pi i^{-k}
                \sum_{\rho | R}
                T^\rho_m(s),
            \end{equation*}
            where
            \begin{equation*}
                T^\rho_m(s)
                = i^{\ell}
                    \left(
                        \frac{\rho}{4 \pi^2}
                    \right)^{\tfrac{1}{2} - s}
                    \fchar(\rho)
                    \sum_{n = 0}^\infty
                    b^\rho(n)
                    S^\rho(s, m\rho - n)
                    V_s(n, m\rho),
            \end{equation*}
            with
            \begin{equation}\label{def_eq:V_n_m}
                V_s(n, m) = \begin{cases}
                    \frac{
                        \Gamma(\frac{k+\ell}{2} - s)
                    }{
                        \Gamma(\frac{k-\ell}{2} +s)
                        \Gamma(\ell)
                    }
                    m^{s - \frac{\ell + 1}{2}}
                    & \text{if } n = 0, \\
                    I_s \left( \frac{m}{n}  \right)
                    n^{s - 1}
                    & \text{if } n > 0.
                \end{cases}
            \end{equation}
            Here $S^\rho(s,B)=S^\rho(s,B;\epsilon, \gchar)$ is given by \Cref{def:ramanujan_sum} and $I_s(x)$ by \Cref{def:mellin_barnes}.
    \end{itemize}
\end{theorem}
\begin{proof}

    Part (a) follows from \eqref{eq:phi_conj_to_L_Pm_g}.
For part (b), consider some $s \in \C$ with $1 < \Re(s) < \frac{k-1}{2} - \gbd$.
It suffices to show that
\begin{equation*}
    T_m(s) =
        \sum_{\rho | R}
        T^\rho_m(s).
\end{equation*}
Fix $\varepsilon > 0$ such that $\Re(s) < \frac{k-1}{2} - \gbd - \varepsilon$ and recall the representation for $T_m(s)$ given by \Cref{lemma:T_m_s_representation_strip}:
\begin{multline*}
    T_m(s) = \ssum{c = 1 \\ N | c}^\infty
        \sum_{r \in (\Z/c\Z)^\times}
            \epsilon(r) e^{2 \pi i m \frac{r}{c}}
        \left(
            \frac{1}{2\pi i}
        \int\displaylimits_{\intvar - \frac{k-1}{2} - i \infty}^{\intvar - \frac{k-1}{2} + i \infty}
            \frac{\Gamma(\frac{k-1}{2} + w)}{\Gamma(\frac{k + 1}{2} - w)}
            \frac{(2\pi \sqrt{m})^{-2w}}{c^{1 - 2w}}
            L_g(s + w, \tfrac{\conj{r}}{c})dw \right. \\
    + \left.
            \frac{\Gamma(\frac{k+\ell}{2} - s)}{\Gamma(\frac{k - \ell}{2} + s)}
            \frac{(2\pi \sqrt{m})^{2s - \ell - 1}}{c^{2s - \ell}}
            \Res_{s=\tfrac{\ell + 1}{2}}(L_g(s, \tfrac{\conj{r}}{c}))
        \right).
\end{multline*}
We will use the functional equation of $L_g(s, \frac{\conj{r}}{c})$ to rewrite this expression.
Fix an integer $c \geq 1$ with $N|c$ and a residue class $r \in (\Z/c\Z)^\times$.
As shown in \Cref{prop:twisted_L_func_equation}, the functional equation of $L_g(s, \frac{\conj{r}}{c})$ depends on $c$, and in particular on $\rho' = \gcd(c, R)$ and $\rho = \frac{R}{\rho'}$.
We find that
\begin{equation*}
    L_g \left( s + w, \frac{\conj{r}}{c}  \right) =
        i^\ell
        \gchar_\rho \left(\frac{c}{\rho'}\right)
        \gchar_{\rho'}^{-1}(\conj{r} \rho)
        \left( \frac{\rho c^2}{4 \pi^2}  \right)^{\frac{1}{2} - s - w}
        \frac{\Gamma(\frac{\ell + 1}{2} - s - w)}{\Gamma(\frac{\ell - 1}{2} + s + w)}
        L_{g^\rho} \left( 1 - s - w, - \frac{r \conj{\rho}}{c} \right).
\end{equation*}
Moreover, we also know by \Cref{prop:twisted_L_func_equation} that
\begin{equation*}
    \Res_{s=\frac{\ell + 1}{2}}\left(L_g\left(s, \frac{\conj{r}}{c}\right)\right) =
    \frac{(2\pi)^\ell}{\Gamma(\ell)} \gchar_\rho\left(\frac{c}{\rho'}\right)
    \gchar_{\rho'}^{-1}(\conj{r}\rho)
    \rho^{-\frac{\ell}{2}}
    i^\ell
    c^{-\ell}
    b^\rho(0).
\end{equation*}
Given the bound $b^\rho(n) = O(n^{\gamma})$ as $n \to \infty$ (see \eqref{def_eq:g_coefficient_bound}), we may replace $L_{g^\rho}(s, \frac{\conj{r}}{c})$ by its series for $\Re(s) > 1 + \gamma$.
So, for $1 < \Re(s) < \frac{k - 1}{2} - \gamma - \intvar$, we can use the functional equation and unfold the $L$-series $L_{g^\rho}(1 - s - w, - \frac{r \conj{\rho}}{c})$ that appears.
If we now sum over the different values for $\rho$, $c$ and $r$, it follows that for $1 < \Re(s) < \frac{k - 1}{2} - \gbd - \intvar$: 
\begin{align*}
    T_m(s) =
        \sum_{\rho | R}
        &\ssum{c = 1 \\ N | c \\ (c, R) = \rho'}^\infty
        \sum_{r \in (\Z/c\Z)^\times}
        \epsilon(r)
        i^\ell
        \gchar_\rho \left(\frac{c}{\rho'}\right)
        \gchar_{\rho'}^{-1}(\conj{r} \rho)
        \left( \frac{\rho}{4 \pi^2}  \right)^{\frac{1}{2} - s}
        c^{-2s}
        e^{2 \pi i m \frac{r}{c}}
        \\
    & \cdot \left( \frac{1}{2\pi i}
    \int\displaylimits_{\intvar - \frac{k-1}{2} - i \infty}^{\intvar - \frac{k-1}{2} + i \infty}
        \frac{\Gamma(\frac{k-1}{2} + w)}{\Gamma(\frac{k + 1}{2} - w)}
        \frac{\Gamma(\frac{\ell+1}{2} - s - w)}{\Gamma(\frac{\ell - 1}{2} + s + w)}
        \sum_{n = 1}^\infty
        \frac{b^\rho(n)}{n^{1 -s}}
        e^{-2\pi i n \frac{r \conj{\rho}}{c}}
        \left( \frac{\rho m}{n}\right)^{-w} dw \right. \\
    & \hspace{20em} \left. + \
        b^\rho(0)
        \frac{\Gamma(\frac{k+\ell}{2} - s)}{\Gamma(\ell) \Gamma(\frac{k - \ell}{2} + s)}
        (\rho m)^{s - \frac{\ell + 1}{2}}
        \right).
\end{align*}
Using a similar argument as in the proof of \cref{lemma:T_m_s_representation_strip}, it can be shown that this expression converges absolutely and uniformly on compact subsets of $1 < \Re(s) < \frac{k - 1}{2} - \gbd - \intvar$, and so we may exchange the order of summation there.
We conclude that
\begin{align*}
    T_m(s)
    &= \sum_{\rho | R}
        i^\ell
        \left( \frac{\rho}{4 \pi^2}  \right)^{\frac{1}{2} - s}
        \sum_{n = 0}^\infty
        b^\rho(n)
        V_s(n, m\rho)
        \ssum{c = 1 \\ N | c \\ (c, R) = \rho'}^\infty
        \frac{\gchar_\rho \left(\frac{c}{\rho'}\right)}{c^{2s}}
        \sum_{r \in (\Z/c\Z)^\times}
        \epsilon(r)
        \gchar_{\rho'}^{-1}(\conj{r} \rho)
        e^{2 \pi i \frac{r(m - n \conj{\rho})}{c}} \\
    &= \sum_{\rho | R}
        i^\ell
        \left( \frac{\rho}{4 \pi^2}  \right)^{\frac{1}{2} - s}
        \sum_{n = 0}^\infty
        b^\rho(n)
        V_s(n, m\rho)
        \ssum{c = 1 \\ N | c \\ (c, R) = \rho'}^\infty
        \frac{\gchar_\rho \left(\frac{c}{\rho'}\right)}{c^{2s}}
        \sum_{r \in (\Z/c\Z)^\times}
        \epsilon(r\rho)
        \gchar_{\rho'}(r)
        e^{2 \pi i \frac{r(m \rho - n)}{c}} \\
    &= \sum_{\rho | R}
        i^\ell
        \left( \frac{\rho}{4 \pi^2}  \right)^{\frac{1}{2} - s}
        \epsilon(\rho)
        \sum_{n = 0}^\infty
        b^\rho(n)
        S^\rho(s, m\rho - n)
        V_s(n, m\rho).
\end{align*}
In the first equality, we used \cref{def:mellin_barnes}.
In the second equality, we used the substitution $r \mapsto r \rho$ to simplify the summation.
In the third equality, we used \cref{def:ramanujan_sum}.
\end{proof}

\begin{remark}
    \Cref{thm:main_result_for_coefficients} agrees with \cite[Equations (50)-(51) p. 2609]{Nelson2013:Stable} in the case where $g$ is a cuspform. The only difference when $g$ is not cuspidal is that the infinite sum ranges over $n\geq 0$ (as opposed to $n\geq 1$). This distinction is relevant in order to be able to recover \cite[IV Theorem 5.8]{Gross1986:Heegner}. 
\end{remark}

\subsection{Modified holomorphic kernel}\label{ss:hk_fourier_coefficients_II}
By summing up the holomorphic kernel functions for different levels, we shall obtain a new kernel function that satisfies an inner product relation for newforms and has nicer Fourier coefficients.
The main result of this section is \Cref{prop:hk_coefficients_2}. We will make use of \cref{notation:n_m}. We introduce some notation inspired and motivated by \cref{prop:sum_of_generalized_ramanujan_sum}.

\begin{notation}\label{not:Xrho}
    Let $R = \rho  \rho'$ be a decomposition with $R$ square-free.
Let: 
\begin{itemize}
    \item $q_{\rho'}:=\mathrm{cond}(\fchar  \gchar_{\rho'})\mid N \rho'$;
    \item $\indchar_{\rho'}$ be the primitive character modulo $q_{\rho'}$ that induces $\fchar  \gchar_{\rho'}$. 
    \item $X_\rho := \ndiv{\lcm(N, \rho')}{q_{\rho'}}$.
\end{itemize}
\end{notation}

\begin{definition}\label{def:Tme_rho}
Using \cref{not:Xrho},
for any divisor $e | X_\rho$ we define
\begin{equation}\label{def:As}
    A_s^\rho(e) := \frac{
        \Gamma(\frac{\ell + k}{2} - s)
        (2 \pi)^{2s}
        \gchar_{\rho}
        \xi_{\rho'}(e)
        }{
            \Gamma(\frac{k-\ell}{2} + s)
            L^{(e)}(\gchar_{\rho} \xi_{\rho'}, 2s)
            e^{2s - 1}
        }.
\end{equation}
Moreover, with $\rho$ and $e$ as above and $m \geq 1$, we define
\begin{equation}\label{def_eq:Td_me}
    T^\rho_{m, e}(s) =
    \frac{\rho^{\frac{1}{2} - s} i^\ell}{2 \pi}
    \fchar(\rho)
    \sum_{n = 0}^\infty
        b^\rho(n)
        S^\rho_e(s, m\rho - n)
        \tilde{V}_s(n, \rho m),
\end{equation}
with $S^\rho_e(s, m\rho - n)$ as in \Cref{prop:sum_of_generalized_ramanujan_sum} (with $\eta=\gchar$) and
\begin{equation*}
    \tilde{V}_s(n, m) = \begin{cases}
        \Gamma(\ell)^{-1} m^{s - \frac{\ell + 1}{2}}
        & \text{if } n = 0, \\
        \tilde{I}_s \left( \frac{m}{n} \right)
        n^{s - 1} & \text{if } n > 0,
    \end{cases}
\end{equation*}
with $\tilde I_s(x)$ as in \cref{prop:mellin_barnes_func_eq}.
Note that for $V_s(n, m)$ as defined in \eqref{def_eq:V_n_m}, we have
\begin{equation*}
    \tilde{V}_s(n, m) = \frac{
            \Gamma(\frac{k-\ell}{2} +s)
        }{
            \Gamma(\frac{k+\ell}{2} - s)
        }
        V_s(n, m).
\end{equation*}
\end{definition}

\begin{lemma}\label{lemma:aid_to_modified_kernel_prop}
    Let $\rho | R$. We have 
    \begin{equation*}
        T_m^\rho(s) =
            A_s^\rho(X_\rho)
            \sum_{e|X_\rho}
            \mu_{\mathrm{Mob}} \left( \frac{X_\rho}{e} \right)
            \frac{e}{X_\rho}
            T^{\rho}_{m, e}(s).
    \end{equation*}
\end{lemma}
\begin{proof}
Recall the definition of $T^\rho_m(s)$ from \Cref{thm:main_result_for_coefficients}.
    The equality follows immediately from \Cref{prop:sum_of_generalized_ramanujan_sum}, where it was proved that
    \begin{equation*}
        S^\rho(s, B)
            = \frac{
                \gchar_\rho
                \xi_{\rho'}(X_\rho)
            }{
                L^{(X_\rho)}(\gchar_\rho \xi_{\rho'}, 2s)
                X_\rho^{2s - 1}
            }
            \sum_{e|X_\rho}
            \mu_{\mathrm{Mob}} \left( \frac{X_\rho}{e} \right)
            \frac{e}{X_\rho}
            S^\rho_e(s, B).
    \end{equation*}
\end{proof}

\begin{notation}\label{not:CCC}
Let $P := \gcd(N, R)$. Note that $P$ is square-free since $R$ is square-free. Let $R':=R^{[P]}$ and $N':=N/P$ so that we have factorizations $R = P  R'$ and $N=P  N'$.
We uniquely factor $\fchar = \fchar'  \fchar_P$ as a product of characters modulo $N^{[P]}$ and $\pdiv{N}{P}$. 
Similarly, we have a decomposition $\gchar = \gchar'  \gchar_P$ into a product of characters modulo $R'$ and $P$.
Let
\begin{itemize}
    \item $C':=\mathrm{cond}(\fchar') \mid N^{[P]}$;
    \item $C_P:=\mathrm{cond}(\fchar_P  \gchar_P) \mid N_{[P]}$;
    \item $C_{g,\rho}':=\mathrm{cond}(\gchar_{\rho}') \mid \rho^{[P]}$, for all $\rho\mid R$, where we note that $\gchar_{\rho}'=\gchar_{\ndiv{\rho}{P}}$;
    \item $C:=C' C_P$.
\end{itemize}    
\end{notation}

By \cref{prop:sum_of_generalized_ramanujan_sum}, only the divisors $\rho\mid R$ satisfying $\gcd(N,\rho)=1$ will be relevant when computing Ramanujan type series and the functions $T_{m,e}^\rho(s)$ of \cref{def:Tme_rho}.

\begin{lemma}\label{lem:epsilon'g_primitive}
Let $R = \rho  \rho'$ be a decomposition with $\gcd(N, \rho) = 1$. Then:
    \begin{itemize}
        \item[$(i)$] $q_{\rho'}=C  C_{g,\rho'}'$;
        \item[$(ii)$]  $X_\rho=\ndiv{N}{C}  \ndiv{\rho'}{N  C_{g,\rho'}'}$;
        \item[$(iii)$] If $\epsilon'_g$ is primitive, then $X_\rho=\ndiv{N}{C}$. In particular, $X_\rho$ is independent of $\rho$.
    \end{itemize}
\end{lemma}

\begin{proof}
The assumption $\gcd(N, \rho) = 1$ forces $P=\gcd(N,\rho')$ whence $P | \rho'$. Observe that
\[
\gcd(C',C'_{g,\rho'})\mid \gcd(N^{[P]},\rho'^{[P]})=\gcd(N,\rho')^{[P]}=P^{[P]}=1.
\]
Moreover, we clearly have $\gcd(C',C_P)=1$ and $\gcd(C_P, C'_{g,\rho'})=1$.
Thus, the conductor $q_{\rho'}$ of $$\xi_{\rho'}=\fchar  \gchar_{\rho'}=\fchar'  (\epsilon_{P}  \gchar_{\rho'_{[P]}}) \gchar_{\rho'^{[P]}}$$ is equal to $C'  C_P  C_{g,\rho'}'=C C_{g,\rho'}'$ since $\rho'_{[P]}=P$. 

Using the expression for $q_{\rho'}$, we see that
\begin{gather*}
    X_\rho = \ndiv{\lcm(N, \rho')}{q_{\rho'}} = \ndiv{N}{q_{\rho'}}  \ndiv{\rho'}{N  q_{\rho'}} = \ndiv{N}{C}  \ndiv{\rho'}{N  C_{g,\rho'}'}.
\end{gather*}
The last equality results from the fact that $\gcd(N, C'_{g,\rho'})=1$, and the fact that $C' \mid N$ and $C_P \mid N$. 

If $\gchar'$ is primitive, we note that $\gchar=\gchar_\rho  \gchar_{\ndiv{\rho'}{P}}  \gchar_P$, and thus $\epsilon_g'= \gchar_\rho  \gchar_{\ndiv{\rho'}{P}}$ has conductor $R'=\rho \ndiv{\rho'}{P}$.
This forces $C'_{g,\rho'} = \ndiv{\rho'}{P}$, so that $$N  C_{g,\rho'}'=N \ndiv{\rho'}{P}=N' P  \ndiv{\rho'}{P}=N'   \rho'_{[P]}  \ndiv{\rho'}{P}=N' \rho',$$ and thus
$
X_\rho = \ndiv{N}{C}  \ndiv{\rho'}{N'  \rho'} = \ndiv{N}{C}.
$
\end{proof}

\begin{definition}\label{def_eq:T_me}
    For $e | \ndiv{N}{C}$, we define
\begin{equation*}
    T_{m, e}(s) := \sum_{\rho | R} T^\rho_{m, e}(s) = \ssum{\rho | R \\ \gcd(N, \rho) = 1} T^\rho_{m, e}(s),
\end{equation*}
where the second equality holds as a consequence of \cref{prop:sum_of_generalized_ramanujan_sum}.
\end{definition}

\begin{lemma}\label{lem:As_indep_rho}
    Assume that $\gchar'$ is primitive. Given $\rho \mid R$ such that $\gcd(N,\rho)=1$, the character $\gchar_{\rho}
        \xi_{\rho'}$ is independent of $\rho$. As a corollary, for all $e\mid N^{[C]}$, the function $A_s^\rho(e)$ defined by \eqref{def:As} is independent of $\rho$. It shall be denoted by $A_s(e)$ and is given by the formula
        \[
        A_s(e) = \frac{
        \Gamma(\frac{\ell + k}{2} - s)
        (2 \pi)^{2s}
        \xi_R(e)
        }{
            \Gamma(\frac{k-\ell}{2} + s)
            L^{(e)}(\xi_R, 2s)
            e^{2s - 1}
        }.
        \]
\end{lemma}

\begin{proof}
    Using \eqref{def:As}, we have
    \[
    A_s^\rho(e) = \frac{
        \Gamma(\frac{\ell + k}{2} - s)
        (2 \pi)^{2s}
        \gchar_{\rho}
        \xi_{\rho'}(e)
        }{
            \Gamma(\frac{k-\ell}{2} + s)
            L^{(e)}(\gchar_{\rho}  \xi_{\rho'}, 2s)
            e^{2s - 1}
        }.
    \]
    Recall that $\gchar'$ is a primitive character of conductor $R'=R^{[P]}$. Since $P=\gcd(N,R)$ and $\gcd(N,\rho)=1$, we see that $\gcd(P,\rho)=1$ and thus $\rho \mid R^{[P]}$. It follows that $\gchar_\rho=\gchar_\rho'$ is primitive of conductor $\rho$. By the proof of \cref{lem:epsilon'g_primitive}, the conductor of $\xi_{\rho'}$ is $C \rho'^{[P]}$. We have $$C=C' C_P \mid N^{[P]} N_{[P]}=N,$$ and thus $\gcd(C,\rho)=1$. Since $R$ is square-free, we also have $\gcd(\rho,\rho')=1$. We have shown that $\gcd(\mathrm{cond}(\gchar_\rho), \mathrm{cond}(\xi_{\rho'}))=1$. Thus, $\gchar_\rho  \xi_{\rho'}$ is a primitive character with conductor given by $\rho  C  \rho'^{[P]}=CR/P$. Note that this conductor is independent of $\rho$.  
    We have $P=\gcd(N,R)$, thus $\gcd(N,R/P)=1$ and $\gcd(N^{[C]},CR/P)=1$, so that $\gchar_\rho  \xi_{\rho'}(e)\neq 0$. The primitive character $\gchar_\rho  \xi_{\rho'}$ induces the character $\gchar_\rho  \epsilon  \gchar_{\rho'}=\epsilon \gchar$ modulo $NR$. 
    
    In conclusion, we have shown that for all $\rho\mid R$ such that $\gcd(N, \rho)=1$, $\gchar_\rho  \xi_{\rho'}$ is a primitive character modulo $CR/P$ that induces the character $\epsilon \gchar$ modulo $NR$. In particular, the character is independent of $\rho$, and so is $A^\rho_s(e)$. We may consider the decomposition of $R$ given by $\rho=1$ and $\rho'=R$ to compute the desired formula for $A_s(e)$. 
\end{proof}

Recall from the proof of \Cref{thm:main_result_for_coefficients} that
\begin{equation*}
    T_m(s) = \sum_{\rho | R} T^\rho_m(s) = \ssum{\rho | R \\ \gcd(N, \rho) = 1} T^\rho_m(s).
\end{equation*}

The second equality stems from the fact that $T^\rho_m(s) = T^\rho_{m, e}(s) = 0$ if $\gcd(N, \rho) \neq 1$ by \Cref{prop:sum_of_generalized_ramanujan_sum}.

\begin{corollary}\label{lemma:aid2_to_modified_kernel_prop}
    Assume that $\gchar'$ is primitive. With $T_m(s)$ and $T_{m, e}(s)$ as above, we have
    \begin{equation*}
        T_m(s) = A_s(\ndiv{N}{C})
            \sum_{e|\ndiv{N}{C}}
            \mu_{\mathrm{Mob}} \left( \frac{\ndiv{N}{C}}{e} \right)
            \frac{e}{\ndiv{N}{C}}
            T_{m, e}(s).
    \end{equation*}
\end{corollary}

\begin{proof}
    Immediate consequence of \Cref{lemma:aid_to_modified_kernel_prop} and \cref{lem:As_indep_rho}.
\end{proof}

Note that for $e\mid N^{[C]}$ the functions $S^\rho_e(s, B)$ and hence $T_{m, e}(s)$ only (implicitly) depend on $\pdiv{N}{C}$, and not on $\ndiv{N}{C}$.
In this sense, if $e$ is a proper divisor of $\ndiv{N}{C}$, the function $T_{m, e}(s)$ comes from holomorphic kernels of a lower level (namely, level $e\pdiv{N}{C}$), and thus from oldforms.
By choosing the right linear combination of holomorphic kernels, we are able to construct a modified kernel whose coefficients depend on fewer $T_{m, e}(s)$'s.

\begin{theorem}\label{prop:hk_coefficients_2}
    Let $R$ be square-free and $k\geq 4$. Set $P:=\gcd(N,R)$ and $D:=R/P$. Then $R=DP$ with $P | N$ and $\gcd(N, D)=1$.
    Let $\fchar$ and $\gchar$ be Dirichlet characters modulo $N$ and $R$.
    Decompose $\fchar = \fchar'  \fchar_P$ and $\gchar = \gchar'  \gchar_P$. Assume that $\gchar'$ is primitive.
    Write $C'$ for the conductor of $\fchar'$, $C_P$ for the conductor of $\fchar_P  \gchar_P$ and $C = C'  C_P$ (as in \cref{not:CCC}).
    Let $g \in M_\ell(\Gamma_0(R), \gchar)$ be a modular form with Fourier expansion
    \begin{equation*}
        g(z) = b(0) + \sum_{n = 1}^\infty b(n) n^{\frac{\ell - 1}{2}} q^n.
    \end{equation*}
    Let $\gbd$ be a bound on the coefficients of $g$ and its Atkin--Lehner translates as in \eqref{def_eq:g_coefficient_bound}.
    For $s \in \C$, define
    \begin{equation*}
        \tilde{\Phi}_{s, g}(z)
        := \frac{(k-2)!}{(4\pi)^{k-1}}
            \sum_{\pdiv{N}{C' P} | e|N}
            \frac{\ndiv{e}{C}}{\ndiv{N}{C}}
            \lconj{A_{\conj{s}}(\ndiv{e}{C})^{-1}}
            \Phi_{s, g, e}(z),
    \end{equation*}
    where $\Phi_{s, g, e}$ is the holomorphic kernel of level $e$ and the function $A_s$ is the one defined in \cref{lem:As_indep_rho}.
    Then $\tilde{\Phi}_{\conj{s}, g}$ has Fourier expansion
    \begin{equation*}
        \tilde{\Phi}_{\conj{s}, g}(z) = \sum_{m = 1}^\infty
            \tilde{\phi}_{\conj{s}, g}(m)
            m^{\frac{k-1}{2}}
            q^m,
    \end{equation*}
    with coefficients $\tilde{\phi}_{\conj{s}, g}(m)$ for $1 < \Re(s) < \frac{k-1}{2} - \gbd$ given by
    \begin{equation*}
        \lconj{\tilde{\phi}_{\conj{s}, g}(m)} =
        \frac{b(m)}{m^s}
            \sum_{\pdiv{N}{C' P} | e|N}
            \frac{\ndiv{e}{C}}{\ndiv{N}{C}}
            A_s(\ndiv{e}{C})^{-1}
            +
            2 \pi i^{-k}
            \sum_{a | \tilde{N}}
            \mu_{\mathrm{Mob}} \left( \frac{\tilde{N}}{a} \right)
            \frac{a\ndiv{N}{C' P}}{\ndiv{N}{C}}
            T_{m, a\ndiv{N}{C' P}}(s).
    \end{equation*}
    where the $T_{m, e}$ are defined as in \eqref{def_eq:Td_me} and $\tilde{N} = \ndiv{(\pdiv{N}{P})}{C}$.
    
    Moreover, $\tilde{\Phi}_{\conj{s}, g} \in S_k(\Gamma_0(N), \fchar)$, and for any $f \in S^\mathrm{new}_k(\Gamma_0(N), \fchar)$, we have
    \begin{equation*}
        L(f \otimes g, s) = 
            \frac{(4\pi)^{k-1}}{(k-2)!}
            \frac{
                \Gamma(\frac{k+\ell}{2} - s)
                (2\pi)^{2s}
                \xi_R(\ndiv{N}{C})
            }{
                \Gamma(\frac{k-\ell}{2} + s)
                L^{(N)}(\xi_R, 2s)
                (\ndiv{N}{C})^{2s - 1}
            }
            \langle f, \tilde{\Phi}_{\conj{s}, g} \rangle,
    \end{equation*}
    where $\xi_R$ is the primitive character modulo $C D$ that induces the character $\epsilon \gchar$ modulo $N D P$.
\end{theorem}

\begin{proof}
    For a divisor $\pdiv{N}{C'P} | e | N$, let $P_{m, e}$ denote the $m$-th Poincaré series for $\Gamma_0(e)$ of weight $k$ and character $\fchar$.
    Note that the conductor of $\epsilon$ divides $e$, so $\fchar$ can indeed be interpreted as a character modulo $e$.
    Recall that
    \begin{equation}\label{eq:L_Pme_g_formula}
        L(P_{m, e} \otimes g, s) = \frac{b(m)}{m^s} + 2 \pi i^{-k}
        T_m(e, s),
    \end{equation}
    where we write $T_m(e, s)$ instead of $T_m(s)$ to explicitly indicate the dependence on the level $e$.
    Now note that $S^\rho_d(s, B)$, and hence $T^\rho_{m, d}(s)$ and $T_{m, d}(s)$, only depend on $\pdiv{N}{C' P}$ and not on $\ndiv{N}{C' P}$. (In fact, it depends on $\pdiv{N}{C}$, but also on $\pdiv{N}{P} (= \pdiv{N}{R})$ since for a divisor $\rho$ of $R$ we have the condition $(\rho, N) = 1$ in the definition of $S^\rho_d(s, B)$).
    Together with the observation that $\pdiv{e}{C} = \pdiv{N}{C}$ since $N_{[C]}\mid e \mid N=N_{[C]}N^{[C]}$, this shows that the coefficients $T_{m, d}(s)$ are equal for all levels that we consider.
    We find by \Cref{lemma:aid2_to_modified_kernel_prop} that for every divisor $\pdiv{N}{C'P} | e | N$,
    \begin{equation*}
        T_m(e, s)
        = A_s(\ndiv{e}{C}) \sum_{d|\ndiv{e}{C}} \mu_{\mathrm{Mob}} \left( \frac{\ndiv{e}{C}}{d} \right) \frac{d}{\ndiv{e}{C}}
        T_{m, d}(s).
    \end{equation*}
    Recall that $C = C'  C_P$, where $C'$ is the conductor of $\fchar'$ and $C_P$ is the conductor of $\fchar_P  \gchar_P$, which is independent of $\ndiv{N}{C' P}$.
    Recall that $\tilde{N} = \ndiv{(\pdiv{N}{P})}{C_P}$. 
    Then for any $\pdiv{N}{C' P} |e| N$, we can write $\ndiv{e}{C}$ uniquely as $\ndiv{e}{C} = d  \tilde{N}$ with $d | \ndiv{N}{C' P}$. Indeed, if we write $e=\pdiv{N}{C' P}d$, then $d\mid N/\pdiv{N}{C' P}=N^{[C' P]}$ and $\ndiv{e}{C}=(\pdiv{N}{C' P} d)^{[C]}=(\pdiv{N}{C' P})^{[C]}  d^{[C]}=\tilde N  d$.
    This allows us to compute:
    \begin{align*}
        \sum_{\pdiv{N}{C' P} |e| N}
            \frac{\ndiv{e}{C}}{\ndiv{N}{C}}
            A_s(\ndiv{e}{C})^{-1}
            T_m(e, s)
        &=\sum_{\pdiv{N}{C' P} |e| N}
            \sum_{d | \ndiv{e}{C}}
            \mu_{\mathrm{Mob}} \left( \frac{\ndiv{e}{C}}{d} \right)
            \frac{d}{\ndiv{N}{C}}
            T_{m, d}(s) \\
        &=\sum_{e| \ndiv{N}{C' P}}
            \sum_{d | e  \tilde{N}}
            \mu_{\mathrm{Mob}} \left( \frac{e  \tilde{N}}{d} \right)
            \frac{d}{\ndiv{N}{C}}
            T_{m, d}(s) \\
        &= \sum_{a | \tilde{N}}
            \mu_{\mathrm{Mob}} \left( \frac{\tilde{N}}{a} \right)
            \sum_{b | \ndiv{N}{C' P}}
            \frac{ab}{\ndiv{N}{C}}
            T_{m, ab}(s) 
            \ssum{e| \ndiv{N}{C' P} \\ b | e}
            \mu_{\mathrm{Mob}} \left( \frac{e}{b} \right)\\
        &= \sum_{a | \tilde{N}}
            \mu_{\mathrm{Mob}} \left( \frac{\tilde{N}}{a} \right)
            \frac{a\ndiv{N}{C' P}}{\ndiv{N}{C}}
            T_{m, a\ndiv{N}{C' P}}(s).
    \end{align*}
    If we now write $\phi_{s, g, e}(m)$ for the $m$-th Fourier coefficient of $\Phi_{s, g, e}(z)$, it follows that
    \begin{align*}
        \lconj{\tilde{\phi}_{\conj{s}, g}(m)}
        &= \frac{(k-2)!}{(4\pi)^{k-1}}
            \sum_{\pdiv{N}{C' P} | e|N}
            \frac{\ndiv{e}{C}}{\ndiv{N}{C}}
            A_s(\ndiv{e}{C})^{-1}
            \lconj{\phi_{\conj{s}, g, e}(m)} \\
        \overset{\eqref{eq:phi_conj_to_L_Pm_g}}&{=} 
            \sum_{\pdiv{N}{C' P} | e|N}
            \frac{\ndiv{e}{C}}{\ndiv{N}{C}}
            A_s(\ndiv{e}{C})^{-1}
            L(P_{m, e} \otimes g, s) \\
        \overset{\eqref{eq:L_Pme_g_formula}}&{=} 
            \sum_{\pdiv{N}{C' P} | e|N}
            \frac{\ndiv{e}{C}}{\ndiv{N}{C}}
            A_s(\ndiv{e}{C})^{-1}
            \left(
                \frac{b(m)}{m^s} + 2 \pi i^{-k} T_m(e, s)
            \right) \\
        \overset{}&{=} \frac{b(m)}{m^s}
            \sum_{\pdiv{N}{C' P} | e|N}
            \frac{\ndiv{e}{C}}{\ndiv{N}{C}}
            A_s(\ndiv{e}{C})^{-1}
            +
            2 \pi i^{-k}
            \sum_{a | \tilde{N}}
            \mu_{\mathrm{Mob}} \left( \frac{\tilde{N}}{a} \right)
            \frac{a\ndiv{N}{C' P}}{\ndiv{N}{C}}
            T_{m, a\ndiv{N}{C' P}}(s).
    \end{align*}
    This proves the formula for the coefficients of $\tilde{\Phi}_{\conj{s}, g}$.
    As each of the holomorphic kernels $\Phi_{\conj{s}, g, e}$ is a cusp form of weight $k$ for $\Gamma_0(e)$ with nebentype $\fchar$, each of them can be lifted to a cusp form of weight $k$ for $\Gamma_0(N)$ with nebentype $\fchar$.
    It follows that $\tilde{\Phi}_{\conj{s}, g}(z)$ is a cusp form of weight $k$ for $\Gamma_0(N)$ with nebentype $\fchar$.
    Moreover, for a newform $f \in S_k^\mathrm{new}(\Gamma_0(N), \epsilon)$, we have $\langle f, \Phi_{\conj{s}, g, e} \rangle = 0$ if $e \neq N$, as newforms are orthogonal to oldforms by definition.
    We conclude that
    \begin{align*}
        \langle f, \tilde{\Phi}_{\conj{s}, g} \rangle
        &= \frac{(k-2)!}{(4\pi)^{k-1}}
            \sum_{\pdiv{N}{C' P} | e|N}
            \frac{\ndiv{e}{C}}{\ndiv{N}{C}}
            A_s(\ndiv{e}{C})^{-1}
            \langle f, \Phi_{\conj{s}, g, e} \rangle \\
        &= \frac{(k-2)!}{(4\pi)^{k-1}}
            A_s(\ndiv{N}{C})^{-1}
            L(f \otimes g, s),
    \end{align*}
    since only $\langle f, \Phi_{\conj{s}, g, N}\rangle \overset{\eqref{def_eq:holomorphic_kernel}}{=} L(f \otimes g, s)$ survives in the sum.
    It follows using \cref{lem:As_indep_rho} that
    \begin{equation*}
        L(f \otimes g, s) = \frac{(4\pi)^{k-1}}{(k-2)!}
            \frac{
                \Gamma(\frac{k+\ell}{2} - s)
                (2\pi)^{2s}
                \xi_R(\ndiv{N}{C})
            }{
                \Gamma(\frac{k-\ell}{2} + s)
                L^{(\ndiv{N}{C})}(\xi_R, 2s)
                (\ndiv{N}{C})^{2s - 1}
            }
            \langle f, \tilde{\Phi}_{\conj{s}, g} \rangle.
    \end{equation*}
    We conclude by noting that  $L^{(\ndiv{N}{C})}(\xi_R, s)=L^{(N)}(\xi_R, s)$ since the conductor of $\xi_R$ is $CR/P=CDP/P=CD$.
\end{proof}

\section{Theta series attached to Hecke characters}\label{s:theta}

\subsection{Hecke characters of imaginary quadratic fields}\label{ss:hecke}

Let $K$ be an imaginary quadratic field of discriminant $-D$ with ring of integers $\oh$. Let $\fm$ be an integral ideal of $\oh$. In this section, we describe properties of Hecke characters of $K$ of conductor $\fm$ and of their associated theta series. We begin with some preliminaries on finite-order characters of $K$.

\subsubsection{Finite-order characters}

We list and prove some properties of finite-order characters $\chi : (\cO/\fm)^\times \to S^1$.
We do not assume for now that $\chi$ is primitive, and we denote its conductor by $\ff$. 

\begin{definition}\label{def:Om_character_gauss_sum}
    Given $\beta \in (\fd \fm)^{-1}$,
    the twisted Gauss sum of $\chi$ is defined by
    \begin{equation*}
        \tau_\chi(\beta) := \sum_{\alpha \in (\cO/\fm)^\times} \chi(\alpha) e(\Tr(\alpha \beta)).
    \end{equation*} 
\end{definition}

An obvious property is the following:
\begin{lemma}\label{lem:Om_gauss_sum_product_coprime}
    Let $\beta \in (\fd \fm)^{-1}$ and $\alpha \in \cO$ with $(\alpha, \fm) = 1$.
    Then
    \begin{equation*}
        \tau_\chi(\alpha \beta) = \bar \chi(\alpha) \tau_\chi(\beta).
    \end{equation*}
\end{lemma}

\begin{proof}
    See \cite[p. 58]{Iwaniec2004:analytic}.
\end{proof}

The following result gives a sufficient and necessary condition for a Gauss sum of a character to vanish. We shall use the notation $(\fa,\fb)$ to denote $\gcd(\fa,\fb)$ for any two ideals $\fa,\fb\trianglelefteq \cO$.

\begin{lemma}\label{lem:gauss_sum_nonzero}
    Let $\beta \in (\fd \fm)^{-1}$ and
    write
    \begin{equation*}
        \fm' = \frac{\fm}{(\beta \fd \fm, \fm)}, \qquad
        \fn' = \frac{\beta \fd \fm}{(\beta \fd \fm, \fm)},
    \end{equation*}
    Then the Gauss sum $\tau_\chi(\beta)$ is non-zero if and only if $\ff | \fm'$, $\fm'/\ff$ is square-free, and $(\fm'/\ff, \ff ) = (\fn', \ff) = 1$.
\end{lemma}

\begin{proof}
    See \cite[p. 477]{Nemchenok1993}.
\end{proof}

\begin{corollary}\label{cor:gauss_sum_nonzero}
    If $\beta \in (\fd \ff)^{-1}$ with $(\beta \fd \ff, \ff) = 1$,
    then the Gauss sum $\tau_\chi(\beta)$ is non-zero.
\end{corollary}
\begin{proof}
    First note that $(\beta \fd \fm, \fm) = \fm/\ff \cdot (\beta \fd \ff, \ff) = \fm/\ff$.
    In the notation of \cref{lem:gauss_sum_nonzero}, we see that $\fm' = \ff$ and that $\fn' = \beta \fd \ff$. By the same \cref{lem:gauss_sum_nonzero} we directly see that $\tau_\chi(\beta)$ does not vanish.
\end{proof}

\begin{remark}
    Let $\beta \in (\fd \ff)^{-1}$ with $(\beta \fd \ff, \ff) = 1$ and consider some $\alpha \in \cO$.
    Note that $\chi(\alpha)$ vanishes if and only if $(\alpha, \fm) \neq 1$.
    However, because $(\alpha \beta \fd \fm, \fm) = \fm/\ff \cdot (\alpha, \ff)$, it follows that $\tau_\chi(\alpha \beta)$ is non-zero exactly if $(\alpha, \ff) = 1$.
    We see that \cref{lem:Om_gauss_sum_product_coprime} also holds for $\alpha \in \cO$ with $(\alpha, \ff) \neq 1$, but does not hold if $(\alpha, \fm) \neq 1$ and $(\alpha, \ff) = 1$.
\end{remark}

If $\fm$ and $\ff$ have the same support, then $(\alpha, \fm) = 1$ if and only if $(\alpha, \ff) = 1$, leading to the following generalization of \cref{lem:Om_gauss_sum_product_coprime}.

\begin{corollary}\label{coro:Om_gauss_sum_product_radical}
    Assume that $\rad(\fm) = \rad(\ff)$.
    If $\beta \in (\fd \ff)^{-1}$ with $(\beta \fd \ff, \ff) = 1$, then for all $\alpha \in \oh$ we have
    \begin{equation*}\label{eq:character_bar_as_gauss_sum}
    \tau_\chi(\alpha \beta) =
        \tau_\chi(\beta)
        \bar\chi(\alpha).
    \end{equation*}
\end{corollary}

\begin{corollary}\label{coro:Gauss}
    Assume that $\rad(\fm) = \rad(\ff)$. If $\beta \in (\fd \ff)^{-1}$ with $(\beta \fd \ff, \ff) = 1$, then for all $\alpha \in \cO$ we have
    \begin{equation*}\label{eq:character_as_gauss_sum}
        \chi(\alpha)=
            \frac{1}{\tau_{\bar\chi}(\beta)}
            \sum_{\gamma \in (\oh/\fm)^\times}
                \bar\chi(\gamma)
                e(\Tr(\gamma \alpha\beta)).
    \end{equation*}
\end{corollary}

\subsubsection{Hecke characters}

Recall that $K$ is an imaginary quadratic field with discriminant $-D$.  We fix an embedding of $K$ into $\C$. A Hecke character of $K$ of infinity type $(\ell_1, \ell_2)$ is a continuous homomorphism $\Xi \colon \mathbb{A}_K^\times/K^\times \longrightarrow \C^\times$ satisfying 
\[
\Xi(x z_\infty) = \Xi(x)  z_\infty^{-\ell_1}\bar{z}_\infty^{-\ell_2}, \qquad \forall x\in \mathbb{A}_K^\times, z_\infty \in K_\infty^\times=\prod_{v\mid \infty} K_v^\times=\C^\times.
\]
The conductor $\fm$ of $\Xi$ is the largest integral ideal of $\oh$ such that $\Xi_{\fp}(u)=1$ for all $u\in (1+\fm \oh_{K, \fp})^\times \hookrightarrow K_{\fp}^\times$ where $\Xi_{\fp} \colon K_{\fp}^\times \longrightarrow \C^\times$ is the local character at $\fp$ associated with $\Xi$. 

Hecke characters are in bijective correspondence with Gr\"ossencharacters and we denote by $$\psi \colon I_K(\fm) \longrightarrow \C^\times$$ the one corresponding to $\Xi$, with $I_K(\fm)$ denoting the group of fractional ideals of $K$ coprime to $\fm$. Explicitly, we have 
\[
\psi(\fa) = \prod_{\fp \mid \fa} \Xi_{\fp}(\pi_{\fp})^{v_{\fp}(\fa)}, \forall \fa\in I_K(\fm) \quad \text{ and } \quad \psi((\alpha)) = \chi(\alpha)\alpha^{\ell_1} \bar\alpha^{\ell_2}, \forall \alpha \in K^\times, (\alpha, \fm)=1,
\]
for some primitive finite-order character $\chi \colon (\oh/\fm)^\times \lra S^1$. This finite-order character can be described using the fact that $\Xi$ is trivial on the principal idèles to obtain
\begin{align*}
1=\Xi((\alpha)) & =\prod_{v\mid \infty} \Xi_v((\alpha_v)) \prod_{\fp\mid \fm} \Xi_{\fp}((\alpha_{\fp})) \prod_{\fp\nmid \fm} \Xi_{\fp}((\alpha_{\fp}))\\
& =\alpha^{-\ell_1} \bar\alpha^{-\ell_2} \prod_{\fp\mid \fm} \Xi_{\fp}((\alpha_{\fp})) \prod_{\fp\nmid \fm} \Xi_{\fp}(\pi_\fp)^{v_{\fp}((\alpha))} \\
& =\alpha^{-\ell_1} \bar\alpha^{-\ell_2} \prod_{\fp\mid \fm} \Xi_{\fp}((\alpha_{\fp})) \psi((\alpha)),
\end{align*}
where in the second equality we used the fact that $\Xi_\fp(\oh_{\fp}^\times)=1$ for $\fp\nmid \fm$. We deduce that 
\[
\psi((\alpha))= \left(\prod_{\fp\mid \fm} \Xi_{\fp}((\alpha_{\fp}))^{-1}\right) \alpha^{\ell_1} \bar\alpha^{\ell_2},
\]
and in particular the finite-order character $\chi$ is given by 
\[
\chi(\alpha):=\prod_{\fp\mid \fm} \Xi_{\fp}((\alpha_{\fp}))^{-1}.
\]
The central character of $\psi$, denoted $\epsilon_\psi$, is the composition 
\[
\epsilon_\psi : (\Z/M\Z)^\times \longrightarrow (\oh/\fm)^\times \overset{\chi}{\longrightarrow} S^1.
\]
We shall write $\psi^* := \psi \circ c$ for the composition of $\psi$ with complex conjugation on ideals. It is a Gr\"ossencharacter of $K$ of conductor $\bar\fm$ and infinity type $(\ell_2, \ell_1)$. We shall denote by $\bar{\psi}$ the Gr\"ossencharacter of $K$ of conductor $\fm$ and infinity type $(\ell_2, \ell_1)$ whose values are the complex conjugates of the values of $\psi$. Concretely, for any ideal $\fa\in I_K(\Nm(\fm))$, we have 
\[
\psi^*(\fa):=\psi(\bar\fa) \qquad \text{ and } \qquad \bar{\psi}(\fa):=\overline{\psi(\fa)}.
\]
Henceforth, we set
\[
M:=\Nm(\fm).
\]

\begin{lemma}\label{lem:psi_bar} We have
  $\psi  \bar{\psi}=\Nm^{\ell_1+\ell_2}$, the equality being between Hecke characters of conductor $\fm$. As a consequence, $\psi^*(\fa)=\chi(\Nm(\fa))\bar{\psi}(\fa)$ for all $\fa$ satisfying $(\fa, M) = 1$.
\end{lemma}

\begin{proof}
    The equality $\psi \bar\psi = \Nm^{\ell_1+\ell_2}$ clearly holds when restricted to principal ideals coprime to $\fm$. Thus, $\psi \bar\psi  \Nm^{-\ell_1-\ell_2}$ induces a class group character $\Cl_K \simeq I_K(\fm)/P_K(\fm) \to \R^\times_+$, which must be trivial since $\Cl_K$ is finite and $\R^\times_+$ is torsion-free. 
    Assuming that $(\fa,M)=1$, we see that 
    \[
\psi(\fa)\psi(\bar\fa)=\psi(\Nm(\fa))=\chi(\Nm(\fa))\Nm(\fa)^{\ell_1+\ell_2}=\chi(\Nm(\fa))\psi \bar\psi(\fa).
    \]
    Dividing both sides by $\psi(\fa)\neq 0$ yields the desired identity.
\end{proof}

\begin{remark}\label{rem:unramified_star_eq_inv}
    When $\psi$ is unramified (i.e., when $\fm=1$), Lemma \ref{lem:psi_bar} yields the identity $\psi^*=\bar{\psi}$, which is used throughout \cite{Lilienfeldt2024:Derivatives}. 
\end{remark}

\subsubsection{Gauss sums}

Recall that $K$ is an imaginary quadratic field of discriminant $-D$.  We fix an embedding of $K$ into $\C$. The ring of integers $\oh$ of $K$ has $w=2u=\vert \oh^\times \vert$ units. Let $\psi$ be a primitive Gr\"ossencharacter of $K$ of conductor $\fm$, infinity type $(\ell-1,0)$, and finite-order character $\chi$. We will sometimes work with the associated unitary Gr\"ossencharacter $\psi':=\psi  \Nm^{-\frac{\ell-1}{2}}$ satisfying $\psi'((\alpha)) = \chi(\alpha) \chi_\infty(\alpha)$ for all $\alpha \in \oh$ with $(\alpha, \fm) = 1$ with $\chi_\infty : \C^\times \to S^1$ given by $\chi_\infty(\alpha) = \left( \frac{\alpha}{|\alpha|} \right)^{\ell - 1}$. Note that $\chi(\epsilon) = \epsilon^{1 - \ell}$ for any $\epsilon \in \oh^\times$. In the parlance of Iwaniec--Kowalski \cite{Iwaniec2004:analytic}, $\psi'$ has frequency $\ell-1$.

\begin{definition}
    Following \cite[p. 60, (3.86)]{Iwaniec2004:analytic} we define the Gauss sum of $\psi'$ to be  
    \begin{equation}\label{def:Gauss_sum_prime}
    \tau(\psi'):=\frac{\chi_{\infty}(x)}{\psi'(\fc)} \sum_{\alpha\in (\fc/\fc\fm)^\times} \chi(\alpha)e(\Tr(\alpha x^{-1})),
    \end{equation}
    where $\fc$ is an integral ideal of $\oh$ such that $(\fc, \fm)=1$ and $\fc\fd\fm=(x)$ with $x\in \oh$. 
\end{definition}
    
    Clearly, this definition is independent of the choice of $x$ since $\chi(\epsilon)\chi_{\infty}(\epsilon)=1$ for all $\epsilon \in \oh^\times$. It is also independent of the choice of $\fc$. Indeed, suppose $\fc'$ is another choice of such an ideal with $\fc'\fd\fm=(x')$. Let $z=x/x'\in K^\times$ and observe that $\fc=(z)\fc'$ and multiplication by $z$ induces a bijection between $(\fc'/\fc'\fm)^\times$ and $(\fc/\fc\fm)^\times$. Hence, 
    \begin{align*}
    \frac{\chi_{\infty}(x)}{\psi'(\fc)} \sum_{\alpha\in (\fc/\fc\fm)^\times} \chi(\alpha)e(\Tr(\alpha x^{-1})) &=\frac{\chi_{\infty}(x)}{\psi'(z\fc')} \sum_{\alpha\in (\fc'/\fc'\fm)^\times} \chi(z\alpha)e(\Tr(z\alpha x^{-1})) \\
    &= \frac{\chi_{\infty}(x)}{\chi(z)\chi_\infty(z)\psi'(\fc')} \sum_{\alpha\in (\fc'/\fc'\fm)^\times} \chi(z)\chi(\alpha)e(\Tr(\alpha (x')^{-1})) \\
    &=\frac{\chi_{\infty}(x')}{\psi'(\fc')} \sum_{\alpha\in (\fc'/\fc'\fm)^\times} \chi(\alpha)e(\Tr(\alpha (x')^{-1})).
    \end{align*}

\begin{proposition}\label{prop:Gauss_sums_compare}
    If $\beta \in (\fd\fm)^{-1}$ satisfies $(\beta \fd\fm, \fm\bar\fm)=1$, then 
    \[
\tau(\psi')=\frac{\psi'(\beta\fd\fm)}{\chi_{\infty}(\beta)} \tau_{\chi}(\beta),
\]
where the Gauss sum $\tau_\chi(\beta)$ is the one in \Cref{def:Om_character_gauss_sum}.
\end{proposition}

\begin{proof}
Take $\fc:=\bar\beta \fd\bar\fm$. The latter is an integral ideal coprime to $\fm$ such that $\fc\fd\fm=\bar\beta \fd\bar\fm\fd\fm=(\bar\beta DM)$. Taking $x=\bar\beta DM$ in \eqref{def:Gauss_sum_prime}, we may then compute
\begin{align*}
    \tau(\psi')&=\frac{\chi_{\infty}(\bar\beta DM)}{\psi'(\bar\beta \fd\bar\fm)} \sum_{\alpha\in (\bar\beta \fd\bar\fm/\bar\beta \fd\bar\fm\fm)^\times} \chi(\alpha)e(\Tr(\alpha (\bar\beta DM)^{-1})) \\
    &=\frac{\chi_{\infty}(\bar\beta DM)}{\psi'(\bar\beta \fd\bar\fm)} \sum_{\alpha\in (\bar\beta \fd\bar\fm/\bar\beta \fd\bar\fm\fm)^\times} \chi(\alpha)e\left(\Tr\left(\frac{\alpha\beta}{\Nm(\beta)DM}\right)\right).
\end{align*}
Given an element $z\in \bar\beta \fd\bar\fm$ such that $(z(\bar\beta \fd\bar\fm)^{-1}, \fm)=1$, multiplication by $z$ induces a bijection between $(\oh/\fm)^\times$ and $(\bar\beta \fd\bar\fm/\bar\beta \fd\bar\fm\fm)^\times$. We may take $z=\Nm(\beta)DM=x\beta$ since $x\beta(\bar\beta \fd\bar\fm)^{-1}=x\beta \fc^{-1} =\fc \fd\fm \beta \fc^{-1}=\beta\fd\fm$ which is coprime to $\fm$ by assumption. Setting $\alpha=\gamma \Nm(\beta)DM$, we obtain 
\[
\tau(\psi')=\frac{\chi_{\infty}(\bar\beta DM)}{\psi'(\bar\beta \fd\bar\fm)} \sum_{\gamma\in (\oh/\fm)^\times} \chi(\gamma \Nm(\beta)DM)e\left(\Tr\left(\gamma\beta\right)\right)=\frac{\chi(\Nm(\beta)DM)\chi_{\infty}(\bar\beta DM)}{\psi'(\bar\beta \fd\bar\fm)} \tau_{\chi}(\beta).
\]
From this, we deduce that
\[
\tau(\psi')=\chi_{\infty}(\beta)^{-1}\frac{\psi'(\Nm(\beta)DM)}{\psi'(\bar\beta \fd\bar\fm)} \tau_{\chi}(\beta)=\frac{\psi'(\beta\fd\fm)}{\chi_{\infty}(\beta)} \tau_{\chi}(\beta).
\]
\end{proof}

\begin{remark}
    According to \cite[Exercise 11 p. 61]{Iwaniec2004:analytic}, we have $$\tau(\psi')=\psi'(\fa)\tau_{\chi}(\beta)$$ for some $(\fa, \fm)=1$ and $\beta \in (\fd\fm)^{-1}$. \Cref{prop:Gauss_sums_compare} does not agree with this assertion, which appears to be incorrect.
\end{remark}

We restate \cref{prop:Gauss_sums_compare} in a form that will be more useful to us.

\begin{corollary}\label{cor:Gauss_sums_compare_bar}
    If $\beta \in (\fd\fm)^{-1}$ satisfies $(\beta \fd \fm, \fm\bar\fm)=1$, then 
    \[
\tau_{\bar\chi}(\beta)=\frac{\bar\chi_{\infty}(\beta)}{\bar\psi'(\beta\fd\fm)}\tau(\bar\psi').
\]
\end{corollary}

\subsection{Binary CM theta series}\label{ss:CMtheta}

Let $K$ be an imaginary quadratic field with discriminant $-D$.  We fix an embedding of $K$ into $\C$. The ring of integers $\oh$ of $K$ has $w=2u=\vert \oh^\times \vert$ units. Let $\psi$ be a primitive Gr\"ossencharacter of $K$ of conductor $\fm$, infinity type $(\ell-1,0)$, and finite-order character $\chi$. The associated unitary Gr\"ossencharacter $\psi':=\psi  \Nm^{-\frac{\ell-1}{2}}$ satisfies $\psi'((\alpha)) = \chi(\alpha) \chi_\infty(\alpha)$ for all $\alpha \in \oh$ with $(\alpha, \fm) = 1$ with $\chi_\infty : \C^\times \to S^1$ given by $\chi_\infty(\alpha) = \left( \frac{\alpha}{|\alpha|} \right)^{\ell - 1}$. Recall that $M:=\Nm(\fm)$.

\begin{definition}\label{def:theta}
    Given $z\in \cH$, recall that $q=q(z)=e^{2\pi i z}$.
    For $\cA \in \Cl_K$, we define the partial theta series $\theta_{\cA, \psi}$ attached to $\psi$ by   
    \begin{equation*}
        \theta_{\cA, \psi}(z):=
            \begin{cases}
              \sum_{\fa \in \cA^{+}} \psi(\fa) q^{\Nm(\fa)}, & \text{ if } \ell>1, \\
              \psi(\cA)\sum_{\fa \in \cA^{+}} q^{\Nm(\fa)}, & \text{ if } \ell=1 \text{ and } \fm\neq 1, \\
              \psi(\cA)\left(\frac{1}{w}+\sum_{\fa \in \cA^{+}} q^{\Nm(\fa)}\right), & \text{ if } \ell=1 \text{ and } \fm=1,
            \end{cases}
    \end{equation*}
    where $\cA^+$ denotes the set of non-zero integral ideals in $\cA$. The theta series associated to $\psi$ is defined by summing the partial theta series:
    \begin{equation*}
        \theta_{\psi}:=\sum_{\cA \in \Cl_K} \theta_{\cA, \psi}.
    \end{equation*}
\end{definition}

\begin{remark}
    When $\ell=1$, $\psi$ is a class group character and the notation $\psi(\cA)$ makes sense.
\end{remark}

\begin{lemma}\label{lem:theta_series_representations}
    Let $\fa \in \cA$ with $(\Nm(\fa), M) = 1$. For $x\in \bar\fa$, we define $Q_\fa(x):=\frac{\Nm(x)}{\Nm(\fa)}$.
    The theta series $\theta_{\cA, \psi}$ has the following representations:
    \begin{equation}\label{lem:theta_as_sum_of_character_a_bar}
        \theta_{\cA, \psi}(z) = \frac{1}{w \psi(\bar \fa)}
            \sum_{x \in \bar \fa}
                \chi(x)
                x^{\ell - 1}
                q^{Q_\fa(x)}=\frac{1}{w \psi(\bar \fa)}
            \sum_{x \in \fa} \chi(\bar x)
                \bar x^{\ell - 1}
                q^{Q_\fa(x)},
    \end{equation}
    where $\chi$ has been extended to a function $\chi \colon \oh \to S^1$ by setting $\chi(x)=0$ if $(x,\fm)\neq 1$.
\end{lemma}
\begin{proof}
If $\fb \in \cA^+$, then the integral ideal $\fb\bar{\fa}$ belongs to the trivial class $\cA \cA^{-1}=1$ in $\Cl_K$. Thus, there exists $x\in \oh\setminus \{ 0 \}$ such that $\fb\bar\fa=(x)$. In particular, $x\in \bar\fa$ since $(x) = \fb \bar\fa \subseteq \cO \bar\fa = \bar\fa$. Note that $x$ is unique up to multiplication by units in $\oh^\times$. Thus,
    \begin{align*}
    \sum_{\fb \in \cA^{+}} \psi(\fb) q^{\Nm(\fb)} &= \frac{1}{w}\sum_{x \in \bar\fa\setminus \{ 0 \}} \psi((x)\bar\fa^{-1}) q^{\Nm((x)\bar\fa^{-1})} \\
    &= \frac{\psi(\bar\fa^{-1})}{w}\sum_{x \in \bar\fa\setminus \{ 0 \}} \psi(x) q^{\frac{\Nm(x)}{\Nm(\fa)}} 
    = \frac{1}{w\psi(\bar\fa)}\sum_{x \in \bar\fa\setminus \{ 0 \}} \chi(x) x^{\ell-1} q^{\frac{\Nm(x)}{\Nm(\fa)}} .
    \end{align*}
    The result follows by comparing constant coefficients. In fact, $\frac{1}{w \psi(\bar \fa)}
            \sum_{x \in \bar \fa}
                \chi(x)
                x^{\ell - 1}
                q^{Q_\fa(x)}$ 
                has constant term equal to
                \[
                \begin{cases}
                    0, & \text{ if } \ell>1, \\
                    0, & \text{ if } \ell=1 \text{ and } \fm\neq 1, \\
                    \frac{1}{w\psi(\bar\fa)}, & \text{ if } \ell=1 \text{ and } \fm= 1.
                \end{cases}
                \]
                This is the same constant coefficient as in \Cref{def:theta} since for $\ell=1$ and $\fm=1$ we have
                $\psi(\bar\fa)^{-1}=\psi(\cA^{-1})^{-1}=\psi(\cA)$ as $\psi$ is a class group character and $[\bar\fa]=\cA^{-1}$.
\end{proof}

\begin{lemma}
    The constant coefficient of $\theta_{\psi}$ is
    \begin{equation*}
        \begin{cases}
          0, & \text{if } \psi\neq 1, \\
          \frac{h}{w}, & \text{if } \psi= 1,
        \end{cases}
    \end{equation*}
    where $h$ denotes the class number of $K$.
\end{lemma}

\begin{proof}
    The only non-trivial case is when $\ell=1$ and $\fm=1$. In this case, $\psi \colon \Cl_K \to S^1$ is a class group character. By orthogonality of characters, the constant coefficient of $\theta_{\psi}$ is then 
    \[
    \frac{1}{w}\sum_{\cA \in \Cl_K} \psi(\cA)=
    \begin{cases}
        0, & \text{ if } \psi\neq 1, \\
        \frac{h}{w}, & \text{ if } \psi=1.
    \end{cases}
    \]
\end{proof}

\subsubsection{Weak modularity}\label{s:weakm}

We prove weak modularity and then proceed to prove more general $\SL_2(\Z)$-transformation properties in the next section. As a by-product, we obtain a proof of the modularity of partial theta series, a result that is well-known, but we were unable to find an elementary proof in the literature.

The main result of this section is the following: 
\begin{proposition}\label{prop:weak_modularity}
Assume that $D$ is square-free and let $\cA\in \Cl_K$. We have
    $$
    (\theta_{\cA, \psi}\vert_{\ell }{\gamma})(z) =\epsilon_K(d) \epsilon_{\psi}(d)\theta_{\cA, \psi}(z), \qquad \text{ for all } \gamma \in \Gamma_0(DM).
    $$
\end{proposition}

In the proof, we will make use of the following definition and lemma.
We fix an ideal $\fa\trianglelefteq \cO$ such that $(\fa, DM)=1$ and $\fa\in \cA$, and set $A:=\Nm(\fa)$. Recall the quadratic form $Q_\fa$ defined in \cref{lem:theta_series_representations}

\begin{definition}\label{def:function_f}
    For $t\in \mathbb{N}$ and $C\in \Q$, we define the function
        \begin{equation*}
            f_{t,C}(z):= z^te^{2\pi i \vert z\vert^2 C}.
        \end{equation*}
\end{definition}

\begin{lemma}\label{cor:Q_functions_equivalent_general}
    Let $c \in \Z$ and $\fd_2 \mid \fd$ with $\Nm(\fd_2) = \delta_2$.
    Then for all $\lambda \in \fa$ and $\mu \in \fa \fd_2 c$, we have $Q_\fa(\lambda) \equiv Q_\fa(\lambda + \mu) \pmod{\delta_2 c}$.
\end{lemma}

\begin{proof}
    We use that
    \begin{equation*}
        \Nm(\lambda + \mu) =  \Nm(\lambda) + \Nm(\mu) + \Tr(\bar\lambda \mu),
    \end{equation*}
    and thus
    \begin{equation*}
        Q_\fa(\lambda + \mu) = Q_\fa(\lambda) + Q_\fa(\mu) + \Tr(\bar\lambda \mu)/\Nm(\fa).
    \end{equation*}
    Clearly, $\delta_2 c$ divides $Q_\fa(\mu)$.
    As $\bar\lambda \mu \in \Nm(\fa) \fd_2 c \subseteq \Nm(\fa) \delta_2 c \fd^{-1}$, its trace is a multiple of $\delta_2 c  \Nm(\fa)$ and the lemma follows.
\end{proof}

\begin{proof}[Proof of \Cref{prop:weak_modularity}]
Throughout this proof, which is inspired by \cite[Lemma IV (2.3)]{Gross1986:Heegner}, we will use the function $e(z):=e^{2\pi i z}$ for $z\in \C$.
Let $\gamma:=\left(\begin{smallmatrix} a & b \\ c & d \end{smallmatrix}\right)\in \Gamma_0(DM)$ and set $\zeta=-\frac{1}{c(cz+d)}$. Write $c=DM c'$ and $A:=\Nm(\fa)$. Then 
\begin{align*}
 \theta_{\cA, \psi}(\gamma z)
    &= \theta_{\cA, \psi} \left(
        \frac{a}{c}+\zeta\right) \\
    &\overset{\eqref{lem:theta_as_sum_of_character_a_bar}}{=}
        \frac{1}{w\psi(\bar{\fa})}
        \sum_{\lambda\in\bar\fa}
            \chi(\lambda)
            \lambda^{\ell-1}
            e\left(Q_{\fa}(\lambda)\left( \frac{a}{c}+\zeta\right)\right) \\
    &\overset{\eqref{cor:Q_functions_equivalent_general}}{=}  \frac{1}{w\psi(\bar{\fa})}
        \sum_{\lambda \in \bar\fa/\bar\fa\fd Mc'}
            \chi(\lambda)
            e_c\left(a Q_{\fa}(\lambda)\right)
        \sum_{\mu\in \bar\fa\fd Mc'}
            f_{\ell-1, \zeta A^{-1}}(\lambda+\mu),
\end{align*}
where the function is the one in \cref{def:function_f}.
The inner sum can be calculated using the Poisson summation formula. The precise version needed is recalled in Appendix \ref{s:poisson}.
We have
\begin{align*}
    \sum_{\mu\in \bar\fa\fd Mc'}
        f_{\ell-1, \zeta A^{-1}}(\lambda+\mu) 
    \overset{\eqref{prop:poisson_summation}}&{=}
        \covol(\bar\fa\fd Mc')^{-1}
    \sum_{\nu\in (\bar\fa\fd Mc')^{\vee}}
        \hat{f}_{\ell-1,\zeta A^{-1}}(\nu)
        e(\Re(\nu\bar{\lambda})) \\
    \overset{(\ref{lemma:ideal_covol_and_dual})}&{=}
        \frac{2}{A D M^2 (c')^2 \sqrt{D}}
    \sum_{\nu\in 2 (\fa\fd Mc')^{-1}\fd^{-1}}
        \hat{f}_{\ell-1,\zeta A^{-1}}(\nu)
        e(\Re(\nu\bar{\lambda})) \\
    \overset{\eqref{eq:f_t_C_transform}}&{=}
        \frac{
            A^{\ell-1} i
        }{
            2^{\ell-1}D\sqrt{D}M^2 (c')^2\zeta^\ell 
        }
        \sum_{\nu\in 2 (c \fa)^{-1}}
        \nu^{\ell-1}
        e\left(-\frac{\vert \nu\vert^2 A}{4\zeta} \right)
        e(\Re(\nu\bar{\lambda})) \\
    \overset{\nu \mapsto 2\nu/c}&{=}
        \frac{
            (-1)^\ell i A^{\ell-1} (cz+d)^\ell
        }{
            \sqrt{D} M c'  
        }
        \sum_{\nu\in \fa^{-1}}
            \nu^{\ell-1}
            e\left(\vert \nu\vert^2 A \left( z + \frac{d}{c} \right) \right)
            e\left(\Tr\left(\frac{\nu\bar{\lambda}}{c} \right)\right).
\end{align*}
We conclude that
\begin{multline*}
    (\theta_{\cA, \psi}|_\ell \gamma) (z) =
        \frac{
            (-1)^\ell i A^{\ell-1} 
        }{
            w \psi(\bar\fa)\sqrt{D} M c'  
        }
        \sum_{\lambda \in \bar\fa/\bar\fa\fd Mc'}
            \chi(\lambda)e_c\left(a Q_{\fa}(\lambda)\right)
        \sum_{\nu\in \fa^{-1}}
            \nu^{\ell-1}
            e\left(\vert \nu\vert^2 A \left( z + \frac{d}{c} \right) \right)
            e\left(\Tr\left(\frac{\nu\bar{\lambda}}{c} \right)\right).
\end{multline*}
We rewrite this as
\begin{equation*}
    (\theta_{\cA, \psi}|_\ell \gamma) (z) =
        \frac{
            (-1)^\ell i A^{\ell-1} 
        }{
            w \psi(\bar\fa)\sqrt{D} M c'  
        }
        \sum_{\nu\in \fa^{-1}}
            \nu^{\ell-1} C_{\chi}(\fd,c,\nu)
            e\left(\vert \nu\vert^2 A \left( z + \frac{d}{c} \right) \right),
\end{equation*}
with 
\[
C_{\chi}(\fd,c,\nu):=\sum_{\lambda \in \fa/\fa\fd Mc'}
                \chi(\bar\lambda)
                e_c(a Q_{\fa}(\lambda) + \Tr(\lambda\nu )).
\]
Let $\lambda_0\in \fa$ such that $(\lambda_0 \fa^{-1},c)=1$, $R=a\Nm(\lambda_0)/A$, and $R^*$ be an inverse of $R\pmod c$.
By \cref{thm:appendix_sum} (applied with $\delta_2=D\equiv 3 \pmod 4$), we have
\begin{equation*}
    C_\chi(\fd, c, \nu) = C \cdot \chi(-A)\bar\chi(a)\chi(\nu) e_c(-R^* \Nm(\lambda_0 \nu)),
\end{equation*}
with 
\[
C= 
    \frac{ic}{\sqrt{D}}  
     \Kchar(R).
\]
Note that the assumption that $D$ is square-free and $\psi$ is primitive are needed to apply \cref{thm:appendix_sum}. We obtain the expression
\begin{equation*}
    C_\chi(\fd, c, \nu) = \frac{ic}{\sqrt{D}}  
     \Kchar(R) \chi(A\nu)\bar\chi(-a) e_c(-R^* \Nm(\lambda_0 \nu)).
\end{equation*}
We thus get
\begin{equation*}
    (\theta_{\cA, \psi}|_\ell \gamma) (z) =
        \frac{
            (-A)^{\ell-1}
        }{
            w \psi(\bar\fa)  
        }
        \Kchar(R)
        \bar \chi(-a)
        \sum_{\nu\in \fa^{-1}}
            \nu^{\ell-1}
            \chi(A\nu)
            e\left(\Nm(\fa)\Nm(\nu)z\right),
\end{equation*}
where we used the equality 
\[
e\left(\vert \nu\vert^2 A \left( z + \frac{d}{c} \right) \right)e_c(-R^* \Nm(\lambda_0 \nu))=e\left(\Nm(\fa)\Nm(\nu)z\right).
\]
We replace $\nu$ by $\frac{\nu}{\Nm(\fa)}$ and obtain
\begin{equation*}
(\theta_{\cA, \psi}\vert_\ell \gamma)(z)=
    \frac{
            (-1)^{\ell-1}
        }{
            w \psi(\bar\fa)  
        }
        \Kchar(R)
        \bar \chi(-a)
        \sum_{\nu\in \bar \fa}
            \nu^{\ell-1}
            \chi(\nu)
            e\left(\frac{\Nm(\nu)}{\Nm(\fa)}z\right)
        \overset{\eqref{lem:theta_as_sum_of_character_a_bar}}{=}
        (-1)^{\ell-1}
        \Kchar(R)
        \bar \chi(-a)
        \theta_{\cA, \psi}(z).
\end{equation*}
Using $\chi(-1) = (-1)^{\ell - 1}$ and $\Kchar(R) = \Kchar(d)$, we conclude that
\begin{equation*}
    (\theta_{\cA, \psi}\vert_\ell \gamma)(z)=
        \epsilon_K(d)
        \chi(d)
        \theta_{\cA, \psi}(z).
\end{equation*}
\end{proof}

\subsubsection{$\SL_2(\Z)$-transformation laws}\label{s:SL2}

Recall that $K$ is an imaginary quadratic field with discriminant $-D$. and a fixed embedding into $\C$. The ring of integers $\oh$ of $K$ has $w=2u=\vert \oh^\times \vert$ units. Let $\psi$ be a primitive Gr\"ossencharacter of $K$ of conductor $\fm$, infinity type $(\ell-1,0)$, and finite-order character $\chi$. The associated unitary Gr\"ossencharacter $\psi':=\psi  \Nm^{-\frac{\ell-1}{2}}$ satisfies $\psi'((\alpha)) = \chi(\alpha) \chi_\infty(\alpha)$ for all $\alpha \in \oh$ with $(\alpha, \fm) = 1$ with $\chi_\infty : \C^\times \to S^1$ given by $\chi_\infty(\alpha) = \left( \frac{\alpha}{|\alpha|} \right)^{\ell - 1}$.

\begin{defnot}\label{defnot:decompositions}
    Suppose that the discriminant $-D$ of $K$ is square-free, i.e., $D\equiv 3\pmod 4$. Suppose also that $M:=\Nm(\fm)$ is square-free and that $\gcd(D,M)=1$.
    \begin{itemize}
        \item[$(i)$] Given a decomposition $D = \delta_1  \delta_2$, we can decompose $-D = D_1  D_2$ as a product of discriminants with $|D_i| = \delta_i$ and $D_i \equiv 1 \pmod{4}$.
Given such a decomposition, the associated genus character $\chi_{D_1 \cdot D_2} : I_K \to \C^\times$ is defined for $\fa \trianglelefteq \cO$ by
\begin{equation}\label{def_eq:fchar_D1_D2}
    \chi_{D_1 \cdot D_2}(\fa) := \begin{cases}
        \Kchar_{\delta_1}(\Nm(\fa)) & \text{if } \gcd(\Nm(\fa), D_1) = 1, \\
        \Kchar_{\delta_2}(\Nm(\fa)) & \text{if } \gcd(\Nm(\fa), D_2) = 1.
    \end{cases}
\end{equation}
Here $\Kchar_{\delta_i}$ is the quadratic character $\epsilon_{\Q(\sqrt{D_i})}$ associated with the quadratic field of discriminant $D_i$, but we shall not use the latter notation. Note that $\fchar_K = \Kchar_{\delta_1}  \Kchar_{\delta_2}$. 
It turns out that \eqref{def_eq:fchar_D1_D2} gives a well-defined character, and that $\chi_{D_1 \cdot D_2}(\fa) = 1$ for any principal ideal $\fa$.
It follows that $\chi_{D_1 \cdot D_2}$ induces a class group character, i.e., a map $\Cl_K \to \C^\times$.
We will use the notation $\chi_{D_1 \cdot D_2}$ for both the character on ideals and the character on classes, and we will also write $\chi_{\delta_1 \cdot \delta_2}$ instead of $\chi_{D_1 \cdot D_2}$ when convenient. Finally, we let $\mathcal{D}_i$ denote the ideal class of the unique ideal $\fd_i \trianglelefteq \oh$ with $\fd_i^2=(D_i)$ for $i=1,2$.
\item[$(ii)$] Given a divisor $\delta | D$, we define
\begin{equation}\label{def:kappa}
    \kappa(\delta) = \begin{cases}
        1 & \text{if } \Kchar_\delta(-1) = 1 \\
        i & \text{if } \Kchar_\delta(-1) = -1
    \end{cases}
    = \begin{cases}
        1 & \text{if } \delta \equiv 1 \pmod{4}, \\
        i & \text{if } \delta \equiv 3 \pmod{4}.
    \end{cases}
\end{equation}
\item[$(iii)$] Given a decomposition $M=\mu_1  \mu_2$, we can decompose $\fm = \fm_1  \fm_2$ uniquely as a product of integral ideals of $\cO$ with $\Nm(\fm_i)=\mu_i$. Indeed, the assumptions on $M$ imply that $M$ is a product of distinct primes $p$ that are all split in $\cO$, i.e., $p\cO=\fp \bar\fp$. For each prime $p\mid M$, we may assume that $\fp \mid \fm$ and $\bar\fp\nmid \fm$ so that $\fm=\prod_{p\mid M} \fp$. It is then clear that $\fm_i:= \prod_{p\mid \mu_i} \fp$. Let $\mathcal{M}_i \in \Cl_K$ denote the ideal class of $\fm_i$.
\item[$(iv)$] Given a decomposition $M=\mu_1  \mu_2$, consider the corresponding ideal decomposition $\fm = \fm_1  \fm_2$ of $(iii)$.
Since $(\fm_1,\fm_2)=1$, the finite-order character $\chi$ of $\psi$ decomposes uniquely as a product $\chi=\chi_1 \chi_2$ of primitive characters of respective conductors $\fm_1$ and $\fm_2$.
For all $\epsilon \in \oh^\times$, we have $\psi'(\epsilon) = \chi(\epsilon) \epsilon^{\ell-1}=1$. We want to choose a partition $\ell-1= (\ell_1-1) + (\ell_2-1)$ such that $\chi_i(\epsilon)\epsilon^{\ell_i-1}=1$ for $i=1,2$.
If $\cO^\times = \langle \zeta \rangle$, where $\zeta$ is a root of unity, we take the following approach.
First note that $\chi_i(\zeta) \zeta^{\ell_i - 1} = 1$ is sufficient, as then $\chi_i(\zeta^k) (\zeta^k)^{\ell_i - 1} = 1^k = 1$.
Write $\chi_i(\zeta) = \zeta^{1 - k_i}$ with $1 \leq k_i \leq w$. Then $\zeta^{1 - k_1 + 1 - k_2} = \chi_1(\zeta) \chi_2(\zeta) = \chi(\zeta) = \zeta^{1 - \ell}$, and so $k_1 - 1 + k_2 - 1 \equiv \ell - 1 \pmod{w}$.
As $0 \leq k_1 - 1 + k_2 - 1 \leq 2(w - 1)$, we can write $k_1 - 1 + k_2 - 1 + wk = \ell - 1$, with $\ell - 1 - 2(w - 1) \leq wk \leq \ell - 1$.
Now set $\ell_1 := k_1 + wk$ and $\ell_2 := k_2$.
Then
\begin{align*}
    \chi_1(\zeta) \zeta^{\ell_1 - 1} &= \chi_1(\zeta) \zeta^{k_1 - 1} \zeta^{wk} = 1, \\
    \chi_2(\zeta) \zeta^{\ell_2 - 1} &= \chi_2(\zeta) \zeta^{k_2 - 1} = 1.
\end{align*}
Moreover, $(\ell_1 - 1) + (\ell_2 - 1) = \ell - 1$ by construction.
This root condition ensures the existence, for $i=1,2$, of a primitive unitary Gr\"ossencharakter $\psi_i'$ of conductor $\fm_i$ with finite-order character $\chi_i$ and infinity type $(\frac{\ell_i - 1}{2}, \frac{1 - \ell_i}{2})$. The character $\psi_i'$ is not unique: any twist by a character of $\Cl_K$ preserves the finite-order character and the infinity type. So there are in fact $h=\vert \Cl_K\vert$ possibilities for the character $\psi'_i$. The product $\psi_1' \psi_2'$ is a Gr\"ossencharakter with finite-order character $\chi$ and infinity type $(\frac{\ell - 1}{2}, \frac{1 - \ell}{2})$, hence it differs from $\psi'$ by a class group character twist. Thus, we may and will choose $\psi'_i$ once and for all such that $\psi_1' \psi_2'=\psi'$. 
    \item[$(v)$] Given a decomposition $M=\mu_1  \mu_2$, consider the corresponding ideal decomposition $\fm = \fm_1  \fm_2$ of $(iii)$ and the finite-order character decomposition $\chi=\chi_1 \chi_2$ of $(iv)$. Consider the finite-order character $\aleph_1(\nu) := \bar \chi_1(\bar \nu) \chi_2(\nu)$ of modulus $\bar \fm_1 \fm_2$. Note that for a unit $\epsilon\in \cO^\times$, $\aleph_1(\epsilon) = \chi(\epsilon) = \epsilon^{1 - \ell}$ and so we can find a Gr\"ossencharacter $\Psi_1$ of infinity type $(\ell - 1, 0)$ and finite-order character $\aleph_1$.
Consider the homomorphism $\tilde\Psi_1 \colon I_K(\bar\fm_1\fm) \to \C^\times$ defined by $\tilde\Psi_1(\fa):=\psi(\fa) \bar\chi_1(\Nm(\fa))$. It is a primitive Gr\"ossencharacter since for all $\alpha\in \oh$ coprime to $\bar\fm_1\fm$, we have $\tilde\Psi_1(\alpha\oh)=\chi(\alpha)\bar\chi_1(\Nm((\alpha)))\alpha ^{\ell-1}$. On the other hand, we have the primitive Gr\"ossencharacter $\Psi_1$ of infinity type $(\ell-1,0)$, modulus $\bar\fm_1\fm_2$ and finite-order character $\aleph_1$. We may restrict it to a non-primitive Gr\"ossencharacter of modulus $\fm_1\bar\fm_1\fm_2=\bar\fm_1\fm$. As Gr\"ossencharacters of moduli $\bar\fm_1\fm$, our two characters are equal on principal ideals. In particular, their quotient is a non-primitive Gr\"ossencharacter of modulus $\bar\fm_1\fm$ that is trivial on principal ideals, hence defines a finite character $I_K(\bar\fm_1\fm)/P_K(\bar\fm_1\fm)\simeq \Cl_K\to S^1$. So, up to twisting $\Psi_1$ by a class group character, we may and will assume that 
\[
\Psi_1(\fa)=\psi(\fa)\bar\chi_1(\Nm(\fa)), \quad \text{ for all } (\fa, \bar\fm_1\fm)=1.
\]
    \end{itemize}
\end{defnot}

The goal of this section is to prove the following $\SL_2(\Z)$-transformation law for partial theta series generalizing \cite[Lemma IV (2.3)]{Gross1986:Heegner}: 

\begin{theorem}\label{cor:full_SL2_transf}
Suppose that the discriminant $-D$ of $K$ is square-free and that $M:=\Nm(\fm)$ is square-free with $\gcd(D,M)=1$.
Let $\gamma =\left(\begin{smallmatrix} a & b \\ c & d \end{smallmatrix} \right) \in \SL_2(\Z)$ and define $\rho_2:=\gcd(c,DM)$ and $\rho_1:=DM/\rho_2$. We then have a decomposition $DM=\rho_1 \rho_2$. For each $i=1,2$, let $\delta_i:=(\rho_i)_{[D]}$ and $\mu_i:=(\rho_i)_{[M]}$ so that $\rho_i=\delta_i \mu_i$. Thus, we obtain the decompositions $D=\delta_1 \delta_2$ and $M=\mu_1  \mu_2$ associated with $\gamma$. Let $\cA$ be an ideal class and choose an integral ideal $\fa$ representing the class such that $(\fa, DM)=1$.
Using \cref{defnot:decompositions}, we have:
    \[
    (\theta_{\cA, \psi}\vert_{\ell} \gamma)(z)=
    \frac{
        \Kchar_{\delta_1}(\frac{c}{\rho_2})
        \Kchar_{\delta_2}(\frac{d}{\mu_2})
        \chi_{D_1\cdot D_2}(\cA)
        \chi_1(c)\chi_2(\frac{d}{\delta_1})
        \psi(\fd_1)
    }{
        \sqrt{\delta_1}
        \kappa(\delta_1)
        \delta_1^{\ell - 1}
        \mu_1^{\frac{\ell - 1}{2}}
        (-1)^{\frac{\ell_1 - 1}{2}}
        \chi_1(\sqrt{-D})
        \tau(\bar \psi_1')
        \psi_2'(\bar\fm_1)
    }
    \theta_{\cA \cD_1 \bar\cM_1, \Psi_1}\left( \frac{z+c^* d}{\delta_1 \mu_1} \right),
    \]
    where $c^*\in \Z$ denotes an inverse of $c$ modulo $\rho_1=\delta_1 \mu_1$ and $\Psi_1$ is
    the primitive Gr\"ossencharacter in \cref{defnot:decompositions} $(v)$.
\end{theorem}

\begin{remark}\label{rem:modularity}
    \cref{cor:full_SL2_transf} implies that $\theta_{\cA,\psi}$ is a modular form of weight $\ell$, level $DM$ and nebentype $\epsilon_K\epsilon_\psi$, i.e., it belongs to the space $M_\ell(\Gamma_0(DM),\epsilon_K\epsilon_\psi)$ as claimed in the introduction. This is a known fact, but our proof is self-contained and elementary.
\end{remark}

\begin{remark}
    In the case where $M=1$ and $\ell=1$, we obtain the transformation formula
    \[
    (\theta_{\cA, \psi}\vert_{\ell} \gamma)(z)=
    \frac{
        \Kchar_{\delta_1}(\frac{c}{\delta_2})
        \Kchar_{\delta_2}(d)
        \chi_{D_1\cdot D_2}(\cA)
        \psi(\mathcal{D}_1)
    }{
        \sqrt{\delta_1}
        \kappa(\delta_1)
    }
    \theta_{\cA \cD_1, \psi}\left( \frac{z+c^* d}{\delta_1} \right),
    \]
    where, according to \Cref{prop:Gauss_sums_compare}, we used that $\tau(\psi')=\psi(\mathcal{D})=1$ since $\psi$ is a class group character and $\cD$ is principal. 
    With $\theta_{\cA}$ defined as in \cite[p. 229 (5.2)]{Gross1986:Heegner}, we have $\theta_{\cA,\psi}=\psi(\cA)\theta_{\cA}$. Thus, with this notation in hand, our formula becomes
    \[
    (\theta_{\cA}\vert_{\ell} \gamma)(z)=
        \Kchar_{\delta_1}(c/\delta_2)
        \Kchar_{\delta_2}(d)
        \kappa(\delta_1)^{-1}
        \delta_1^{-\frac12}
        \chi_{D_1\cdot D_2}(\cA)
    \theta_{\cA \cD_1}\left( \frac{z+c^* d}{\delta_1} \right),
    \]
    thereby recovering \cite[Lemma IV (2.3)]{Gross1986:Heegner}.
\end{remark}

Our path toward proving \cref{cor:full_SL2_transf} begins with the case where $c\mid DM$: 

\begin{proposition}\label{thm:theta_transformation2}
    Under the same assumptions as in \cref{cor:full_SL2_transf} and using the same notations, 
    let $\gamma =\left(\begin{smallmatrix} a & b \\ c & d \end{smallmatrix} \right) \in \SL_2(\Z)$ and assume that $\rho_2:=\gcd(c,DM)=c=\delta_2 \mu_2$. Then
    \[
    (\theta_{\cA, \psi}\vert_{\ell} \gamma)(z)=
    \frac{
        \Kchar_{\delta_2}(d \mu_2)
        \chi_{D_1\cdot D_2}(\cA)
        \chi_1(c)
        \psi(\fd_1)
    }{
        \sqrt{\delta_1}
        \kappa(\delta_1)
        \chi_2(a \delta_1)
        \delta_1^{\ell - 1}
        \mu_1^{\frac{\ell - 1}{2}}
        (-1)^{\frac{\ell_1 - 1}{2}}
        \chi_1(\sqrt{-D})
        \tau(\bar \psi_1')
        \psi_2'(\bar\fm_1)
    }
    \theta_{\cA \cD_1 \bar\cM_1, \Psi_1}\left( \frac{z+c^*d}{\delta_1 \mu_1} \right).
    \]
\end{proposition}

\begin{remark}
In the case where $\mu_1=M$, \cref{thm:theta_transformation2} gives the formula
\[
    (\theta_{\cA, \psi}\vert_{\ell} \gamma)(z)=
    \frac{
        \Kchar_{\delta_2}(d)
        \chi_{D_1\cdot D_2}(\cA)
        \psi(\fd_2)
    }{
        \sqrt{\delta_1}
        \kappa(\delta_1)
        \tau(\bar\psi')
        (D M)^{\frac{l-1}{2}}
    }
    \theta_{\cA \cD_1 \bar\cM, \Psi_1}\left( \frac{z+c^*d}{\delta_1 M} \right).
    \]
    In the unramified case, this formula amounts to
    \[
    (\theta_{\cA, \psi}\vert_{\ell} \gamma)(z)=
    \frac{
        \Kchar_{\delta_2}(d)
        \chi_{D_1\cdot D_2}(\cA)
    }{
        \sqrt{\delta_1}
        \kappa(\delta_1)
        \psi(\fd_1)
    }
    \theta_{\cA \cD_1, \psi}\left( \frac{z+c^*d}{\delta_1} \right),
    \]
    thereby recovering \cite[Proposition 2.14]{Lawson:thesis}. Note that we used the equalities 
    \[
    \tau(\bar\psi')=\bar\psi'(\fd)=\bar\psi(\fd)D^{\frac{1-\ell}{2}}=\psi(\fd)D^{\frac{1-\ell}{2}}=\psi(\fd_1)\psi(\fd_2)D^{\frac{1-\ell}{2}}
    \]
    that are valid in the unramified case.
\end{remark}

\begin{proof}[Proof of \Cref{thm:theta_transformation2}]
Set $\zeta:=-\frac{1}{c(cz+d)}$. By assumption $c=\delta_2 \mu_2 = \rho_2 \mid DM$. We have 
\begin{align*}
 \theta_{\cA, \psi}(\gamma z)
    &= \theta_{\cA, \psi} \left(
        \frac{a}{c}+\zeta\right) \\
    &\overset{\eqref{lem:theta_as_sum_of_character_a_bar}}{=}
        \frac{1}{w\psi(\bar{\fa})}
        \sum_{\lambda\in\bar\fa}
            \chi(\lambda)
            \lambda^{\ell-1}
            e\left(Q_{\fa}(\lambda)\left( \frac{a}{c}+\zeta\right)\right) \\
    &\overset{\eqref{cor:Q_functions_equivalent_general}}{=} \frac{1}{w\psi(\bar{\fa})}
        \sum_{\lambda \in \bar\fa/\bar\fa\fd_2\mu_2}
            e_c\left(a Q_{\fa}(\lambda)\right)
        \sum_{\mu\in \bar\fa\fd_2\mu_2}
            \chi(\lambda+\mu)
            f_{\ell-1, \zeta A^{-1}}(\lambda+\mu),
\end{align*}
where the latter function is the one in \cref{def:function_f}.
The inner sum can be calculated using the Doubly Twisted Poisson Summation (\Cref{thm:doubly_twisted_poisson}), where we take $\Lambda = \bar \fa \fd_2 \mu_2 \subseteq \fm_2$.
If $\beta \in (\fd \fm_1)^{-1}$ with $(\beta \fd \fm_1, \fm_1) = 1$ and $A:=\Nm(\fa)$, then
{\footnotesize
\begin{align*}
    &\sum_{\mu\in \bar\fa\fd_2\mu_2}
        \chi(\lambda+\mu)
        f_{\ell-1, \zeta A^{-1}}(\lambda+\mu) \\
    \overset{\eqref{eq:doubly_twisted_poisson}}&{=}
        \frac{\covol(\bar\fa\fd_2\mu_2)^{-1} \chi_2(\lambda)}{\tau_{\bar\chi_1}(\beta)}
    \sum_{\iota \in (\oh/\fm_1)^\times}
        \bar\chi_1(\iota)
    \sum_{\nu\in (\bar\fa\fd_2 \mu_2)^{\vee}}
        \hat{f}_{\ell-1,\zeta A^{-1}}(\nu-2\overline{\beta\iota})
        e(\Re(\nu\bar{\lambda})) \\
    \overset{(\ref{lemma:ideal_covol_and_dual})}&{=}
        \frac{2 \chi_2(\lambda)}{\tau_{\bar\chi_1}(\beta) A \delta_2 \mu_2^2 \sqrt{D}}
    \sum_{\iota \in (\oh/\fm_1)^\times}
        \bar\chi_1(\iota)
    \sum_{\nu\in 2 (\delta_2  \fa \fd_1 \mu_2 )^{-1}}
        \hat{f}_{\ell-1,\zeta A^{-1}}(\nu-2\overline{\beta\iota})
        e(\Re(\nu\bar{\lambda})) \\
    \overset{\eqref{eq:f_t_C_transform}}&{=}
        \frac{
            A^{\ell-1} i \chi_2(\lambda)
        }{
            2^{\ell-1}\delta_2\sqrt{D}\mu_2^2\tau_{\bar\chi_1}(\beta)\zeta^\ell 
        }
        \sum_{\iota \in (\oh/\fm_1)^\times}
            \bar{\chi}_1(\iota)
        \sum_{\nu\in 2 (c \fa \fd_1)^{-1}}
        (\nu-2\overline{\beta\iota})^{\ell-1}
        e\left(-\frac{\vert \nu-2\overline{\beta\iota}\vert^2 A}{4\zeta} \right)
        e(\Re(\nu\bar{\lambda})) \\
    \overset{\nu \mapsto 2\nu/c}&{=}
        \frac{
            (-1)^\ell iA^{\ell-1} (cz + d)^\ell\chi_2(\lambda)
        }{
            \sqrt{D}\mu_2\tau_{\bar\chi_1}(\beta) 
        }
        \sum_{\iota \in (\oh/\fm_1)^\times}
            \bar\chi_1(\iota)
        \sum_{\nu\in (\fa \fd_1 )^{-1}}
            (\nu- c\overline{\beta\iota})^{\ell-1}
            e\left(\vert \nu- c \overline{\beta\iota}\vert^2 A \left( z + \frac{d}{c} \right) \right)
            e\left(\Tr\left(\frac{\nu\bar{\lambda}}{c} \right)\right).
\end{align*}}
We conclude that
{\footnotesize
\begin{equation*}
    (\theta_{\cA, \psi}\vert_{\ell} \gamma)(z)
    =
        \frac{
            (-1)^\ell A^{\ell-1}i
        }{
            w\psi(\bar{\fa}) \sqrt{D} \mu_2 \tau_{\bar\chi_1}(\beta)
        }
        \sum_{\iota \in (\oh/\fm_1)^\times}
            \bar\chi_1(\iota)
        \sum_{\nu\in (\fa \fd_1)^{-1}}
            C_{\chi_2}(\fd_2, c, \nu)
            (\nu-c \overline{\beta\iota})^{\ell-1}
            e\left(A \vert \nu-c\overline{\beta\iota}\vert^2\left(z+\frac{d}{c} \right) \right),
\end{equation*}}
with
\begin{equation}\label{eq:cst_xhi2}
    C_{\chi_2}(\fd_2, c, \nu):=
    \sum_{\lambda \in \fa/\fa\fd_2\mu_2}
    \chi_2(\bar\lambda)
    e_c\left(a Q_{\fa}(\lambda)+\Tr\left(\lambda\nu\right)\right).
\end{equation}

Let $\lambda_0\in \fa$ such that $(\lambda_0 \fa^{-1},\fd_2 \mu_2)=1$, $R=a\Nm(\lambda_0)/A$, and $R^*$ be an inverse of $R\pmod{\delta_2\mu_2}$ divisible by $\delta_1$.
By \cref{thm:appendix_sum} (applied with $\chi=\chi_2$), we have
\[
C_{\chi_2}(\fd_2, c, \nu) = C \cdot \chi_2(-R^*\Nm(\lambda_0) \nu) e_c(-R^* \Nm(\lambda_0 \nu)),
\]
with
\begin{equation}\label{C:cst_SL2}
C=(-1)^{\frac{\tilde c_{[\delta_2]}-1}{2}\cdot \frac{\delta_2-3}{2}} 
    \frac{c}{\sqrt{\delta_2}}   \kappa(\delta_2) 
     \Kchar_{\delta_2}(c^{[\delta_2]}R)  \left( \frac{\delta_1}{\tilde c_{[\delta_2]}} \right)\epsilon_K(c^{[\delta_2]})  
     =\mu_2 \delta_2^{\frac{1}{2}}
     \kappa(\delta_2) 
     \Kchar_{\delta_2}(\mu_2 R),
\end{equation}
since $c=\delta_2\mu_2$, $\tilde c= \mu_2$, and $\epsilon_K(\mu_2)=1$ since all primes dividing $M$ split in $K$. Here the function $\kappa$ is the one defined in \cref{defnot:decompositions} $(ii)$.

Without loss of generality, we may and will assume from now on that $R^*$ is divisible by $\delta_1 \mu_1$.
This ensures that we have:
\begin{gather*}
    R^* \Nm(\lambda_0 c \overline{\beta \iota}) \in \delta_1 \mu_1  \delta_2^2 \mu_2^2  \frac{1}{D \mu_1} \Z \subseteq \delta_2 \mu_2 \Z = c\Z, \\
    R^* \Tr(\Nm(\lambda_0) \nu c \beta \iota) \in
        \delta_1 \mu_1  \frac{1}{\delta_1}  c  \frac{1}{\mu_1} \Z =
        c\Z.
\end{gather*}
It follows that that
\begin{align*}
    e_c(-R^* \Nm(\lambda_0 (\nu - c
    \overline{\beta\iota})))
    &=
    e_c(-R^* \Nm(\lambda_0 \nu))
    e_c(-R^* \Nm(\lambda_0 c
    \overline{\beta\iota}))
    e_c(R^* \Tr(\Nm(\lambda_0) \nu c
    \beta \iota)) \\
    &=
    e_c(-R^* \Nm(\lambda_0 \nu)).
\end{align*}

As shown in \Cref{lemma:product_of_exponents} below, we have
\begin{multline*}
e\left(
    A
    \Nm(\nu-c\overline{\beta\iota})
    \left(z+\frac{d}{c}\right)
\right)
e_c(
    -R^*
    \Nm(\lambda_0(\nu - c
    \overline{\beta\iota}))
    ) \\ 
    = e\left(
    \Nm(\fa\fd_1\fm_1)
    \Nm(\nu - c\overline{\beta\iota})
    \frac{z+c^*d}{\delta_1 \mu_1}
\right),
\end{multline*}
where $c^*$ denotes an inverse of $c$ modulo $\delta_1 \mu_1$.
We thus get
\begin{multline*}
    (\theta_{\cA, \psi}\vert_\ell \gamma)(z)
    = \frac{(-1)^\ell A^{\ell-1}iC}{w\psi(\bar{\fa}) \sqrt{D} \mu_2 \tau_{\bar\chi_1}(\beta) } \\
        \cdot \sum_{\iota \in (\oh/\fm_1)^\times}
        \sum_{\nu\in (\fa \fd_1)^{-1}}
            \chi_2(-R^*\Nm(\lambda_0) \nu)
            e\left(
    \Nm(\fa\fd_1\fm_1)
    \Nm(\nu - c\overline{\beta\iota})
    \frac{z+c^*d}{\delta_1 \mu_1}
\right)\bar\chi_1(\iota) (\nu-c \overline{\beta\iota})^{\ell -1}.
\end{multline*}
We simplify this formula further by making the change of variables $\iota' = -c\iota$.
As $(c, \fm_1) = 1$, $\iota'$ ranges over $(\cO/\fm_1)^\times$ as well.
If we also replace $\nu$ by $\frac{\bar \nu}{\Nm(\fa \fd_1)}$, we obtain
\begin{multline*}
    (\theta_{\cA, \psi}\vert_\ell \gamma)(z)
    = \frac{(-1)^\ell iC}{w\psi(\bar{\fa}) \sqrt{D} \mu_2 \tau_{\bar\chi_1}(\beta) \bar\chi_1(-c) \delta_1^{\ell -1}} \\
        \cdot \sum_{\iota \in (\oh/\fm_1)^\times}
        \sum_{\nu\in \fa \fd_1}
            \chi_2\left(\frac{-R^*\Nm(\lambda_0) \bar\nu}{\Nm(\fa\fd_1)}\right)
            e\left(
            \frac{\Nm(\nu + A \delta_1 \beta \iota)}{\Nm(\fa\fd_1)}
            \frac{z+c^*d}{\delta_1}
        \right)
        \bar\chi_1(\iota)
        \overline{\nu+A \delta_1 \beta \iota}^{\ell-1}.
\end{multline*}
We make the change of variables $\iota'=A\delta_1 \iota$. Note that $A\delta_1\in \fa\fd_1$ satisfies $(A\delta_1(\fa\fd_1)^{-1},\fm_1)=1$, and thus we can view $\iota'$ as ranging over $(\fa\fd_1/\fa\fd_1\fm_1)^\times$ when $\iota$ ranges over $(\mathcal{O}/\fm_1)^\times$.
We thus obtain
\begin{multline*}
    (\theta_{\cA, \psi}\vert_\ell \gamma)(z)
    = \frac{(-1)^\ell iC}{w\psi(\bar{\fa}) \sqrt{D} \mu_2 \tau_{\bar\chi_1}(\beta) \bar\chi_1(-A\delta_1c) \delta_1^{\ell-1}} \\
        \cdot \sum_{\iota \in (\fa\fd_1/\fa\fd_1\fm_1)^\times}
        \sum_{\nu\in \fa \fd_1}
            \chi_2\left(\frac{-R^*\Nm(\lambda_0) \bar\nu}{\Nm(\fa\fd_1)}\right)
            e\left(
            \frac{\Nm(\nu + \beta\iota)}{A\delta_1}
            \frac{z+c^*d}{\delta_1}
        \right)
        \bar\chi_1(\iota)
        \overline{\nu+ \beta\iota}^{\ell-1}.
\end{multline*}

Factor out $\beta$ and replace $\nu' = \beta^{-1} \nu$ to obtain
\begin{multline*}
    (\theta_{\cA, \psi}\vert_\ell \gamma)(z)
    = \frac{(-1)^\ell iC}{w\psi(\bar{\fa}) \sqrt{D} \mu_2 \tau_{\bar\chi_1}(\beta) \bar\chi_1(-A\delta_1c) \delta_1^{\ell-1}} \\
        \cdot \bar\beta^{\ell-1} \sum_{\iota \in (\fa\fd_1/\fa\fd_1\fm_1)^\times}
        \sum_{\nu\in \fa \fd_1 \beta^{-1}}
            \chi_2\left(\frac{-R^*\Nm(\lambda_0) \overline{\beta\nu}}{\Nm(\fa\fd_1)}\right)
            e\left(
            \Nm(\beta)
            \frac{\Nm(\nu + \iota)}{A\delta_1}
            \frac{z+c^*d}{\delta_1}
        \right)
        \bar\chi_1(\iota)
        \overline{\nu + \iota}^{\ell-1}.
\end{multline*}
Choosing $\beta$ to lie in $\fm_1^{-1}$ from now on, we observe that $\mu_1\Nm(\beta)\beta^{-1}=\mu_1\bar\beta \in \fm_1 \bar \fm_1 \bar \beta \subseteq \fm_1$. Inside the exponential we multiply by $\Nm(\mu_1\beta)/\Nm(\mu_1\beta)$ to obtain
{\footnotesize
\begin{multline*}
    (\theta_{\cA, \psi}\vert_\ell \gamma)(z)
    = \frac{(-1)^\ell iC}{w\psi(\bar{\fa}) \sqrt{D} \mu_2 \tau_{\bar\chi_1}(\beta) \bar\chi_1(-A\delta_1c) \delta_1^{\ell-1}} \\
        \cdot \bar\beta^{\ell-1} \sum_{\iota \in (\fa\fd_1/\fa\fd_1\fm_1)^\times}
        \sum_{\nu\in \fa \fd_1 \beta^{-1}}
            \chi_2\left(\frac{-R^*\Nm(\lambda_0) \overline{\beta\nu}}{\Nm(\fa\fd_1)}\right)
            e\left(
            \frac{\Nm(\Nm(\fm_1\beta)\nu + \Nm(\fm_1\beta)\iota)}{\Nm(\fa \fd_1 \fm_1 \beta)}
            \frac{z+c^*d}{\delta_1\mu_1}
        \right)
        \bar\chi_1(\iota)
        \overline{\nu + \iota}^{\ell-1}.
\end{multline*}}

Assume now that $\beta\in \fm_1^{-1}$ has been chosen such that $(\mu_1\Nm(\beta), \fm_1)=1$. This is always possible by Lemma \ref{lem:coprime_beta} below.
Make the change of variables $\nu'=\Nm(\fm_1 \beta) \nu$ and $\iota'=\Nm(\fm_1 \beta)\iota$.
Note that $\Nm(\fm_1 \beta)\in \bar\beta \bar\fm_1$ satisfies $(\Nm(\fm_1\beta)(\bar\beta \bar \fm_1)^{-1},\fm_1)=1$, and thus we can view $\iota'$ as ranging over $(\fa\fd_1\bar\beta\bar\fm_1/\fa\fd_1\bar\beta \bar\fm_1\fm_1)^\times$ when $\iota$ ranges over $(\fa\fd_1/\fa\fd_1\fm_1)^\times$.
We thus obtain
\begin{multline*}
    (\theta_{\cA, \psi}\vert_\ell \gamma)(z)
    = \frac{(-1)^\ell iC}{w\psi(\bar{\fa}) \sqrt{D} \mu_2 \tau_{\bar\chi_1}(\beta) \bar\chi_1(-A\delta_1c) \delta_1^{\ell-1}} 
    \frac{
        \bar\beta^{\ell - 1}
    }{
        (\mu_1\Nm(\beta))^{\ell-1}\bar\chi_1(\mu_1\Nm(\beta))
    } \\
        \cdot \sum_{\iota \in (\fa\fd_1\bar\beta\bar\fm_1/\fa\fd_1\bar\beta \bar\fm_1\fm_1)^\times}
    \sum_{\nu\in \fa\fd_1 \bar\beta\bar\fm_1\fm_1}
            \chi_2\left(\frac{-R^*\Nm(\lambda_0) \overline{\beta\nu}}{\Nm(\fa\fd_1\fm_1 \beta)}\right)
            e\left(
            \frac{\Nm(\nu + \iota)}{\Nm(\fa \fd_1\beta \fm_1)}
            \frac{z+c^*d}{\delta_1 \mu_1}
        \right)
        \bar\chi_1(\nu+\iota)
        \overline{\nu + \iota}^{\ell-1}.
\end{multline*}

Observe that $\frac{\bar\nu}{\beta} \in \bar\fa\fd_1 \mu_1$ and
\begin{equation*}
    \chi_2\left(\frac{-R^*\Nm(\lambda_0) \overline{\beta\nu}}{\Nm(\fa\fd_1\fm_1 \beta)}\right) = \chi_2\left(\frac{-R^*\Nm(\lambda_0)}{\Nm(\fa\fd_1)}\frac{\bar\nu}{\beta\mu_1}\right) =\chi_2\left(-\frac{RR^*}{a\delta_1 \mu_1}\right)
    \chi_2\left(\frac{\bar \nu}{\beta}\right),
\end{equation*}
where we recall that $R=a \frac{\Nm(\lambda_0)}{\Nm(\fa)}$. Thus, we arrive at the expression
\begin{multline*}
    (\theta_{\cA, \psi}\vert_\ell \gamma)(z)
    = \frac{(-1)^\ell iC}{w\psi(\bar{\fa}) \sqrt{D} \mu_2 \tau_{\bar\chi_1}(\beta) \bar\chi_1(-A\delta_1c) \delta_1^{\ell-1}} 
    \frac{
        \bar\beta^{\ell - 1}
    }{
        (\mu_1\Nm(\beta))^{\ell-1}\bar\chi_1(\mu_1\Nm(\beta)) 
    }  \chi_2\left(-\frac{RR^*}{a\delta_1 \mu_1}\right) \\
        \cdot \sum_{\iota \in (\fa\fd_1\bar\beta\bar\fm_1/\fa\fd_1\bar\beta \bar\fm_1\fm_1)^\times}
    \sum_{\nu\in \fa\fd_1 \bar\beta\bar\fm_1\fm_1}
            \bar\chi_1(\nu+\iota) \chi_2\left(\frac{\bar \nu}{\beta}\right)
        \overline{\nu + \iota}^{\ell-1}
            e\left(
            \frac{\Nm(\nu + \iota)}{\Nm(\fa \fd_1\beta \fm_1)}
            \frac{z+c^*d}{\delta_1 \mu_1}
        \right).
\end{multline*}

Given $\iota = [\bar\beta x] \in \fa\fd_1\bar\beta\bar\fm_1/\fa\fd_1\bar\beta \bar\fm_1\fm_1$, we have $x \in  \cO$.
The ideals $\bar \fm_2$ and $\fa \fd_1 \fm_1 \bar \fm_1$ are coprime by the assumptions on $M$ and $D$, hence there exists $y \in \bar \fm_2$ and $z \in \fa \fd_1  \fm_1 \bar \fm_1$ such that $y + z =x$.
Thus, $\iota = \bar\beta y  + \bar\beta z$.
Since $\bar\beta z \in \fa \fd_1 \bar\beta  \fm_1 \bar \fm_1$, we obtain $\iota=[\bar\beta y]$.
In particular, we have
$$\chi_2\left(\frac{\bar \nu}{\beta}\right)=\chi_2\left(\frac{\bar \nu}{\beta} +\bar y\right)=\chi_2\left(\frac{\bar \nu + \beta \bar y}{\beta}\right) = \chi_2\left(\frac{\overline{\nu + \iota}}{\beta}\right).$$
We may thus replace $\nu$ by $\nu + \iota$ inside of $\chi_2$ in the expression above and collapse the sums to obtain
 \begin{multline*}
    (\theta_{\cA, \psi}\vert_\ell \gamma)(z)
    = \frac{(-1)^\ell iC}{w\psi(\bar{\fa}) \sqrt{D} \mu_2 \tau_{\bar\chi_1}(\beta) \bar\chi_1(-A\delta_1c) \delta_1^{\ell-1}} 
    \frac{
        \bar\beta^{\ell - 1}
    }{
        (\mu_1\Nm(\beta))^{\ell-1}\bar\chi_1(\mu_1\Nm(\beta)) 
    }  \chi_2\left(-\frac{RR^*}{a\delta_1 \mu_1 \beta}\right) \\
    \cdot\sum_{\nu\in \fa\fd_1 \bar\beta\bar\fm_1}
            \bar\chi_1(\nu) \chi_2(\bar \nu)
        \overline{\nu}^{\ell-1}
            e\left(
            \frac{\Nm(\nu)}{\Nm(\fa \fd_1\beta \fm_1)}
            \frac{z+c^*d}{\delta_1 \mu_1}
        \right).
\end{multline*}

By \cref{lem:coprime_beta}, we may choose $\beta\in \fm_1^{-1}$ such that $(\mu_1\Nm(\beta), \fm)=1$.
Recall the Gr\"ossencharacter $\Psi_1$ of \cref{defnot:decompositions} $(v)$.
By \eqref{lem:theta_as_sum_of_character_a_bar}, we have
\begin{align*}
\theta_{\cA \cD_1 \bar\cM_1, \Psi_1}(z) &=
    \frac{1}{w \Psi_1(\bar\fa\fd_1 \beta\fm_1)}
        \sum_{\nu\in\fa\fd_1 \bar\beta\bar\fm_1}
            \bar \chi_1(\nu) \chi_2(\bar\nu)
            \bar \nu^{\ell - 1}
            e(Q_{\fa \fd_1 \beta \fm_1}(\nu)z).
\end{align*}
Here we used $\fa\fd_1 \bar\beta \bar\fm_1$ as a representative of the ideal class $\cA\cD_1\bar\cM_1$, which is allowed since it is coprime to $\fm$ by the coprimality assumption on $\beta$.
Using \eqref{lem:theta_as_sum_of_character_a_bar}, we arrive at the formula
\begin{multline*}
    (\theta_{\cA, \psi}\vert_\ell \gamma)(z)
    = \frac{(-1)^\ell iC}{\sqrt{D} \mu_2 \tau_{\bar\chi_1}(\beta) \bar\chi_1(-c) \delta_1^{\ell-1}} 
    \frac{
        \bar\beta^{\ell - 1}
    }{
        (\mu_1\Nm(\beta))^{\ell-1} 
    } 
    \frac{w \Psi_1(\bar\fa\fd_1 \beta\fm_1)}{w \psi(\bar{\fa})  \bar\chi_1(A\delta_1 \Nm(\beta)\mu_1)} \\
    \cdot \chi_2\left(-\frac{RR^*}{a\delta_1 \mu_1 \beta}\right) 
    \theta_{\cA \cD_1 \bar \cM_1, \Psi_1}\left( \frac{z+c^*d}{\delta_1 \mu_1} \right).
\end{multline*}
Observe that $(\bar\fa\fd_1 \beta\fm_1), \bar\fm_1\fm)=1$ since we imposed that $\Nm(\beta\fm_1)$ be coprime to $\fm$. It follows that we have $\Psi_1(\bar\fa\fd_1 \beta\fm_1))=\psi(\bar\fa\fd_1 \beta\fm_1))\bar\chi_1(A\delta_1 \Nm(\beta) \mu_1)$.
Simplifying the constant using $\chi_1(-1)  \chi_2(-1) = \chi(-1) = (-1)^{\ell - 1}$ and $RR^* \equiv 1 \pmod{c}$ yields
\begin{equation*}
    (\theta_{\cA, \psi}\vert_{\ell} \gamma)(z)
    =
    \frac{
        -
        i
        C
       \chi_1(c)
    }{
       \sqrt{D} \mu_2 \tau_{\bar\chi_1}(\beta)
    } 
    \frac{
        1
    }{
        (\delta_1\mu_1\beta)^{\ell-1}
    }
    \psi(\fd_1 \beta \fm_1)
    \bar \chi_2\left(a\delta_1 \mu_1 \beta\right) 
    \theta_{\cA \cD_1 \bar\cM_1, \Psi_1}\left( \frac{z+c^*d}{\delta_1 \mu_1} \right).
\end{equation*}
From the formula \eqref{C:cst_SL2} for the constant $C$ we see that
\begin{align*}
C&=\kappa(\delta_2) \delta_2^{\frac{1}{2}} 
     \Kchar_{\delta_2}(a)\Kchar_{\delta_2}(\Nm(\lambda_0\fa^{-1}))
     \Kchar_{\delta_2}(\mu_2) \mu_2  \overset{\eqref{def_eq:fchar_D1_D2}}{=}\kappa(\delta_2) \delta_2^{\frac{1}{2}} 
     \Kchar_{\delta_2}(d^{-1})\chi_{D_1\cdot D_2}(\cA^{-1})
     \Kchar_{\delta_2}(\mu_2) \mu_2  \\
     &=\kappa(\delta_2) \delta_2^{\frac{1}{2}} \Kchar_{\delta_2}(d) \chi_{D_1 \cdot D_2}(\cA) \Kchar_{\delta_2}(\mu_2) \mu_2.
\end{align*}
Using the identity
$
    -i\kappa(\delta_2)\delta_2^{\frac{1}{2}}D^{-\frac{1}{2}} =
    (\delta_1^{\frac{1}{2}}\kappa(\delta_1))^{-1}
$
and the formula for $C$, we arrive at the equality
\begin{equation*}
    (\theta_{\cA, \psi}\vert_{\ell} \gamma)(z)
    =
    \frac{
       \Kchar_{\delta_2}(d \mu_2) \chi_{D_1 \cdot D_2}(\cA)
       \chi_1(c)
    }{
       \delta_1^{\frac{1}{2}} \kappa(\delta_1) \tau_{\bar\chi_1}(\beta)
    } 
    \frac{
        \psi(\fd_1 \beta \fm_1)
    }{
        (\delta_1\mu_1\beta)^{\ell-1}
    }
    \bar \chi_2\left(a\delta_1 \mu_1 \beta\right) 
    \theta_{\cA \cD_1 \bar\cM_1, \Psi_1}\left( \frac{z+c^*d}{\delta_1 \mu_1} \right),
\end{equation*}
Hence our constant becomes 
\[
V:=\frac{
        \Kchar_{\delta_2}(d \mu_2)
        \chi_{D_1\cdot D_2}(\cA)
        \chi_1(c) 
        \psi(\fd_1 \beta \fm_1)
    }{
        \sqrt{\delta_1}
        \kappa(\delta_1)
        \tau_{\bar\chi_1}(\beta)
        (\delta_1 \mu_1 \beta)^{\ell-1}
        \chi_2\left(a\delta_1 \mu_1 \beta\right) 
    }.
\]
Write $\psi = \psi_1  \psi_2$, where $\psi_i = \psi_i'  \Nm^{\frac{\ell_i - 1}{2}}$ and $\psi'=\psi_1'  \psi_2'$ is a (non-canonical) splitting of unitary Gr\"ossencharacters as in \cref{defnot:decompositions} $(iv)$. The Gr\"ossencharacter $\psi_i'$ has finite-order character $\chi_i$ and character at infinity $\chi_{\infty}^{(\ell_i-1)}$ mapping $x$ to $(x/\vert x\vert)^{\ell_i-1}$.
It remains to prove the equality 
    \begin{equation}\label{cstV}
    V= \frac{
        \Kchar_{\delta_2}(d \mu_2)
        \chi_{D_1\cdot D_2}(\cA)
        \chi_1(c)
        \psi(\fd_1)
    }{
        \sqrt{\delta_1}
        \kappa(\delta_1)
        \chi_2(a \delta_1)
        \tau(\bar \psi_1')
        \delta_1^{\ell - 1}
        \mu_1^{\frac{\ell - 1}{2}}
        (-1)^{\frac{\ell_1 - 1}{2}}
        \chi_1(\sqrt{-D})
        \psi_2'(\bar\fm_1)
    }.
    \end{equation}
Using \Cref{cor:Gauss_sums_compare_bar}, we know that
\begin{equation*}
    \tau_{\bar\chi_1}(\beta) =
    \frac{\bar\chi_{\infty}^{(\ell_1 - 1)}(\beta)}{\bar \psi_1'(\beta \fd \fm_1)} \tau(\bar \psi_1') =
    \frac{\bar \beta^{\ell_1 - 1}}{|\beta|^{\ell_1 - 1} \bar \psi_1'(\beta \fd \fm_1)} \tau(\bar \psi_1').
\end{equation*}
Plugging this into the above formula for the constant $V$ yields
\begin{align*}
    V &= \frac{
        \Kchar_{\delta_2}(d \mu_2)
        \chi_{D_1\cdot D_2}(\cA)
        \chi_1(c)
        |\beta|^{\ell_1 - 1}
        \bar\psi_1'(\beta \fd \fm_1)
        \psi(\fd_1 \beta \fm_1)
    }{
        \sqrt{\delta_1}
        \kappa(\delta_1)
        \bar\beta^{\ell_1 - 1}
        (\delta_1 \mu_1 \beta)^{\ell-1}
        \chi_2\left(a\delta_1 \mu_1 \beta\right)
        \tau(\bar \psi_1')
    } \\
    &= \frac{
        \Kchar_{\delta_2}(d \mu_2)
        \chi_{D_1\cdot D_2}(\cA)
        \chi_1(c)
        \delta_2^{\frac{\ell_1 - 1}{2}}
    }{
        \sqrt{\delta_1}
        \kappa(\delta_1)
        \chi_2(a)
        \tau(\bar \psi_1')
        (\delta_1 \mu_1)^{\frac{\ell - 1}{2}}
        \psi_1(\fd_2)
    }
    \frac{
        \bar\psi_2(\fd_1 \bar\fm_1)
    }{
        (\delta_1 \mu_1)^{\frac{\ell_2-1}{2}}
    }.
\end{align*}
Now note that
\begin{equation*}
    \psi_1(\fd_1) \psi_1(\fd_2) = \psi_1((\sqrt{-D})) =
      \chi_1(\sqrt{-D})
      \chi_\infty^{(\ell_1 - 1)}(\sqrt{-D})
      \Nm(\sqrt{-D})^{\frac{\ell_1 - 1}{2}} 
      =
      \chi_1(\sqrt{-D})
      (-D)^{\frac{\ell_1 - 1}{2}}.
\end{equation*}
It follows that
\begin{align*}
    V &= \frac{
        \Kchar_{\delta_2}(d \mu_2)
        \chi_{D_1\cdot D_2}(\cA)
        \chi_1(c)
        \psi_1'(\fd_1)
        \bar\psi_2'(\fd_1 \bar\fm_1)
    }{
        \sqrt{\delta_1}
        \kappa(\delta_1)
        \chi_2(a)
        \tau(\bar \psi_1')
        (\delta_1 \mu_1)^{\frac{\ell - 1}{2}}
        (-1)^{\frac{\ell_1 - 1}{2}}
        \chi_1(\sqrt{-D})
    } \\
    &= \frac{
        \Kchar_{\delta_2}(d \mu_2)
        \chi_{D_1\cdot D_2}(\cA)
        \chi_1(c)
        \psi(\fd_1)
    }{
        \sqrt{\delta_1}
        \kappa(\delta_1)
        \chi_2(a \delta_1)
        \tau(\bar \psi_1')
        \delta_1^{\ell - 1}
        \mu_1^{\frac{\ell - 1}{2}}
        (-1)^{\frac{\ell_1 - 1}{2}}
        \chi_1(\sqrt{-D})
        \psi_2'(\bar\fm_1)
    },
\end{align*}
and we have proved the desired identity \eqref{cstV}.
\end{proof}

In the proof of \Cref{thm:theta_transformation2}, we made use of the following lemmas, the first of which generalizes \cite[Formula p. 285]{Gross1986:Heegner}: 

\begin{lemma}\label{lemma:product_of_exponents}
    let $\gamma =\left(\begin{smallmatrix} a & b \\ c & d \end{smallmatrix} \right) \in \SL_2(\Z)$ and assume that $\rho_2:=\gcd(c,DM)=c=\delta_2 \mu_2$.
    Let $\lambda_0\in \fa$ such that $(\lambda_0 \fa^{-1},\fd_2 \mu_2)=1$, $R=a\Nm(\lambda_0)/A$, and $R^*$ be an inverse of $R$ modulo $\delta_2\mu_2$ divisible by $\delta_1\mu_1$. Let $\nu \in (\fa \fd_1)^{-1}$, $\iota \in \cO$, $\beta \in (\fd \fm_1)^{-1}$, $A:=\Nm(\fa)$. Then:
    \begin{equation*}
        e\left(A\Nm(\nu - c \overline{\iota \beta}) \left(z+\frac{d}{c}\right) \right)
        e_c(-R^*\Nm(\lambda_0 (\nu - c \overline{\iota \beta}))
        =
            e\left(\Nm(\fa\fd_1 \fm_1)\Nm(\nu - c \overline{\iota \beta})\frac{z+c^*d}{\delta_1 \mu_1}\right),
    \end{equation*}
    where $c^*$ is an inverse of $c = \delta_2 \mu_2$ modulo $\delta_1 \mu_1$.
\end{lemma}

\begin{proof}
We have 
\begin{multline*}
e\left(A\Nm(\nu - c \overline{\iota \beta}) \left(z+\frac{d}{c}\right) \right)
e_c(-R^*\Nm(\lambda_0 (\nu - c \overline{\iota \beta})) \\
=
e_{\delta_1 \mu_1}\left(\mathrm{Nm}(\fa\fd_1 \fm_1(\nu - c \overline{\iota \beta}))\left( z + \frac{d-R^* \frac{\mathrm{Nm}(\lambda_0)}{A}}{c} \right) \right).
\end{multline*}

We claim that $d-R^* \frac{\mathrm{Nm}(\lambda_0)}{A} \equiv 0 \pmod c$. It suffices to show that $ad-R^* a\frac{\mathrm{Nm}(\lambda_0)}{A} \equiv 0 \pmod c$ since $ad-bc=1$ and thus $a$ is invertible modulo $c$ with inverse $d$. Recall that $a\frac{\mathrm{Nm}(\lambda_0)}{A}=R$ and $R^* R \equiv 1 \pmod c$. Thus, $ad-R^* a\frac{\mathrm{Nm}(\lambda_0)}{A} \equiv ad - 1 \pmod c \equiv 0 \pmod c$, as desired.

Next, observe that $\mathrm{Nm}(\fa\fd_1 \fm_1(\nu - c \overline{\iota \beta}))\in \Z$ since $\fa\fd_1 \bar\fm_1 (\nu - c \overline{\iota \beta})\subseteq \oh$. Thus, only the residue class modulo $\delta_1 \mu_1$ of the integer $\frac{d-R^* \frac{\mathrm{Nm}(\lambda_0)}{A}}{c}$ matters in the above formula. Since $\frac{\mathrm{Nm}(\lambda_0)}{A}\in \Z$ and $\delta_1 \mu_1 \mid R^*$ and $(c, \delta_1 \mu_1)=1$, this residue class is $c^* d$ and the proof is complete.
\end{proof}

\begin{lemma}\label{lem:coprime_beta}
Let $\fa, \fb$ be ideals in $\cO$. Then there exists some $\beta \in \fa^{-1}$ such that $(\Nm(\beta \fa), \fb) = 1$.
\end{lemma}
\begin{proof}
    Any ideal class in $\Cl_K$ contains infinitely many prime ideals (a consequence of Chebotarev's Density Theorem).
    Let $\fp \in [\fa]$ be a prime ideal such that $(\fp\bar \fp, \fb) = 1$.
    Then $\fp = (\beta)\fa$ for some $\beta \in K^\times$.
    By definition, we have $\beta \in \fa^{-1}$.
    Moreover, $(\Nm(\beta \fa), \fb) = (\beta \fa \bar \beta \bar \fa, \fb) = (\fp \bar \fp, \fb) = 1.$
\end{proof}

\begin{proof}[Proof of \Cref{cor:full_SL2_transf}]
    We proceed as in \cite[Lemma IV (2.3)]{Gross1986:Heegner}. Choose $x\in \Z$ such that $\gcd(x,\rho_2)=1$ and $cx\equiv d \rho_2 \pmod{\rho_1}$. Since $\gcd(x,\rho_2)=1$, there exists a matrix $\gamma_1=\left(\begin{smallmatrix} \cdot & \cdot \\ \rho_2 & x \end{smallmatrix} \right) \in \SL_2(\Z)$. Then $\gamma_0=\gamma\gamma_1^{-1}=\left(\begin{smallmatrix} ax-b\rho_2 & \cdot \\ cx-d\rho_2 & \cdot \end{smallmatrix}\right) \in \Gamma_0(DM)$ since $cx-d\rho_2\equiv 0 \pmod{\rho_1}$ by choice of $x$, $cx-d\rho_2\equiv 0 \pmod{\rho_2}$ as $\rho_2\mid c$, and $\gcd(\rho_1,\rho_2)=1$ as $DM$ is square-free. By \Cref{prop:weak_modularity}, we have 
    \[
    (\theta_{\cA, \psi}\vert_{\ell} \gamma_0)(z)=\epsilon_K(ax-b\rho_2)\bar\chi(ax-b\rho_2)\theta_{\cA, \psi}(z).
    \]
    Observe that
    \begin{multline*}
        \epsilon_K(ax-b\rho_2)=\Kchar_{\delta_1}(ax-b\rho_2)\Kchar_{\delta_2}(ax-b\rho_2)=\Kchar_{\delta_1}(ac^{-1}d\rho_2-b\rho_2)\Kchar_{\delta_2}(ax)\\ =\Kchar_{\delta_1}((1+bc)c^{-1}\rho_2-b\rho_2)\Kchar_{\delta_2}(ax)=\Kchar_{\delta_1}(c^{-1}\rho_2)\Kchar_{\delta_2}(ax)
    \end{multline*}
    and similarly
    \begin{equation*}
        \bar\chi(ax-b\rho_2)=\bar\chi_1(ax-b\rho_2)\bar\chi_2(ax-b\rho_2)=\bar\chi_1(c^{-1}\rho_2)\bar\chi_2(ax).
    \end{equation*}
    We thus obtain
    \[
    (\theta_{\cA, \psi}\vert_{\ell} \gamma_0)(z)=\Kchar_{\delta_1}(c^{-1}\rho_2)\Kchar_{\delta_2}(ax)\bar\chi_1(c^{-1}\rho_2)\bar\chi_2(ax)\theta_{\cA, \psi}(z).
    \]
    Hence, by \Cref{thm:theta_transformation2}, we see that 
    \begin{align*}
    &(\theta_{\cA, \psi}\vert_{\ell} \gamma)(z) =(\theta_{\cA, \psi}\vert_{\ell} \gamma_0\gamma_1)(z)=\Kchar_{\delta_1}(c^{-1}\rho_2)\Kchar_{\delta_2}(ax)\bar\chi_1(c^{-1}\rho_2)\bar\chi_2(ax) (\theta_{\cA, \psi}\vert_{\ell}\gamma_1)(z) \\
    &=
    \frac{
        \Kchar_{\delta_1}(\frac{\rho_2}{c})
        \Kchar_{\delta_2}(a \mu_2)
        \chi_{D_1\cdot D_2}(\cA)
        \chi_1(c)
        \psi(\fd_1)
    }{
        \sqrt{\delta_1}
        \kappa(\delta_1)
        \chi_2(a \delta_1)
        \delta_1^{\ell - 1}
        \mu_1^{\frac{\ell - 1}{2}}
        (-1)^{\frac{\ell_1 - 1}{2}}
        \chi_1(\sqrt{-D})
        \tau(\bar \psi_1')
        \psi_2'(\bar\fm_1)
    }
    \theta_{\cA \cD_1 \bar\cM_1, \Psi_1}\left( \frac{z+\rho_2^*x}{\delta_1 \mu_1} \right)\\
    &=
    \frac{
        \Kchar_{\delta_1}(\frac{c}{\rho_2})
        \Kchar_{\delta_2}(\frac{d}{\mu_2})
        \chi_{D_1\cdot D_2}(\cA)
        \chi_1(c)\chi_2(\frac{d}{\delta_1})
        \psi(\fd_1)
    }{
        \sqrt{\delta_1}
        \kappa(\delta_1)
        \delta_1^{\ell - 1}
        \mu_1^{\frac{\ell - 1}{2}}
        (-1)^{\frac{\ell_1 - 1}{2}}
        \chi_1(\sqrt{-D})
        \tau(\bar \psi_1')
        \psi_2'(\bar\fm_1)
    }
    \theta_{\cA \cD_1 \bar\cM_1, \Psi_1}\left( \frac{z+c^* d}{\delta_1 \mu_1} \right).
    \end{align*}
\end{proof}

\subsubsection{Properties of Fourier coefficients}

Let $\cA\in \Cl_K$ be an ideal class. 
Define the coefficients $b_{\cA, \psi}(n)$ via
\begin{equation*}
    \theta_{\cA, \psi}(z) = b_{\cA, \psi}(0) + \sum_{n = 1}^\infty b_{\cA, \psi}(n) n^{\frac{\ell - 1}{2}} q^n.
\end{equation*}
In other words, for $n \geq 1$,
\begin{equation}\label{def:bcAn}
    b_{\cA, \psi}(n) = n^{\frac{1 - \ell}{2}}
        \sum_{\substack{\fb \in \cA^+ \\ \Nm(\fb) = n}}
        \psi(\fb).
\end{equation}

For any decomposition $DM=\rho \rho'$, we also define $b^\rho_{\cA, \psi}(n)$ to be the normalized coefficients of
\begin{equation*}
    \theta^\rho_{\cA, \psi}(z) = (\theta_{\cA, \psi} \big\vert_\ell w_\rho)(z) = b^\rho_{\cA, \psi}(0) + \sum_{n = 1}^\infty b^\rho_{\cA, \psi}(n) n^{\frac{\ell - 1}{2}} q^n.
\end{equation*}
We factor $\rho = \delta  \mu$ and $\rho' = \delta'  \mu'$ such that $D = \delta  \delta'$ and $M = \mu  \mu'$. Sometimes, we will prefer the notation $(\rho_1, \rho_2)=(\rho,\rho')$, $(\delta_1, \delta_2)=(\delta,\delta')$, and $(\mu_1, \mu_2)=(\mu,\mu')$. No matter the choice of notation, the corresponding decompositions of $\fm$ and $\fd$ are $\fm=\fm_1\fm_2$ and $\fd=\fd_1\fd_2$.  
Recall that the associated Gr\"ossencharacter $\Psi_1$ of conductor $\bar\fm_1\fm_2$ was defined in \cref{defnot:decompositions} $(v)$.

\begin{proposition}\label{prop:theta_series_coefficient_properties}
    Suppose that the discriminant $-D$ of $K$ is square-free and that $M:=\Nm(\fm)$ is square-free with $\gcd(D,M)=1$.
    The normalized Fourier coefficients satisfy the following properties:
    \begin{enumerate}
        \item $b_{\cA, \psi}(nD) =
            \chi(\fd)  (-1)^{\frac{\ell - 1}{2}}  b_{\cA, \psi}(n)$ for all $n \geq 1$.
            \label{prop:theta_series_coefficient_properties_D}
        \item $b_{\cA, \psi}(n \delta^2) = \chi(\delta)  b_{\cA, \psi}(n)$ for all $n \geq 1$ and $\delta | D$. 
            \label{prop:theta_series_coefficient_properties_square}
        \item $b_{\cA, \psi}(n) = 0$ if $\cO$ has no ideals of norm $n$.
            \label{prop:theta_series_coefficient_properties_zero}
        \item $b_{\cA \cD_1, \psi}(n) = \psi(\fd_1)^{-1} \delta_1^{\frac{\ell - 1}{2}} b_{\cA, \psi}(n \delta_1)$ for all divisors $\delta_1 | D$, where $\cD_1 = [\fd_1]$ is the ideal class of the unique ideal of norm $\delta_1$.
            \label{prop:theta_series_coefficient_properties_class_d}
        \item $b_{\cA, \psi}(n) = \psi(\bar\fm_1)^{-1} \mu_1^{\frac{\ell - 1}{2}} b_{\cA \bar\cM_1, \psi}(n \mu_1)$ for all divisors $\mu_1 | M$, where $\cM_1$ is the ideal class of the unique divisor $\fm_1 | \fm$ of norm $\mu_1$.
            \label{prop:theta_series_coefficient_properties_class_m}
        \item Let $p\vert M$ be a prime divisor. Then $p$ splits in $K$ since $M$ is square-free. Let $\fp \vert p\cO$ denote the prime ideal that satisfies $\fp \vert \bar\fm_1\fm_2$ and write $\mathcal{P}$ for its ideal class. Then
        $$b_{\cA \bar\cM_1, \Psi_1}(n) = \Psi_1(\bar\fp)^{-1} p^{\frac{\ell - 1}{2}} b_{\cA \bar\cM_1 \bar{\mathcal{P}}, \Psi_1}(n p).$$
        Moreover, we have 
        \[
        b_{\cA \bar\cM_1, \psi}(n)=
        \begin{cases}\psi(\fp)^{-1} p^{\frac{\ell - 1}{2}} b_{\cA \bar\cM_1 \mathcal{P}, \psi}(n p), & \text{ if } \fp \mid \bar\fm_1, \\
        \psi(\bar\fp)^{-1} p^{\frac{\ell - 1}{2}} b_{\cA \bar\cM_1 \bar{\mathcal{P}}, \psi}(n p), & \text{ if } \fp \mid \fm_2.    
        \end{cases}
        \]
            \label{prop:theta_series_coefficient_properties_class_m_3}    
        \item For all $n \geq 1$ and any decomposition $DM = \rho  \rho'$, we have 
        \[
        b^\rho_{\cA, \psi}(n) =
            \frac{
                \sqrt{\mu}
                \chi_2(\mu)
                \Kchar_{\delta'}(\rho \mu')
                \chi_{\delta\cdot \delta'}(\cA)
                \chi_1(\rho')
            }{
                \kappa(\delta)
                \tau(\bar \psi_1')
                (-1)^{\frac{\ell_1 - 1}{2}}
                \chi_1(\sqrt{-D})
                \psi_2'(\bar\fm_1)
            }
                \Psi_1(\bar\fc_1)  \bar\chi_1(n^{[\mu]})  n_{[\mu]}^{\frac{1-\ell}{2}} b_{\cA \cC_1 \bar\cM_1, \psi}(n^{[\mu]}\delta).
        \]
        where $\cC_1=[\fc_1]\in \Cl_K$ and $\fc_1=\prod_{\fp\mid \bar\fm_1} \fp^{v_p(n_{[M]})}$.
            \label{prop:theta_series_coefficient_properties_ak}
        \item For any decomposition $DM = \rho  \rho'$, we have 
        \[
        b^\rho_{\cA, \psi}(0) = \kappa(\delta)^{-1}
                \Kchar_{\delta'}(\delta)
                \chi_{\delta\cdot \delta'}(\cA)
            b_{\cA, \psi}(0).
        \]
        \label{prop:theta_series_coefficient_properties_ak_const}
        \item $b^\rho_{\cA, \psi}(n) = O(n^\varepsilon)$ as $n \to \infty$, for any $\varepsilon > 0$ and divisor $\rho | DM$.
            \label{prop:theta_series_coefficient_properties_asymp}
    \end{enumerate}
\end{proposition}

\begin{remark}\label{Eis_genus}
 We briefly comment on the constant term relation \eqref{prop:theta_series_coefficient_properties_ak_const}. The equality is non-void only when $\ell=1$ and $\fm=1$ in which case $\psi$ is a class group character and $b_{\cA, \psi}(0)=\psi(\cA)/w$. Summing the equality over all ideal classes yields the identity 
 \[ 
 b^\rho_\psi(0)=\sum_{\cA\in \Cl_K} b^\rho_{\cA, \psi}(0)= \frac{\Kchar_{\delta'}(\delta)}{w\kappa(\delta)} \sum_{\cA\in \Cl_K}
                \chi_{\delta\cdot \delta'}(\cA)\psi(\cA)=\frac{h\Kchar_{\delta'}(\delta)}{w\kappa(\delta)} \mathbf{1}_{\psi=\chi_{\delta\cdot \delta'}}
 \]
 by orthogonality of characters. We thus recover the well-known fact that $\theta_\psi$ is non-cuspidal (hence Eisenstein) if and only if $\psi$ is a genus character, that is, if and only if $\psi^2=1$. 
\end{remark}

\begin{proof} \hfill \,
    \begin{enumerate}
        \item There is a unique ideal of norm $D$. It is principal and given by $\fd = (\sqrt{-D})$.
        It follows that
        \begin{equation*}
            (nD)^{\frac{\ell - 1}{2}}
            b_{\cA, \psi}(nD)
            =
                \sum_{\substack{\fa \in \cA^+ \\ \Nm(\fa) = nD}}
                \psi(\fa)
            =
                \psi(\fd)
                \sum_{\substack{\fa \in \cA^+ \\ \Nm(\fa) = n}}
                \psi(\fa)
            =
                \chi(\fd)
                (-D)^{\frac{\ell - 1}{2}}
                n^{\frac{\ell - 1}{2}}
                b_{\cA, \psi}(n).
        \end{equation*}

        \item There is a unique ideal of norm $\delta^2$. It is principal and given by $(\delta)$.
        It follows that
        \begin{equation*}
            (n \delta^2)^{\frac{\ell - 1}{2}}
            b_{\cA, \psi}(n\delta^2)
            =
                \sum_{\substack{\fa \in \cA^+ \\ \Nm(\fa) = n\delta^2}}
                \psi(\fa)
            =
                \psi((\delta))
                \sum_{\substack{\fa \in \cA^+ \\ \Nm(\fa) = n}}
                \psi(\fa)
            =
                \chi(\delta)
                (\delta^2 n)^{\frac{\ell - 1}{2}}
                b_{\cA, \psi}(n).
        \end{equation*}
        \item Clear.

        \item
        We use the uniqueness of the ideal $\fd_1$, together with the fact that $\cD_1^2 = 1$:
        \begin{multline*}
            n^{\frac{\ell-1}{2}}
            b_{\cA \cD_1, \psi}(n) =
                \ssum{\fa \in (\cA\cD_1)^+ \\ \Nm(\fa) = n}
                    \psi(\fa)
                =
                \frac{1}{\psi(\fd_1)}
                \ssum{\fa \in (\cA\cD_1)^+ \\ \Nm(\fa) = n}
                    \psi(\fa \fd_1) \\
                =
                \frac{1}{\psi(\fd_1)}
                \ssum{\fa \in \cA^+ \\ \Nm(\fa) = n \delta_1}
                    \psi(\fa)
                =
                \psi(\fd_1)^{-1}
                (n \delta_1)^{\frac{\ell - 1}{2}}
                b_{\cA, \psi}(n\delta_1).
        \end{multline*}

        \item
        We use the following bijection:
        \begin{align*}
            \{ \fa \in \cA^+ \mid \Nm(\fa) = n, \gcd(\fa, \fm) = 1 \} &\leftrightarrow 
            \{ \fb \in (\cA \bar\cM_1)^+ \mid \Nm(\fb) = n \mu_1, \gcd(\fb, \fm) = 1 \} \\
            \fa &\leftrightarrow \fa \bar \fm_1.
        \end{align*}
        It is clear that the map is well-defined and injective.
        To see that it is surjective, consider some $\fb$ in the second set.
        Let $\bar \fp| \bar \fm_1$ be some divisor. As $p = \Nm(\fp) | \mu_1 \vert \Nm(\fb)$, we see that either $\fp | \fb$ or $\bar \fp | \fb$ and the former is impossible due to the coprimality condition.
        Repeating this shows that $\bar \fm_1 | \fb$ and hence $\fb = (\fb \bar\fm_1^{-1}) \bar \fm_1$ lies in the image of the map.
        We conclude:
        \begin{multline*}
            n^{\frac{\ell-1}{2}}
            b_{\cA, \psi}(n) =
                \ssum{\fa \in \cA^+ \\ \Nm(\fa) = n}
                    \psi(\fa)
                =
                \frac{1}{\psi(\bar\fm_1)}
                \ssum{\fa \in \cA^+ \\ \Nm(\fa) = n}
                    \psi(\fa\bar\fm_1) \\
                =
                \frac{1}{\psi(\bar\fm_1)}
                \ssum{\fb \in (\cA \bar\cM_1)^+ \\ \Nm(\fb) = n \mu_1}
                    \psi(\fb)
                =
                \psi(\bar\fm_1)^{-1}
                (n \mu_1)^{\frac{\ell - 1}{2}}
                b_{\cA \bar\cM_1, \psi}(n\mu_1).
        \end{multline*}

        \item The first equality is a special case of $(5)$ with $\psi=\Psi_1$, $\cA=\cA\cM_1$, $\fm_1=\fp$, $\mu_1=p$. The second equality is similarly a special case of $(5)$.
    
        \item 
        Let $DM = \rho  \rho' = \delta\mu  \delta'\mu'$ be a decomposition and let $-D = D_1  D_2$ be the corresponding decomposition of fundamental discriminants (as in \cref{defnot:decompositions}).
        Define
        \begin{equation*}
            \gamma_1 = \begin{pmatrix}
                x & y \\
                \rho' & \rho
            \end{pmatrix} \quad \text{ and }  \quad
            \gamma_2 = \begin{pmatrix}
                \rho & 0 \\
                0 & 1
            \end{pmatrix},
        \end{equation*}
        where $x\rho-y\rho'=1$ (possible since $\gcd(\rho,\rho')=1$), so that $\omega_\rho=\gamma_1  \gamma_2$.
        We apply \cref{cor:full_SL2_transf} (or rather \Cref{thm:theta_transformation2}) with $\gamma_1$ to find that
        \begin{equation*}
            (\theta_{\cA, \psi}|_\ell \gamma_1)(z)
                =
        \frac{
            \Kchar_{\delta'}(\rho \mu')
            \chi_{\delta\cdot \delta'}(\cA)
            \chi_1(\rho')
            \psi(\fd_1)
        }{
            \sqrt{\delta}
            \kappa(\delta)
            \chi_2(x\delta)
            \tau(\bar \psi_1')
            \delta^{\ell - 1}
            \mu^{\frac{\ell - 1}{2}}
            (-1)^{\frac{\ell_1 - 1}{2}}
            \chi_1(\sqrt{-D})
            \psi_2'(\bar\fm_1)
        }
                \theta_{\cA \cD_1 \bar\cM_1, \Psi_1}
                \left( \frac{z}{\rho} \right).
        \end{equation*}
        It follows that
        \begin{multline}\label{funfun''}
            \theta^\rho_{\cA, \psi}(z)
            = (\theta_{\cA, \psi}|_\ell \gamma_1 \gamma_2)(z) =
            \rho^{\frac{\ell}{2}}
            (\theta_{\cA, \psi}|_\ell \gamma_1)(\rho z) \\
            =
            \frac{
                \sqrt{\mu}
                \chi_2(\mu)
                \Kchar_{\delta'}(\rho \mu')
                \chi_{\delta\cdot \delta'}(\cA)
                \chi_1(\rho')
                \psi(\fd_1)
            }{
                \kappa(\delta)
                \tau(\bar \psi_1')
                \delta^{\frac{\ell - 1}{2}}
                (-1)^{\frac{\ell_1 - 1}{2}}
                \chi_1(\sqrt{-D})
                \psi_2'(\bar\fm_1)
            }
                \theta_{\cA \cD_1 \bar\cM_1, \Psi_1}(z).
        \end{multline}
        Here we used $x \equiv \rho^{-1} \equiv \delta^{-1} \mu^{-1} \pmod{\rho'}$.
        Comparing coefficients, we find that
        \begin{align*}
            b^\rho_{\cA, \psi}(n) =
            \frac{
                \sqrt{\mu}
                \chi_2(\mu)
                \Kchar_{\delta'}(\rho \mu')
                \chi_{\delta\cdot \delta'}(\cA)
                \chi_1(\rho')
                \psi(\fd_1)
            }{
                \kappa(\delta)
                \tau(\bar \psi_1')
                \delta^{\frac{\ell - 1}{2}}
                (-1)^{\frac{\ell_1 - 1}{2}}
                \chi_1(\sqrt{-D})
                \psi_2'(\bar\fm_1)
            }
                b_{\cA \cD_1 \bar\cM_1, \Psi_1}(n).
        \end{align*}
        Any prime divisor $p\mid M$ of $M$ splits since $M$ is square-free and we denote by $\p \mid (p)$ the prime ideal satisfying $\fp \mid \bar\fm_1 \fm_2$.
        Define the ideals 
        \[
        \fc := \prod_{\fp \vert \bar\fm_1 \fm_2} \fp^{v_p(n_{[M]})}, \quad \fc_1 := \prod_{\fp \vert \bar\fm_1} \fp^{v_p(n_{[M]})}, \quad \fc_2 := \prod_{\fp \vert \fm_2} \fp^{v_p(n_{[M]})}. 
        \]
        Observe that $\fc=\fc_1 \fc_2$, and $\Nm(\fc)=n_{[M]}$, $\Nm(\fc_1)=n_{[\mu]}$, $\Nm(\fc_2)=n_{[\mu']}$.
        Repeated use of \eqref{prop:theta_series_coefficient_properties_class_m_3} yields the equality 
        \[
        b_{\cA' \cD_1 \bar\cM_1, \Psi_1}(m)=\Psi_1(\bar\fc)^{-1} n_{[M]}^{\frac{\ell-1}{2}}b_{\cA' \cD_1 \bar\cC \bar\cM_1, \Psi_1}(m n_{[M]}).
        \]
        Taking $m=n^{[M]}$ and $\cA'=\cA\cC$ in the above equation yields 
        \[
        b_{\cA \cC \cD_1 \bar\cM_1, \Psi_1}(n^{[M]})=\Psi_1(\bar\fc)^{-1} n_{[M]}^{\frac{\ell-1}{2}}b_{\cA \cD_1 \bar\cM_1, \Psi_1}(n),
        \]
        from which we deduce that
        \[
        b_{\cA \cD_1 \bar\cM_1, \Psi_1}(n)=\Psi_1(\bar\fc) n_{[M]}^{\frac{1-\ell}{2}} b_{\cA \cC \cD_1 \bar\cM_1, \Psi_1}(n^{[M]}).
        \]
        Since $n^{[M]}$ is coprime to $M$, any ideal $\fa$ of norm $n^{[M]}$ is coprime to $\bar\fm_1 \fm$ and thus $\Psi_1(\fa)=\bar\chi_1(n^{[M]})\psi(\fa)$. From this, it follows that 
        \[
        b_{\cA \cD_1 \bar\cM_1, \Psi_1}(n)=\Psi_1(\bar\fc) n_{[M]}^{\frac{1-\ell}{2}} \bar\chi_1(n^{[M]}) b_{\cA \cC \cD_1 \bar\cM_1, \psi}(n^{[M]}).
        \]
        Repeated use of \eqref{prop:theta_series_coefficient_properties_class_m_3} for each $p\vert n_{[M]}$ yields the equality 
        \[
        b_{\cA \cC \cD_1 \bar\cM_1, \psi}(n^{[M]})=\psi(\fc_1)^{-1}\psi(\bar\fc_2)^{-1} n_{[M]}^{\frac{\ell-1}{2}}b_{\cA \cC \cD_1 \bar\cM_1 \cC_1 \bar\cC_2, \psi}(n)=\psi(\fc_1)^{-1}\psi(\bar\fc_2)^{-1} n_{[M]}^{\frac{\ell-1}{2}}b_{\cA \cD_1 \cC_1^2 \bar\cM_1, \psi}(n).
        \]
        Combining the above equalities gives
        \begin{align*}
            b_{\cA \cD_1 \bar\cM_1, \Psi_1}(n)& =\Psi_1(\bar\fc) n_{[M]}^{\frac{1-\ell}{2}} \bar\chi_1(n^{[M]}) \psi(\fc_1)^{-1}\psi(\bar\fc_2)^{-1} n_{[M]}^{\frac{\ell-1}{2}}b_{\cA \cD_1 \cC_1^2 \bar\cM_1, \psi}(n) \\
            &=\Psi_1(\bar\fc) \bar\chi_1(n^{[M]}) \psi(\fc_1)^{-1}\psi(\bar\fc_2)^{-1} b_{\cA \cD_1 \cC_1^2 \bar\cM_1, \psi}(n).
        \end{align*}
        Observing that $(\bar\fc_2, \bar\fm_1\fm) =1$ and using the resulting equality $\Psi_1(\bar{\fc}_2)=\bar{\chi}_1(n_{[\mu']}) \psi(\bar\fc_2)$ yields
        \begin{equation*}
             b_{\cA \cD_1 \bar\cM_1, \Psi_1}(n) =\frac{\Psi_1(\bar\fc_1)}{\psi(\fc_1)}  \bar\chi_1(n_{[\mu']}n^{[M]}) b_{\cA \cD_1 \cC_1^2 \bar\cM_1, \psi}(n)  = \frac{\Psi_1(\bar\fc_1)}{\psi(\fc_1)}  \bar\chi_1(n^{[\mu]}) b_{\cA \cD_1 \cC_1^2 \bar\cM_1, \psi}(n).
        \end{equation*}
        Next, we use \eqref{prop:theta_series_coefficient_properties_class_d} in the form $b_{\cA \cD_1, \psi}(n) = \psi(\fd_1)^{-1} \delta^{\frac{\ell - 1}{2}} b_{\cA, \psi}(n \delta)$ to obtain 
        \[
        b_{\cA \cD_1 \bar\cM_1, \Psi_1}(n)=\delta^{\frac{\ell - 1}{2}}\frac{\Psi_1(\bar\fc_1)}{\psi(\fc_1 \fd_1)}  \bar\chi_1(n^{[\mu]}) b_{\cA \cC_1^2 \bar\cM_1, \psi}(n\delta).
        \]
        We have shown that 
        \[
        b^\rho_{\cA, \psi}(n) =
            \frac{
                \sqrt{\mu}
                \chi_2(\mu)
                \Kchar_{\delta'}(\rho \mu')
                \chi_{\delta\cdot \delta'}(\cA)
                \chi_1(\rho')
            }{
                \kappa(\delta)
                \tau(\bar \psi_1')
                (-1)^{\frac{\ell_1 - 1}{2}}
                \chi_1(\sqrt{-D})
                \psi_2'(\bar\fm_1)
            }
                \frac{\Psi_1(\bar\fc_1)}{\psi(\fc_1)}  \bar\chi_1(n^{[\mu]}) b_{\cA \cC_1^2 \bar\cM_1, \psi}(n\delta).
        \]
        We can further remove a factor of $\cC_1$ using a formula similar to \eqref{prop:theta_series_coefficient_properties_class_m}:
        \[
        b_{\cA \cC_1^2 \bar\cM_1, \psi}(n\delta)=\psi(\fc_1) n_{[\mu]}^{\frac{1-\ell}{2}} b_{\cA \cC_1 \bar\cM_1, \psi}(n^{[\mu]}\delta),
        \]
        which leads to
        \[
        b^\rho_{\cA, \psi}(n) =
            \frac{
                \sqrt{\mu}
                \chi_2(\mu)
                \Kchar_{\delta'}(\rho \mu')
                \chi_{\delta\cdot \delta'}(\cA)
                \chi_1(\rho')
            }{
                \kappa(\delta)
                \tau(\bar \psi_1')
                (-1)^{\frac{\ell_1 - 1}{2}}
                \chi_1(\sqrt{-D})
                \psi_2'(\bar\fm_1)
            }
                \Psi_1(\bar\fc_1)  \bar\chi_1(n^{[\mu]})  n_{[\mu]}^{\frac{1-\ell}{2}} b_{\cA \cC_1 \bar\cM_1, \psi}(n^{[\mu]}\delta).
        \]

        \item
        As in the proof of the previous point, we have 
        \begin{equation*}
            \theta^\rho_{\cA, \psi}(z)
            =
            \frac{
                \sqrt{\mu}
                \chi_2(\mu)
                \Kchar_{\delta'}(\rho \mu')
                \chi_{\delta\cdot \delta'}(\cA)
                \chi_1(\rho')
                \psi(\fd_1)
            }{
                \kappa(\delta)
                \tau(\bar \psi_1')
                \delta^{\frac{\ell - 1}{2}}
                (-1)^{\frac{\ell_1 - 1}{2}}
                \chi_1(\sqrt{-D})
                \psi_2'(\bar\fm_1)
            }
                \theta_{\cA \cD_1 \bar\cM_1, \Psi_1}(z).
        \end{equation*}
        Recall from \eqref{lem:theta_as_sum_of_character_a_bar} that
        \begin{align*}
\theta_{\cA \cD_1 \bar\cM_1, \Psi_1}(z) &=
    \frac{1}{w \Psi_1(\bar\fa\fd_1 \beta\fm_1)}
        \sum_{\nu\in\fa\fd_1 \bar\beta\bar\fm_1}
            \bar \chi_1(\nu) \chi_2(\bar\nu)
            \bar \nu^{\ell - 1}
            e(Q_{\fa \fd_1 \beta \fm_1}(\nu)z).
\end{align*}
It follows immediately that $\theta^\rho_{\cA, \psi}(0)=0$ if $\ell>1$ or if $\ell=1$ and $\mathrm{cond}(\Psi_1)=\bar{\fm}_1\fm_2 \neq 1$. Similarly, $\theta_{\cA, \psi}(0)=0$ if $\ell>1$ or if $\ell=1$ and $\mathrm{cond}(\psi)=\fm \neq 1$. In the remaining case, that is when $\ell=1$ and $\Psi_1=\psi$ is a class group character, we have 
\[
b_{\cA \cD_1 \bar\cM_1, \Psi_1}(0)=\frac{\Psi_1(\cA \cD_1 \bar\cM_1)}{w}=\frac{\psi(\cA \cD_1)}{w}=\psi(\cD_1)b_{\cA, \psi}(0).
\]
Thus, using the fact that $\rho=\delta$ and $\rho'=\delta'$, we have
\begin{equation*}
b^{\delta}_{\cA, \psi}(0)=\frac{
                \sqrt{\mu}
                \Kchar_{\delta'}(\rho \mu')
                \chi_{\delta\cdot \delta'}(\cA)
                \psi(\cD_1)
            }{
                \kappa(\delta)
                \tau(\bar \psi')
                \delta^{\frac{\ell - 1}{2}}
                (-1)^{\frac{\ell_1 - 1}{2}}
            }
            \psi(\cD_1)b_{\cA, \psi}(0) =
            \kappa(\delta)^{-1}
                \Kchar_{\delta'}(\delta)
                \chi_{\delta\cdot \delta'}(\cA)
            b_{\cA, \psi}(0).
\end{equation*}

        \item 
        $\theta^\rho_{\cA, \psi}(z)$ is again a theta series. As $|\psi_1(\fa)| = \Nm(\fa)^{\frac{\ell - 1}{2}}$, it follows from \eqref{funfun''} that
        \begin{equation*}
           \left| b^\rho_{\cA, \psi}(n) \right| \doteq \left| b_{\cA \cD_1 \cM_1, \Psi_1}(n) \right| \leq 
           n^{\frac{1 - \ell}{2}} \sum_{\substack{\fa \in \cA \\ \Nm(\fa) = n}} n^{\frac{\ell - 1}{2}} = \# \{ \fa \in \cA \mid \Nm(\fa) = n \} = O(n^\varepsilon),
        \end{equation*}
        where $\doteq$ means equality up to a non-zero constant independent of $n$.
    \end{enumerate}
\end{proof}

\section{Rankin--Selberg $L$-functions}\label{s:RSLfct}

Let $f=\sum_{n\geq 1} a_f(n) q^n \in S_k(\Gamma_0(N), \epsilon_f)$ be a normalized newform of weight $k\geq 2$, level $N\geq 1$, and nebentype $\epsilon_f$ of conductor $N_{\epsilon_f} \mid N$. Let $K$ be an imaginary quadratic field with square-free discriminant $-D$ coprime to $N$ equipped with a fixed embedding into $\C$. Fix a Hecke character $\Xi$ of $K$ of infinity type $(\ell-1, 0)$ with corresponding Gr\"ossencharacter $\psi$ of conductor $\mathfrak{m}$ with $M=\Nm(\fm)$ square-free and $\gcd(D,M)=1$. Let $\theta_\psi=\sum_{n\geq 0} r_\psi(n)q^n \in M_{\ell}(\Gamma_0(DM), \epsilon_K \epsilon_\psi)$ denote the theta series associated with $\psi$ (\cref{def:theta} and \cref{rem:modularity}), where  we recall that $\epsilon_\psi$ is the central character of $\psi$ and $\epsilon_K$ is the quadratic character of $K$. The goal of this section is to establish, using work of Li \cite{Li1979:L_series}, the functional equation satisfied by the Dirichlet series $L(f\otimes \theta_\psi,s)$ defined by \eqref{RSconvolutionL}.

\begin{remark}
    There is no loss in generality in assuming that the infinity type of $\psi$ is of the above form since we can always arrange this by multiplying by a suitable power of the norm character. Multiplying by powers of the norm character has the effect of shifting the variable $s$ in the $L$-functions we are about to introduce, which is a harmless operation.
\end{remark}

\subsection{$L$-series}

We consider three types of Rankin--Selberg series, only two of which deserve the name of $L$-function in the ramified case. We shall make explicit the relations between these three functions in the next section.

\subsubsection{The automorphic Rankin--Selberg $L$-function}\label{s:Laut} Let $\pi_f$ and $\pi_\psi$ denote the unitary automorphic representations of $\GL_2(\mathbb{A}_\Q)$ associated with $f$ and $\theta_\psi$, and let $L(\pi_f \times \pi_{\psi},s)$ denote the associated automorphic Rankin--Selberg $L$-function (defined in \cite{JacquetLanglands1970, Jacquet1972:automorphicfromsII}). The shifted version of this $L$-function 
\begin{equation}\label{def:Lnormalized}
L(f,\psi,s):=L\left(\pi_f \times \pi_{\psi}, s-\frac{k+\ell}{2} +1\right),
\end{equation}
is the one considered in the Bertolini--Darmon--Prasanna papers \cite{BDP:DukeGHC,BDP:CrelleConiveau} and in \cref{s:bb}. The Euler factors of $L(f,\psi,s)$ at good prime ideals $\fp$ (i.e., $\fp \nmid \fm N$) are given by 
\[
L_\fp(f,\psi,s)=(1-\psi(\fp)\alpha_{\Nm(\fp)} \Nm(\fp)^{-s})^{-1}(1-\psi(\fp)\beta_{\Nm(\fp)} \Nm(\fp)^{-s})^{-1},
\]
where $\alpha_{p^j}:=\alpha_p^j$ and $\beta_{p^j}:=\beta_p^j$, and the local Euler factor of $L(f,s)$ at $p\nmid N$ is
\[
L_p(f,s):=(1-\alpha_p p^{-s})^{-1}(1-\beta_p p^{-s})^{-1}.
\]
It is known that $L(\pi_f \times \pi_{\psi},s)$ satisfies a nice symmetric functional equation centered at $s=1/2$. Equivalently, $L(f,\psi,s)$ satisfies a symmetric functional equation centered at $s=c$ with $c:=(k+\ell-1)/2$. This shall be made precise in \cref{s:RS_FE}. 

\subsubsection{The Rankin--Selberg convolution $L$-series}\label{s:Lseries}
Define, as in \eqref{RSconvolutionL}, for $\Re(s)>1$ the Dirichlet series 
\[
    L(f\otimes \psi, s):=L(f\otimes \theta_\psi,s)=\sum_{n\geq 1} \frac{a_f(n)n^{-\frac{k-1}{2}} r_{\psi}(n) n^{-\frac{\ell-1}{2}}}{n^s} = \sum_{n\geq 1} a_f(n)r_{\psi}(n) n^{-\left(s+\frac{k+\ell}{2}-1\right)}.
\]
The $L$-function $L(\pi_f \times \pi_{\psi},s)$ coincides, up to a finite number of Euler factors at bad primes, with the function
\[
\tilde L(f,\psi, s) :=L(\epsilon_f \epsilon_K \epsilon_\psi, 2s) L(f\otimes \psi, s),
\]
where $\epsilon_f \epsilon_K \epsilon_\psi$ is viewed as a character modulo $\lcm(N, DM)$. This will be made explicit in \cref{prop:Lcompare} below.
In particular, $L(f,\psi,s)$ coincides, up to a finite number of Euler factors at bad primes, with the function
\[
\tilde L\left(f,\psi, s-\frac{k+\ell}{2} +1\right) = L(\epsilon_f \epsilon_K \epsilon_{\psi}, 2s-k-\ell+2)  \sum_{n\geq 1}  \frac{a_f(n) r_{\psi}(n)}{n^s}.
\]

\subsubsection{Li's completed Rankin--Selberg $L$-function}\label{s:LiL}

Assuming that $\ell \leq k$, Li \cite{Li1979:L_series} considers a completed $L$-series \footnote{In \cite{Li1979:L_series}, Li only deals with $L$-functions associated with two (cuspidal) newforms for convenience (forcing $\psi^2\neq 1$ in the case $\ell=1$ by \cref{Eis_genus}), but assures us in the last paragraph of their introduction that their method also applies when exactly one of the two forms is an Eisenstein series (i.e., when $\ell=1$ and $\psi^2=1$). For this reason, we do not impose any restrictions on $\psi$ other than $\ell\leq k$. Anyway, $\theta_\psi$ can only be Eisenstein in the unramified case, and the relevant functional equation can be established in a simpler way in the absence of ramification, see \cref{rmk:unramified_MHK}.}
 \begin{equation}\label{def:LiLfct}
\Psi_{\theta_\psi, \bar{f}}(s):=(2\pi)^{-2s} \Gamma\left( s+\frac{k-\ell}{2} \right)\Gamma\left( s+\frac{k+\ell}{2} - 1 \right) \cdot  \prod_{q\mid N} \eta_q(f,\psi, s)^{-1} \cdot \tilde L(f,\psi, s),
\end{equation}
where, for $q\mid N$, 
    \[
    \eta_q(f,\psi,s):=\theta_q(s, \theta_\psi, \overline{f})
    \]
    in the notation of \cite[p. 142, eq. (2.1)]{Li1979:L_series}.
These Euler factors are explicitly described in \cref{lem:LiTheta} below. The function $\Psi_{\theta_\psi, \bar{f}}(s)$ admits a nice functional equation by \cite[Theorem 2.2]{Li1979:L_series} that will be made explicit in \cref{s:RS_FE} below.

\subsection{Euler factors}

We shall write down the precise relations between $L(\pi_f \times \pi_\psi, s)$, $\tilde L(f,\psi, s)$, and $\Psi_{\theta_\psi, \bar{f}}(s)$ following \cite{Li1979:L_series} in the setting that interests us. Throughout this section, we assume the following:

\begin{iassumption}\label{assumption1} \hfill \,
\begin{itemize}
    \item $k\geq 4$;
    \item $1 \leq \ell \leq k$;
    \item $\gcd(N,D)=1$;
    \item $DM$ is square-free;
    \item $\epsilon_f=\epsilon_\psi^{-1}$;
    \item $k\equiv \ell-1 \pmod 2$;
    \item $f$ is a normalized newform.
\end{itemize}
\end{iassumption}

\begin{remark}\label{rmk:self-dual}
    The assumption $\epsilon_f=\epsilon_\psi^{-1}$ implies self-duality of $L$-functions in the sense that
    \[
    L(\pi_f^*\times \pi_\psi^*,s)=L(\pi_f\times \pi_\psi,s),
    \]
    where $*$ denotes the dual representation. In fact, we have $\pi_f^* \simeq \pi_f \otimes \epsilon_f^{-1}$ and $\pi_\psi^* \simeq \pi_\psi \otimes (\epsilon_K\epsilon_\psi)^{-1}$, so that 
    \[
    L(\pi_f^*\times \pi_\psi^*,s)=L(\pi_f \otimes \epsilon_f^{-1} \times \pi_\psi \otimes (\epsilon_K\epsilon_\psi)^{-1},s)=L(\pi_f\times (\pi_\psi\otimes \epsilon_K),s)=L(\pi_f\times \pi_\psi,s)
    \]
        as $\pi_\psi$ is the automorphic induction of $\psi$ from $K$ to $\Q$ and thus satisfies $\pi_\psi\otimes \epsilon_K\simeq \pi_\psi$. Moreover, this holds locally at all places and hence for each individual Euler factor.
\end{remark}

\begin{notation}\label{not:Pfq}
    We will sometimes use the notation $R=DM$ for the level of $\theta_\psi$. Moreover, we set $P:=\gcd(N,R)=\gcd(N,M)$ and write $M=PM'$ with $\gcd(N,M')=1$. If $q \mid M$, then $q$ splits in $K$ since $q\nmid D$ and $M$ is the square-free norm of the ideal $\fm$. We denote by $\fq$ the prime above $q$ that divides $\fm$.
\end{notation}

We are going to prove the following result at the end of this section.

\begin{proposition}\label{prop:Lcompare}
    Under \cref{assumption1}, we have 
    \[
L(\pi_f\times \pi_\psi,s) = L^{(NM')}(\epsilon_K, 2s) L(f\otimes \psi, s) \prod_{\substack{q\Vert N \\ q\mid N_{\epsilon_f}}} \left( 1-\overline{a_f(q)}\overline{\psi(\bar\fq)}q^{-\left(s+\frac{k+\ell}{2}-1\right)} \right)^{-1}.
\]
\end{proposition}

\begin{remark}\label{rem:linear}
    We make two important remarks.
    \begin{itemize}
        \item Note that $\epsilon_f\epsilon_K\epsilon_\psi=\epsilon_K$ as characters modulo $\lcm(N, MD)=NDM'$. Thus, $L(\epsilon_f\epsilon_K\epsilon_\psi,s)=L^{(NM')}(\epsilon_K,s)$.
        In the case where $f$ has trivial nebentype, we have $N_{\epsilon_f}=1$ and according to Proposition \ref{prop:Lcompare} we have
    \[
    L(\pi_f\times \pi_\psi,s) = L^{(NM')}(\epsilon_K, 2s) L(f\otimes \psi, s),
    \]
    which is consistent with \cite{Gross1986:Heegner} and \cite{Lilienfeldt2024:Derivatives} where $\psi$ is assumed to be unramified. On the other hand, as soon as $N_{\epsilon_f}\neq 1$ the condition $\epsilon_f=\epsilon_\psi^{-1}$ forces the Gr\"ossencharacter $\psi$ to be ramified and the additional Euler factors must crucially be included in order to guarantee a symmetric functional equation.
    \item  The assignment $f\mapsto L(f\otimes \psi,s)$ belongs to the dual vector space $f\in S_k(\Gamma_0(N), \epsilon_f)^\vee$ by linearity of Fourier coefficients, but this seems to not hold in general for the assignment $f\mapsto L(\pi_f\times \pi_\psi,s)$. In fact, one would first have to make sense of $L(\pi_f\times \pi_\psi,s)$ when $f$ is not a Hecke eigenform. But then the representation $\pi_f$ is reducible and the formalism of automorphic $L$-function implies that $L(\pi_f\times \pi_\psi,s)$ is a product of powers of Rankin--Selberg $L$-functions associated with normalized Hecke eigenforms. This is certainly not linear in $f$. Alternatively, it is possible to write $L(\pi_f\times \pi_\psi,s)$ as a sum of such $L$-functions by convention. Then the assignment is linear, but the representation-theoretic aspects are lost. Thus, by definition the holomorphic kernel function concerns the convolution $L$-series $L(f\otimes \psi,s)$ for varying $f$, and not the $L$-function $L(\pi_f\times \pi_\psi,s)$.
    \end{itemize}    
\end{remark}

In preparation for the proof of Proposition \ref{prop:Lcompare}, we exhibit a dictionary between Li's setup/notation \cite[Section 2]{Li1979:L_series} and ours: 
\begin{itemize}
    \item $F_1 = \theta_{\psi}$, $N_1=DM=DPM'$, $k_1=\ell$, $\nu_1=\epsilon_K\epsilon_\psi$, $a_1(n)=r_\psi(n)$;
    \item $F_2 = \overline{f}$, $N_2=N$, $k_2=k$, $\nu_2= \overline{\epsilon_f}$, $a_2(n)=\overline{a_f(n)}$;
    \item $\epsilon = \nu_1 \overline{\nu_2}=\epsilon_K \epsilon_\psi \epsilon_f = \epsilon_K$ as characters modulo $DNM'$;
    \item $\mathbf{N}:=\lcm(N_1,N_2)=\lcm(DM,N)=DNM'$;
    \item $\mathbf{M}:=\mathrm{cond}(\epsilon)=\mathrm{cond}(\epsilon_K)=D$; 
    \item $\mathbf{M}':=(\mathbf{N}/\mathbf{M})_{[\mathbf{M}]}=(DNM'/D)_{[D]}=(NM')_{[D]}=1$;
    \item $\mathbf{M}'':=(\mathbf{N}/\mathbf{M})^{[\mathbf{M}]}=\mathbf{N}^{[\mathbf{M}]}=(NM')^{[D]}=NM'$;
    \item For $q\mid \mathbf{N}$:
    \begin{itemize}
        \item $Q:=\mathbf{N}_{[q]}=(DNM')_{[q]}$;
        \item $Q':= (\mathbf{M}')_{[q]}=1$;
        \item $Q_1:=(N_1)_{[q]}=(DM)_{[q]}$;
        \item $Q_2:=(N_2)_{[q]}=N_{[q]}$. 
    \end{itemize}
    \item $\mathbf{N}/\mathbf{M}=DNM'/D=NM'=\prod_q q^{r(q)}$; 
    \item We have 
    \begin{align*}
        L_{F_1,F_2}(s)& :=L(\epsilon, 2s)\sum_{n\geq 1} a_1(n)\overline{a_2(n)} n^{-\left(s+\frac{k_1+k_2}{2}-1\right)} \\ 
        & = L^{(NM')}(\epsilon_K,2s) \sum_{n\geq 1} r_\psi(n)a_f(n) n^{-\left(s+\frac{k+\ell}{2}-1\right)} \\
        & = L^{(NM')}(\epsilon_K,2s) L(f\otimes \psi, s) \\
        & = \tilde{L}(f,\psi,s).
    \end{align*}
\end{itemize}

\begin{lemma}\label{lem:ABC}
    Let $q\mid \mathbf{M}''=NM'$ (i.e., $r(q)\geq 1$ in the prime decomposition of $NM'$ above).
    The condition $Q_1=Q_2$ is equivalent to $q\mid P$ and $q\Vert N$. Moreover, when this condition is satisfied, we have $\overline{r_{\psi}(q)}\neq 0$. In particular, the condition 
\begin{equation}\label{cond:Li}
    Q_1=Q_2 \quad \text{ and } \quad a_1(q)=a_2(q)=0
\end{equation}
is never met.
\end{lemma}

\begin{proof}
    If $q\mid N^{[P]}$, then $q\nmid Q_1$ and $q\mid Q_2$. If $q\mid P$, then $q\mid Q_1$ and $q\mid Q_2$. If $q\mid M'$, then $q\mid Q_1$ and $q\nmid Q_2$.
    Thus, $Q_1=Q_2$ implies that $q\mid P$. But $DM$ is square-free, so $Q_1=q$ and thus $Q_2=q$, i.e., $q\Vert N$. In the other direction, it is clear that $q\mid P$ and $q\Vert N$ implies that $Q_1=Q_2=q$. 
    
    Assume now that $Q_1=Q_2$. Then $Q_1=Q_2=q\mid P$. Let $\fq \mid \fm$ be the prime above $q$ of \cref{not:Pfq}. Then we have 
    \begin{equation}\label{fourcoeffpsi}
        r_{\psi}(q)=\psi(\fq)+\psi(\bar\fq)=\psi(\bar\fq) \neq 0
    \end{equation}
    since $(\bar\fq,\fm)=1$ and $(\fq,\fm)\neq 1$. 
\end{proof}

\begin{remark}\label{def:lambda}
When $q\mid N$, Atkin--Lehner theory tells us that $a_f(q)$ is the $U_q$-eigenvalue of $f$ and if $q\Vert N$ and $a_f(q)\neq 0$, then we have $\lambda_q(f)=q^{k/2-1} \tau(\epsilon_{f,q})/a_f(q)$ where $\lambda_q(f)$ is the ``$W_q$-eigenvalue'' of $f$ (i.e., $f\vert W_q=\lambda_q(f) f'$ for some normalized newform $f'\in S_k(\Gamma_0(N), \overline{\epsilon_{f,q}} \epsilon_{f,N/q})$). See \cite[Theorem 1.5]{Li1979:L_series}.     
\end{remark}

\begin{corollary}
    Assumptions $A)-C)$ of \cite[p. 141]{Li1979:L_series} are satisfied in our situation.
\end{corollary}

\begin{proof}
    Assumption A) is void since, by Lemma \ref{lem:ABC}, the condition \eqref{cond:Li} is never met. Assumptions B) and C) are void due to the fact that $\mathbf{M}'=1$.
\end{proof}

\begin{corollary}\label{cond:mq}
    Let $m(q)$ denote the integer defined in \cite[p. 142]{Li1979:L_series} for $q\mid \mathbf{M}''=NM'$. We have 
    \[
    m(q)=0, \qquad \forall q\mid NM'.
    \]
\end{corollary}

\begin{proof}
    Direct consequence of Lemma \ref{lem:ABC} since, by definition, $m(q)$ can only be non-zero when condition \eqref{cond:Li} is met.
\end{proof}

\begin{definition}\label{def:S}
    Define the finite set of primes
    \[
    S:=\{ q\mid \mathbf{M}'' \colon Q_1=Q_2=q, \nu_{1,q}=\nu_{2,q}=1 \}.
    \]
\end{definition}

\begin{lemma}\label{lem:S}
    We have $S= \{ q\Vert N \colon q\mid P/N_{\epsilon_f} \}$.
\end{lemma}

\begin{proof}
    By Lemma \ref{lem:ABC}, $Q_1=Q_2=q$ if and only if $q\Vert N$ and $q\mid P$. The condition $\nu_{1,q}=\nu_{2,q}=1$ translates to $\epsilon_{f,q}=1$ which is equivalent to $q\nmid N_{\epsilon_f}$.
\end{proof}

\begin{definition}
    Define 
    \[
    \eta_q(f,\psi,s):=\theta_q(s, \theta_\psi, \overline{f})
    \]
    in the notation of \cite[p. 142, eq. (2.1)]{Li1979:L_series}.
\end{definition}

\begin{lemma}\label{lem:LiTheta}
    Let $q\mid \mathbf{M}''=NM'$. If $Q_1=Q_2$, then let $\fq\mid \fm$ be the prime ideal above $q\mid P$ of \cref{not:Pfq}. We have 
    \[
    \eta_q(f,\psi,s)=
    \begin{cases}
        1-\overline{\psi(\bar\fq)}\overline{a_f(q)}q^{1-\left(s+\frac{k+\ell}{2}-1\right)}, & q\in S, \\
        1-\overline{\psi(\bar\fq)}\overline{a_f(q)}q^{-\left(s+\frac{k+\ell}{2}-1\right)}, & q\Vert N \text{ and } q\mid N_{\epsilon_f}, \\
        1, & \text{otherwise.}
    \end{cases}
    \]
\end{lemma}

\begin{proof}
    Direct comparison with the definition of $\theta_q(s, f, \overline{\theta_\psi})$ in \cite[p. 142]{Li1979:L_series} once we note that: 
    \begin{itemize}
        \item $Q_1=Q_2=q$ and $\nu_{1,q}=\nu_{2,q}=1$ if and only if $q\in S$; 
        \item $Q_1=Q_2=\mathrm{cond}(\nu_{1,q})=\mathrm{cond}(\nu_{2,q})$ if and only if $q\Vert N$ and $q\mid N_{\epsilon_f}$;
        \item $m(q)=[ r(q)/2 ]>0$ or $m(q)=[ r(q)/2 ]$ with $r(q)\geq 1$ even never occur by Lemma \ref{cond:mq};
        \item $Q_1=Q_2$ implies that $q\mid P$ splits in $K$ so that $\epsilon_K(q)=1$ and $r_\psi(q)=\psi(\bar\fq)$ by \eqref{fourcoeffpsi}.
    \end{itemize}
\end{proof}

\begin{proof}[Proof of Proposition \ref{prop:Lcompare}]
According to \cite[p. 145]{Li1979:L_series}, when written as Euler products (and disregarding Gamma factors), the functions $L(\pi_f\times \pi_\psi,s)$ (\cref{s:Laut}) and $\Psi_{f,\bar\theta_\psi}(s)$ (\cref{s:LiL}) agree at all primes except at the primes $q\in S$ (Definition \ref{def:S} and \cref{lem:S}). In fact, we have 
\[
L_q(\pi_f\times \pi_\psi,s)=\Psi_{f,\bar\theta_\psi,q}(s)\eta_q(f,\psi, s), \qquad \forall q\in S.
\]
Thus, we have 
\[
\prod_{q\mid \mathbf{M}''} \eta_q(f,\psi, s)^{-1} \cdot \tilde L(f,\psi, s) \cdot  \prod_{q\in S} \eta_q(f,\psi, s)=L(\pi_f\times \pi_\psi,s),
\]
from which we deduce that 
\[
L(\pi_f\times \pi_\psi,s) = \prod_{\substack{q\mid \mathbf{M}'' \\ q\not\in S}} \eta_q(f,\psi, s)^{-1} \cdot \tilde L(f,\psi, s)=\prod_{\substack{q\mid NM' \\ q\not\in S}} \eta_q(f,\psi, s)^{-1} \cdot L^{(NM')}(\epsilon_K, 2s) L(f\otimes \psi, s).
\]
Proposition \ref{prop:Lcompare} is then a consequence of Lemma \ref{lem:LiTheta}.
\end{proof}

\subsection{Functional equations}\label{s:RS_FE}

Li's main theorem \cite[Theorem 2.2]{Li1979:L_series} states that the function \eqref{def:LiLfct} satisfies the functional equation 
\begin{equation}\label{FE:Li}
    \Psi_{\theta_\psi,\bar f}(s) = A(s) \Psi_{\overline{\theta_\psi},f}(1-s), 
\end{equation}
with $A(s)$ explicitly given by the formula \cite[p. 144, eq. (2.11)]{Li1979:L_series}.

\begin{proposition}\label{prop:As}
    Under Assumption \ref{assumption1} and assuming $\theta_\psi$ is cuspidal \footnote{This still holds when $\theta_\psi$ is not cuspidal, see \cref{rmk:unramified_MHK}.}, we have $$A(s)=-\epsilon_K(N)(DNM')^{1-2s}.$$
\end{proposition}

\begin{proof}
The formula \cite[p. 144, eq. (2.11)]{Li1979:L_series} gives
\begin{align*}
    A(s)&=\prod_{q\mid \mathbf{M}''} (\epsilon_K(q) q^{1-2s})^{r(q)}  \prod_{q\mid D} \tau(\epsilon_{K,q}) \Lambda_q(\theta_\psi, \bar f) q^{1-s} q^{-s} \nu_{1, DNM'/q}(q^2) \epsilon_{f,DNM'/q}(q) \\
    &= \epsilon_K(NM')(NM')^{1-2s} \prod_{q\mid D} \tau(\epsilon_{K,q}) \overline{\psi(\mathfrak{q})} q^{-\ell/2} \lambda_q(\theta_\psi) \overline{\lambda_q(\bar f)} q^{1-2s} \epsilon_{K, D/q}(q^2) \epsilon_{\psi}(q^2) \epsilon_f(q) \\
    &= \epsilon_K(N^{[P]})(NM')^{1-2s} \prod_{q\mid D} \tau(\epsilon_{K,q}) \overline{\psi(\mathfrak{q})} q^{-\ell/2} \lambda_q(\theta_\psi) \overline{\lambda_q(\bar f)} q^{1-2s} \epsilon_{\psi}(q).
\end{align*}
In the above formulas, $\mathfrak{q}$ is the prime ideal above $q\mid D$ such that $q\oh=\mathfrak{q}^2$. In the third equality, we used the fact that all $q\mid M$ split in $K$ so that $\epsilon_K(q)=1$, the assumption $\epsilon_f=\epsilon_\psi^{-1}$, and the fact that $\epsilon_{K,D/q}$ is a quadratic character so that $\epsilon_{K, D/q}(q^2)=1$. 

Note that $\theta_\psi$ is a newform since $\psi$ is assumed primitive. When $q\mid D$, the $U_q$-eigenvalue of $\theta_\psi$ is $a_1(q)=\psi(\mathfrak{q})\neq 0$ since $(D,M)=1$. Thus, as in \cref{def:lambda}, we have
\[
\lambda_q(\theta_\psi)\psi(\mathfrak{q})=q^{\ell/2-1} \tau(\epsilon_{K,q}\epsilon_{\psi,q})=q^{\ell/2-1} \tau(\epsilon_{K,q}).
\] 
We thus obtain
\begin{align*}
    A(s)&= \epsilon_K(N^{[P]})(NM')^{1-2s} \prod_{q\mid D} \tau(\epsilon_{K,q})^2 \frac{\overline{\psi(\mathfrak{q})}}{\psi(\fq)} q^{-1}  \overline{\lambda_q(\bar f)} q^{1-2s} \epsilon_\psi(q)\\
    &= \epsilon_K(N^{[P]})(NM')^{1-2s} \prod_{q\mid D} (-1)^{((q-1)/2)^2} \frac{\overline{\psi(\mathfrak{q})}}{\psi(\fq)}  \overline{\lambda_q(\bar f)} q^{1-2s} \epsilon_\psi(q)\\
    &= (-1)^{\omega_3(D)}\epsilon_K(N^{[P]})(DNM')^{1-2s} \prod_{q\mid D} \frac{\overline{\psi(\mathfrak{q})}}{\psi(\fq)}  \overline{\lambda_q(\bar f)}\epsilon_\psi(q).
\end{align*}
In the above formula, $\omega_3(D)$ is the number of prime divisors of $D$ that are congruent to $3\pmod 4$. But $D$ is square-free by Assumption \ref{assumption1}, whence $-D\equiv 1\pmod 4$ which forces $\omega_3(D)\equiv 1\pmod 2$. We thus arrive at the formula
\[
A(s)=(DNM')^{1-2s} \left(-\epsilon_K(N^{[P]})\prod_{q\mid D} \frac{\overline{\psi(\mathfrak{q})}}{\psi(\fq)}  \overline{\lambda_q(\bar f)} \epsilon_\psi(q)\right).
\]
The factor in brackets is some complex number of absolute value $1$, namely the global root number. We simplify its expression using Lemma \ref{lem:psi_bar}, which implies that $\epsilon_\psi(q)\overline{\psi(\mathfrak{q})}=\psi(\bar\fq)=\psi(\fq)$ since $q$ is ramified, thus arriving at
\[
A(s)=(DNM')^{1-2s} \left(-\epsilon_K(N^{[P]})\prod_{q\mid D}   \overline{\lambda_q(\bar f)}\right).
\]
Finally, the pseudo-eigenvalue $\lambda_q(\bar f)$ defined by Li must be interpreted (according to \cite[p. 137]{Li1979:L_series}) as $\lambda_{N_{[q]}}(\bar f)=\lambda_1(\bar f)=1$. In conclusion, $A(s)$ simplifies to the expression
\[
A(s)=(DNM')^{1-2s} \left(-\epsilon_K(N)\right),
\]
where to ease notation we used the equality $\epsilon_K(N^{[P]})=\epsilon_K(N)$.
\end{proof}

\begin{remark}
    The assumption $\ell\leq k$ in \cref{assumption1} forces the archimedean local root number to be $-1$, which explains the minus sign in Proposition \ref{prop:As}. It also places us in a geometric situation where generalized Heegner cycles on generalized Kuga--Sato varieties are available. The geometric situation when $\ell > k$ is vastly different and is the subject of recent work of Ichino--Prasanna \cite{IchinoPrasanna2026}.
\end{remark}

If we define the completed $L$-function 
\begin{equation}\label{def:Lambda_tilde}
    \tilde\Lambda(f,\psi,s):=(DNM')^s \Psi_{\theta_\psi, \bar f}(s),
\end{equation}
then the functional equation \eqref{FE:Li} becomes
\[
\tilde\Lambda(f,\psi,s)=-\epsilon_K(N)\tilde\Lambda(\bar f,\bar \psi,1-s).
\]

\begin{lemma}\label{lem:selfdual}
    Under Assumption \ref{assumption1}, $\Psi_{\theta_\psi, \bar f}(s)$ is self-dual in the sense that $\Psi_{\theta_{\bar\psi}, f}(s)=\Psi_{\theta_\psi, \bar f}(s)$.
\end{lemma}

\begin{proof}
We have 
\[
\Psi_{\theta_\psi, \bar f}(s)=(2\pi)^{-2s} \Gamma\left( s+\frac{k-\ell}{2} \right)\Gamma\left( s+\frac{k+\ell}{2} - 1 \right) \cdot  \prod_{\substack{q\in S}} \eta_q(f,\psi, s)^{-1} \cdot L(\pi_f\times\pi_\psi, s).
\]
We know that $L(\pi_f\times\pi_\psi, s)$ is self-dual by Remark \ref{rmk:self-dual}, so it only remains to prove that the Euler factors $\eta_q(f,\psi,s)$ are self-dual for $q\in S$. For such $q$, 
    we have 
    \[
    \overline{a_f(q)}=
        \overline{\epsilon_{f,N/q}(q)}a_f(q)
    \]
    by \cite[Theorem 3]{Li1975}.
    Similarly, we have 
    \[
    \overline{r_\psi(q)}=
        \overline{\epsilon_{K}(q)\epsilon_{\psi,M/q}(q)}r_\psi(q).
    \]
    Thus, 
    \begin{equation}\label{eq:etadual}
        \eta_q(\bar f, \bar \psi, s)=
        1-\overline{r_\psi(q)a_f(q)}q^{1-\left(s+\frac{k+\ell}{2}-1\right)}=\eta_q(f,\psi,s)
    \end{equation}
    since $\overline{\epsilon_K(q)\epsilon_{\psi,M/q}(q)}\overline{\epsilon_{f,N/q}(q)}=\epsilon_K(q)=1$ for $q\in S$.
\end{proof}

\begin{corollary}\label{coro:FELi}
    Under \cref{assumption1}, we have 
    \[
\tilde\Lambda(f,\psi,s)=-\epsilon_K(N)\tilde\Lambda(f, \psi,1-s).
\]
    In particular, assuming the Heegner hypothesis $\epsilon_K(N)=1$, we have
\[
\tilde\Lambda(f,\psi,s)=-\tilde\Lambda(f, \psi,1-s).
\]
\end{corollary}

\begin{remark} 
The following statements are taken from \cite{BDP:DukeGHC}.
Define the archimedean Euler factor
\[
L_{\infty}(f,\psi,s)=\Gamma_{\C}(s)\Gamma_{\C}(s-\ell+1),
\]
where $\Gamma_{\C}(s)=2(2\pi)^{-s}\Gamma(s)$. Define the completed Rankin--Selberg $L$-function as
\[
\Lambda^{\mathrm{BDP}}(f,\psi,s):=L_{\infty}(f,\psi,s) L(f,\psi,s),
\]
where $L(f,\psi,s)$ was defined in \eqref{def:Lnormalized}.
It extends meromorphically to $\C$ and admits a functional equation of the form
\begin{equation}\label{FE:BDP}
\Lambda^{\mathrm{BDP}}(f,\psi,s)=\epsilon(f,\psi,s)\Lambda^{\mathrm{BDP}}(\bar{f},\bar\psi,k+\ell-1-s).
\end{equation}
In the self-dual case, this gives the functional equation
\begin{equation}\label{FE:BDP2}
\Lambda^{\mathrm{BDP}}(f,\psi,s)=\epsilon(f,\psi,s)\Lambda^{\mathrm{BDP}}(f,\psi,k+\ell-1-s).
\end{equation}
We can be more precise and define 
\[
\Lambda(f,\psi,s):=(DNM')^{s-\frac{k+\ell}{2}+1}\Lambda^{\mathrm{BDP}}(f,\psi,s).
\]
When evaluated at $s+\frac{k+\ell}{2}-1$, we obtain
\begin{align*}
    \Lambda\left(f,\psi,s+\frac{k+\ell}{2}-1\right)&=(DNM')^{s} L_{\infty}\left(f,\psi,s+\frac{k+\ell}{2}-1\right) L\left(f,\psi,s+\frac{k+\ell}{2}-1\right) \\
    &=(DNM')^s  \Gamma_{\C}\left(s+\frac{k+\ell}{2}-1\right)\Gamma_{\C}\left(s+\frac{k-\ell}{2}\right) L\left(\pi_f\times \pi_\psi,s\right) \\
    &=\frac{4}{(2\pi)^{k-1}}(DNM')^s (2\pi)^{-2s} \Gamma\left(s+\frac{k+\ell}{2}-1\right)\Gamma\left(s+\frac{k-\ell}{2}\right) L\left(\pi_f\times \pi_\psi,s\right) \\
    &=\frac{4}{(2\pi)^{k-1}}\cdot \prod_{\substack{q\in S}} \eta_q(f,\psi, s) \cdot \tilde\Lambda(f,\psi,s),
\end{align*}
with $\tilde\Lambda(f,\psi,s)$ as in \eqref{def:Lambda_tilde}.
Under Assumption \ref{assumption1}, using Corollary \ref{coro:FELi} we find that
\[
\Lambda\left(f,\psi,s+\frac{k+\ell}{2}-1\right)=\left(-\epsilon_K(N) \prod_{\substack{q\in S}} \frac{\eta_q(f,\psi, s)}{\eta_q(f,\psi, 1-s)}  \right)\Lambda\left(f,\psi,\frac{k+\ell}{2}-s\right).
\]
Thus, $\Lambda(f,\psi,s)$ satisfies a nice functional equation with center $c:=\frac{k+\ell-1}{2}$. As $k\equiv \ell-1 \pmod 2$ by \cref{assumption1}, the center is an integer. Evaluating the above equation at $s-\frac{k+\ell}{2}+1$ yields the functional equation
\[
\Lambda^{\mathrm{BDP}}(f,\psi,s)=\left(-\epsilon_K(N) (DNM')^{k+\ell-1-2s} \prod_{\substack{q\in S}} \frac{\eta_q\left(f,\psi, s-c+1/2\right)}{\eta_q\left(f,\psi, c+1/2-s\right)}  \right)\Lambda^{\mathrm{BDP}}(f,\psi,k+\ell-1-s).
\]
By comparing with \eqref{FE:BDP2}, we conclude that 
\[
\epsilon(f,\psi,s)=-\epsilon_K(N) (DNM')^{k+\ell-1-2s} \prod_{\substack{q\in S}} \frac{\eta_q\left(f,\psi, s-c+1/2\right)}{\eta_q\left(f,\psi, c+1/2-s\right)}.
\]
In particular, 
\[
\epsilon(f,\psi,c)=-\epsilon_K(N).
\]
These observations are consistent with \cite[Remark 2) p. 144]{Li1979:L_series}, where it is stated that the product 
\[
\prod_{\substack{q\in S}} \frac{\eta_q(f,\psi, s)}{\eta_q(\bar f,\bar \psi, 1-s)}
\]
is part of the local $\epsilon$-constant of $L(\pi_f\times \pi_\psi,s)$ (without assuming self-duality).
\end{remark}

\section{Central derivative formulas}\label{s:derivative}

In this section, we prove the main theorem of the paper (\cref{thm:central_derivative}). The first step is to apply \cref{prop:hk_coefficients_2} to compute the modified holomorphic kernel in the case where $g$ is a (partial) theta series. 

Let $f=\sum_{n\geq 1} a_f(n) q^n \in S_k(\Gamma_0(N), \epsilon)$ be a normalized newform of weight $k\geq 4$, level $N\geq 1$, and nebentype $\epsilon$ of conductor $N_{\epsilon} \mid N$. Let $K$ be an imaginary quadratic field with square-free discriminant $-D$ coprime to $N$ equipped with a fixed embedding into $\C$. Fix a Hecke character $\Xi$ of $K$ of infinity type $(\ell-1, 0)$ with corresponding Gr\"ossencharacter $\psi$ of conductor $\mathfrak{m}$ with $M=\Nm(\fm)$ square-free and $\gcd(D,M)=1$. Let $\theta_{\cA,\psi}=\sum_{n\geq 0} r_{\cA,\psi}(n)q^n \in M_{\ell}(\Gamma_0(DM), \epsilon_K \epsilon_\psi)$ denote the partial theta series associated with $\psi$ and an ideal class $\cA\in \Cl_K$ (\cref{def:theta} and \cref{rem:modularity}), where  we recall that $\epsilon_\psi$ is the central character of $\psi$ and $\epsilon_K$ is the quadratic character of $K$. Throughout this section, we work under \cref{assumption1}.

\subsection{Preparation}\label{ss:prep}

We make explicit the notation and definitions of \cref{ss:hk_fourier_coefficients_II} in our specific situation under \cref{assumption1} with $g=\theta_{\cA,\psi}$ in view of applying \cref{prop:hk_coefficients_2} in the next subsection.

Let $R=DM$ be the level of $g$. Let $\rho \mid R$ with $\gcd(N, \rho)=1$. Write $\rho'=R/\rho$ and let $P:=\gcd(N,R)=\gcd(N,M)$ and write $M=PM'$ with $\gcd(N,M')=1$. The assumption $\gcd(N,\rho)=1$ implies that $P\mid \rho'$. We write $\rho'=\delta' P \nu'$ with $\delta' \mid D$ and $\nu' \mid M'$. We also write $\rho=\delta \mu$ with $\delta\mid D$ and $\mu\mid M$. Observe that $D=\delta\delta'$, $M=\mu P \nu'$, and $M'=\mu \nu'$. Using \cref{not:Xrho}, we see that $\epsilon  \epsilon_{g,\rho'}=\epsilon  \epsilon_{K,\delta'}  \epsilon_{\psi, P\nu'}$. We have $N_\epsilon \mid P$ and $\epsilon \epsilon_\psi=1$ as characters modulo $\lcm(N,M)=NM'$. Thus, the primitive character inducing $\epsilon  \epsilon_{g,\rho'}$ is $\xi_{\rho'}=\epsilon_{K,\delta'}$ of modulus $q_{\rho'}=\delta'$. We then see that $X_\rho = \ndiv{\lcm(N, \rho')}{q_{\rho'}}=\ndiv{(N\delta'\nu')}{\delta'}=N\nu'$. Using \cref{not:CCC}, we have $\epsilon'=\epsilon_{N^{[P]}}=1$ and 
\begin{itemize}
    \item $C'=\mathrm{cond}(\fchar')=1$ since $\epsilon'=\epsilon_{N^{[P]}}=1$ and $N_{\epsilon} \mid P$;
    \item $C_P=\mathrm{cond}(\fchar_P  \gchar_P)=\mathrm{cond}(\fchar_{N_{[P]}}  \epsilon_{\psi, P})=1$ since $\epsilon \epsilon_\psi=1$ and $N_{\epsilon}\mid P$;
    \item $C_{g,\rho'}'=\mathrm{cond}(\gchar_{\rho'}')=\mathrm{cond}(\gchar_{\ndiv{\rho'}{P}})=\mathrm{cond}(\epsilon_{K,\delta'} \epsilon_{\psi,\nu'}) = \delta'$ since $\gcd(\mathrm{cond}(\epsilon_{\psi}), \nu')=1$;
    \item $C=C' C_P=1$.
\end{itemize}   
By \cref{lem:epsilon'g_primitive}, we have 
\begin{itemize}
        \item $q_{\rho'}=C  C_{g,\rho'}'=1 \cdot \delta' = \delta'$;
        \item  $X_\rho=\ndiv{N}{C}  \ndiv{\rho'}{N  C_{g,\rho'}'} = N^{[1]} \ndiv{\rho'}{N  \delta'} = N (\delta' P \nu')^{[N\delta']}=N\nu'$;
        \item $\epsilon'_g=\epsilon_{g,DM'}=\epsilon_K \epsilon_{\psi,M'}$ is not primitive unless $M'=1$ since $\gcd(\mathrm{cond}(\epsilon_\psi),M')=1$ and thus $\epsilon_{\psi,M'}$ is the trivial character modulo $M'$.
    \end{itemize}
    These calculations are consistent with the above derivation of $X_\rho$ and $q_{\rho'}$.
    The non-primitivity of $\epsilon_g'$ prohibits us from using \cref{prop:hk_coefficients_2} directly. We record the following consequence of the last point above as a lemma:

    \begin{lemma}\label{lem:MmidNiff}
        Let $g=\theta_{\cA, \psi}$. Under \cref{assumption1}, $\epsilon_g'$ is primitive if and only if $M\mid N$.
    \end{lemma}

    \begin{proof}
        Since $\epsilon'_g=\epsilon_K \epsilon_{\psi,M'}$, it is primitive if and only if $M'=1$, that is, $M=P=\gcd(N,M)$.
    \end{proof}

    \begin{proposition}\label{prop:As_nonprim}
        Under \cref{assumption1}, given $e\mid X_\rho=N\nu'$ the quantity $A^\rho_s(e)$ in \eqref{def:As} is given by
        \begin{equation*}
    A_s^\rho(e) = \prod_{p\mid \mu} \Big( 1-\frac{1}{p^{2s}} \Big)^{-1} \frac{
        \Gamma(\frac{\ell + k}{2} - s)
        (2 \pi)^{2s}
        \epsilon_K(e)
        }{
            \Gamma(\frac{k-\ell}{2} + s)
            L^{(e)}(\epsilon_K, 2s)
            e^{2s - 1}
        }.
\end{equation*}
    \end{proposition}

    \begin{proof}
    Observe that $\gchar_{\rho} 
        \xi_{\rho'}=\epsilon_{K, \delta} \epsilon_{\psi,\mu}  \epsilon_{K,\delta'} = \epsilon_K  \epsilon_{\psi,\mu} = \epsilon_{K}$ as characters modulo $D\mu$. Given a divisor $e\mid N\nu'$, note that $\gcd(e,D\mu)=1$ and thus $\gchar_{\rho} 
        \xi_{\rho'}(e)=\epsilon_K(e)$. The quantity $A^\rho_s(e)$ in \eqref{def:As} is thus given by
    \begin{equation}
    A_s^\rho(e) = \frac{
        \Gamma(\frac{\ell + k}{2} - s)
        (2 \pi)^{2s}
        \epsilon_K(e)
        }{
            \Gamma(\frac{k-\ell}{2} + s)
            L^{(e\mu)}(\epsilon_K, 2s)
            e^{2s - 1}
        }.
\end{equation}
Observe that 
\[ 
L^{(e\mu)}(\epsilon_K, 2s)=\prod_{p\mid \mu} \Big( 1-\frac{\epsilon_K(p)}{p^{2s}} \Big) L^{(e)}(\epsilon_K, 2s)=\prod_{p\mid \mu} \Big( 1-\frac{1}{p^{2s}} \Big) L^{(e)}(\epsilon_K, 2s),
\]
where we used the fact that all primes dividing $\mu$ split in $K$. We may thus rewrite 
\begin{equation}
    A_s^\rho(e) = \prod_{p\mid \mu} \Big( 1-\frac{1}{p^{2s}} \Big)^{-1} \frac{
        \Gamma(\frac{\ell + k}{2} - s)
        (2 \pi)^{2s}
        \epsilon_K(e)
        }{
            \Gamma(\frac{k-\ell}{2} + s)
            L^{(e)}(\epsilon_K, 2s)
            e^{2s - 1}
        }.
\end{equation}
\end{proof}

\begin{corollary}\label{coro:notprimAs}
    Under \cref{assumption1}, we have
    $A_s^\rho(X_\rho) =\mu^{2s - 1} A^1_s(X_1)$.
\end{corollary}

\begin{proof}
By \cref{prop:As_nonprim} in the case $e=X_\rho$, we see that 
\begin{multline*}
    A_s^\rho(X_\rho) = A_s^\rho(N\nu') = \mu^{2s - 1} \frac{
        \Gamma(\frac{\ell + k}{2} - s)
        (2 \pi)^{2s}
        \epsilon_K(N)
        }{
            \Gamma(\frac{k-\ell}{2} + s)
            L^{(NM')}(\epsilon_K, 2s)
            (NM')^{2s - 1}
        } \\ =\mu^{2s - 1} A^1_s(NM')=\mu^{2s - 1} A^1_s(X_1).
\end{multline*}
This calculation is the counterpart of \cref{lem:As_indep_rho} in a case where $\epsilon'_g$ is not necessarily primitive. 
\end{proof}

We will need the following arithmetic function.

\begin{definition}\label{def:hateps}
    Let $D = \delta \delta'$ be a decomposition.
    We define the multiplicative arithmetic function $\hat{\fchar}_{K, \delta \cdot \delta'} : \Z \to \C$ by
    \begin{equation*}
        \hat{\fchar}_{K, \delta \cdot \delta'}(n) = \Kchar_\delta(\pdiv{n}{\delta'})  \Kchar_{\delta'}(\ndiv{n}{\delta'}).
    \end{equation*}
\end{definition}
Note that $\hat{\epsilon}_{K, \delta \cdot \delta'}(n) = \pm 1$ if $n \neq 0$ and that $\hat{\epsilon}_{K, \delta \cdot \delta'}(0) = 0$.
For a decomposition $D = \delta_1 \delta_2 \delta_3$, it satisfies
\begin{equation}\label{eq:chi_d1_d2_d3_cocycle}
    \hat{\fchar}_{K, \delta_1 \delta_2 \cdot \delta_3}(n)
    \hat{\fchar}_{K, \delta_1 \delta_3 \cdot \delta_2}(n)
    \hat{\fchar}_{K, \delta_1 \cdot \delta_2 \delta_3}(n) = 1.
\end{equation}
By taking $\delta_1 = 1$, it follows that $\hat{\fchar}_{K, \delta \cdot \delta'}$ depends on the order of the decomposition in the following way:
\begin{equation}\label{eq:chi_d1_d2_change_order}
    \hat{\fchar}_{K, \delta \cdot \delta'}(n) = \fchar_K(\ndiv{n}{D}) \hat{\fchar}_{K, \delta' \cdot \delta}(n).
\end{equation}

Recall from \eqref{def_eq:fchar_D1_D2} the character on ideals $\chi_{\delta \cdot \delta'}$.
Given an integral ideal $\fa \trianglelefteq \cO$, it is related to $\hat{\epsilon}_{K, \delta \cdot \delta'}$ in the following way:
\begin{equation}\label{eq:chi_d1_d2_ideal}
    \chi_{\delta \cdot \delta'}(\fa) = \hat{\fchar}_{K, \delta \cdot \delta'}(\Nm(\fa)).
\end{equation} 
In fact, if one extends $\hat{\fchar}_{K, \delta \cdot \delta'}$ to $\Q$ via $\hat{\fchar}_{K, \delta \cdot \delta'}(\frac{m}{n}) = \hat{\fchar}_{K, \delta \cdot \delta'}(mn)$, then \eqref{eq:chi_d1_d2_ideal} holds for any fractional ideal $\fa$ of $\cO$.

By \cref{lemma:aid_to_modified_kernel_prop} and \cref{coro:notprimAs}, we have
\begin{align*}
        T_m^\rho(s) & =
            \mu^{2s - 1} A^1_s(NM')
            \sum_{e|N\nu'}
            \mu_{\mathrm{Mob}} \left( \frac{N\nu'}{e} \right)
            \frac{e}{N\nu'}
            T^{\rho}_{m, e}(s) \\
            & =
            \mu^{2s - 1} A^1_s(NM')
            \sum_{e|\frac{NM'}{\mu}}
            \mu_{\mathrm{Mob}} \left( \frac{NM'}{e\mu} \right)
            \frac{e\mu}{NM'}
            T^{\rho}_{m, e}(s).
    \end{align*}
    Summing over all $\rho\mid R$ with $\gcd(N,\rho)=1$ yields
    \begin{align*}
        T_m(s) = \ssum{\rho | R \\ \gcd(N, \rho) = 1} T^\rho_m(s)& = \ssum{\delta | D \\ \mu \mid M'} \mu^{2s - 1} A^1_s(NM')
            \sum_{e|\frac{NM'}{\mu}}
            \mu_{\mathrm{Mob}} \left( \frac{NM'}{e\mu} \right)
            \frac{e\mu}{NM'}
            T^{\rho}_{m, e}(s) \\
            &=A^1_s(NM')\sum_{\mu \mid M'}  \mu^{2s - 1} 
            \sum_{e|\frac{NM'}{\mu}}
            \mu_{\mathrm{Mob}} \left( \frac{NM'}{e\mu} \right)
            \frac{e\mu}{NM'}
            \sum_{\delta | D} T^{\delta\mu}_{m, e}(s) \\
            &=A^1_s(NM')   
            \sum_{e|NM'} \ssum{\mu \mid \frac{NM'}{e} \\ \gcd(N,\mu)=1} \mu^{2s - 1}
            \mu_{\mathrm{Mob}} \left( \frac{NM'}{e\mu} \right)
            \frac{e\mu}{NM'}
            \sum_{\delta | D} T^{\delta\mu}_{m, e}(s).
    \end{align*}
    Recall that 
    \begin{equation*}
    T^\rho_{m, e}(s) =
    \frac{\rho^{\frac{1}{2} - s} i^\ell}{2 \pi}
    \fchar(\rho)
    \sum_{n = 0}^\infty
        b^\rho(n)
        S^\rho_e(s, m\rho - n)
        \tilde{V}_s(n, \rho m).
\end{equation*}
    According to \cref{prop:sum_of_generalized_ramanujan_sum}, we have
    \begin{equation*}
        S^\rho_e(s, B) := \begin{cases}
        \frac{\tau(\epsilon_{K,\delta'}) \hat{\epsilon}_{K,\delta\cdot \delta'}(B) \epsilon_{K,\delta}(\mu)}
            {\delta'^{2s}\pdiv{B}{\delta'}^{2s-1} \epsilon_{K,\delta}(M)}
        \sum_{d | (\ndiv{B}{\delta'}/e)^{[\mu]}}
        \epsilon_K(d)
        d^{1 - 2s}
            & \text{if }
                B \neq 0,\
                e|B,\ \\
        \epsilon_{K,\delta}\epsilon_{\psi,\mu}(\rho')^{-1}L^{(\mu)}(\epsilon_K, 2s - 1)
            & \text{if }
            B = 0,\
            \delta' = 1, \\
        0 & \text{otherwise,}
        \end{cases}
    \end{equation*} 
    where we used \cref{def:hateps}.
    In the case where $\mu=1$, so that $\rho=\delta$, we have 
    \begin{equation}\label{eq:Sdelta}
        S^\delta_e(s, B) := \begin{cases}
        \frac{\tau(\epsilon_{K,\delta'}) \hat{\epsilon}_{K,\delta\cdot \delta'}(B)}
            {\delta'^{2s}\pdiv{B}{\delta'}^{2s-1} \epsilon_{K,\delta}(M)}
        \sum_{d | (\ndiv{B}{\delta'}/e)}
        \epsilon_K(d)
        d^{1 - 2s}
            & \text{if }
                B \neq 0,\
                e|B,\ \\
        L(\epsilon_K, 2s - 1)
            & \text{if }
            B = 0,\
            \delta' = 1, \\
        0 & \text{otherwise,}
        \end{cases}
    \end{equation}
    where we used the equality $\epsilon_{K}(M)=1$.

\subsection{Modified holomorphic kernel in the case $M\mid N$}\label{ss:MHK_theta}

We keep the notation and assumptions of \cref{ss:prep}, but in addition we assume that $M \mid N$. By \cref{lem:MmidNiff}, this is equivalent to assuming that $\epsilon'_g$ is primitive. We are then in a position to apply \cref{prop:hk_coefficients_2} in the case $g=\theta_{\cA,\psi}$. 

The notation simplifies vastly compared to \cref{ss:prep}. Namely, $P=\gcd(N,R)=\gcd(N,M)=M$ so that $M'=\mu=\nu'=1$. The assumption $\gcd(N,\rho)=1$ imposed on $\rho \mid R$ implies that $M \mid \rho'$ and $\rho'=\delta' M$ with $\delta'\mid D$. We have $\rho=\delta\mid D$. Thus, decompositions of $R=\rho\rho'$ with $\gcd(N,\rho)=1$ are in bijection with decompositions of $D=\delta\delta'$: in fact, $\rho=\delta$ and $\rho'=\delta' M$. In the notation of \Cref{prop:hk_coefficients_2}, ``$D$'' denotes $R/P$, which in our case is $DM/M=D$, so the notation matches perfectly. We have $X_\rho=N\nu'=N$, which is independent of $\rho$. Moreover, in the notation of \Cref{prop:hk_coefficients_2}, we have $\tilde N=(N_{[P]})^{[C]}=(N_{[M]})^{[1]}=N_{[M]}$.

We can now state the main theorem of this subsection.
\begin{theorem}\label{thm:hk_theta_coefficients}
    In addition to \cref{assumption1}, we assume that $M\mid N$. 
    For a class $\cA \in \Cl_K$, consider the partial theta series
    \begin{equation*}
        \theta_{\cA, \hchar}(z) = b(0) +
            \sum_{n = 1}^\infty
            b(n)
            n^{\frac{\ell - 1}{2}}
            e^{2\pi i n z} \in M_\ell(\Gamma_0(DM), \epsilon_K\epsilon_\psi)
    \end{equation*} 
    Then for $\frac{3-k}{2} < \Re(s) < \frac{k-1}{2}$, the holomorphic kernel function $\tilde{\Phi}_{\bar s, \cA, \psi}:=\tilde\Phi_{\bar s, \theta_{\cA, \psi}}$ has Fourier coefficients whose complex conjugates are given by: 
    \begin{align} \label{first}
        \lconj{\tilde{\phi}_{\conj{s}, \cA, \psi}(m)} &=
            i^{k - \ell + 1}
            \Kchar(-N)
            L^{(M)}(\Kchar, 2s)
            \frac{N^{2s - 1}}{(2\pi)^{2s}}
            \frac{
                \Gamma(\frac{1}{2} - s)
                \Gamma(\frac{1}{2} + s)
            }{
                \Gamma(\frac{\ell - k}{2} + 1 - s)
                \Gamma(\frac{\ell + k}{2} - s)
            }
            \frac{b(m)}{m^s} \\ \label{second}
        &\hspace{1em}+ 
            i^{k - \ell + 1} \frac{\varphi(M)}{M} L(\epsilon_K, 2-2s) \frac{D^{1-2s}}{(2\pi)^{2-2s}} 
            \frac{\Gamma(s - \tfrac{1}{2}) \Gamma(\tfrac{3}{2} - s)}{\Gamma\left( \frac{\ell-k}{2} + s \right)\Gamma\left( \frac{\ell+k}{2} -1 + s \right)} 
            \frac{b(m)}{m^{1 - s}} \\ \label{third}
        &\hspace{1em}+ 
            \frac{i^{- k}D^{\frac{1}{2} - s}}{\chi(\sqrt{-D})}  
    \ssum{n \geq 1 \\ \ndiv{N}{M}|mD - n \neq 0}
    \frac{b(n)}{n^{1 - s}}
    \sigma_{s,\cA}\left(\frac{mD - n}{\ndiv{N}{M}}\right)
    \tilde{I}_s \left( \frac{mD}{n} \right) \\ \label{fourth}
        &\hspace{1em}+ 
            i^{k - \ell + 1}
            \frac{m^{s - \frac{\ell + 1}{2}}}{\Gamma(\ell) \sqrt{D}}
            b(0)
            \Js_{s, \cA}\left( \frac{mD}{N} \right), 
    \end{align}
    with
    \begin{equation}\label{def_eq:Js}
    \sigma_{s,\cA}(t):=
        \sum_{d | t}
        \kappa(t,d)\Kchar(d)d^{1 - 2s}
         \sum_{\delta' | (D,t)} \hat{\epsilon}_{K, \delta \cdot \delta'}(-\ndiv{N}{M}t)
        \chi_{\delta\cdot \delta'}(\cA) 
        \pdiv{t}{\delta'}^{1 - 2s},
\end{equation}
where
\[
\kappa(t,d):=\sum_{a\mid \gcd(\pdiv{N}{M},t/d)} \mu_{\mathrm{Mob}}\left( \frac{\pdiv{N}{M}}{a} \right)\frac{a}{\pdiv{N}{M}}.
\]
\end{theorem}

\begin{proof}
    We have a bound $b^\delta(n) = O(n^\varepsilon)$ as $n \to \infty$, for any $\varepsilon > 0$ and $\delta | D$.
    By \Cref{prop:hk_coefficients_2}, we find, for $1 < \Re(s) < \frac{k-1}{2}$, that
    \begin{align} \label{one}
        \overline{\phi_{\bar s, \cA, \psi}(m)} &=
            \frac{b(m)}{m^s}
            \sum_{\pdiv{N}{M}|e|N}
                \frac{e}{N}
                \frac{\Gamma(\frac{k-\ell}{2} + s) L^{(e)}(\epsilon_K, 2s)}{\Gamma(\frac{\ell + k}{2} - s) (2 \pi)^{2s} \Kchar(e) e^{1-2s}} \\ \label{two}
                &
            \qquad \qquad + 2 \pi i^{-k}
            \sum_{a | \pdiv{N}{M}}
                \mu_{\mathrm{Mob}}\left(\frac{\pdiv{N}{M}}{a}\right)
                \frac{a \ndiv{N}{M}}{N}
            T_{m, a \ndiv{N}{M}}(s).
    \end{align}
    In order to obtain the first term \eqref{first}, consider the sum
    \begin{align*}
        \sum_{\pdiv{N}{M}|e|N}
            \frac{e}{N}
            \frac{L^{(e)}(\epsilon_K, 2s)}{\Kchar(e)e^{1-2s}} =
        \Kchar(\pdiv{N}{M})
        \pdiv{N}{M}^{2s - 1}
        \sum_{e|\ndiv{N}{M}}
            \frac{e}{\ndiv{N}{M}}
            \frac{L^{(eM)}(\epsilon_K, 2s)}{\Kchar(e)e^{1-2s}}.
    \end{align*}
    Here we used the fact that $\epsilon_K$ is quadratic and that the prime divisors of $M$ and $N_{[M]}$ are the same.
    In what follows, we will use the fact that for any Dirichlet character $\epsilon$ and integer $e$ with $(e, M) = 1$,
\begin{equation}\label{eq:restricted_to_dirichlet_L_function}
        L^{(eM)}(\epsilon_K, 2s)
        = L^{(M)}(\epsilon_K, 2s)
            \prod_{p|e}
            \left( 1 - \frac{\epsilon_K(p)}{p^{2s}} \right).
    \end{equation}
    Moreover, we have
    \begin{align*}\label{eq:rw_fchar_sum_prod}
        \sum_{e|\ndiv{N}{M}}
            \Kchar(e)
            e^{2s}
            \prod_{p|e}
            \left( 1 - \frac{\Kchar(p)}{p^{2s}} \right)
        &=   \sum_{e|\ndiv{N}{M}}
            \Kchar(e)
            e^{2s}
            \sum_{d|e}
            \mu_{\mathrm{Mob}}(d)
            \Kchar(d)
            d^{-2s} \\
        &= \sum_{d|\ndiv{N}{M}}
            \mu_{\mathrm{Mob}}(d)
            \sum_{e|\ndiv{N}{M}, d|e}
            \Kchar(\tfrac{e}{d})
            \left(\frac{e}{d}\right)^{2s} \\
        &= \sum_{d|\ndiv{N}{M}}
            \mu_{\mathrm{Mob}}(d)
            \sum_{e|\frac{\ndiv{N}{M}}{d}}
            \Kchar(e)
            e^{2s} \\
        &= \sum_{e|\ndiv{N}{M}}
            \Kchar(e)
            e^{2s}
            \sum_{d|\frac{\ndiv{N}{M}}{e}}
            \mu_{\mathrm{Mob}}(d) \\
        &= \Kchar(\ndiv{N}{M}) (\ndiv{N}{M})^{2s}.
    \end{align*}
    It follows that
    \begin{multline*}
        \sum_{e|\ndiv{N}{M}}
            \frac{e}{\ndiv{N}{M}}
            \frac{L^{(eM)}(\epsilon_K, 2s)}{\Kchar(e)e^{1-2s}}
    \overset{\eqref{eq:restricted_to_dirichlet_L_function}}{=}
        \frac{L^{(M)}(\Kchar, 2s)}{\ndiv{N}{M}}
            \sum_{e|\ndiv{N}{M}}
            \Kchar(e)
            e^{2s}
            \prod_{p|e}
            \left( 1 - \frac{\Kchar(p)}{p^{2s}} \right) \\
        =
        \Kchar(\ndiv{N}{M}) L^{(M)}(\Kchar, 2s) (\ndiv{N}{M})^{2s - 1}.
    \end{multline*}
    This allows us to obtain the first term \eqref{first} from \eqref{one}:
    \begin{multline*}
        \frac{b(m)}{m^s}
        \frac{
            \Gamma(\frac{k - \ell}{2} + s)
        }{
            \Gamma(\frac{k + \ell}{2} - s)
            (2\pi)^{2s}
        }
        \sum_{\pdiv{N}{M}|e|N}
        \frac{e}{N}
        \frac{L^{(e)}(\epsilon_K, 2s)}{\Kchar(e)e^{1-2s}}
        = \frac{b(m)}{m^s}
            \Kchar(N)
            L^{(M)}(\Kchar, 2s)
            N^{2s - 1}
            \frac{
                \Gamma(\frac{k - \ell}{2} + s)
            }{
                \Gamma(\frac{k + \ell}{2} - s)
                (2\pi)^{2s}
            } \\
            =i^{k - \ell + 1}
            \frac{b(m)}{m^s}
            \Kchar(-N)
            L^{(M)}(\Kchar, 2s)
            \frac{N^{2s - 1}}{(2\pi)^{2s}}
            \frac{
                \Gamma(\frac{1}{2} - s)
                \Gamma(\frac{1}{2} + s)
            }{
                \Gamma(\frac{\ell - k}{2} + 1 - s)
                \Gamma(\frac{k + \ell}{2} - s)
            }.
    \end{multline*}
    Here we used that $\Kchar(-1) = -1$, and we used the following equality, which follows from the reflection formula for $\Gamma(s)$:
    \begin{equation*}
        \Gamma\left( \frac{k - \ell}{2} + s \right)
        \Gamma\left( \frac{\ell - k}{2} + 1 - s \right)
    =
    \frac{
    (-1)^{\frac{k - \ell - 1}{2}}\pi}{\cos(\pi s)}
    =   
        (-1)^{-\ell}
        i^{k + \ell - 1}
        \Gamma\left( \frac{1}{2} - s \right)
        \Gamma\left( \frac{1}{2} + s \right).
    \end{equation*}

    We now consider the second term \eqref{two} in the expression for $\overline{\phi_{\bar s, \cA, \psi}(m)}$, namely
    \begin{equation*}
        2 \pi i^{-k}
            \sum_{a | \pdiv{N}{M}}
                \mu_{\mathrm{Mob}}\left(\frac{\pdiv{N}{M}}{a}\right)
                \frac{a \ndiv{N}{M}}{N}
            T_{m, a \ndiv{N}{M}}(s).
    \end{equation*}
    Recall that for all $e\mid N$ and $\delta \mid D$, 
\begin{equation}\label{def_eq:Td_me_spec} 
    T^\delta_{m, e}(s) =
    \frac{\delta^{\frac{1}{2} - s} i^\ell}{2 \pi}
    \epsilon(\delta)
    \sum_{n = 0}^\infty
        b^\delta(n)
        S^\delta_e(s, m\delta - n)
        \tilde{V}_s(n, \delta m),
\end{equation}
with (compare with \eqref{eq:Sdelta})
\begin{equation}\label{def_eq:S_delta_e_specific}
        S^\delta_e(s, B) = \begin{cases}
        \frac{\tau(\Kchar_{\delta'}) \hat{\epsilon}_{K, \delta \cdot \delta'}(B)}
            {\delta'^{2s}\pdiv{B}{\delta'}^{2s-1} \Kchar_{\delta}(M)}
        \ssum{d | \tfrac{B}{e} \\ (d, D)  = 1}
        \Kchar(d)
        d^{1 - 2s}
            & \text{if }
                B \neq 0,\
                e|B, \\
        L(\Kchar, 2s - 1)
            & \text{if }
            B = 0,\
            \delta = D, \\
        0 & \text{otherwise,}
        \end{cases}
    \end{equation}
and
\begin{equation*}
    \tilde{V}_s(n, m) = \begin{cases}
        \Gamma(\ell)^{-1} m^{s - \frac{\ell + 1}{2}}
        & \text{if } n = 0, \\
        \tilde{I}_s \left( \frac{m}{n} \right)
        n^{s - 1} & \text{if } n > 0.
    \end{cases}
\end{equation*}
    For a divisor $a \mid \pdiv{N}{M}$, using \eqref{def_eq:Td_me_spec} we thus have
    \begin{equation}\label{eq:T_m_N}
        T_{m, a\ndiv{N}{M}}(s) = \sum_{\delta | D} T^\delta_{m, a\ndiv{N}{M}} = \sum_{\delta | D}
        \frac{\delta^{\frac{1}{2} - s} i^\ell}{2 \pi}
    \epsilon(\delta)
    \sum_{n = 0}^\infty
        b^\delta(n)
        S^\delta_{a\ndiv{N}{M}}(s, m\delta - n)
        \tilde{V}_s(n, \delta m).
    \end{equation}    
    In order to obtain the second \eqref{second} and third \eqref{third} terms of $\phi_{\bar s, \cA, \psi}(m)$, we consider the summands for $n \geq 1$ in the above series:
    \begin{equation*}
        \sum_{\delta | D}
        \frac{\delta^{\frac{1}{2} - s} i^\ell}{2 \pi} \fchar(\delta) 
        \sum_{n = 1}^\infty
            \frac{b^{\delta}(n)}{n^{1 - s}}
            S^{\delta}_{a\ndiv{N}{M}}(s, m \delta - n)
            \tilde{I}_s \left( \frac{\delta m}{n} \right).
    \end{equation*}
    After multiplying by $2 \pi i^{-k}$ and substituting $n \mapsto \frac{n}{\delta'}$, this becomes equal to
    \begin{equation*}
        i^{\ell - k}
        \sum_{\delta | D}
            D^{\frac{1}{2} - s}
            \fchar(\delta)
            \ssum{n = 1  \\ \delta'|n}^\infty
            \frac{b^{\delta}(\frac{n}{\delta'})}{n^{1 - s}}
            \sqrt{\delta'}
            S^{\delta}_{a\ndiv{N}{M}} \left(s, \frac{mD - n}{\delta'} \right)
            \tilde{I}_s \left( \frac{mD}{n} \right).
    \end{equation*}
    By \Cref{def_eq:S_delta_e_specific}, the term corresponding to some $n \geq 1$ is only non-zero if one of the following two conditions are satisfied:
    \begin{enumerate}
        \item $n\neq mD$ and $a \ndiv{N}{M} \mid \frac{mD - n}{\delta'}$ (i.e., $a \ndiv{N}{M} \mid mD - n$ since $\gcd(a \ndiv{N}{M}, \delta')=1$);
        \item $n=mD$ and $\delta=D$.
    \end{enumerate}
    Moreover, using \Cref{prop:theta_series_coefficient_properties} (with the corresponding property above each equality sign below), we know that
    \begin{equation*}
        b^\delta(\tfrac{n}{\delta'})
    \overset{\eqref{prop:theta_series_coefficient_properties_ak}}{=}
            C_1(\delta)
            b(\tfrac{n}{\delta'} \delta)
    \overset{\eqref{prop:theta_series_coefficient_properties_square}}{=}
        C_2(\delta)
            b(nD)
    \overset{\eqref{prop:theta_series_coefficient_properties_D}}{=}
            C_3(\delta)
            b(n),
    \end{equation*}
    with constants
    \begin{align*}
        C_1(\delta) & =
            \Kchar_{\delta'}(\delta M)
            \chi_{\delta\cdot \delta'}(\cA)
            \kappa(\delta)^{-1}, \\
        C_2(\delta) & = \chi(\delta')^{-1}  C_1(\delta), \\
        C_3(\delta) & = \chi(\sqrt{-D})  (-1)^{\frac{\ell - 1}{2}}  C_2(\delta)=i^{\ell-1}\chi(\sqrt{-D}) \chi(\delta')^{-1} \Kchar_{\delta'}(\delta M)
            \chi_{\delta\cdot \delta'}(\cA)
            \kappa(\delta)^{-1}.
    \end{align*}
Note that 
\begin{equation}\label{eq:C3D}
    C_3(D)=
            -i^\ell \chi_{D\cdot 1}(\cA)
             \chi(\sqrt{-D})=-i^\ell
             \chi(\sqrt{-D}),
\end{equation}
where we used the fact that $\chi_{D\cdot 1}(\cA)=1$ \cite[p. 268]{Gross1986:Heegner}. 
We obtain
\begin{multline} \label{eqa}
        i^{\ell - k}
        \sum_{\delta | D}
            D^{\frac{1}{2} - s}
            \fchar(\delta)
            \ssum{n = 1  \\ \delta'|n}^\infty
            \frac{b^{\delta}(\frac{n}{\delta'})}{n^{1 - s}}
            \sqrt{\delta'}
            S^{\delta}_{a\ndiv{N}{M}} \left(s, \frac{mD - n}{\delta'} \right)
            \tilde{I}_s \left( \frac{mD}{n} \right) \\ 
            = 
            i^{\ell - k} 
        \sum_{\delta | D} C_3(\delta)
            D^{\frac{1}{2} - s}
            \fchar(\delta)
            \ssum{n \geq 1, \delta'|n  \\ a \ndiv{N}{M} \mid mD - n\neq 0}
            \frac{b(n)}{n^{1 - s}}
            \sqrt{\delta'}
            S^{\delta}_{a\ndiv{N}{M}} \left(s, \frac{mD - n}{\delta'} \right)
            \tilde{I}_s \left( \frac{mD}{n} \right) \\
            + i^{\ell - k} C_3(D) L(\Kchar, 2s-1)
            D^{\frac{1}{2} - s}
            \fchar(D)
            \frac{b(mD)}{(mD)^{1 - s}}
            \tilde{I}_s \left( 1 \right).
    \end{multline}
    Using \cref{prop:theta_series_coefficient_properties} \eqref{prop:theta_series_coefficient_properties_D} and \eqref{eq:C3D}, the last term is equal to 
    \begin{multline*}
        i^{\ell - k} i^{\ell-1} \chi(\sqrt{-D}) C_3(D) L(\Kchar, 2s-1)
            D^{\frac{1}{2} - s}
            \fchar(D)
            \frac{b(m)}{(mD)^{1 - s}}
            \tilde{I}_s \left( 1 \right) \\
            =
             \chi(-D)(-1)^{\ell-1} i^{\ell - k-1}  L(\Kchar, 2s-1)
            D^{\frac{1}{2} - s}
            \fchar(D)
            \frac{b(m)}{(mD)^{1 - s}}
            \tilde{I}_s \left( 1 \right).
    \end{multline*}
    By \cref{prop:completed_mellin_barnes_values}, we have 
    \[
    \tilde{I}_s \left( 1 \right)=\frac{\Gamma(2s-1)}{\Gamma\left( \frac{\ell-k}{2} + s \right)\Gamma\left( \frac{\ell+k}{2} + s -1 \right)}.
    \]
    Moreover, $1=\psi(-1)=\chi(-1)(-1)^{\ell-1}$, and $\chi(D)=\epsilon_{\psi}(D)=\epsilon(D)^{-1}$. We thus arrive at the expression
    \[
            \frac{i^{\ell - k-1}}{\sqrt{D}}  L(\Kchar, 2s-1)
            \frac{b(m)}{m^{1 - s}}
            \frac{\Gamma(2s-1)}{\Gamma\left( \frac{\ell-k}{2} + s \right)\Gamma\left( \frac{\ell+k}{2} + s -1 \right)}.
    \]
    The functional equation for $L(\epsilon_K,s)$ \cite[Theorem VII.2.8]{Neukirch1999:Algebraic} implies that 
    \[
    L(\Kchar, 2s-1)=\frac{(2\pi)^{2s-1}}{\pi} D^{\frac{1}{2}-2s+1}\sin\left( \pi s \right) \Gamma(2-2s) L(\epsilon_K, 2-2s).
    \]
    We thus obtain
    \[
            \frac{i^{\ell - k-1}}{\sqrt{D}}  \frac{(2\pi)^{2s-1}}{\pi} D^{\frac{1}{2}-2s+1}\sin\left( \pi s \right) \Gamma(2-2s) L(\epsilon_K, 2-2s)
            \frac{b(m)}{m^{1 - s}}
            \frac{\Gamma(2s-1)}{\Gamma\left( \frac{\ell-k}{2} + s \right)\Gamma\left( \frac{\ell+k}{2} + s -1 \right)}.
    \]
    We use the equality
    \begin{equation*}
        2 \sin(\pi s) \Gamma(2 - 2s) \Gamma(2s - 1) =
        \frac{-2\pi \sin(\pi s)}{\sin(2\pi s)} =
        \frac{-\pi}{\cos(\pi s)} =
        \Gamma(s - \tfrac{1}{2}) \Gamma(\tfrac{3}{2} - s),
    \end{equation*}
    which follows from the reflection formula for $\Gamma(s)$,
    to rewrite the last expression as
\[
            i^{\ell - k-1} L(\epsilon_K, 2-2s) \frac{D^{1-2s}}{(2\pi)^{2-2s}} 
            \frac{b(m)}{m^{1 - s}}
            \frac{\Gamma(s - \tfrac{1}{2}) \Gamma(\tfrac{3}{2} - s)}{\Gamma\left( \frac{\ell-k}{2} + s \right)\Gamma\left( \frac{\ell+k}{2} -1 + s \right)}.
    \]
    Finally, the desired second term \eqref{second} is obtained by taking the appropriate sum in \eqref{two} over divisors of $N_{[M]}$:
    \begin{align*}
         \sum_{a | \pdiv{N}{M}} &
                \mu_{\mathrm{Mob}}\left(\frac{\pdiv{N}{M}}{a}\right)
                \frac{a \ndiv{N}{M}}{N}
            i^{\ell - k-1} L(\epsilon_K, 2-2s) \frac{D^{1-2s}}{(2\pi)^{2-2s}} 
            \frac{b(m)}{m^{1 - s}}
            \frac{\Gamma(s - \tfrac{1}{2}) \Gamma(\tfrac{3}{2} - s)}{\Gamma\left( \frac{\ell-k}{2} + s \right)\Gamma\left( \frac{\ell+k}{2} -1 + s \right)} \\
            &=
            i^{\ell - k-1} L(\epsilon_K, 2-2s) \frac{D^{1-2s}}{(2\pi)^{2-2s}} 
            \frac{b(m)}{m^{1 - s}}
            \frac{\Gamma(s - \tfrac{1}{2}) \Gamma(\tfrac{3}{2} - s)}{\Gamma\left( \frac{\ell-k}{2} + s \right)\Gamma\left( \frac{\ell+k}{2} -1 + s \right)} \sum_{a | \pdiv{N}{M}}
                \mu_{\mathrm{Mob}}\left(\frac{\pdiv{N}{M}}{a}\right)
                \frac{a}{N_{[M]}} \\
            &=i^{k - \ell + 1} \frac{\varphi(M)}{M} L(\epsilon_K, 2-2s) \frac{D^{1-2s}}{(2\pi)^{2-2s}} 
            \frac{b(m)}{m^{1 - s}}
            \frac{\Gamma(s - \tfrac{1}{2}) \Gamma(\tfrac{3}{2} - s)}{\Gamma\left( \frac{\ell-k}{2} + s \right)\Gamma\left( \frac{\ell+k}{2} -1 + s \right)}.
    \end{align*}

    The desired third term \eqref{third} is obtained by taking the appropriate sum in \eqref{two} over divisors of $N_{[M]}$ of the first term in \eqref{eqa}: 
    \begin{multline}\label{prethird}
    \sum_{a | \pdiv{N}{M}}
                \mu_{\mathrm{Mob}}\left(\frac{\pdiv{N}{M}}{a}\right)
                \frac{a}{N_{[M]}}
    i^{\ell - k} 
        \sum_{\delta | D} C_3(\delta)
            D^{\frac{1}{2} - s}
            \fchar(\delta) \\
            \cdot \ssum{n \geq 1, \delta'|n  \\ a \ndiv{N}{M} \mid mD - n\neq 0}
            \frac{b(n)}{n^{1 - s}}
            \sqrt{\delta'}
            S^{\delta}_{a\ndiv{N}{M}} \left(s, \frac{mD - n}{\delta'} \right)
            \tilde{I}_s \left( \frac{mD}{n} \right).
    \end{multline}
    We rearrange the sums to get
    \begin{multline*}
        i^{\ell - k} D^{\frac{1}{2} - s}
    \sum_{a | \pdiv{N}{M}}
                \mu_{\mathrm{Mob}}\left(\frac{\pdiv{N}{M}}{a}\right)
                \frac{a}{N_{[M]}} \\
                \cdot
            \ssum{n \geq 1  \\ a \ndiv{N}{M} \mid mD - n\neq 0}
            \frac{b(n)}{n^{1 - s}}
            \sum_{\delta' | (D,n)} C_3(\delta)
            \fchar(\delta) \sqrt{\delta'}
            S^{\delta}_{a\ndiv{N}{M}} \left(s, \frac{mD - n}{\delta'} \right)
            \tilde{I}_s \left( \frac{mD}{n} \right).
    \end{multline*}
    Define, for $a\mid N_{[M]}$,
    \[
    \sigma_{s, \cA, a}^*(n):=\sum_{\delta' | (D,n)} \kappa(\delta')\Kchar_{\delta'}(\delta) \chi_{\delta\cdot \delta'}(\cA) \sqrt{\delta'}
            S^{\delta}_{a\ndiv{N}{M}} \left(s, \frac{mD - n}{\delta'} \right)
            \Kchar_{\delta'}( M).
    \]
    Using the equality
    \begin{equation*}
    \kappa(\delta)^{-1}=-i\kappa(\delta'),
\end{equation*}
along with \eqref{prop:theta_series_coefficient_properties_D}, and $\epsilon(\delta)=\epsilon_\psi(\delta)^{-1}=\chi(\delta)^{-1}$, we see that the expression \eqref{prethird} becomes
\[
     \frac{i^{- k}D^{\frac{1}{2} - s}}{\chi(\sqrt{-D})}  
    \sum_{a | \pdiv{N}{M}}
                \mu_{\mathrm{Mob}}\left(\frac{\pdiv{N}{M}}{a}\right)
                \frac{a}{N_{[M]}}
            \ssum{n \geq 1  \\ a \ndiv{N}{M} \mid mD - n\neq 0}
            \frac{b(n)}{n^{1 - s}}
            \sigma_{s, \cA, a}^*(n)
            \tilde{I}_s \left( \frac{mD}{n} \right).
    \]
Swapping the sums yields the expression
\begin{equation*}
     \frac{i^{- k}D^{\frac{1}{2} - s}}{\chi(\sqrt{-D})}  
    \ssum{n \geq 1 \\ \ndiv{N}{M}|mD - n \neq 0}
    \frac{b(n)}{n^{1 - s}}
    \tilde{I}_s \left( \frac{mD}{n} \right)
    \sum_{a | \gcd(\pdiv{N}{M}, \frac{mD - n}{\ndiv{N}{M}})}
        \mu_{\mathrm{Mob}}\left(\frac{\pdiv{N}{M}}{a}\right)
        \frac{a}{N_{[M]}}
        \sigma_{s, \cA, a}^*(n).
\end{equation*}

Write $t = \frac{mD - n}{\ndiv{N}{M}}$ so that $\frac{mD - n}{\delta'} = \frac{\ndiv{N}{M}t}{\delta'}$.
By \eqref{def_eq:S_delta_e_specific}, for $\delta' | \gcd(D, n)$, we have
\begin{equation*}
    S^\delta_{a \ndiv{N}{M}}(s, \tfrac{t\ndiv{N}{M}}{\delta'}) = \frac{\tau(\Kchar_{\delta'}) \hat{\epsilon}_{K, \delta \cdot \delta'}\left(\frac{\ndiv{N}{M}t}{\delta'}\right)}
            {\delta'^{2s}\pdiv{\left(\frac{\ndiv{N}{M}t}{\delta'}\right)}{\delta'}^{2s-1} \Kchar_{\delta}(M)}
        \ssum{d | \tfrac{\left(\frac{\ndiv{N}{M}t}{\delta'}\right)}{a \ndiv{N}{M}} \\ (d, D)  = 1}
        \Kchar(d)
        d^{1 - 2s}.
\end{equation*}
Using the fact that $\tau(\Kchar_{\delta'}) = \kappa(\delta') \sqrt{\delta'}$ (\cite[Lemma 4.8.1]{Miyake2006:ModularForms}), this simplifies to the expression
\begin{equation*}
    S^\delta_{a \ndiv{N}{M}}(s, \tfrac{t\ndiv{N}{M}}{\delta'}) = \frac{\kappa(\delta') \sqrt{\delta'}}
            {\delta'^{2s}(\pdiv{t}{\delta'}/\delta')^{2s-1}}
        \Kchar_{\delta}(M) 
        \hat{\epsilon}_{K, \delta \cdot \delta'}(\ndiv{N}{M}t\delta')
        \ssum{d | \tfrac{t}{a} \\ (d, D)  = 1}
        \Kchar(d)
        d^{1 - 2s}.
\end{equation*}
We thus see that
\begin{align*}
    &\sum_{a | \gcd(\pdiv{N}{M}, t)}
        \mu_{\mathrm{Mob}}\left(\frac{\pdiv{N}{M}}{a}\right)
        \frac{a}{N_{[M]}}
        \sigma_{s, \cA, a}^*(n) \\
        &=
        \sum_{a | \gcd(\pdiv{N}{M}, t)}
        \mu_{\mathrm{Mob}}\left(\frac{\pdiv{N}{M}}{a}\right)
        \frac{a}{N_{[M]}}
        \sum_{\delta' | (D,n)} \kappa(\delta')\Kchar_{\delta'}(\delta) \chi_{\delta\cdot \delta'}(\cA) \sqrt{\delta'}
            S^{\delta}_{a\ndiv{N}{M}} \left(s, \frac{mD - n}{\delta'} \right)
            \Kchar_{\delta'}(M) \\
        &= \sum_{a | \gcd(\pdiv{N}{M}, t)}
        \mu_{\mathrm{Mob}}\left(\frac{\pdiv{N}{M}}{a}\right)
        \frac{a}{N_{[M]}}
        \sum_{\delta' | (D,t)}
        \hat{\epsilon}_{K, \delta \cdot \delta'}(-\ndiv{N}{M}t)
        \chi_{\delta\cdot \delta'}(\cA) 
        \pdiv{t}{\delta'}^{1 - 2s}
        \ssum{d | \tfrac{t}{a} \\ (d, D)  = 1}
        \Kchar(d)
        d^{1 - 2s},
\end{align*}
where we used the equalities:
\[
\begin{cases}
    \Kchar_{\delta}(M) \Kchar_{\delta'}(M)=\Kchar(M)=1, & \\
    \Kchar_{\delta'}(\delta) \hat{\epsilon}_{K, \delta \cdot \delta'}(\delta') = \hat{\epsilon}_{K, \delta \cdot \delta'}(D) = 1, & \text{ see \cref{def:hateps}}.
\end{cases}
\]
We swap sums to arrive at
\begin{align*}
    &\sum_{a | \gcd(\pdiv{N}{M}, t)}
        \mu_{\mathrm{Mob}}\left(\frac{\pdiv{N}{M}}{a}\right)
        \frac{a}{N_{[M]}}
        \sigma_{s, \cA, a}^*(n) \\
        &= \sum_{\delta' | (D,t)} \hat{\epsilon}_{K, \delta \cdot \delta'}(-\ndiv{N}{M}t)
        \chi_{\delta\cdot \delta'}(\cA) 
        \pdiv{t}{\delta'}^{1 - 2s}
        \sum_{a | \gcd(\pdiv{N}{M}, t)}
        \mu_{\mathrm{Mob}}\left(\frac{\pdiv{N}{M}}{a}\right)
        \frac{a}{N_{[M]}}
        \ssum{d | \tfrac{t}{a} \\ (d, D)  = 1}
        \Kchar(d)
        d^{1 - 2s}.
\end{align*}
We continue by further swapping sums:
\begin{align*}
    \sum_{a | \gcd(\pdiv{N}{M}, t)}
        \mu_{\mathrm{Mob}}\left(\frac{\pdiv{N}{M}}{a}\right)
        \frac{a}{N_{[M]}}
        \ssum{d | \tfrac{t}{a} \\ (d, D)  = 1}
        \Kchar(d)
        d^{1 - 2s}=
    \sum_{d | t}
        \Kchar(d)
        d^{1 - 2s}
        \sum_{a | \gcd(\pdiv{N}{M}, t/d)}
        \mu_{\mathrm{Mob}}\left(\frac{\pdiv{N}{M}}{a}\right)
        \frac{a}{N_{[M]}}.
\end{align*}
In conclusion, we have obtained
\begin{align*}
    &\sum_{a | \gcd(\pdiv{N}{M}, t)}
        \mu_{\mathrm{Mob}}\left(\frac{\pdiv{N}{M}}{a}\right)
        \frac{a}{N_{[M]}}
        \sigma_{s, \cA, a}^*(n) \\
        &= \sum_{\delta' | (D,t)} \hat{\epsilon}_{K, \delta \cdot \delta'}(-\ndiv{N}{M}t)
        \chi_{\delta\cdot \delta'}(\cA) 
        \pdiv{t}{\delta'}^{1 - 2s}
        \sum_{d | t}
        \kappa(t,d)
        \Kchar(d)
        d^{1 - 2s} \\
        & = \sigma_{s,\cA}(t).
\end{align*}
We have arrived at the desired expression for the third term \eqref{third}, namely
\begin{equation*}
     \frac{i^{- k}D^{\frac{1}{2} - s}}{\chi(\sqrt{-D})}  
    \ssum{n \geq 1 \\ \ndiv{N}{M}|mD - n \neq 0}
    \frac{b(n)}{n^{1 - s}}
    \sigma_{s,\cA}\left(\frac{mD - n}{\ndiv{N}{M}}\right)
    \tilde{I}_s \left( \frac{mD}{n} \right).
\end{equation*}

The fourth term \eqref{fourth} is obtained by considering the summands for $n = 0$ occurring in \eqref{eq:T_m_N}, namely it is equal to 
\begin{multline}\label{funfun}
    2 \pi i^{-k}
            \sum_{a | \pdiv{N}{M}}
                \mu_{\mathrm{Mob}}\left(\frac{\pdiv{N}{M}}{a}\right)
                \frac{a \ndiv{N}{M}}{N}\sum_{\delta | D}
        \frac{\delta^{\frac{1}{2} - s} i^\ell}{2 \pi}
    \epsilon(\delta)
        b^\delta(0)
        S^\delta_{a\ndiv{N}{M}}(s, m\delta)
        \tilde{V}_s(0, \delta m) \\
        = 2 \pi i^{-k}
            \sum_{a | \pdiv{N}{M}}
                \mu_{\mathrm{Mob}}\left(\frac{\pdiv{N}{M}}{a}\right)
                \frac{a \ndiv{N}{M}}{N}\sum_{\delta | D}
        \frac{\delta^{\frac{1}{2} - s} i^\ell}{2 \pi \Gamma(\ell)}
    \epsilon(\delta)
        b^\delta(0)
        S^\delta_{a\ndiv{N}{M}}(s, m\delta)
        (\delta m)^{s - \frac{\ell + 1}{2}}.
\end{multline}
This term is only non-zero when $\ell=1$ and $\fm=1$ by \eqref{prop:theta_series_coefficient_properties_ak_const} and \cref{def:theta}, so we now restrict to this setting. In particular, $M=1$, so \eqref{funfun} simplifies to
\[
2 \pi i^{-k}
            \sum_{\delta | D}
        \frac{\delta^{\frac{1}{2} - s} i^\ell}{2 \pi \Gamma(\ell)}
    \epsilon(\delta)
        b^\delta(0)
        S^\delta_{N}(s, m\delta)
        (\delta m)^{s - \frac{\ell + 1}{2}}.
\]
Moreover, $S^\delta_{N}(s, m\delta)$ is non-zero only if $N\mid m\delta$ by \eqref{def_eq:S_delta_e_specific}, in which case
\[
S^\delta_{N}(s, m\delta)=\frac{\sqrt{\delta'}\kappa(\delta')  \hat{\epsilon}_{K, \delta \cdot \delta'}(m\delta)}
            {\delta'^{2s}m_{[\delta']}^{2s-1}}
        \ssum{d | \tfrac{m\delta}{N} \\ (d, D)  = 1}
        \Kchar(d)
        d^{1 - 2s},
\]
where we again used $\tau(\Kchar_{\delta'}) = \kappa(\delta') \sqrt{\delta'}$.
Coupled with \cref{prop:theta_series_coefficient_properties} \eqref{prop:theta_series_coefficient_properties_ak_const}
\[
b^\delta(0)=\kappa(\delta)^{-1}
                \Kchar_{\delta'}(\delta)
                \chi_{\delta\cdot \delta'}(\cA)
            b(0),
\]
we see that \eqref{funfun} is equal to 
\[
i^{\ell-k}
            \sum_{\delta | D}
        \frac{\delta^{\frac{1}{2} - s}}{\Gamma(\ell)}
    \epsilon(\delta) b(0)
        \kappa(\delta)^{-1}
                \Kchar_{\delta'}(\delta)
                \chi_{\delta\cdot \delta'}(\cA)(m\delta)^{s - \frac{\ell + 1}{2}}
        \frac{\sqrt{\delta'}\kappa(\delta')  \hat{\epsilon}_{K, \delta \cdot \delta'}(m\delta)}
            {\delta'^{2s}m_{[\delta']}^{2s-1}}
        \ssum{d | \tfrac{m\delta}{N} \\ (d, D)  = 1}
        \Kchar(d)
        d^{1 - 2s}.
\]
The condition $\epsilon=\epsilon_\psi^{-1}$ forces $\epsilon=1$ in our current setting ($M=1$), so \eqref{funfun} reduces to
\[
i^{\ell-k}
            \sum_{\delta | D}
        \frac{\delta^{\frac{1}{2} - s}}{\Gamma(\ell)}
    b(0) 
        \kappa(\delta)^{-1}
                \Kchar_{\delta'}(\delta)
                \chi_{\delta\cdot \delta'}(\cA)(m\delta)^{s - \frac{\ell + 1}{2}}
        \frac{\sqrt{\delta'}\kappa(\delta')  \hat{\epsilon}_{K, \delta \cdot \delta'}(m\delta)}
            {\delta'^{2s}m_{[\delta']}^{2s-1}}
        \ssum{d | \tfrac{m\delta}{N} \\ (d, D)  = 1}
        \Kchar(d)
        d^{1 - 2s},
\]
which gives the desired fourth term \eqref{fourth} since $\kappa(t,d)=1$ when $M=1$.

    We have now shown the theorem for $1 < \Re(s) < \frac{k-1}{2}$.
    In the wider range $\frac{3 - k}{2} < \Re(s) < \frac{k-1}{2}$, we appeal to the uniqueness of a meromorphic extension.
    It is clear that the first \eqref{first}, second \eqref{second} and fourth \eqref{fourth} terms admit meromorphic extensions to the whole complex plane.
    For the third term \eqref{third}, we first consider $\frac{1}{2} \leq \Re(s) < \frac{k-1}{2}$.
    In that case, we have the bounds $b(n) = O(n^\varepsilon)$, $\tilde{I}_s \left( \frac{mD}{n} \right) = O(n^{\frac{1-k}{2}})$ and $\Js_{s, \cA}(n) = O(n^\varepsilon)$ as $n \to \infty$.
    It follows that the summand of the third term \eqref{third} satisfies the bound $O(n^{s + \epsilon - \frac{k+1}{2}})$ as $n \to \infty$, for any $\varepsilon > 0$.
    In particular, we see that the third term \eqref{third} converges absolutely and uniformly on compact subsets of $\{ s \in \C \mid \frac{1}{2} \leq \Re(s) < \frac{k-1}{2} \}$ (excluding obvious poles of the summand).
    Now consider the range $\frac{3-k}{2} < \Re(s) \leq \frac{1}{2}$.
    In that case we have the same bounds for $b(n)$ and $\tilde{I}_s \left(\frac{mD}{n}\right)$.
    For $\Js_{s, \cA}(n)$, we have the bound $\Js_{s, \cA}(n) = O(n^{1 - 2s + \varepsilon})$ as $n \to \infty$ (due to the fact that $d\mid n$ must be coprime to $D$ as otherwise $\epsilon_K(D)=0$ and thus, if $\delta'\mid (D,n)$, then $dn_{[\delta']} \mid n$).
    We see that the summand is bounded by $O(n^{\varepsilon + \frac{1-k}{2} - s})$ as $n \to \infty$, for any $\varepsilon > 0$.
    It follows that the sum converges absolutely and uniformly on compact subsets of $\{ s \in \C \mid \frac{3-k}{2} < \Re(s) \leq \frac{1}{2} \}$ (once again, excluding obvious poles of the summand).
    We see that the third term \eqref{third} is meromorphic on both regions and as they overlap on the line $\Re(s) = \frac{1}{2}$, we conclude that the third term \eqref{third} defines a meromorphic function on $\frac{3-k}{2} < \Re(s) < \frac{k-1}{2}$.
    This concludes the proof.
\end{proof}

The following lemma can be used to obtain an alternative expression for $\kappa(t,d)$:

\begin{lemma}\label{lem:mobius}
    Let $N\geq 1$ and $t$ be integers, and let $N_t:=\frac{N}{\gcd(N,t)}$. Then 
    \[
    \sum_{a\mid \gcd(N,t)} \mu_{\mathrm{Mob}}\left( \frac{N}{a} \right)\frac{a}{N}=\frac{\mu_{\mathrm{Mob}}\left( N_t \right)}{N_t} \frac{\phi\left( \gcd(N,t)^{[N_t]} \right)}{\gcd(N,t)^{[N_t]}}=\frac{\mu_{\mathrm{Mob}}(N_t)\phi\left( \gcd(N,t)^{[N_t]} \right) \gcd(N,t)_{[N_t]}}{N}.
    \]
    In particular, the sum is trivial if $N_t$ is not square-free. In the case where $N$ is square-free, we have the simpler formula
    \[
    \sum_{a\mid \gcd(N,t)} \mu_{\mathrm{Mob}}\left( \frac{N}{a} \right)\frac{a}{N}=\frac{\mu_{\mathrm{Mob}}(N_t)}{N}\phi\left( \frac{N}{N_t} \right)=\frac{\mu_{\mathrm{Mob}}(N_t)}{\phi(N_t)}\frac{\phi\left( N \right)}{N}.
    \]
\end{lemma}

\begin{proof}
    We begin by making the change of variables $b=N/a$ to arrive at 
    \[
    \sum_{a\mid \gcd(N,t)} \mu_{\mathrm{Mob}}\left( \frac{N}{a} \right)\frac{a}{N}=\sum_{N_t \mid b \mid N} \frac{\mu_{\mathrm{Mob}}\left( b \right)}{b}.
    \]
    We then perform the change of variables $b=cN_t$ to arrive at
    \[
    \sum_{a\mid \gcd(N,t)} \mu_{\mathrm{Mob}}\left( \frac{N}{a} \right)\frac{a}{N}=\sum_{ c \mid \gcd(N,t)} \frac{\mu_{\mathrm{Mob}}\left( cN_t \right)}{cN_t}.
    \]
    Note that if $\gcd(c,N_t)\neq 1$, then $\mu_{\mathrm{Mob}}\left( cN_t \right)=0$ and, on the other hand, if $\gcd(c,N_t)= 1$, then $\mu_{\mathrm{Mob}}\left( cN_t \right)=\mu_{\mathrm{Mob}}(N_t)\mu_{\mathrm{Mob}}(c)$. We deduce that 
    \begin{multline*}
        \sum_{a\mid \gcd(N,t)} \mu_{\mathrm{Mob}}\left( \frac{N}{a} \right)\frac{a}{N}=\frac{\mu_{\mathrm{Mob}}\left( N_t \right)}{N_t}\sum_{\substack{c \mid \gcd(N,t) \\ \gcd(c,N_t)=1}} \frac{\mu_{\mathrm{Mob}}\left( c \right)}{c}\\=\frac{\mu_{\mathrm{Mob}}\left( N_t \right)}{N_t}\sum_{c \mid \gcd(N,t)^{[N_t]}} \frac{\mu_{\mathrm{Mob}}\left( c \right)}{c}=\frac{\mu_{\mathrm{Mob}}\left( N_t \right)}{N_t}\prod_{p \mid \gcd(N,t)^{[N_t]}} \left( 1-\frac{1}{p} \right)=\frac{\mu_{\mathrm{Mob}}\left( N_t \right)}{N_t} \frac{\phi\left( \gcd(N,t)^{[N_t]} \right)}{\gcd(N,t)^{[N_t]}}.
    \end{multline*}
    The result follows by noting that 
    \[
    N_t \gcd(N,t)^{[N_t]} = \frac{N}{\gcd(N,t)}  \gcd(N,t)^{[N_t]} = \frac{N}{\gcd(N,t)_{[N_t]}\gcd(N,t)^{[N_t]}}  \gcd(N,t)^{[N_t]}=\frac{N}{\gcd(N,t)_{[N_t]}}.
    \]
\end{proof}

\subsection{Functional equations}

We work under Assumption \ref{assumption1} and also assume $M\vert N$. Recall the modified holomorphic kernels $\tilde \Phi_{s,\cA, \psi}\in S_k(\Gamma_0(N), \epsilon)$ attached to the partial theta series $\theta_{\cA, \psi} \in M_\ell(\Gamma_0(DM), \epsilon_K\epsilon_\psi)$ and define
\[
\tilde \Phi_{s,\psi}:=\sum_{\cA\in \Cl_K} \tilde \Phi_{s,\cA, \psi} \in S_k(\Gamma_0(N), \epsilon).
\]
This cuspform agrees with the modified holomorphic kernel $\tilde \Phi_{s,\theta_\psi}$ attached to $\theta_\psi \in M_\ell(\Gamma_0(DM), \epsilon_K\epsilon_\psi)$ (at least up to addition of oldforms).

We record the following consequence of the functional equation satisfied by the Rankin--Selberg $L$-function (\cref{coro:FELi}):

\begin{corollary}\label{FEMHK}
    Under Assumption \ref{assumption1} and assuming $M\vert N$, we have 
    \begin{equation*}
            \langle f, \tilde \Phi_{1/2,\psi} \rangle 
            = -\epsilon_K(N)
            \langle f, \tilde \Phi_{1/2,\psi} \rangle, \qquad \forall f\in S_k^{\mathrm{new}}(\Gamma_0(N),\epsilon).
\end{equation*}
    In particular, if $\epsilon_K(N)=1$, then
\begin{equation}\label{halfzero}
\langle f, \tilde \Phi_{1/2,\psi} \rangle=0, \qquad \forall f\in S_k^{\mathrm{new}}(\Gamma_0(N),\epsilon).
\end{equation}
\end{corollary}

\begin{proof}
Theorem \ref{thm:hk_theta_coefficients} gives an explicit formula for the Fourier coefficients of the modified holomorphic kernel $\tilde \Phi_{s,\cA, \psi}$ attached to $\theta_{\cA, \psi}$, which satisfies
\[
L(f \otimes \theta_{\cA, \psi}, s) = 
            \frac{(4\pi)^{k-1}}{(k-2)!}
            \frac{
                \Gamma(\frac{k+\ell}{2} - s)
                (2\pi)^{2s}
                \epsilon_K(N)
            }{
                \Gamma(\frac{k-\ell}{2} + s)
                L^{(N)}(\epsilon_K, 2s)
                N^{2s - 1}
            }
            \langle f, \tilde \Phi_{\conj{s},\cA, \psi} \rangle, \qquad \forall f\in S_k^{\mathrm{new}}(\Gamma_0(N), \epsilon).
\]
We have $\sum_{\cA \in \Cl_K} L(f \otimes \theta_{\cA, \psi}, s)=L(f\otimes \psi,s)$ and $\tilde L(f,\psi,s)=L^{(N)}(\epsilon_K, 2s)L(f \otimes \psi, s)$, from which we deduce that
\[
\tilde L(f,\psi,s)= 
            \frac{(4\pi)^{k-1}}{(k-2)!}
            \frac{
                \Gamma(\frac{k+\ell}{2} - s)
                (2\pi)^{2s}
                \epsilon_K(N)
            }{
                \Gamma(\frac{k-\ell}{2} + s)
                N^{2s - 1}
            }
            \langle f, \tilde \Phi_{\conj{s},\psi} \rangle, \qquad \forall f\in S_k^{\mathrm{new}}(\Gamma_0(N), \epsilon).
\]
Recall the completed $L$-function $\tilde\Lambda(f,\psi,s)$ defined by \eqref{def:Lambda_tilde} (here $M'=1$ since $M\mid N$):
\[
\tilde\Lambda(f,\psi,s):=(DN)^s (2\pi)^{-2s} \Gamma\left( s-\frac{\ell-k}{2} \right)\Gamma\left( s+\frac{k+\ell}{2} - 1 \right) \cdot  \prod_{\substack{q\Vert N \\ q\vert M}} \eta_q(f,\psi, s)^{-1} \cdot \tilde L(f,\psi, s).
\]
For all $f\in S_k^{\mathrm{new}}(\Gamma_0(N), \epsilon)$, we see that 
\[
\tilde\Lambda(f,\psi,s) = \epsilon_K(N)D^sN^{1-s}
            \frac{(4\pi)^{k-1}}{(k-2)!} \Gamma\left( s+\frac{k+\ell}{2} - 1 \right)\Gamma\left(\frac{k+\ell}{2} - s\right) 
              \cdot \prod_{\substack{q\Vert N \\ q\vert M}} \eta_q(f,\psi, s)^{-1} \cdot
            \langle f, \tilde \Phi_{\conj{s},\psi} \rangle.
\]
By \Cref{coro:FELi}, we have
\[
\tilde\Lambda(f,\psi,s) = -\epsilon_K(N)\tilde\Lambda(f,\psi,1-s), 
\]
which translates to
\[
D^sN^{1-s}
            \cdot \prod_{\substack{q\Vert N \\ q\vert M}} \eta_q(f,\psi, s)^{-1} \cdot
            \langle f, \tilde \Phi_{\conj{s},\psi} \rangle=-\epsilon_K(N)D^{1-s} N^s
             \cdot \prod_{\substack{q\Vert N \\ q\vert M}} \eta_q(f,\psi, 1-s)^{-1} \cdot
            \langle f, \tilde \Phi_{\overline{1-s},\psi} \rangle.
\]
At $s=1/2$, we obtain
\begin{equation*}
            \prod_{\substack{q\Vert N \\ q\vert M}} \eta_q(f,\psi, 1/2)^{-1} \cdot\langle f, \tilde \Phi_{1/2,\psi} \rangle 
            = -\epsilon_K(N)
              \cdot \prod_{\substack{q\Vert N \\ q\vert M}} \eta_q(f,\psi, 1/2)^{-1} \cdot
            \langle f, \tilde \Phi_{1/2,\psi} \rangle.
\end{equation*}
The Euler factors are non-zero (see \cref{lem:LiTheta}) and the result follows.
\end{proof}

\begin{remark}[$M=1$]\label{rmk:unramified_MHK}
    In the unramified setting, that is, when $M=1$, \cref{assumption1} forces $\epsilon$ to be the trivial character, so $f\in S_k(\Gamma_0(N))$ and $k$ is even. The formula of \cref{thm:hk_theta_coefficients} for the $m$-th Fourier coefficient of the modified holomorphic kernel $\tilde\Phi_{\conj{s}, \cA, \psi}$ with $\frac{3-k}{2} < \Re(s) < \frac{k-1}{2}$ then becomes
    \begin{align} \label{first1}
        \lconj{\tilde{\phi}_{\conj{s}, \cA, \psi}(m)} &=
            i^{k - \ell + 1}
            \Kchar(-N)
            L(\Kchar, 2s)
            \frac{N^{2s - 1}}{(2\pi)^{2s}}
            \frac{
                \Gamma(\frac{1}{2} - s)
                \Gamma(\frac{1}{2} + s)
            }{
                \Gamma(\frac{\ell - k}{2} + 1 - s)
                \Gamma(\frac{\ell + k}{2} - s)
            }
            \frac{b(m)}{m^s} \\ \label{second1}
        &\hspace{1em}+ 
            i^{k - \ell + 1} L(\epsilon_K, 2-2s) \frac{D^{1-2s}}{(2\pi)^{2-2s}} 
            \frac{\Gamma(s - \tfrac{1}{2}) \Gamma(\tfrac{3}{2} - s)}{\Gamma\left( \frac{\ell-k}{2} + s \right)\Gamma\left( \frac{\ell+k}{2} -1 + s \right)} 
            \frac{b(m)}{m^{1 - s}}\\ \label{third1}
        &\hspace{1em}+ 
            i^{- k}D^{\frac{1}{2} - s}  
    \ssum{n \geq 1 \\ N|mD - n \neq 0}
    \frac{b(n)}{n^{1 - s}}
    \sigma_{s,\cA}\left(\frac{mD - n}{N}\right)
    \tilde{I}_s \left( \frac{mD}{n} \right) \\ \label{fourth1}
        &\hspace{1em}+ 
            i^{k - \ell + 1}
            \frac{m^{s - \frac{\ell + 1}{2}}}{\Gamma(\ell) \sqrt{D}}
            b(0)
            \Js_{s, \cA}\left( \frac{mD}{N} \right), 
    \end{align}
    with
    \begin{equation}\label{def_eq:Js_M1}
    \sigma_{s,\cA}(t)=
        \sum_{d | t}
        \Kchar(d)d^{1 - 2s}
         \sum_{\delta' | (D,t)} \hat{\epsilon}_{K, \delta \cdot \delta'}(-Nt)
        \chi_{\delta\cdot \delta'}(\cA) 
        \pdiv{t}{\delta'}^{1 - 2s},
\end{equation}
since $\kappa(t,d)=1$ in this case. This simplified version of $\sigma_{s,\cA}(t)$ can be shown to satisfy the functional equation
    \begin{equation}\label{lemma:Js_func_eq}
        \Js_{1 - s, \cA}(t) =
            \mathrm{sgn}(t)
            \epsilon_K(-N)
            |t|^{2s - 1}
            \hat{\fchar}_{K, D_1 \cdot D_2}(-Nt)
            \chi_{D_1 \cdot D_2}(\cA)
            \Js_{s, \cA}(t),
    \end{equation}
    where $D = D_1  D_2$ with $|D_1| = \gcd(t, D)$. For the proof, the interested reader may refer to \cite[Lemma 4.14]{Lawson:thesis}. This functional equation is a special feature of the $M=1$ case, as our numerical calculations in SageMath have revealed. Together with the obvious symmetries between \eqref{first1} and \eqref{second1}, the functional equations of $\sigma_{s\cA}$ \eqref{lemma:Js_func_eq} and of $\tilde I_s$  (\cref{prop:mellin_barnes_func_eq}) can in turn be used to prove a functional equation for the modified holomorphic kernel $\tilde{\Phi}_{s, \cA, \psi}$:
    \begin{equation}\label{thm:hk_theta_func_eq}
        \tilde{\Phi}_{1 - s, \cA, \psi} =
            \fchar_K(-N)
            D^{2s - 1}
            N^{1 - 2s}
            \tilde{\Phi}_{s, \cA, \psi}.
    \end{equation}
A complete proof can be found in \cite[Theorem 4.15]{Lawson:thesis}. Finally, the functional equation \eqref{thm:hk_theta_func_eq} can be used to recover \cref{coro:FELi} in the case $M=1$ or even the stronger result for partial $L$-functions \cite[Theorem 3.1]{Lilienfeldt2024:Derivatives}. For a full proof, see \cite[Theorem 4.16]{Lawson:thesis}. The reason why this works in the unramified case is the equality of $L$-functions
\[
L(\pi_f \times \pi_{\psi},s)=\tilde L(f,\psi,s)
\]
that was already noted in \cref{rem:linear}. The holomorphic kernel encodes information directly about the automorphic $L$-function $L(\pi_f \times \pi_{\psi},s)$ and can thus be expected to satisfy a functional equation inducing the one of $L(\pi_f \times \pi_{\psi},s)$. In the ramified setting ($M\neq 1$), the holomorphic kernel encodes the $L$-series $\tilde L(f,\psi,s)$, which does not in general satisfy a nice functional equation before correcting with suitable Euler factors at bad places. Thus, one should not expect a functional equation of the form \eqref{thm:hk_theta_func_eq} in the ramified setting, and in fact numerical verifications in SageMath confirm this lack of symmetry. It should be possible to recover \cref{coro:FELi} in the ramified case using holomorphic kernels by adapting Li's \cite{Li1979:L_series} arguments, thereby giving an alternative proof of Li's main theorem. This is however not the objective of the present paper and we simply use Li's results to derive the functional equation we need, namely \cref{FEMHK}.
\end{remark}

\subsection{Central derivatives}\label{ss:central_derivative}

In this section, we prove the main theorem of this paper (\cref{thm:central_derivative}), generalizing \cite{Lilienfeldt2024:Derivatives} and \cite{Gross1986:Heegner}.

Recall the function $\sigma_{s,\cA}$ \eqref{def_eq:Js} defined for integers $t\geq 1$ by
\[
    \sigma_{s,\cA}(t)=
        \sum_{d | t}
        \kappa(t,d)\Kchar(d)d^{1 - 2s}
         \sum_{\delta' | (D,t)} \hat{\epsilon}_{K, \delta \cdot \delta'}(-\ndiv{N}{M}t)
        \chi_{\delta\cdot \delta'}(\cA) 
        \pdiv{t}{\delta'}^{1 - 2s},
\]
with
\[
\kappa(t,d)=\sum_{a\mid \gcd(\pdiv{N}{M},t/d)} \mu_{\mathrm{Mob}}\left( \frac{\pdiv{N}{M}}{a} \right)\frac{a}{\pdiv{N}{M}}=
    \frac{\mu_{\mathrm{Mob}}\left( N_{[M,t,d]} \right)}{N_{[M,t,d]}} \frac{\phi\left( \gcd(\pdiv{N}{M},t/d)^{[N_{[M,t,d]}]} \right)}{\gcd(\pdiv{N}{M},t/d)^{[N_{[M,t,d]}]}}.
\]
The second equality was obtained using \cref{lem:mobius} and $N_{[M,t,d]}:=\frac{N_{[M]}}{\gcd(N_{[M]},t/d)}$. 
Given a non-zero integer $t\in \Z$ and a divisor $d\mid t$, we define
\[
\eta_\cA(t,d):=
\begin{cases}
    0 & \text{ if } \gcd(d, t/d, D)\neq 1, \\
    \Kchar_{\delta_1}(d)\Kchar_{\delta_2}(-N^{[M]}\frac{t}{d})\chi_{D_1\cdot D_2}(\cA) & \text{ if } \gcd(d, t/d, D) = 1,
\end{cases}
\]
where $-D=D_1 D_2$ is a decomposition of discriminants with $\vert D_2\vert=\gcd(d,D)$. Given $s\in \C$ and $t\in \Z$, define
\[
\upsilon_{s,\cA}(t):=
\begin{cases}
    (-D)^{\frac{\ell-1}{2}} \frac{\epsilon_K(-N)}{2} L(\epsilon_K, -s) & \text{ if } t=0, \\
    \sum_{d\mid t} \kappa(t,d^{[D]})\eta_\cA(t,d) (t/d)^s & \text{ if } t\neq 0,
\end{cases}
\]
and for $t\geq 1$, 
\[
\tilde{\sigma}_\cA(t):=\sum_{d\mid t} \kappa(t,d^{[D]}) \eta_\cA(t,d) \log(t/d^2).
\]

\begin{theorem}\label{thm:central_derivative}
Let $K$ be an imaginary quadratic field with square-free discriminant $-D$. Fix a level $N$ coprime to $D$ and fix weights $1\leq \ell < k$ with $k\geq 4$ such that $k\equiv \ell-1 \pmod 2$. Assume that $\epsilon_K(N)=1$. Let $\psi$ be a primitive Gr\"ossencharacter of $K$ of infinity type $(\ell-1,0)$ with finite-order character $\chi$ and conductor $\fm$ whose norm $M=\Nm(\fm)$ is square-free and divides $N$. Let $\epsilon$ be a Dirichlet character modulo $N$ that satisfies $\epsilon=\epsilon_\psi^{-1}$ as characters modulo $N$. For $m\geq 1$, define $a_m$ by the formula
{\small
\begin{align*}
&a_m m^{-\frac{k-\ell-1}{2}}= \\
    &(-1)^{\ell} \psi(\fd) \sum_{1 \leq t \leq \frac{mD}{N^{[M]}}} 
    \sum_{\cA \in \Cl_K} r_{\cA,\bar\psi}(mD-tN^{[M]})
    \left(\log\left( \frac{N^{[M]}}{D} \right)\sigma_{\cA}\left(t\right) + \tilde\sigma_\cA(t) \right)
    P_{\frac{k-\ell-1}{2}}^{(0,\ell-1)}\left( 1-\frac{2tN^{[M]}}{mD} \right) \\
    &+(-D)^{\ell-1}  \frac{\varphi(M)h}{M u} r_{\bar\psi}(m)  
                 \left( 2\frac{L'(\epsilon_K,1)}{L(\epsilon_K,1)}+\log\left(\frac{DN}{4\pi^2 m}\right) + \frac{\Gamma'}{\Gamma}\left( \frac{k+\ell-1}{2} \right)+\frac{\Gamma'}{\Gamma}\left( \frac{k-\ell+1}{2}  \right) +\sum_{p\mid M} \frac{\log(p)}{p-1} \right) \\
    & +(-1)^\ell \psi(\fd)
    \sum_{t\geq 1} 
    \sum_{\cA \in \Cl_K} r_{\cA,\bar\psi}(mD+tN^{[M]})
    \sigma_{\cA}\left(-t\right)
    2Q_{\frac{k-\ell-1}{2}}^{(0,\ell-1)}\left(1+\frac{2tN^{[M]}}{mD}\right),
\end{align*}}
where 
\[
\sigma_{\cA}(t):=\upsilon_{0,\cA}(t)=
        \sum_{d\mid t} \kappa(t,d^{[D]})\eta_\cA(t,d) \quad \text{ and } \quad \tilde{\sigma}_\cA(t):=\sum_{d\mid t} \kappa(t,d^{[D]}) \eta_\cA(t,d) \log(t/d^2),
\]
and $P_{\frac{k-\ell-1}{2}}^{(0,\ell-1)}$ is a Jacobi polynomial (\cref{def:jacobi_polynomial}) and $Q_{\frac{k-\ell-1}{2}}^{(0,\ell-1)}$ a Jacobi function of the second kind (\cref{def:jacobi_function}).
Then $\sum_{m\geq 1} a_m e^{2\pi i m z} \in S_k(\Gamma_0(N), \epsilon)$, and for all $f\in S_k^{\mathrm{new}}(\Gamma_0(N), \epsilon)$, we have $\tilde L(f,\psi, 1/2)=0$ and 
\[
\tilde L'(f,\psi, 1/2)=\frac{(-1)^{\ell-1}(2\pi)^{k}2^{k-1}}{(k-2)! \sqrt{D} D^{\ell-1}}
            \left\langle f, \sum_{m\geq 1} a_m e^{2\pi i m z} \right\rangle.
\]
In particular,
\[
L'(\pi_f\times \pi_\psi,1/2)= \frac{(-1)^{\ell-1}(2\pi)^{k}2^{k-1}}{(k-2)! \sqrt{D} D^{\ell-1}} \cdot \prod_{\substack{q\Vert N \\ q\mid N_{\epsilon}}} \left( 1-\frac{\overline{a_f(q)}\overline{\psi(\bar\fq)}}{q^{\frac{k+\ell-1}{2}}} \right)^{-1} \cdot
            \left\langle f, \sum_{m\geq 1} a_m e^{2\pi i m z} \right\rangle. 
\]
\end{theorem}

\begin{remark}[$M=1$]\label{FEsigma}
    In the unramified setting, under the assumption $\epsilon_K(N)=1$, the functional equation \eqref{lemma:Js_func_eq} implies that for every integer $1\leq t\leq mD/N$ such that $r_{\cA, \bar \psi}(mD-tN)\neq 0$, we have 
\begin{equation}\label{eq:sigma_trivial_1/2}
    \sigma_\cA(t)=\upsilon_{0,\cA}(t)=\sigma_{1/2,\cA}\left( t \right)=0.
\end{equation}
Indeed, if $\fb\in \cA$ has norm $n=mD-tN\neq 0$, then $n\equiv -Nt \pmod D$ and $\gcd(n,D_2)=1$, so that $\chi_{D_1\cdot D_2}(\cA)=\epsilon_{K,\delta_2}(n)=\hat\epsilon_{K, D_1\cdot D_2}(-Nt)$ by \eqref{def_eq:fchar_D1_D2} and \cref{def:hateps}, and the sign in \eqref{lemma:Js_func_eq} becomes $-1$. For $t=mD/N$, we have $\gcd(t,D)=D$, $D_2=1$, $\chi_{D\cdot 1}=1$, and the sign in \eqref{lemma:Js_func_eq} is again $-1$.
 The formula for $a_m$ in Theorem \ref{thm:central_derivative} thus becomes
\begin{align*}
    a_m&=m^{\frac{k-\ell-1}{2}} (-D)^{\frac{\ell-1}{2}} \left[ - \sum_{1 \leq t \leq \frac{mD}{N}} 
    \sum_{\cA \in \Cl_K} r_{\cA,\bar\psi}(mD-tN)
    \tilde\sigma_\cA(t)
    P_{\frac{k-\ell-1}{2}}^{(0,\ell-1)}\left( 1-\frac{2tN}{mD} \right) \right. \\
    &+(-D)^{\frac{\ell-1}{2}}  \frac{h}{u} r_{\bar\psi}(m)  
                 \left( 2\frac{L'(\epsilon_K,1)}{L(\epsilon_K,1)}+\log\left(\frac{DN}{4\pi^2 m}\right) + \frac{\Gamma'}{\Gamma}\left( \frac{k+\ell-1}{2} \right)+\frac{\Gamma'}{\Gamma}\left( \frac{k-\ell+1}{2}  \right) \right) \\
    &\left. -
    \sum_{t\geq 1} 
    \sum_{\cA \in \Cl_K} r_{\cA,\bar\psi}(mD+tN)
    \sigma_{\cA}\left(-t\right)
    2Q_{\frac{k-\ell-1}{2}}^{(0,\ell-1)}\left(1+\frac{2tN}{mD}\right)\right],
\end{align*}
where we used the equality $\psi(\fd)=(-D)^{\frac{\ell-1}{2}}$ and the fact that $(-1)^\ell=-1$ since $k$ is necessarily even and $\ell$ must therefore be odd, as well as the equality \eqref{eq:sigma_trivial_1/2}. \Cref{rem:unramified_star_eq_inv} implies that $r_{\cA,\bar\psi}(n)=r_{\bar\cA,\psi}(n)$ and \Cref{thm:central_derivative} thus recovers (the sum over $\cA\in \Cl_K$ of) \cite[Theorem 5.10]{Lawson:thesis} and \cite[Theorem 3.6]{Lilienfeldt2024:Derivatives} in the unramified case. Note that the factor $(-D)^{\frac{\ell-1}{2}}$ is due to differences in normalizations in the respective central derivative formulas. Note also that in the unramified case, our methods can be used to recover \cite[Theorem 3.6]{Lilienfeldt2024:Derivatives} on the nose (i.e., for partial $L$-functions) using the functional equation described in \cref{rmk:unramified_MHK}. This was done in detail in \cite{Lawson:thesis}.  
\end{remark}

In preparation for the proof of \cref{thm:central_derivative} below, we need three lemmas.

\begin{lemma}\label{lem:sigma_upsilon}
    If $t$ is a non-zero integer, then $\sigma_{s,\cA}(t)=t^{1-2s} \upsilon_{2s-1,\cA}(t)$ for all $s\in \C$.
\end{lemma}

\begin{proof}
    Any divisor $d\mid t$ that satisfies $\gcd(d,t/d,D)=1$ can be uniquely written as $d=d' t_{[\delta']}$ where $d':=d^{[D]}\mid t^{[D]}$ and $\delta':=\gcd(D,d)\mid \gcd(D,t)$.
    Decompose $-D=D_1 D_2$ as a product of fundamental discriminants with $\vert D_1\vert = D/\delta'=:\delta$ and $\vert D_2 \vert = \delta'=\gcd(D,d)$. 
    Observe, using \cref{def:hateps} and \eqref{eq:chi_d1_d2_change_order}, that 
    \[
    \epsilon_K(d')\hat\epsilon_{K,\delta\cdot \delta'}(d)=\epsilon_K(d^{[D]})\hat\epsilon_{K,\delta\cdot \delta'}(d)=\hat\epsilon_{K,\delta'\cdot \delta}(d)=\Kchar_{\delta'}(d_{[\delta]})\Kchar_{\delta}(d^{[\delta]})=\Kchar_{\delta}(d)=\Kchar_{\delta}(d't_{[\delta']})
    \]
    and 
    \[
    \hat\epsilon_{K,\delta\cdot \delta'}(-N^{[M]}t/d)=\Kchar_{\delta}((-N^{[M]}t/d)_{[\delta']})\Kchar_{\delta'}((-N^{[M]}t/d)^{[\delta']})=\Kchar_{\delta'}(-N^{[M]}t/d),
    \]
    whence
    \[
    \Kchar_{\delta}(d't_{[\delta']})\Kchar_{\delta'}\left(-N^{[M]}\frac{t}{d't_{[\delta']}}\right)=\epsilon_K(d')\hat\epsilon_{K,\delta\cdot \delta'}(d)\hat\epsilon_{K,\delta\cdot \delta'}(-N^{[M]}t/d)=\hat\epsilon_{K,\delta\cdot \delta'}(-N^{[M]}t).
    \]
    We deduce that 
    \[
    \eta_\cA(t,d)=\eta(t,d't_{[\delta']})=\Kchar_{\delta}(d't_{[\delta']}) \Kchar_{\delta'}\left(-N^{[M]}\frac{t}{d't_{[\delta']}}\right) \chi_{\delta\cdot \delta'}(\cA)=\epsilon_K(d')\hat\epsilon_{K,\delta\cdot \delta'}(-N^{[M]}t)\chi_{\delta\cdot \delta'}(\cA).
    \]
    We conclude that 
    \begin{align*}
        \sigma_{s,\cA}(t)&=\sum_{d' | t^{[D]}}
        \kappa(t,d')\Kchar(d')(d')^{1 - 2s}
         \sum_{\delta' | (D,t)} \hat{\epsilon}_{K, \delta \cdot \delta'}(-\ndiv{N}{M}t)
        \chi_{\delta\cdot \delta'}(\cA) 
        \pdiv{t}{\delta'}^{1 - 2s} \\
        &=\sum_{d' | t^{[D]}} \sum_{\delta' | (D,t)}
        \kappa(t,d')\Kchar(d')
        \hat{\epsilon}_{K, \delta \cdot \delta'}(-\ndiv{N}{M}t)
        \chi_{\delta\cdot \delta'}(\cA) 
        (d'\pdiv{t}{\delta'})^{1 - 2s} \\
        &=\sum_{\substack{d | t \\ \gcd(d,t/d,D)=1}}
        \kappa(t,d^{[D]})\eta_\cA(t,d) d^{1 - 2s} \\
        &=\sum_{d \mid t}
        \kappa(t,d^{[D]})\eta_\cA(t,d) d^{1 - 2s} \\
        &=t^{1-2s}\sum_{d\mid t}
        \kappa(t,d^{[D]})\eta_\cA(t,d) (t/d)^{2s - 1} \\
        &=t^{1-2s} \upsilon_{2s-1,\cA}(t).
    \end{align*}
\end{proof}

\begin{lemma}\label{lem:der_sigma}
    Let $t\geq 1$ be an integer. We have 
    \[
    \left.\frac{\partial \sigma_{s,\cA}}{\partial s}\left(t\right)\right\vert_{s=1/2} = \tilde\sigma_\cA(t)-\log(t)\upsilon_{0,\cA}(t).
    \]
\end{lemma}

\begin{proof}
    By \Cref{lem:sigma_upsilon}, we have $\sigma_{s,\cA}(t)=t^{1-2s} \upsilon_{2s-1,\cA}(t)$, so that
    \[
   \left.\frac{\partial \sigma_{s,\cA}}{\partial s}\left(t\right)\right\vert_{s=1/2} = -2\log(t)\upsilon_{0,\cA}(t) + 2\left.\frac{\partial \upsilon_{s,\cA}}{\partial s}\left(t\right)\right\vert_{s=0}.
    \]
    We have
    \begin{align*}
    2\left.\frac{\partial \upsilon_{s,\cA}}{\partial s}\left(t\right)\right\vert_{s=0}&=2\left.\sum_{d\mid t} \kappa(t,d^{[D]})\eta_\cA(t,d) \log(t/d) (t/d)^s \right\vert_{s=0} \\
    &=\left.\sum_{d\mid t} \kappa(t,d^{[D]})\eta_\cA(t,d) ( \log(t/d^2)+\log(t) ) (t/d)^s \right\vert_{s=0} \\
    &=\sum_{d\mid t} \kappa(t,d^{[D]})\eta_\cA(t,d) ( \log(t/d^2)+\log(t) ) \\
    &=\tilde\sigma_\cA(t)+\log(t)\upsilon_{0,\cA}(t).
    \end{align*}
\end{proof}

\begin{lemma}\label{lem:Fhalf}
    The function
     \begin{equation}\label{def:F}
         F(s):=\frac{
                \Gamma(\frac{1}{2} - s)
                \Gamma(\frac{1}{2} + s)
            }{
                \Gamma(\frac{\ell - k}{2} + 1 - s)
                \Gamma(\frac{\ell + k}{2} - s)
            }
     \end{equation}
     satisfies
     \[
    F(1/2)=(-1)^{\frac{k-\ell-1}{2}}\frac{\Gamma\left( \frac{k-\ell+1}{2} \right)}{\Gamma\left( \frac{k+\ell-1}{2} \right)} \quad \text{ and } \quad  \frac{F'(1/2)}{F(1/2)}=\frac{\Gamma'}{\Gamma}\left( \frac{k+\ell-1}{2} \right)+\frac{\Gamma'}{\Gamma}\left( \frac{k-\ell+1}{2} \right).
    \]
\end{lemma}

   \begin{proof}
        The first formula can be checked by observing that both $\Gamma(\frac{1}{2} - s)$ and $\Gamma(\frac{\ell - k}{2} + 1 - s)$ have a pole at $s=1/2$, computing the residues, and evaluating $F$ at $s=1/2$. The second formula can be obtained by computing the Laurent expansions of the four gamma functions around $s=1/2$.
   \end{proof}

\begin{proof}[Proof of \Cref{thm:central_derivative}]
We have $\ord_{s=1/2} \tilde\Lambda(f,\psi,s) \equiv 1\pmod 2$ by \Cref{coro:FELi}. In particular, $\tilde\Lambda(f,\psi,1/2)=0$. Recall from \eqref{def:Lambda_tilde} and \eqref{def:LiLfct} that 
\[
\tilde\Lambda(f,\psi,s)=(DN)^s (2\pi)^{-2s} \Gamma\left( s-\frac{\ell-k}{2} \right)\Gamma\left( s+\frac{k+\ell}{2} - 1 \right) \cdot  \prod_{q\mid N} \eta_q(f,\psi, s)^{-1} \cdot \tilde L(f,\psi, s).
\]
The vanishing of $\tilde\Lambda(f,\psi,1/2)$ implies that $\tilde L(f,\psi, 1/2)=0$ since all the other factors are non-zero. We therefore seek to compute $\tilde L'(f,\psi,1/2)$. Recall the formula
\[
\tilde L(f,\psi,s)= 
            \frac{(4\pi)^{k-1}}{(k-2)!}
            \frac{
                \Gamma(\frac{k+\ell}{2} - s)
                (2\pi)^{2s}
                \epsilon_K(N)
            }{
                \Gamma(\frac{k-\ell}{2} + s)
                N^{2s - 1}
            }
            \langle f, \tilde \Phi_{\conj{s},\psi} \rangle, \qquad \forall f\in S_k^{\mathrm{new}}(\Gamma_0(N), \epsilon).
\]
Since $\langle f, \tilde \Phi_{1/2,\psi} \rangle=0$ for all $f\in S_k^{\mathrm{new}}(\Gamma_0(N), \epsilon)$ by \Cref{FEMHK}, we see that 
\[
\tilde L'(f,\psi,1/2)= 
            \frac{(2\pi)^{k}2^{k-1}}{(k-2)! \sqrt{D} (-D)^{\frac{\ell-1}{2}}}
            \left\langle f, C_\psi  \left. \frac{\partial}{\partial s}\tilde\Phi_{\conj{s},\psi} \right\vert_{s=1/2} \right\rangle,
\]
where 
\begin{equation}\label{def:Cpsi}
    C_\psi:=(-1)^{\frac{\ell-1}{2}} D^{\frac\ell2}\frac{
                \Gamma(\frac{k+\ell-1}{2})  
            }{
                \Gamma(\frac{k-\ell+1}{2})}=i^{\ell-1} D^{\frac\ell2}\frac{
                \Gamma(\frac{k+\ell-1}{2})  
            }{
                \Gamma(\frac{k-\ell+1}{2})}.
\end{equation}
By \Cref{thm:hk_theta_coefficients}, we have 
\begin{equation*}
    \tilde\Phi_{\conj{s}, \psi}(z) = \sum_{m = 1}^\infty \left(\sum_{\cA \in \Cl_K}\phi_{\conj{s}, \cA, \psi}(m)\right) m^{\frac{k-1}{2}} e^{2 \pi i m z}=:\sum_{m = 1}^\infty \tilde\phi_{\conj{s}, \psi}(m) m^{\frac{k-1}{2}} e^{2 \pi i m z},
\end{equation*}
and 
\[
\lconj{\tilde{\phi}_{\conj{s}, \psi}(m)}=t_{m,1}(s)+t_{m,2}(s)+t_{m,3}(s)+t_{m,4}(s)
\]
with (using the function $F$ defined by \eqref{def:F})
\begin{align}\label{t1}
    t_{m,1}(s)&=i^{k - \ell + 1}
            \Kchar(-N)
            L^{(M)}(\Kchar, 2s)
            \frac{N^{2s - 1}}{(2\pi)^{2s}}
            F(s)
            \frac{b(m)}{m^s} \\ \label{t2}
            t_{m,2}(s)&=i^{k - \ell + 1} \frac{\varphi(M)}{M} L(\epsilon_K, 2-2s) \frac{D^{1-2s}}{(2\pi)^{2-2s}} 
            F(1-s)\frac{b(m)}{m^{1 - s}} \\ \label{t3}
            t_{m,3}(s)&=\frac{i^{- k}D^{\frac{1}{2} - s}}{\chi(\sqrt{-D})}  
    \ssum{n \geq 1 \\ \ndiv{N}{M}|mD - n \neq 0} \sum_{\cA \in \Cl_K}
    \frac{b_\cA(n)}{n^{1 - s}}
    \sigma_{s,\cA}\left(\frac{mD - n}{\ndiv{N}{M}}\right)
    \tilde{I}_s \left( \frac{mD}{n} \right) \\ \label{t4}
    t_{m,4}(s)&=i^{k - \ell + 1}
            \frac{m^{s - \frac{\ell + 1}{2}}}{\Gamma(\ell) \sqrt{D}} \sum_{\cA \in \Cl_K}
            b_\cA(0)
            \Js_{s, \cA}\left( \frac{mD}{N} \right),
\end{align}
where $b(m):=\sum_{\cA \in \Cl_K} b_{\cA}(m)$.

    We have 
    \[
    \left. \frac{\partial}{\partial s}\tilde{\phi}_{\conj{s}, \psi}(m) \right\vert_{s=1/2}=\overline{t'_{m,1}(1/2)}+\overline{t'_{m,2}(1/2)}+\overline{t'_{m,3}(1/2)}+\overline{t'_{m,4}(1/2)}.
    \]
    An elementary calculation using the Leibniz rule reveals that
    \[
    t'_{m,1}(s)=i^{k-\ell+1}\epsilon_K(-N) \frac{N^{2s-1}}{(2\pi)^{2s}} \frac{b(m)}{m^s} L^{(M)}(\epsilon_K,2s) F(s) \left( 2\frac{(L^{(M)})'(\epsilon_K,2s)}{L^{(M)}(\epsilon_K,2s)}+2\log\left(\frac{N}{2\pi \sqrt{m}}\right) + \frac{F'(s)}{F(s)} \right).
    \]
    Note that 
    \[
    L^{(M)}(\epsilon_K,2s)=L(\epsilon_K,2s)\prod_{p\mid M} (1-\epsilon_K(p)p^{-2s})=L(\epsilon_K,2s)\prod_{p\mid M} (1-p^{-2s})
    \]
    since every prime dividing $M$ splits in $K$. Thus, 
    \[
    L^{(M)}(\epsilon_K,1)=L(\epsilon_K,1)\prod_{p\mid M} (1-p^{-1})=\frac{2\pi h \varphi(M)}{\omega \sqrt{D} M},
    \]
    where we used the analytic class number formula \cite[(22.59)]{Iwaniec2004:analytic}.
    Using \cref{lem:Fhalf} and the assumption that $\epsilon_K(N)=1$, we obtain
    {\small
    \begin{align*}
        &t'_{m,1}(1/2)=i^{k-\ell+1}\epsilon_K(-N) \frac{1}{2\pi} \frac{b(m)}{\sqrt{m}} L^{(M)}(\epsilon_K,1) F(1/2) \left( 2\frac{(L^{(M)})'(\epsilon_K,1)}{L^{(M)}(\epsilon_K,1)}+2\log\left(\frac{N}{2\pi \sqrt{m}}\right) + \frac{F'(1/2)}{F(1/2)} \right) \\
        &=(mD)^{-\frac{1}{2}} \frac{\varphi(M)}{M} \frac{h}{\omega} b(m) \frac{\Gamma\left( \frac{k-\ell+1}{2} \right)}{\Gamma\left( \frac{k+\ell-1}{2} \right)} \left( 2\frac{(L^{(M)})'(\epsilon_K,1)}{L^{(M)}(\epsilon_K,1)}+2\log\left(\frac{N}{2\pi \sqrt{m}}\right) + \frac{\Gamma'}{\Gamma}\left( \frac{k+\ell-1}{2} \right)+\frac{\Gamma'}{\Gamma}\left( \frac{k-\ell+1}{2} \right) \right).
    \end{align*}}
    Observing that 
    \[
    \frac{(L^{(M)})'(\epsilon_K,1)}{L^{(M)}(\epsilon_K,1)}=\frac{L'(\epsilon_K,1)}{L(\epsilon_K,1)}+\sum_{p\mid M} \frac{\log(p)}{p-1}
    \]
    gives the formula
    \begin{multline*}
    t'_{m,1}(1/2)=(mD)^{-\frac{1}{2}} \frac{\varphi(M)}{M} \frac{h}{\omega} b(m) \frac{\Gamma\left( \frac{k-\ell+1}{2} \right)}{\Gamma\left( \frac{k+\ell-1}{2} \right)} \\ \cdot \left( 2\frac{L'(\epsilon_K,1)}{L(\epsilon_K,1)}+2\log\left(\frac{N}{2\pi \sqrt{m}}\right) + \frac{\Gamma'}{\Gamma}\left( \frac{k+\ell-1}{2} \right)+\frac{\Gamma'}{\Gamma}\left( \frac{k-\ell+1}{2}  \right) +2\sum_{p\mid M} \frac{\log(p)}{p-1} \right).
    \end{multline*}
    The second term \eqref{t2} can be computed in the same way, leading to the formula 
    \begin{multline*}
        t'_{m,2}(1/2)=(mD)^{-\frac{1}{2}} \frac{\varphi(M)}{M} \frac{h}{\omega} b(m) \frac{\Gamma\left( \frac{k-\ell+1}{2} \right)}{\Gamma\left( \frac{k+\ell-1}{2} \right)} \\ \cdot \left( 2\frac{L'(\epsilon_K,1)}{L(\epsilon_K,1)}+2\log\left(\frac{D}{2\pi \sqrt{m}}\right) + \frac{\Gamma'}{\Gamma}\left( \frac{k+\ell-1}{2} \right)+\frac{\Gamma'}{\Gamma}\left( \frac{k-\ell+1}{2} \right) \right). 
    \end{multline*}
    Using the notation \eqref{def:Cpsi}, we thus obtain 
    \begin{multline*}
        C_\psi(\overline{t'_{m,1}(1/2)+t'_{m,2}(1/2)})m^{\frac{k-1}{2}}=2i^{\ell-1} D^{\frac\ell2} 
                (mD)^{-\frac{1}{2}} m^{\frac{k-1}{2}} \frac{\varphi(M)}{M} \frac{h}{\omega} \overline{b(m)} \\ \cdot \left( 2\frac{L'(\epsilon_K,1)}{L(\epsilon_K,1)}+\log\left(\frac{DN}{4\pi^2 m}\right) + \frac{\Gamma'}{\Gamma}\left( \frac{k+\ell-1}{2} \right)+\frac{\Gamma'}{\Gamma}\left( \frac{k-\ell+1}{2}  \right) +\sum_{p\mid M} \frac{\log(p)}{p-1} \right).
    \end{multline*}
    We conclude that
    {\small
    \begin{multline*}
        C_\psi(\overline{t'_{m,1}(1/2)+t'_{m,2}(1/2)})m^{\frac{k-1}{2}}= \\
                (-D)^{\frac{\ell-1}{2}} m^{\frac{k-\ell-1}{2}} \frac{\varphi(M)}{M} \frac{h}{u} r_{\bar\psi}(m)  
                 \left( 2\frac{L'(\epsilon_K,1)}{L(\epsilon_K,1)}+\log\left(\frac{DN}{4\pi^2 m}\right) + \frac{\Gamma'}{\Gamma}\left( \frac{k+\ell-1}{2} \right)+\frac{\Gamma'}{\Gamma}\left( \frac{k-\ell+1}{2}  \right) +\sum_{p\mid M} \frac{\log(p)}{p-1} \right),
    \end{multline*}}
    where we recall that $u=\omega/2$.

    The third term \eqref{t3} is
    \[
    t_{m,3}(s)=\frac{i^{- k}D^{\frac{1}{2} - s}}{\chi(\sqrt{-D})}  
    \sum_{\cA \in \Cl_K}\ssum{n \geq 1 \\ \ndiv{N}{M}|mD - n \neq 0} 
    \frac{b_\cA(n)}{n^{1 - s}}
    \sigma_{s,\cA}\left(\frac{mD - n}{\ndiv{N}{M}}\right)
    \tilde{I}_s \left( \frac{mD}{n} \right).
    \]
    We split the infinite sum into two parts: the finite sum for $n<mD$ and the infinite sum for $n>mD$. Writing 
    \begin{align*}
        S_{\cA,1}(s)&:=\frac{i^{- k}D^{\frac{1}{2} - s}}{\chi(\sqrt{-D})}\sum_{1 \leq t < \frac{mD}{N^{[M]}}} 
    \frac{b_\cA(mD-tN^{[M]})}{(mD-tN^{[M]})^{1 - s}}
    \sigma_{s,\cA}\left(t\right)
    \tilde{I}_s \left( \frac{mD}{mD-tN^{[M]}} \right),  \\
        S_{\cA,2}(s)&:=\frac{i^{- k}D^{\frac{1}{2} - s}}{\chi(\sqrt{-D})} 
    \sum_{t\geq 1} 
    \frac{b_\cA(mD+tN^{[M]})}{(mD+tN^{[M]})^{1 - s}}
    \sigma_{s,\cA}\left(-t\right)
    \tilde{I}_s \left( \frac{mD}{mD+tN^{[M]}} \right),
    \end{align*}
    we see that 
    \[
    t_{m,3}(s)= \sum_{\cA \in \Cl_K} (S_{\cA,1}(s)+S_{\cA,2}(s)).
    \]
    Using \cref{lemma:I_tilde_eval_at_points} and \cref{lemma:I_tilde_derivative_eval_at_half}, for $1 \leq t < \frac{mD}{N^{[M]}}$ we have 
    \[
    \tilde I_{1/2}\left( \frac{mD}{mD-tN^{[M]}}\right)=- D^{\frac\ell2}i^k\left( \frac{mD-tN^{[M]}}{mD} \right)^{\frac{\ell}{2}} C_\psi^{-1} P_{\frac{k-\ell-1}{2}}^{(0,\ell-1)}\left( 1-\frac{2tN^{[M]}}{mD} \right)
    \]
    and 
    \[
    \frac{\partial}{\partial s} \left. \tilde I_s \left( \frac{mD}{mD-tN^{[M]}} \right) \right\vert_{s=1/2} = \log\left( \frac{tN^{[M]}}{mD-tN^{[M]}} \right)\tilde I_{1/2}\left( \frac{mD}{mD-tN^{[M]}}\right).
    \]

    We have 
    \begin{align*}
        S_{\cA,1}'(s)&=-\frac{i^{- k}D^{\frac{1}{2} - s}}{\chi(\sqrt{-D})} \log(D)\sum_{1 \leq t < \frac{mD}{N^{[M]}}} 
    \frac{b_\cA(mD-tN^{[M]})}{(mD-tN^{[M]})^{1 - s}}
    \sigma_{s,\cA}\left(t\right)
    \tilde{I}_s \left( \frac{mD}{mD-tN^{[M]}} \right)  \\
        &+\frac{i^{- k}D^{\frac{1}{2} - s}}{\chi(\sqrt{-D})} \sum_{1 \leq t < \frac{mD}{N^{[M]}}} 
    \frac{b_\cA(mD-tN^{[M]})}{(mD-tN^{[M]})^{1 - s}} \log(mD-tN^{[M]})
    \sigma_{s,\cA}\left(t\right)
    \tilde{I}_s \left( \frac{mD}{mD-tN^{[M]}} \right) \\
    &+\frac{i^{- k}D^{\frac{1}{2} - s}}{\chi(\sqrt{-D})} \sum_{1 \leq t < \frac{mD}{N^{[M]}}} 
    \frac{b_\cA(mD-tN^{[M]})}{(mD-tN^{[M]})^{1 - s}}
    \frac{\partial \sigma_{s,\cA}}{\partial s}\left(t\right)
    \tilde{I}_s \left( \frac{mD}{mD-tN^{[M]}} \right) \\
    &+\frac{i^{- k}D^{\frac{1}{2} - s}}{\chi(\sqrt{-D})} \sum_{1 \leq t < \frac{mD}{N^{[M]}}} 
    \frac{b_\cA(mD-tN^{[M]})}{(mD-tN^{[M]})^{1 - s}}
    \sigma_{s,\cA}\left(t\right)
    \frac{\partial \tilde{I}_s}{\partial s} \left( \frac{mD}{mD-tN^{[M]}} \right).
    \end{align*}
Evaluating at $s=1/2$ yields
    \begin{align*}
       S_{\cA,1}'(1/2)&=\frac{i^{- k}}{\chi(\sqrt{-D})}  \sum_{1 \leq t < \frac{mD}{N^{[M]}}} 
    \frac{b_\cA(mD-tN^{[M]})}{(mD-tN^{[M]})^{1/2}}
    \log\left( \frac{tN^{[M]}}{D} \right)\sigma_{1/2,\cA}\left(t\right)
    \tilde{I}_{1/2} \left( \frac{mD}{mD-tN^{[M]}} \right)  \\
    & \qquad \qquad +\frac{i^{- k}}{\chi(\sqrt{-D})} \sum_{1 \leq t < \frac{mD}{N^{[M]}}} 
    \frac{b_\cA(mD-tN^{[M]})}{(mD-tN^{[M]})^{1/2}}
    \left.\frac{\partial \sigma_{s,\cA}}{\partial s}\left(t\right)\right\vert_{s=1/2}
    \tilde{I}_{1/2} \left( \frac{mD}{mD-tN^{[M]}} \right) \\
    &=\frac{- \bar\chi(\sqrt{-D}) }{C_\psi  m^{\frac{\ell}{2}}} \sum_{1 \leq t < \frac{mD}{N^{[M]}}} 
    r_{\cA,\psi}(mD-tN^{[M]})
    \left( \log\left( \frac{tN^{[M]}}{D} \right)\sigma_{1/2,\cA}\left(t\right) \right. \\
    & \qquad \qquad \qquad \qquad \qquad \qquad \qquad \qquad \left. + \left.\frac{\partial \sigma_{s,\cA}}{\partial s}\left(t\right)\right\vert_{s=1/2} \right)
    P_{\frac{k-\ell-1}{2}}^{(0,\ell-1)}\left( 1-\frac{2tN^{[M]}}{mD} \right).
    \end{align*}
We conclude that 
\begin{multline*}
    C_\psi \overline{S_{\cA,1}'(1/2)} m^{\frac{k-1}{2}} = (-1)^{\ell} \chi(\sqrt{-D}) m^{\frac{k-\ell-1}{2}} \\
    \cdot\sum_{1 \leq t < \frac{mD}{N^{[M]}}} 
    r_{\cA,\bar\psi}(mD-tN^{[M]})
    \left(\log\left( \frac{tN^{[M]}}{D} \right)\sigma_{1/2,\cA}\left(t\right) + \left.\frac{\partial \sigma_{s,\cA}}{\partial s}\left(t\right)\right\vert_{s=1/2} \right)
    P_{\frac{k-\ell-1}{2}}^{(0,\ell-1)}\left( 1-\frac{2tN^{[M]}}{mD} \right). 
\end{multline*}
Using \cref{lemma:I_tilde_eval_at_points} and \cref{lemma:I_tilde_derivative_eval_at_half}, for $t \geq 1$ we have 
    \[
    \tilde I_{1/2}\left( \frac{mD}{mD+tN^{[M]}}\right)=0
    \]
    and 
    \[
    \frac{\partial}{\partial s} \left. \tilde I_s \left( \frac{mD}{mD+tN^{[M]}} \right) \right\vert_{s=1/2} =  - i^k D^{\frac\ell2}\left(\frac{mD+tN^{[M]}}{mD}\right)^{\frac\ell2} C_\psi^{-1} 2Q_{\frac{k-\ell-1}{2}}^{(0,\ell-1)}\left(1+\frac{2tN^{[M]}}{mD}\right).
    \]
It follows that 
\begin{align*}
        S'_{\cA,2}(1/2)&= \frac{-\bar\chi(\sqrt{-D})}{C_\psi m^{\frac{\ell}{2}}} 
    \sum_{t\geq 1} 
    r_{\cA,\psi}(mD+tN^{[M]})
    \sigma_{1/2,\cA}\left(-t\right)
    2Q_{\frac{k-\ell-1}{2}}^{(0,\ell-1)}\left(1+\frac{2tN^{[M]}}{mD}\right).
    \end{align*}
We conclude that 
\begin{multline*}
    C_\psi \overline{S_{\cA,2}'(1/2)} m^{\frac{k-1}{2}} \\
    = (-1)^\ell\chi(\sqrt{-D}) m^{\frac{k-\ell-1}{2}}
    \sum_{t\geq 1} 
    r_{\cA,\bar\psi}(mD+tN^{[M]})
    \sigma_{1/2,\cA}\left(-t\right)
    2Q_{\frac{k-\ell-1}{2}}^{(0,\ell-1)}\left(1+\frac{2tN^{[M]}}{mD}\right). 
\end{multline*}
    
The fourth term is only relevant when $\ell=1$ and $\fm=1$. Using the fact that $\Js_{1/2, \cA}\left( \frac{mD}{N} \right)=0$ in this case (by \eqref{eq:sigma_trivial_1/2} in \Cref{FEsigma}), we see that
\begin{align*}
    t_{m,4}'(1/2)&=i^{k}
            \frac{m^{- \frac{\ell}{2}}}{\sqrt{D}} \sum_{\cA \in \Cl_K}
            b_\cA(0)
            \left. \frac{\partial \Js_{s, \cA}}{\partial s}\left( \frac{mD}{N} \right)\right\vert_{s=1/2} \\
            &\overset{\ref{lem:der_sigma}}{=}i^{k}
            \frac{m^{- \frac{\ell}{2}}}{\sqrt{D}} \sum_{\cA \in \Cl_K}
            b_\cA(0)
            \tilde\sigma_\cA\left( \frac{mD}{N} \right),
\end{align*}
so that 
\begin{align*}
C_\psi \overline{t_{m,4}'(1/2)} m^{\frac{k-1}{2}}&=
            i^{k+\ell-1} m^{\frac{k-\ell-1}{2}} \sum_{\cA \in \Cl_K}
            r_{\cA,\bar\psi}(0)
             \tilde\sigma_\cA\left( \frac{mD}{N} \right)  \\
             &= (-1)^{\frac{k+\ell-1}{2}} m^{\frac{k-\ell-1}{2}} \sum_{\cA \in \Cl_K}
            r_{\cA,\bar\psi}(0)
             \tilde\sigma_\cA\left( \frac{mD}{N} \right) \\
             &= (-1)^\ell (-1)^{\frac{k-\ell-1}{2}} m^{\frac{k-\ell-1}{2}} \sum_{\cA \in \Cl_K}
            r_{\cA,\bar\psi}(0)
             \tilde\sigma_\cA\left( \frac{mD}{N} \right) \\
             &= (-1)^\ell m^{\frac{k-\ell-1}{2}} \sum_{\cA \in \Cl_K}
            r_{\cA,\bar\psi}(0)
             \tilde\sigma_\cA\left( \frac{mD}{N} \right)P_{\frac{k-\ell-1}{2}}^{(0,\ell-1)}\left( -1 \right),
\end{align*}
since $P_{\frac{k-\ell-1}{2}}^{(0,\ell-1)}\left( -1 \right)=(-1)^{\frac{k-\ell-1}{2}}$ by \eqref{eq:Jacobi_polynomial_eval_neg_one}.
Since $\sigma_{1/2,\cA}(mD/N)=0$ in the unramified case of \eqref{eq:sigma_trivial_1/2}, we can group $C_\psi \overline{t_{m,4}'(1/2)} m^{\frac{k-1}{2}}$ with the terms arising from $C_\psi \overline{S_{\cA,1}'(1/2)} m^{\frac{k-1}{2}}$ (it corresponds specifically to the term with $t=mD/N$).

Summing up the relevant terms, adjusting for the constant in the theorem, and applying Lemmas \ref{lem:sigma_upsilon} and \ref{lem:der_sigma} completes the proof. The last equality is obtained by applying \Cref{prop:Lcompare}.
\end{proof}

\appendix

\section{Poisson summation}\label{s:poisson}

We collect some definitions and results that are tailored to suit the needs of this paper.

\begin{definition}
    Given a function $f\in L^1(\C)$, its associated Fourier transform is defined by
    \begin{equation*}
        \hat{f}(z)=\int_{\C} f(w)e(-\Re(\bar{z}w))dw.
    \end{equation*}
\end{definition}

\begin{lemma}[Fourier inversion]
    Let $f \in L^1(\C)$ with $\hat{f}\in L^1(\C)$. Then $f(-w)=\hathat{f}(w)$.
\end{lemma}

\begin{lemma}\label{lem:Fourier_shift}
    Let $\lambda \in \C$ and $f \in L^1(\C)$. Define $F \in L^1(\C)$ via $F(w) = f(w + \lambda)$. Then
    \begin{equation*}
        \hat{F}(z) = \hat{f}(z) e(\Re(\bar{z} \lambda)).
    \end{equation*}
\end{lemma}

\begin{lemma}\label{lemma:f_t_C_transform}
    Given $t\in \mathbb{N}$ and $C\in \Q$ define 
    \begin{equation*}
        f_{t, C}(z) = z^t e^{2 \pi i |z|^2 C}.
    \end{equation*}
    Then its Fourier transform is given by
    \begin{equation*}\label{eq:f_t_C_transform}
        \hat{f}_{t,C}(z)
            =\frac{i}{(2C)^{t+1}} z^t e\left( \frac{-\vert z\vert^2}{4C}\right).
    \end{equation*}
\end{lemma}

\begin{definition}
    Let $\Lambda \subseteq \C$ be a lattice. Then we define its dual lattice by
    \begin{equation*}
        \Lambda^\vee
            := \{ u\in \R^2 \mid \langle u,v \rangle\in \Z, \forall v\in \Lambda  \}
            = \{ z\in \C \mid \Re(\bar{z}w)\in \Z, \forall w\in \Lambda \}.
    \end{equation*}
\end{definition}

Let $\cO$ denote the ring of integers of an imaginary quadratic field of discriminant $\Delta_K$.

\begin{lemma}\label{lemma:ideal_covol_and_dual}
    Let $\fa \trianglelefteq \oh$ be an ideal.
    Then $\covol(\fa) = \frac{\sqrt{|\Delta_K|}}{2}  \Nm(\fa)$ and $\fa^\vee = 2 \bar \fa^{-1} \fd^{-1}$.
\end{lemma}

\begin{proposition}[Poisson summation]\label{prop:poisson_summation}
    Let $\Lambda \subseteq \C$ be a lattice and $f \in L^1(\C)$ with $\hat f \in L^1(\C)$.
    Then
    \begin{equation*}
            \sum_{w \in \Lambda} f(w)=\frac{1}{\covol(\Lambda)} \sum_{z\in \Lambda^\vee} \hat{f}(z).
    \end{equation*}
\end{proposition}

\begin{corollary}\label{cor:Poisson_fourier_inversion}
    Let $f \in L^1(\C)$ with $\hat{f} \in L^1(\C)$. Fix a lattice $\Lambda \subseteq \C$ and a point $\lambda \in \C$.
    Then
    \begin{equation*}
        \sum_{w \in \Lambda} f(w+\lambda)=\frac{1}{\covol(\Lambda)} \sum_{z\in \Lambda^\vee} \hat{f}\left(z\right)e\left( \Re\left(\bar{z}\lambda\right)\right),
    \end{equation*}
    and via Fourier inversion
    \begin{equation*}
        \sum_{w\in \Lambda^\vee}
            f\left(w\right)
            e\left( \Re\left(\bar{w}\lambda\right)\right)
        = \covol(\Lambda)
            \sum_{z \in \Lambda}
            \hat{f}( z-\lambda).
    \end{equation*}
\end{corollary}

\begin{theorem}[Twisted Poisson summation]\label{thm:twisted_poisson}
    Let $f \in L^1(\C)$ with $\hat{f} \in L^1(\C)$.
    Let $\chi : (\oh/\fm)^\times \to S^1$ be of conductor $\ff$ and suppose that $\rad(\ff) = \rad(\fm)$.
    Fix a non-zero ideal $\Lambda \trianglelefteq \oh$ and an element $\lambda \in \oh$.
    Finally, fix $\beta \in (\fd \ff)^{-1}$ such that $(\beta \fd \ff, \ff) = 1$.
    Then
    \begin{equation*}\label{eq:twisted_poisson}
        \sum_{\mu\in \Lambda}
            \chi(\mu+\lambda)
            f(\mu+\lambda)
        =
        \frac{\covol(\Lambda)^{-1}}{\tau_{\bar\chi}(\beta)}
        \sum_{\gamma \in (\oh/\fm)^\times}
            \bar\chi(\gamma)
        \sum_{\nu\in\Lambda^{\vee}}
            \hat{f}(\nu-2\overline{\beta\gamma})
            e(\Re(\nu\bar{\lambda})).
    \end{equation*}
\end{theorem}
\begin{proof}
We write $F(w):=f(w+\lambda)$. We calculate
\begin{align*}
    \sum_{\mu\in \Lambda}
        \chi(\mu+\lambda)
        f(\mu+\lambda)
    &\overset{\eqref{eq:character_as_gauss_sum}}{=}
        \frac{1}{\tau_{\bar\chi}(\beta)}
        \sum_{\gamma \in (\oh/\fm)^\times}
            \bar\chi(\gamma)
        \sum_{\mu\in \Lambda}
            F(\mu)
            e(\Tr(\beta\gamma(\mu+\lambda))) \\
    &=
        \frac{1}{\tau_{\bar\chi}(\beta)}
        \sum_{\gamma \in (\oh/\fm)^\times}
            \bar\chi(\gamma)
            e(\Re(2\beta\gamma \lambda))
        \sum_{\mu\in (\Lambda^\vee)^\vee}
            F(\mu)
            e(\Re(2\beta\gamma \mu)) \\
    &=
        \frac{1}{\tau_{\bar\chi}(\beta)}
        \sum_{\gamma \in (\oh/\fm)^\times}
            \bar\chi(\gamma)
            e(\Re(2\beta \gamma \lambda))
        \sum_{\mu\in (\Lambda^\vee)^\vee}
            F(\mu)
            e(\Re(\bar{\mu}  2\overline{\beta \gamma})) \\
    &\overset{\eqref{cor:Poisson_fourier_inversion}}{=}
        \frac{\covol(\Lambda^{\vee})}{\tau_{\bar\chi}(\beta)}
        \sum_{\gamma \in (\oh/\fm)^\times}
            \bar\chi(\gamma)
            e(\Re(2\beta \gamma \lambda))
        \sum_{\nu\in\Lambda^{\vee}}
        \hat{F}(\nu-2\overline{\beta\gamma}) \\
    &\overset{\eqref{lem:Fourier_shift}}{=}
        \frac{\covol(\Lambda)^{-1}}{\tau_{\bar\chi}(\beta)}
        \sum_{\gamma \in (\oh/\fm)^\times}
            \bar\chi(\gamma)
            e(\Re(2\beta \gamma \lambda))
        \sum_{\nu\in\Lambda^{\vee}}
            \hat{f}(\nu-2\overline{\beta\gamma})
            e(\Re((\bar{\nu}-2\beta\gamma)\lambda)) \\
    &=
        \frac{\covol(\Lambda)^{-1}}{\tau_{\bar\chi}(\beta)}
        \sum_{\gamma \in (\oh/\fm)^\times}
            \bar\chi(\gamma)
        \sum_{\nu\in\Lambda^{\vee}}
            \hat{f}(\nu-2\overline{\beta\gamma})
            e(\Re(\nu\bar{\lambda})).
\end{align*}
\end{proof}

In the special case where $\Lambda$ is contained in some divisor $\fm'$ of $\fm$, we can factor out part of the character. That leads to the following theorem. 

First a bit of notation. For any factorization $\fm = \fm_1  \fm_2$ into coprime ideals, there is a factorization of $\chi$ into a product of characters $\chi_1 \chi_2$ of conductors $\fm_1$ and $\fm_2$ respectively. Indeed, by the Chinese Remainder Theorem, there is an isomorphism of groups $(\oh/\fm)^\times\simeq (\oh/\fm_1)^\times\times (\oh/\fm_2)^\times$, and we define $\chi_i(x)=\chi(\tilde x)$ where $\tilde x$ represents the unique class modulo $\fm$ such that $\tilde x \equiv x \pmod{\fm_i}$ and $\tilde x \equiv 1 \pmod{\fm_j}$ for $j\neq i$. The characters $\chi_i$ are clearly primitive whenever $\psi$ is primitive. If $x\in \oh$ satisfies $x \equiv x_i \pmod{\fm_i}$ for $i=1,2$, then it is equally clear that $\chi(x)=\chi_1(x_1)\chi_2(x_2)$.

\begin{theorem}[Doubly twisted Poisson summation]\label{thm:doubly_twisted_poisson}
    Let $f \in L^1(\C)$ with $\hat{f} \in L^1(\C)$.
    Let $\chi : (\oh/\fm)^\times \to S^1$ be of conductor $\fm$.
    Fix a non-zero ideal $\Lambda \trianglelefteq \oh$ and an element $\lambda \in \oh$.
    Factor $\fm = \fm_1  \fm_2$ into coprime ideals such that $\Lambda \subseteq \fm_2$, and factor $\chi=\chi_1 \chi_2$ accordingly.
    Finally, fix $\beta \in (\fd\fm_1)^{-1}$ such that $(\beta \fd\fm_1, \fm_1) = 1$.
    Then
    \begin{equation*}\label{eq:doubly_twisted_poisson}
        \sum_{\mu\in \Lambda}
            \chi(\mu+\lambda)
            f(\mu+\lambda)
        =
        \frac{\covol(\Lambda)^{-1} \chi_2(\lambda)}{\tau_{\bar\chi_1}(\beta)}
        \sum_{\gamma \in (\oh/\fm_1)^\times}
            \bar\chi_1(\gamma)
        \sum_{\nu\in\Lambda^{\vee}}
            \hat{f}(\nu-2\overline{\beta\gamma})
            e(\Re(\nu\bar{\lambda})).
    \end{equation*}
\end{theorem}
\begin{proof}
First observe that
\begin{equation*}
        \sum_{\mu\in \Lambda}
        \chi(\mu+\lambda)
        f(\mu+\lambda)
    = \sum_{\mu\in \Lambda}
        \chi_1(\mu+\lambda)
        \chi_2(\mu+\lambda)
        f(\mu+\lambda) \\
    = \chi_2(\lambda)
        \sum_{\mu\in \Lambda}
        \chi_1(\mu+\lambda)
        f(\mu+\lambda).
\end{equation*}
Now apply \Cref{thm:twisted_poisson}.
\end{proof}

\section{Explicit formulas for some finite sums} \label{app:finite_sums}

Let $D \equiv 3 \pmod{4}$ and $K = \Q(\sqrt{-D})$ so that $\Delta_K=-D$. Let $\fm \trianglelefteq \cO$ be any integral ideal. Let $\chi : (\cO/\fm)^\times \to S^1$ be a character of conductor $\ff$.
Let $M = \Nm(\fm)$ be the norm of the modulus and $F = \Nm(\ff)$ the norm of the conductor. Assume that $\mathrm{rad}(\fm)=\mathrm{rad}(\ff)$.

Consider a factorization $\fd = \fd_1  \fd_2$ of the different into ideals with respective norms $\delta_1$ and $\delta_2$ such that $D=\delta_1\delta_2$.
Let $c \in \Z$ be divisible by $\delta_2 M$ and coprime to $\delta_1$ and let $a \in \Z$ be coprime to $c$.
Write $c = \delta_2 \tilde{c}$.
Let $\fa \trianglelefteq \cO$ be an integral ideal with $(\fa, \fd_2 \tilde{c}) = 1$ and let $A:=\Nm(\fa)$ and $Q_\fa(\lambda):=N_{K/\Q}(\lambda)/\Nm(\fa)\in \Z_{\geq 1}$ for all $\lambda\in \fa$.

For $\nu \in (\fa \fd_1)^{-1}$, consider the following sum
\begin{equation*}
    C_\chi(\fd_2, c, \nu) := \sum_{\lambda \in \fa/\fa \fd_2 \tilde{c}}
        \chi(\bar \lambda)
            e_{c}(a Q_\fa(\lambda) + \Tr(\lambda \nu)),
\end{equation*}
where $e_c(x):=e^{\frac{2\pi i x}{c}}$. Special cases of this sum appear in \cref{s:weakm} and \cref{s:SL2}.
The goal of this appendix is to prove the following result (we restate all assumptions for convenience of the reader):

\begin{theorem}  \label{thm:appendix_sum}
Let $D \equiv 3 \pmod{4}$ and $K = \Q(\sqrt{-D})$ so that $\Delta_K=-D$. Let $\fm \trianglelefteq \cO$ be any integral ideal. Let $\chi : (\cO/\fm)^\times \to S^1$ be a character of conductor $\ff$.
Let $M := \Nm(\fm)$ be the norm of the modulus. 
Consider a factorization $\fd = \fd_1  \fd_2$ of the different into ideals with respective norms $\delta_1$ and $\delta_2$ such that $D=\delta_1\delta_2$.
Let $c \in \Z$ be divisible by $\delta_2 M$ and coprime to $\delta_1$ and let $a \in \Z$ be coprime to $c$.
Write $c = \delta_2 \tilde{c}$.
Let $\fa \trianglelefteq \cO$ be an integral ideal with $(\fa, \fd_2 \tilde{c}) = 1$ and let $A:=\Nm(\fa)$.
Let $\lambda_0 \in \fa$ such that $(\lambda_0 \fa^{-1}, \fd_2 \tilde{c}) = 1$ and set $R := a  \Nm(\lambda_0)/A$.
Let $R^*$ denote an inverse of $R$ modulo $c$ divisible by $\delta_1$.
Assume that $\mathrm{rad}(\fm)=\mathrm{rad}(\ff)$. Then, for all $\nu \in (\fa \fd_1)^{-1}$, we have
\begin{equation*}
    C_\chi(\fd_2, c, \nu) = C \chi(-R^*\Nm(\lambda_0) \nu) e_c(-R^* \Nm(\lambda_0 \nu)),
\end{equation*}
with 
\[
C=(-1)^{\frac{\tilde c_{[\delta_2]}-1}{2}\cdot \frac{\delta_2-3}{2}} 
    \frac{c}{\sqrt{\delta_2}}   \kappa(\delta_2) 
     \Kchar_{\delta_2}(c^{[\delta_2]}R)  \left( \frac{\delta_1}{\tilde c_{[\delta_2]}} \right)\epsilon_K(c^{[\delta_2]}).
\]
Moreover, we have the simplified formula
    \[
    \chi(-R^*\Nm(\lambda_0) \nu)=\chi(-A)\bar\chi(a)\chi(\nu).
    \]
\end{theorem}

\begin{proof}
    Combine \cref{lem:C_sum_general} and \cref{lem:cst_C_general} proved below.
\end{proof}

We first consider the special case where $\fm = 1$.

\begin{lemma}\label{lem:C_sum_m_1}
    With notations as above, assume that $\fm = 1$.
    Let $\lambda_0 \in \fa$ such that $(\lambda_0 \fa^{-1}, \fd_2 \tilde{c}) = 1$ and define $R = a  \Nm(\lambda_0)/A$.
    Let $R^*$ denote an inverse of $R$ modulo $c$ divisible by $\delta_1$.
    Then, we have
    \begin{equation*}
        C_1(\fd_2, c, \nu) = C_{\tilde c}(R)  e_c (-R^* \Nm(\lambda_0 \nu)),
    \end{equation*}
    where
    \begin{equation}\label{def:cst_Cbis}
    C_{\tilde c}(R):=\sum_{v \in \oh/\fd_2 \tilde{c}}
            e_c (R\Nm(v)).
\end{equation}
\end{lemma}

\begin{proof}
    We want to evaluate
    \begin{equation*}
        C_1(\fd_2, c, \nu) = \sum_{\lambda \in \fa/\fa \fd_2 \tilde{c}}
            e_c(a Q_\fa(\lambda) + \Tr(\lambda \nu)).
    \end{equation*}
    There is a correspondence between $\oh/\fd_2 \tilde{c}$ and $\fa/\fa \fd_2 \tilde{c}$ given by $v \leftrightarrow \lambda_0 v$.
It follows that
\begin{equation*}
    C_1(\fd_2, c, \nu) =
        \sum_{v \in \oh/\fd_2 \tilde{c}}
        e_c \left(
            R \Nm(v) + \Tr\left(\lambda_0 v \nu\right)
        \right).
\end{equation*}
The trace $\Tr(\lambda_0 v \nu)$ lies in $\Z$, as $\lambda_0 v \nu \in \fd_1^{-1} \subseteq \fd^{-1}$. 
Moreover, $R$ is coprime to $c$ since $a$ is coprime to $c$ and $\lambda_0 \fa^{-1}$ is coprime to $\fd_2 \tilde{c}$. In particular, $R$ admits an inverse $R^*$ modulo $c$ that is divisible by $\delta_1$.
Then
    \begin{equation*}
        e_c (R \Nm(v) + \Tr(\lambda_0 v \nu)) =
        e_c (R \Nm(v) + R \Tr(R^* \lambda_0 v \nu)) = e_c (R \Nm(v + R^*\overline{\lambda_0 \nu}) - R^*\Nm(\lambda_0 \nu)).
    \end{equation*}
In the first equality, we used the equality $R R^*  \Tr(\lambda_0 v \nu) = \Tr(\lambda_0 v \nu) + c\Z$.
In the second, we used the equality $\Nm(x + y) = \Nm(x) + \Nm(y) + \Tr(x \bar{y})$.
In the third, we used the identity
\begin{equation*}
    R \Nm(R^* \lambda_0 \nu)
    = R  (R^*)^2  \Nm(\lambda_0 \nu)
    = (1 + c\Z)  R^*  \Nm(\lambda_0 \nu)
    = R^* \Nm(\lambda_0 \nu) + c\Z,
\end{equation*}
valid since $\Nm(\lambda_0 \nu)\in \frac{1}{\delta_1}\Z$ and $\delta_1 \mid R^*$.
We deduce that
\begin{align*}
    C_1(\fd_2, c, \nu) &=
    e_c (-R^* \Nm(\lambda_0 \nu))
    \sum_{v \in \oh/\fd_2 \tilde{c}}
        e_c (R\Nm(v + R^*\overline{\lambda_0 \nu})) \\
    &= 
    e_c (-R^* \Nm(\lambda_0 \nu))
        \sum_{v \in \oh/\fd_2 \tilde{c}}
            e_c (R\Nm(v)),
\end{align*}
as desired, where we observed that
$R^* \overline{\lambda_0 \nu} \in R^* \fd_1^{-1}=R^*\delta_1^{-1}\fd_1 \subseteq \fd_1 \subseteq \cO$.
\end{proof}

\begin{lemma}\label{lem:C_sum_general}
    Assume that $\mathrm{rad}(\fm)=\mathrm{rad}(\ff)$. Then
    \begin{equation*}
        C_\chi(\fd_2, c, \nu) = C_{\tilde c}(R) \chi(-R^*\Nm(\lambda_0) \nu) e_c(-R^* \Nm(\lambda_0 \nu)),
    \end{equation*}
    with $C_{\tilde c}(R)$ defined by \eqref{def:cst_Cbis}. Moreover, we have the simplified formula
    \[
    \chi(-R^*\Nm(\lambda_0) \nu)=\chi(-A)\bar\chi(a)\chi(\nu).
    \]
\end{lemma}
\begin{proof}
    Let $\beta \in (\fd \ff)^{-1}$ with $(\beta \fd \ff, \ff) = 1$. Then
    \begin{align*}
        C_\chi(\fd_2, c, \nu) 
        \overset{\ref{coro:Gauss}}&{=}
            \frac{1}{\tau_{\bar \chi}(\beta)}
            \sum_{\lambda \in \fa/\fa \fd_2 \tilde{c}}
            \sum_{\gamma \in (\cO/\fm)^\times}
            \bar \chi(\gamma)
            e(\Tr(\gamma \bar \lambda \beta))
            e_c(a Q_\fa(\lambda) + \Tr(\lambda \nu)) \\
        &=
            \frac{1}{\tau_{\bar \chi}(\beta)}
            \sum_{\gamma \in (\cO/\fm)^\times}
            \bar \chi(\gamma)
            \sum_{\lambda \in \fa/\fa \fd_2 \tilde{c}}
            e_c(a Q_\fa(\lambda) + \Tr(\lambda (\nu + c \overline{\beta \gamma})) \\
        &=
            \frac{1}{\tau_{\bar \chi}(\beta)}
            \sum_{\gamma \in (\cO/\fm)^\times}
            \bar \chi(\gamma)
            C_1(\fd_2, c, \nu + c \overline{\beta \gamma}).
    \end{align*}
    Note that $c \bar \beta \in \fd_2 \bar \ff  (\fd \bar\ff)^{-1} = \fd_1^{-1} \subseteq (\fa \fd_1)^{-1}$, so that $\nu + c \overline{\beta \gamma}\in (\fa \fd_1)^{-1}$.
    By \cref{lem:C_sum_m_1}, we thus see that
    \begin{equation*}
        C_\chi(\fd_2, c, \nu) =
            \frac{C_{\tilde c}(R)}{\tau_{\bar\chi}(\beta)}
    \sum_{\gamma \in (\cO/\fm)^\times}
        \bar\chi(\gamma) e_c (-R^* \Nm(\lambda_0 (\nu + c \overline{\gamma \beta})).
    \end{equation*}
Next, we note that
\begin{align*}
    e_c(-R^* \Nm(\lambda_0 (\nu + c \overline{\gamma \beta}))) &=
    e_c(-R^* \Nm(\lambda_0 \nu))
    e_c(-R^* \Tr(\Nm(\lambda_0) \nu c \gamma \beta))
    e_c(-R^* \Nm(\lambda_0 c \overline{\gamma \beta})) \\
    &= e_c(-R^* \Nm(\lambda_0 \nu)) e(-R^* \Tr(\Nm(\lambda_0) \nu \gamma \beta)).
\end{align*}
Here we used that $\Nm(c \bar\beta) \in \frac{c}{\delta_1}\Z$ and that $R^*$ is divisible by $\delta_1$ to conclude that $e_c(-R^* \Nm(\lambda_0 c \overline{\gamma \beta}))=1$.
It follows that
\begin{align*}
C_\chi(\fd_2, c, \nu)&=\frac{C_{\tilde c}(R)}{\tau_{\bar\chi}(\beta)} e_c(-R^* \Nm(\lambda_0 \nu))
    \sum_{\gamma \in (\cO/\fm)^\times}
        \bar\chi(\gamma) e(-R^* \Tr(\Nm(\lambda_0) \nu \gamma \beta)) \\
    &= C_{\tilde c}(R) e_c(-R^* \Nm(\lambda_0 \nu))
    \frac{\tau_{\bar \chi}(-R^*\Nm(\lambda_0) \nu \beta)}{\tau_{\bar\chi}(\beta)} \\
    &= C_{\tilde c}(R)  \chi(-R^* \Nm(\lambda_0) \nu)  e_c(-R^* \Nm(\lambda_0 \nu)).
\end{align*}
In the last line, we used \cref{coro:Gauss}, which requires $\mathrm{rad}(\fm)=\mathrm{rad}(\ff)$.
Recalling that $R=a  \Nm(\lambda_0)/A$, we see that $\chi(-R^*\Nm(\lambda_0) \nu)=\chi(-R^*R A\nu)\bar\chi(a)=\chi(-A)\bar\chi(a)\chi(\nu)$. 
We thus deduce that
$
C_{\chi}(\nu)=C_{\tilde c}(R) e_c(-R^* \Nm(\lambda_0 \nu))  \chi(-A)\bar\chi(a)\chi(\nu).
$
\end{proof}

It remains to evaluate sums of the form
\begin{equation}\label{sum:Cc}
   C_{\tilde c}(t) := \sum_{v \in \cO/\fd_2 \tilde c} e_{\tilde{c} \delta_2}(t \Nm(v)),
\end{equation}
with $\tilde c\in \Z$ and $t\in \Z$.
In fact, taking $t=R$ gives the sum defined by \eqref{def:cst_Cbis}.

To evaluate \eqref{sum:Cc}, we must first be able to evaluate sums of the form
\begin{equation*}
    S_c(t) := \sum_{v \in \cO/(c)} e_c(t \Nm(v)),
\end{equation*}
with $c,t\in \Z$.
We first need the special case where $c$ is a power of 2. In the proof we will use properties of generalized quadratic Gauss sums defined for integers $k,l \in \Z$ and $m\in \mathbb{N}$ by
    \begin{equation}\label{genGausssum}
    G(k,l,m):=\sum_{r=0}^{m-1} e_m(kr^2+lr).
    \end{equation}
    We record the following explicit formula as a lemma:
    \begin{lemma}\label{lem:wiki}
        Let $k,l\in \Z$ and $m>0$ with $m$ odd and $\gcd(k,m)=1$. Let $\psi(k)$ denote an integer such that $4\psi(k)k\equiv 1 \pmod m$. Then 
        \[
        G(k,l,m)=\kappa(m)\sqrt{m} \left( \frac{k}{m} \right) e_m(-\psi(k)l^2), 
        \]
        where we use $\kappa$ from \eqref{def:kappa} extended to all odd integers.
    \end{lemma}

    \begin{proof}
        Observe that $2,k\in (\Z/m\Z)^\times$, so we can complete the square: 
        \begin{multline*}
            G(k,l,m)=\sum_{r=0}^{m-1} e_m((4k)^{-1} ((2kr+l)^2-l^2)=e_m(-\psi(k)l^2)\sum_{r=0}^{m-1} e_m(\psi(k)(2kr+l)^2)\\
            =e_m(-\psi(k)l^2)\sum_{s=0}^{m-1} e_m(\psi(k)s^2)=e_m(-\psi(k)l^2)G(\psi(k), 0, m)=e_m(-\psi(k)l^2)\kappa(m)\sqrt{m} \left( \frac{\psi(k)}{m}  \right),
        \end{multline*}
        where in the last equality, we used the formula \cite[(3.38)]{Iwaniec2004:analytic} for classical quadratic Gauss sums. 
     \end{proof}

\begin{lemma}\label{lem:cst_S_power_2}
    Let $n \geq 1$ and let $t \in \Z$ be odd. Then
    \begin{equation*}
        S_{2^n}(t) = 2^n \Kchar(2^n).
    \end{equation*}
\end{lemma}

\begin{proof}
We start by observing that
\begin{equation*}
    S_{2^n}(t)
    = \sum_{v \in \cO/(2^n)} e_{2^n}(t \Nm(u)) = \sum_{a, b \in \Z/2^n\Z}
        e_{2^n}(t (a^2 + ab + \tfrac{1 + D}{4} b^2)).
\end{equation*}
In the case that $n = 1$, one can reduce the sum to
\begin{equation*}
    e_2(0) + e_2(1) + e_2(\tfrac{1 + D}{4}) + e_2(\tfrac{1 + D}{4}) = 2  e_2(\tfrac{1 + D}{4}) =  2  \Kchar(2).
\end{equation*}
We will now assume that $n \geq 2$.
Write
\begin{equation*}
    f(a, b) = e_{2^n}(t (a^2 + ab + \tfrac{1 + D}{4} b^2)).
\end{equation*}
Fix a $b \in \Z/2^n \Z$. As $2n - 2 \geq n$, we see for any $a \in \Z/2^n\Z$ that
\begin{align*}
    f(a + 2^{n - 1}, b) &= e_{2^n}(t(a^2 + 2^n + 2^{2n -2} + ab + 2^{n - 1}b + \tfrac{1 + D}{4} b^2)) \\
       &= e_{2^n}(2^{n-1} t b)  e_{2^n}(t(a^2 + ab + \tfrac{1 + D}{4} b^2)) \\
       &= (-1)^b f(a, b).
\end{align*}
Note that $(-1)^b = -1$ if and only if $b \in 1 + 2\Z/2^n\Z$.
As a result, we see that for fixed $b \in 1 + 2\Z/2^n\Z$, the terms for each $a$ vanish in pairs.
For fixed $b \in 2\Z/2^n\Z$, we can pair up $f(a, b)$ with $f(a + 2^{n-1}, b)$ to reduce a sum over $a \in \Z/2^n\Z$ to a sum over $a \in \Z/2^{n-1}\Z$.
We deduce that
\begin{align*}
    S_{2^n}(t)
    &= 2 \sum_{b \in 2\Z/2^n\Z}
        \sum_{a \in \Z/2^{n-1}\Z}
        e_{2^n}(t(a^2 + ab + \tfrac{1 + D}{4} b^2)) \\
    &= 2 \sum_{b \in \Z/2^{n-1}\Z}
        \sum_{a \in \Z/2^{n-1}\Z}
        e_{2^n}(t(a^2 + 2ab +  (1 + D) b^2)) \\
    &= 2 \sum_{b \in \Z/2^{n-1}\Z}
        \sum_{a \in \Z/2^{n-1}\Z}
        e_{2^n}(t((a + b)^2 + Db^2)) \\
    &= 2 \sum_{u \in \Z/2^{n-1}\Z}
            e_{2^n}(tu^2)
          \sum_{v \in \Z/2^{n-1}\Z}
            e_{2^n}(tDv^2).
\end{align*}

Using the fact that each exponent is invariant under $u \mapsto u + 2^{n - 1}$, it becomes clear that each sum is half a (generalized) quadratic Gauss sum \eqref{genGausssum}:
\begin{align*}
    G(t, 0,  2^n)=\sum_{u \in \Z/2^n \Z} e_{2^n}(t u^2) = (1 + i)  \kappa(t)^{-1}   2^\frac{n}{2}  \left( \frac{2^n}{t} \right),
\end{align*}
where we recall the (extended) notation \eqref{def:kappa}:
\begin{equation*}
    \kappa(t) = \begin{cases}
        1 & \text{if } t \equiv 1 \pmod{4}, \\
        i & \text{if } t \equiv 3 \pmod{4}.
    \end{cases}
\end{equation*}
We conclude that
\begin{equation*}
    S_{2^n}(t) = 2  (1 + i)^2  i^{-1}  2^{n - 2}  \left( \frac{2^n}{t} \right)  \left( \frac{2^n}{tD} \right) = 2^n  \left( \frac{2^n}{D} \right) = 2^n  \left( \frac{-D}{2^n} \right)=2^n \epsilon_K(2^n).
\end{equation*}
Here we used the identity $\kappa(t) \kappa(tD) = i$, which holds since exactly one of $t$ and $tD$ is equivalent to $1$ mod $4$ as $D\equiv 3 \pmod 4$ by assumption.
\end{proof}

\begin{lemma}\label{lem:cst_S_odd}
    Let $c \in \Z$ be odd such that $\gcd(c,D)=1$ and let $t \in \Z$ such that $\gcd(t,c)=1$.
    Then
    \begin{equation*}
        S_c(t) = c  \epsilon_K(c).
    \end{equation*}
\end{lemma}

\begin{proof}
Begin by noting that 
$S_c(t) = S_{\vert c\vert}(\mathrm{sgn}(c)t)$.
It thus suffices to prove the lemma for positive $c$: if $c<0$, then
\[
S_c(t) = S_{\vert c\vert}(-t)=\vert c\vert \epsilon_K(\vert c\vert)=-c\epsilon_K(-c)=c\epsilon_K(c),
\]
since $\epsilon_K(-1)=-1$. Assume now that $c>0$.
As $2$ is invertible in $\Z/c\Z$, it follows that
\begin{align*}
    S_c(t)
    &= \sum_{a, b \in \Z/c\Z} e_{c}(t(a^2 + ab + \tfrac{1 + D}{4} b^2)) = \sum_{a, b \in \Z/c\Z} e_{c}(t((2a)^2 + (2a)(2b) + \tfrac{1 + D}{4} (2b)^2)) \\
    &= \sum_{a, b \in \Z/c\Z} e_{c}(t((2a+b)^2 +D b^2)) = \sum_{u \in \Z/c\Z} e_{c}(tu^2) \sum_{v \in \Z/c\Z} e_{c}(tDv^2) = G(t, 0, c)  G(tD, 0, c),
\end{align*}
where we used the notation \eqref{genGausssum} for (generalized) quadratic Gauss sums.
Two applications of \Cref{lem:wiki} reveal that
\begin{equation*}
    S_c(t) =  \kappa(c) c^\frac{1}{2} \left( \frac{t}{c} \right)
    \kappa(c) c^\frac{1}{2} \left( \frac{t D}{c} \right)
    =
    c \left( \frac{-D}{c} \right)
    = c  \epsilon_K(c).
\end{equation*}
\end{proof}

By using the Chinese Remainder Theorem we deduce the following:
\begin{corollary}\label{cor:cst_S_general}
    Let $c \in \Z$ such that $\gcd(c,D)=1$ and let $t \in \Z$ such that $\gcd(t,c)=1$.
    Then
    \begin{equation*}
        S_c(t) = c  \epsilon_K(c).
    \end{equation*}
\end{corollary}

\begin{proof}
If $c$ is odd, we are done by \cref{lem:cst_S_odd}, so assume that $c$ is even and write $c = 2^n  c'$, where $c'$ is odd.
Let $p, q \in \Z$ with $2^n p + c' q = 1$.
Then $\frac{1}{c} = \frac{p}{c'} + \frac{q}{2^n}$.
Also, note that by the Chinese Remainder Theorem
\begin{align*}
    \cO/c &\cong \cO/2^n \times \cO/c' \\
     u q c' + 2^n pv &\leftrightarrow (u, v)
\end{align*}
Now note that
\begin{equation*}
    \Nm(u q c' + 2^n pv) = \Nm(u q c') + \Nm(2^n pv) + c  \Tr(u \bar v pq).
\end{equation*}
From this, and by using \cref{lem:cst_S_power_2} and \cref{lem:cst_S_odd}, it follows that
\begin{align*}
    S_c(t)
    &=
    \sum_{u \in \cO/2^n}
    \sum_{v \in \cO/c'}
        e_{2^n}(qt \Nm(u q c'))
        e_{c'}(pt \Nm(2^n pv)) \\
    &=
    \left(
        \sum_{u \in \oh/(2^n)}
        e_{2^n}(qt \Nm(u))
    \right)
    \left( 
        \sum_{v \in \oh/(c')}
        e_{c'}(pt\Nm(v))
    \right) \\
    &= S_{2^n}(qt)S_{c'}(pt) = 2^n  \Kchar(2^n)  c'  \epsilon_K(c') = c  \Kchar(c).
\end{align*}
\end{proof}

\begin{lemma}\label{lem:cst_C_pdiv_D}
    Consider a decomposition $D = \delta_1  \delta_2$.
    Let $c \in \Z$ with $\delta_2 \mid c$ and $\ndiv{c}{\delta_2} = \pm 1$ so that $c$ is in particular odd. Write $\tilde{c} = \frac{c}{\delta_2}$ and let $t \in \Z$ such that $\gcd(t, c) = 1$.
    Then, with the notation \eqref{sum:Cc}, we have
    \begin{equation*}
        C_{\tilde{c}}(t) = 
        (-1)^{\frac{\tilde{c}-1}{2}\cdot \frac{\delta_2-3}{2}} 
    \frac{c}{\sqrt{\delta_2}}   \kappa(\delta_2) 
     \Kchar_{\delta_2}(t)  \left( \frac{\delta_1}{\tilde c} \right).
    \end{equation*}
\end{lemma}

\begin{proof}
Begin by noting that 
$C_{\tilde c}(t) = C_{\vert \tilde c \vert}(\mathrm{sgn}(c)t)$.
Suppose that the lemma is true for positive $c$. Then, if $c<0$, we have
\[
C_{\tilde c}(t) = C_{\vert \tilde c \vert}(-t)=(-1)^{\frac{\vert \tilde c \vert-1}{2}\cdot \frac{\delta_2-3}{2}} 
    \frac{\vert c \vert}{\sqrt{\delta_2}}   \kappa(\delta_2) 
     \Kchar_{\delta_2}(-t)  \left( \frac{\delta_1}{\vert \tilde c \vert} \right).
\]
Let $D_2\mid D$ be the fundamental discriminant with $\vert D_2\vert=\delta_2$ and note that $D_2=-\delta_2$ if $\delta_2 \equiv 3\pmod 4$ and $D_2=\delta_2$ if $\delta_2 \equiv 1\pmod 4$. In other words, $\epsilon_{K,\delta_2}(-1)=(-1)^{\frac{\delta_2-1}{2}}$. Since $\delta_1>0$, we have $\left( \frac{\delta_1}{\vert \tilde c \vert} \right)=\left( \frac{\delta_1}{\tilde c} \right)\left( \frac{\delta_1}{-1} \right)=\left( \frac{\delta_1}{\tilde c} \right)$. Thus, we find that
\begin{align*}
    C_{\tilde c}(t) &= -(-1)^{\frac{\delta_2-1}{2}}(-1)^{\frac{- \tilde c -1}{2}\cdot \frac{\delta_2-3}{2}} 
    \frac{c}{\sqrt{\delta_2}}   \kappa(\delta_2) 
     \Kchar_{\delta_2}(t)  \left( \frac{\delta_1}{\tilde c} \right)\\
     &=-(-1)^{\frac{\delta_2-1}{2}}(-1)^{\Big(\frac{- \tilde c -1}{2}+\frac{\tilde{c}-1}{2}\Big)\cdot \frac{\delta_2-3}{2}} \cdot 
    (-1)^{\frac{\tilde{c}-1}{2}\cdot \frac{\delta_2-3}{2}} \frac{c}{\sqrt{\delta_2}}   \kappa(\delta_2) 
     \Kchar_{\delta_2}(t)  \left( \frac{\delta_1}{\tilde c} \right) \\
     &=
    (-1)^{\frac{\tilde{c}-1}{2}\cdot \frac{\delta_2-3}{2}} \frac{c}{\sqrt{\delta_2}}   \kappa(\delta_2) 
     \Kchar_{\delta_2}(t)  \left( \frac{\delta_1}{\tilde c} \right).
\end{align*}
Hence, it suffices to prove the lemma when $c>0$, which we now assume.
There is an exact sequence 
\begin{equation*}
0\to \tilde{c}\oh/\fd_2 \tilde{c} \to \oh/\fd_2 \tilde{c} \to \oh/\tilde{c} \to 0,
\end{equation*}
and thus 
\begin{equation*}
\oh/\fd_2 \tilde{c} = \bigsqcup_{\alpha \in \oh/(\tilde{c})} \left( \alpha + \tilde{c} \oh/\fd_2\tilde{c}\right).
\end{equation*}
Coupled with the identity $\Nm(\alpha + \beta)=\Nm(\alpha) + \Nm(\beta) + \Tr(\alpha \bar\beta)$, we obtain
\begin{equation*}
C_{\tilde c}(t)=\sum_{u \in \cO/\fd_2 \tilde{c}}
        e_{c}(t \Nm(u))=\sum_{\alpha \in \oh/\tilde{c}} \sum_{\beta \in \tilde{c}\oh/\fd_2 \tilde{c}}
        e_{c}(t \Nm(\alpha))e_{c}(t \Nm(\beta))e_{c}(t \Tr(\alpha\bar\beta)).
\end{equation*}
Multiplication by $\tilde{c}$ induces an isomorphism $\oh/\fd_2 \simeq \tilde{c}\oh/\fd_2 \tilde{c}$, so we may write $\beta=\tilde{c}\beta'$ and obtain
\begin{align*}
    C_{\tilde c}(t)
        &=\sum_{\alpha \in \oh/(\tilde{c})} \sum_{\beta \in \oh/\fd_2}
        e_{c}(t \Nm(\alpha))e_{c}(t \Nm(\tilde{c}\beta))e_{c}(t\tilde{c} \Tr(\alpha\bar\beta)) \\
        &=\sum_{\beta \in \oh/\fd_2} e_{\delta_2}(t \tilde{c} \Nm(\beta))
        \sum_{\alpha \in \oh/(\tilde{c})} e_{c}(t \Nm(\alpha)) e_{\delta_2}(t \Tr(\alpha\bar\beta)) \\
        &= \sum_{n \in \Z/\delta_2\Z}
        e_{\delta_2}(t \tilde{c} n^2) \sum_{\alpha \in \oh/(\tilde{c})} e_{c}(t \Nm(\alpha)) e_{\delta_2}(t \Tr(\alpha) n).
\end{align*}
Changing the summation over $\oh/(\tilde{c})$ into a double sum and using the notation \eqref{genGausssum} yields
\begin{align*}
     C_{\tilde c}(t) &=
    \sum_{n \in \Z/\delta_2\Z}
        e_{\delta_2}(t \tilde{c} n^2)
    \sum_{a \in \Z/\tilde{c}\Z}
    \sum_{b \in \Z/\tilde{c}\Z}
        e_{c}(\tfrac{t}{4}((2a + b)^2 + Db^2)
        e_{\delta_2}(t (2a + b) n) \\
    \overset{b \mapsto b - 2a}&{=}
    \sum_{n \in \Z/\delta_2\Z}
        e_{\delta_2}(t \tilde{c} n^2)
    \sum_{a \in \Z/\tilde{c}\Z}
    \sum_{b \in \Z/\tilde{c}\Z}
        e_{c}(\tfrac{t}{4}(b^2 + D(b - 2a)^2)
        e_{\delta_2}(tbn) \\
    &=
    \sum_{n \in \Z/\delta_2\Z}
        e_{\delta_2}(t \tilde{c} n^2)
    \sum_{b \in \Z/\tilde{c}\Z}
        e_{c}(t \tfrac{1 + D}{4}b^2)
        e_{\delta_2}(tbn)
    \sum_{a \in \Z/\tilde{c}\Z}
        e_{c}(tD(a^2 - ab)) \\
    &=
    \sum_{n \in \Z/\delta_2\Z}
        e_{\delta_2}(t \tilde{c} n^2)
    \sum_{b \in \Z/\tilde{c}\Z}
        e_{c}(t \tfrac{1 + D}{4}b^2)
        e_{\delta_2}(tbn)
        G(t \delta_1, -t b \delta_1 , \tilde{c}) \\
    &=
    \sum_{b \in \Z/\tilde{c}\Z}
        e_{c}(t \tfrac{1 + D}{4}b^2)
        G(t \delta_1, -t b \delta_1 , \tilde{c})
    \sum_{n \in \Z/\delta_2\Z}
        e_{\delta_2}(t \tilde{c} n^2)
        e_{\delta_2}(tbn) \\
    &=
    \sum_{b \in \Z/\tilde{c}\Z}
        e_{c}(t \tfrac{1 + D}{4}b^2)
        G(t \delta_1, -t b \delta_1 , \tilde{c})
        G(t \tilde{c}, tb, \delta_2).
\end{align*}
By \cref{lem:wiki}, since $\tilde c>0$ is odd and $\gcd(t\delta_1, \tilde c)=1$ (as $\gcd(t,c)=1$ by assumption and $c=c_{[\delta_2]}c^{[\delta_2]}=c_{[\delta_2]}$ and $\gcd(\delta_1,\delta_2)=1$ since $D$ is square-free), we have
\begin{equation*}
        G(t\delta_1, -tb\delta_1, \tilde{c}) = \kappa(\tilde{c})  \sqrt{\tilde{c}}  \left( \frac{t \delta_1}{\tilde{c}} \right) 
        e_{\tilde{c}}(-\psi_1  t^2 \delta_1^2 b^2),
\end{equation*}
where $\psi_1\in \Z$ such that $4 \psi_1 t \delta_1 \equiv 1 \pmod{\tilde{c}}$.
If we write $\alpha = \gcd(\delta_2, \tilde{c})$ and $\beta = \frac{\delta_2}{\alpha}$, we find that
\begin{equation*}
    G(t \tilde{c}, tb, \delta_2) = \begin{cases}
        \alpha  G(t \tfrac{\tilde{c}}{\alpha}, t\tfrac{b}{\alpha}, \beta) & \text{if } b \equiv 0 \pmod \alpha, \\
        0 & \text{otherwise}.
    \end{cases}
\end{equation*}
Furthermore, in the first case, we see using \cref{lem:wiki} (since $\beta>0$ is odd and $\gcd(t \tfrac{\tilde{c}}{\alpha}, \beta)=1$ due to the fact that $\gcd(t \tfrac{\tilde{c}}{\alpha}, \beta)=\gcd(t,\beta)\mid \gcd(t,\delta_2)\mid \gcd(t,c)=1$) that
\begin{equation*}
    G(t \tfrac{\tilde{c}}{\alpha}, t\tfrac{b}{\alpha}, \beta) =
        \kappa(\beta)  \sqrt{\beta}  \left( \frac{t \tilde{c} / \alpha}{\beta} \right)  e_\beta(- \psi_2 t^2 \tfrac{b^2}{\alpha^2}),
\end{equation*}
where $\psi_2\in \Z$ such that $4 \psi_2 t \tilde{c}/\alpha \equiv 1 \pmod{\beta}$.
Denote the resulting constant for now by
\begin{equation}\label{def:Q}
Q:= \kappa(\tilde{c})  \sqrt{\tilde{c}}  \left( \frac{t \delta_1}{\tilde{c}} \right) \alpha \kappa(\beta)  \sqrt{\beta}  \left( \frac{t \tilde{c} / \alpha}{\beta} \right).
\end{equation}
We then obtain
\begin{align*}
     C_{\tilde c}(t) &= Q  \sum_{b \in \alpha \Z/\tilde{c}\Z}
        e_{c}(t \tfrac{1 + D}{4}b^2)
        e_{\tilde{c}}(-\psi_1 t^2 b^2 \delta_1^2)
        e_\beta(- \psi_2 t^2 \tfrac{b^2}{\alpha^2}) \\
    &= Q \sum_{b \in \Z/(\tilde{c}/\alpha)\Z}
        e_{c \beta}(t \delta_2 \alpha \tfrac{1 + D}{4} b^2 - \psi_1 t^2 D^2 \alpha b^2 - \psi_2 t^2 b^2 c) \\
        &= Q \sum_{b \in \Z/(\tilde{c}/\alpha)\Z}
        e_{(\tilde c / \alpha) \beta}\Big(\Big(t \tfrac{1 + D}{4} - \psi_1 t^2 D \delta_1 - \psi_2 t^2  \frac{\tilde c}{\alpha}\Big)b^2\Big).
\end{align*}
Note that $\beta\mid D$ and thus $t \tfrac{1 + D}{4} - \psi_1 t^2 D \delta_1 - \psi_2 t^2 \tfrac{\tilde{c}}{\alpha} \equiv 0 \pmod{\beta}$ since $\psi_2 t^2 \frac{\tilde{c}}{\alpha} \equiv t \frac{1 + D}{4} \pmod{\beta}$. We deduce that
\[
C_{\tilde c}(t) =Q\cdot  G\Big(\beta^{-1}\Big(t \tfrac{1 + D}{4} - \psi_1 t^2 D \delta_1 - \psi_2 t^2  \frac{\tilde c}{\alpha}\Big), 0, \frac{\tilde c}{\alpha}\Big).
\]
By \cref{lem:wiki} since $\tfrac{\tilde{c}}{\alpha}>0$ is odd, we have
\begin{equation*}
    G(\beta^{-1}(t \tfrac{1 + D}{4} - \psi_1 t^2 D \delta_1 - \psi_2 t^2 \tfrac{\tilde{c}}{\alpha}), 0, \tfrac{\tilde{c}}{\alpha}) = \kappa(\tfrac{\tilde{c}}{\alpha})  \sqrt{\frac{\tilde{c}}{\alpha}}  \left( \frac{\beta^{-1}(t \tfrac{1 + D}{4} - \psi_1 t^2 D \delta_1 - \psi_2 t^2 \tfrac{\tilde{c}}{\alpha})}{\tilde{c}/\alpha} \right).
\end{equation*}
Since
\begin{gather*}
   \beta^{-1}(t \tfrac{1 + D}{4} - \psi_1 t^2 D \delta_1 - \psi_2 t^2 \tfrac{\tilde{c}}{\alpha}) \equiv (t \tfrac{1 + D}{4} - \psi_1 t^2 D \delta_1 ) \beta^{-1} \equiv (t (1 + D) - 4 \psi_1 t^2 \delta_1 D) (4\beta)^{-1} \\
    \equiv (t (1 + D) - t D) (4\beta)^{-1} \equiv t (4 \beta)^{-1} \pmod{\tfrac{\tilde{c}}{\alpha}},
\end{gather*}
we see using the formula \eqref{def:Q} for $Q$ that
\begin{equation*}
    C_{\tilde c}(t) = 
    \kappa(\tilde{c})  \sqrt{\tilde{c}}  \left( \frac{t \delta_1}{\tilde{c}} \right)
     \alpha 
    \kappa(\beta)  \sqrt{\beta}  \left( \frac{t \tilde{c} / \alpha}{\beta} \right)
     \kappa(\tfrac{\tilde{c}}{\alpha})  \sqrt{\tilde{c}/\alpha}  \left( \frac{ t  (4 \beta)^{-1} }{\tilde{c}/\alpha} \right).
\end{equation*}
Using that the Kronecker symbol is quadratic and multiplying all the Kronecker symbols yields:
\begin{equation*}
     \left( \frac{t \delta_1}{\tilde{c}} \right) \left( \frac{t \tilde{c} / \alpha}{\beta} \right) \left( \frac{ t  (4 \beta)^{-1} }{\tilde{c}/\alpha} \right) = 
     \left( \frac{\delta_1}{\tilde{c}} \right)
     \left( \frac{t}{\tilde{c}^2 \beta / \alpha} \right)
     \left( \frac{\tilde{c}/\alpha}{\beta} \right)
     \left( \frac{\beta}{\tilde{c}/\alpha} \right)  =
     \left( \frac{\delta_1}{\tilde{c}} \right)
     \left( \frac{t}{\delta_2} \right)
     \left( \frac{\tilde{c}/\alpha}{\beta} \right)
     \left( \frac{\beta}{\tilde{c}/\alpha} \right).
\end{equation*}
Recall that $D_2\mid D$ is the fundamental discriminant with $\vert D_2\vert=\delta_2$ and $D_2=-\delta_2$ if $\delta_2 \equiv 3\pmod 4$ and $D_2=\delta_2$ if $\delta_2 \equiv 1\pmod 4$. We have $\gcd(t,\delta_2)=1$ and by quadratic reciprocity \cite[(3.36)]{Iwaniec2004:analytic}, we see that
\[
\left( \frac{t}{\delta_2} \right)=\left( \frac{\delta_2}{t} \right)(-1)^{\frac{t'-1}{2}\cdot \frac{\delta_2-1}{2}}=
\begin{cases}
    \left( \frac{\delta_2}{t} \right), & \text{ if } \delta_2\equiv 1\pmod 4, \\
    \left( \frac{-\delta_2}{t} \right), & \text{ if } \delta_2\equiv 3\pmod 4,
\end{cases}
\]
where $t'=t^{[2]}$.
In particular $\left( \frac{t}{\delta_2} \right)=\left(\frac{D_2}{t} \right)=\epsilon_{K,\delta_2}(t)$. We have $\gcd(\tilde c/\alpha, \delta_2/\alpha)=1$ and using quadratic reciprocity again, we observe that
\[
\left( \frac{\tilde{c}/\alpha}{\beta} \right)
     \left( \frac{\beta}{\tilde{c}/\alpha} \right)=(-1)^{\frac{\tilde c/\alpha - 1}{2}\cdot \frac{\delta_2/\alpha - 1}{2}}.
\]
Finally, one checks that 
\[
\kappa(\beta)\kappa(\tilde c) \kappa(\tfrac{\tilde{c}}{\alpha})(-1)^{\frac{\tilde c/\alpha - 1}{2}\cdot \frac{\delta_2/\alpha - 1}{2}} = \kappa(\tfrac{\beta\tilde{c}}{\alpha})\kappa(\tilde{c})=\kappa(\delta_2)(-1)^{\frac{\tilde{c}-1}{2}\cdot \frac{\delta_2-3}{2}}.
\]
We thus find that
\begin{equation*}
    \kappa(\beta)  \kappa(\tilde{c})  \kappa(\tfrac{\tilde{c}}{\alpha})  
     \left( \frac{\tilde{c}/\alpha}{\beta} \right)
     \left( \frac{\beta}{\tilde{c}/\alpha} \right) = \kappa(\delta_2)(-1)^{\frac{\tilde{c}-1}{2}\cdot \frac{\delta_2-3}{2}}.
\end{equation*}
Putting everything together gives
$
    C_{\tilde c}(t) = (-1)^{\frac{\tilde{c}-1}{2}\cdot \frac{\delta_2-3}{2}} 
    \frac{c}{\sqrt{\delta_2}}   \kappa(\delta_2) 
     \Kchar_{\delta_2}(t)  \left( \frac{\delta_1}{\tilde c} \right).
$
\end{proof}

\begin{lemma}\label{lem:cst_C_general}
Consider a decomposition $D = \delta_1  \delta_2$.
Let $c \in \Z$ such that $\delta_2\mid c$ and $\gcd(\delta_1,c)=1$. Write $\tilde{c} = \frac{c}{\delta_2}$ and let $t \in \Z$ such that $\gcd(t,c)=1$. Then
\begin{equation*}    
C_{\tilde c}(t) = (-1)^{\frac{\tilde c_{[\delta_2]}-1}{2}\cdot \frac{\delta_2-3}{2}} 
    \frac{c}{\sqrt{\delta_2}}   \kappa(\delta_2) 
     \Kchar_{\delta_2}(tc^{[\delta_2]})  \left( \frac{\delta_1}{\tilde c_{[\delta_2]}} \right)\epsilon_K(c^{[\delta_2]}).
\end{equation*}
\end{lemma}

\begin{proof}
    Let $p, q \in \Z$ such that $p  \pdiv{c}{\delta_2} + q  \ndiv{c}{\delta_2} = 1$. Note that $\tilde c = \tfrac{c}{\delta_2}=\tfrac{c_{[\delta_2]}}{\delta_2}c^{[\delta_2]}=\tilde c_{[\delta_2]}c^{[\delta_2]}$.
    We want to apply the Chinese Remainder Theorem to the ideals $\fd_2 (\tilde c_{[\delta_2]})$ and $(c^{[\delta_2]})$. We have $1=(\fd_2 (\tilde c_{[\delta_2]}),(c^{[\delta_2]}))=\fd_2(\tilde c_{[\delta_2]})+(c^{[\delta_2]})$ so there exist $\alpha\in \fd_2$ and $\beta\in \oh_K$ such that $\alpha\tilde c_{[\delta_2]}+\beta c^{[\delta_2]}=1$. Any choice of $\alpha, \beta$ will yield and isomorphism $\cO/\fd_2 \tilde c_{[\delta_2]} \times \cO/(c^{[\delta_2]})\simeq \cO/\fd_2 \tilde c$. We may take $\alpha=p\delta_2$ and $\beta=q$. The isomorphism is then explicitly given by $$(u,v)\mapsto uqc^{[\delta_2]}+vp\delta_2 \tilde c_{[\delta_2]}=uqc^{[\delta_2]}+vp c_{[\delta_2]}.$$
    Using the equality 
    \[
    \Nm(u q c^{[\delta_2]} + vp c_{[\delta_2]}) = \Nm(u q c^{[\delta_2]}) + \Nm(vp c_{[\delta_2]}) + c  \Tr(u \bar v pq),
    \]
    we obtain the decomposition
\begin{align*}
    C_{\tilde c}(t)
    &=
    \left(
        \sum_{u \in \cO/\fd_2 \tilde c_{[\delta_2]}}
        e_{\pdiv{c}{\delta_2}}(qt \Nm(u))
    \right)
    \left( 
        \sum_{v \in \cO/\ndiv{c}{\delta_2}}
        e_{\ndiv{c}{\delta_2}}(pt \Nm(v))
    \right)=C_{\tilde c_{[\delta_2]}}(qt)S_{c^{[\delta_2]}}(pt).
\end{align*}
\cref{cor:cst_S_general} applies to $S_{c^{[\delta_2]}}(pt)$ since $\gcd(pt,c^{[\delta_2]})=1$ and $\gcd(D, c^{[\delta_2]})=1$ as $\gcd(\delta_1,c)=1$ by assumption. It follows that
\[
S_{c^{[\delta_2]}}(pt)=c^{[\delta_2]}\epsilon_K(c^{[\delta_2]}).
\]
\cref{lem:cst_C_pdiv_D} applies to $C_{\tilde c_{[\delta_2]}}(qt)$ since $(c_{[\delta_2]})^{[\delta_2]}=1$ and $\gcd(qt, c_{[\delta_2]})=1$. It follows that 
\[
C_{\tilde c_{[\delta_2]}}(qt)=(-1)^{\frac{\tilde c_{[\delta_2]}-1}{2}\cdot \frac{\delta_2-3}{2}} 
    \frac{c_{[\delta_2]}}{\sqrt{\delta_2}}   \kappa(\delta_2) 
     \Kchar_{\delta_2}(qt)  \left( \frac{\delta_1}{\tilde c_{[\delta_2]}} \right).
\]
We deduce that
\begin{align*}
    C_{\tilde c}(t)
    &=(-1)^{\frac{\tilde c_{[\delta_2]}-1}{2}\cdot \frac{\delta_2-3}{2}} 
    \frac{c_{[\delta_2]}}{\sqrt{\delta_2}}   \kappa(\delta_2) 
     \Kchar_{\delta_2}(qt)  \left( \frac{\delta_1}{\tilde c_{[\delta_2]}} \right)c^{[\delta_2]}\epsilon_K(c^{[\delta_2]})
     \\
     &=(-1)^{\frac{\tilde c_{[\delta_2]}-1}{2}\cdot \frac{\delta_2-3}{2}} 
    \frac{c}{\sqrt{\delta_2}}   \kappa(\delta_2) 
     \Kchar_{\delta_2}(tc^{[\delta_2]})  \left( \frac{\delta_1}{\tilde c_{[\delta_2]}} \right)\epsilon_K(c^{[\delta_2]}),
\end{align*}
where we used the fact that $\epsilon_{K,\delta_2}$ is quadratic and $qc^{[\delta_2]}\equiv 1 \pmod{\delta_2}$ since $\delta_2\mid c_{[\delta_2]}$.
\end{proof}

\section{Changes to the Goldfeld--Zhang method}\label{as:changes_to_gz}
In this appendix, we give a list of adjustments and corrections that we had to make while deriving a formula for the holomorphic kernel, compared to \cite{Goldfeld1999:holomorphic}.
This includes both differences in definitions and corrections to formulas. Recall that \cite{Goldfeld1999:holomorphic} only treats the case where $f\in S_k(\Gamma_0(N))$ with $k$ even and $g\in M_\ell(\Gamma_0(R), \epsilon_g)$ with $\epsilon_g$ primitive. Moreover, in \cite{Goldfeld1999:holomorphic} the level of $g$ is denoted $D$ and the nebentype is denoted $\epsilon$. Nelson's list \cite[(1)-(7), p. 2602-2603]{Nelson2013:Stable} is a subset of ours.

\begin{enumerate}
    \item
        \cite[Section 3]{Goldfeld1999:holomorphic}:
        When defining the holomorphic kernel, the inner product $\langle \Phi_{s, g}, f \rangle$ should be $\langle f, \Phi_{\conj{s}, g} \rangle$ instead, as $f \mapsto \langle \Phi_{s, g}, f \rangle$ is not a linear map.
        As a result, all formulas for the coefficients of the holomorphic kernel should be conjugated.
    \item
        \cite[Proposition 3.6]{Goldfeld1999:holomorphic}:
        The formula for $\gamma(m, n; s)$ when $n > m$ should contain $\frac{m}{m-n}$ instead of $\frac{n}{m - n}$.
        Note that we do not derive this in this paper.
    \item
        \cite[Proposition 4.2]{Goldfeld1999:holomorphic}:
        $L_g(s, \tfrac{a}{c})$ does not have a pole at $s = \frac{1 - \ell}{2}$ with residue $-b(0)$.
        Instead, $L^*_g(s, \tfrac{a}{c})$ satisfies that description.
        Moreover, the functional equation should contain the factor $i^\ell$ instead of $i^{-\ell}$.
        See \Cref{prop:twisted_L_func_equation}.
    \item
        \cite[Definition 5.2]{Goldfeld1999:holomorphic}:
        We use the notation $\tau(\epsilon_{g,\delta})$ instead of $G(\delta)$.
        This is because we define $S^\delta(s, B)$ differently, see point \eqref{error:S_delta_def} below.
        Note that $G(\delta) = \tau(\lconj{\epsilon_{g,\delta}})$.
    \item
        \cite[Lemma 5.3]{Goldfeld1999:holomorphic}:
        The statement of the lemma is incorrect and should use $\epsilon_{g,\delta'}^{-1}(r)$ instead of $\epsilon_{g,\delta'}(r)$ in the generalized Ramanujan sum.
        From their proof, it is clear that this is a typing error.
    \item\label{error:S_delta_def}
        \cite[Equation (6.4)]{Goldfeld1999:holomorphic}:
        We define $S^\delta(s, B)$ with $\epsilon_{g,\delta'}(r)$ instead of $\epsilon^{-1}_{g,\delta'}(r)$.
        See \Cref{def:ramanujan_sum}.
        This difference stems from a mistake in the proof of \cite[Theorem 6.5]{Goldfeld1999:holomorphic}, where they use the functional equation of $L_g(s, \frac{\conj{r}}{c})$, but write $\conj{a}$ where $r$ should be used instead.
    \item
        \cite[Theorem 6.5]{Goldfeld1999:holomorphic}:
        In part (a), the coefficients should be conjugated.
        In part (b), the formula should contain $i^\ell$ instead of $i^{-\ell}$ and no factor $\epsilon^{-2}_{g,D/\delta'}(\delta)$.
        Moreover, the formula holds only for $s$ in a certain vertical strip.
        See \Cref{thm:main_result_for_coefficients}.
    \item
        \cite[Proposition 7.1]{Goldfeld1999:holomorphic}:
        Due to the difference in the definition of $S^\delta(s, B)$, the occurrences of $\epsilon_{g,\delta'}$ should be replaced by $\epsilon_{g,\delta'}^{-1}$.
        In particular, $\epsilon_g^\delta$ becomes $\epsilon_g^{-1}$ and $L^\delta_{N_2}(2s)$ becomes $L_{N_2}(2s)$.
        See \Cref{prop:sum_of_generalized_ramanujan_sum}.
        We use the notation $\ndiv{N}{\delta'}$ instead of $N_2$.
    \item
        \cite[Proposition 8.3]{Goldfeld1999:holomorphic}:
        In the case where $x > 1$, the hypergeometric function should have $\ell$ as the third argument instead of $k$.
    \item
        \cite[Proposition 9.1]{Goldfeld1999:holomorphic}:
        The formula for $\tilde{\phi}_{s, g}$ should be conjugated, not contain $\mu\left(\frac{N_2}{e}\right)$, and contain $i^\ell$ instead of $i^{-\ell}$.
        The formula for $T_{m, N_2}$ should use $S^\delta_{N_2}$ instead of $S^\delta_e$.
        Also, $\langle \tilde{\Phi}_{s, g}, f \rangle$ should be $\langle f, \tilde{\Phi}_{\conj{s}, g} \rangle$.
        The assumption that $\epsilon_g$ must be a real character can be dropped.
        Lastly, the formula holds only for $s$ in a certain vertical strip.
        See \Cref{prop:hk_coefficients_2}.
    \item
        \cite[Proposition 10.1]{Goldfeld1999:holomorphic}:
        See \cite[Theorem C.1]{Lawson:thesis} for the corrected formula for the coefficients.
    \item
        \cite[Theorem 11.5]{Goldfeld1999:holomorphic}:
        See \Cref{thm:hk_theta_coefficients} for the corrected formula for the coefficients.
\end{enumerate}

\phantomsection
\bibliographystyle{abbrv}
\bibliography{biblio}

\end{document}

%% file: commands.tex
\def\lra{{\longrightarrow \, }}
\def\SL{{\rm SL}}
\def\GL{{\rm GL}}

\def\Nm{{\mathrm{Nm}}}

\newcommand{\covol}{\mathrm{covol}}

\DeclareMathOperator{\Cl}{Cl}

 \DeclareMathOperator{\CH}{CH}

 \DeclareMathOperator{\sgn}{sign}
  
 \DeclareMathOperator{\Tr}{Tr}
\DeclareMathOperator{\ord}{ord}

\DeclareMathOperator{\lcm}{lcm}

\newcommand{\mat}[4]{\left( \begin{array}{cc} {#1} & {#2} \\ {#3} & {#4}
\end{array} \right)}

\def\fa{\mathfrak{a}}

\def\fb{\mathfrak{b}}
\def\fc{\mathfrak{c}}
\def\ff{\mathfrak{f}}

\def\fp{\mathfrak{p}}

\def\p{\mathfrak{p}}
\def\fm{\mathfrak{m}}
\def\fn{\mathfrak{n}}

\def\fd{\mathfrak{d}}
\def\fq{\mathfrak{q}}

\def\d{\mathrm{d}}

\def\Z{\mathbb{Z}}

\def\Q{\mathbb{Q}}

\def\C{\mathbb{C}}

\def\R{\mathbb{R}}

\def\bdf{\begin{defn}}
\def\edf{\end{defn}}
\def\cM{\mathcal{M}}

\def\cH{\mathcal{H}}

\def\cO{\mathcal{O}}

\def\cA{\mathcal{A}}

\def\cD{\mathcal{D}}

\def\Gal{{\rm Gal}}

\def\cC{{\mathcal C}}

\def\d1{d^{(1)}}

\def\d{\mathbf{d}}

\def\cA{\mathcal{A}}

\def\oh{\mathcal{O}}

%% file: biblio.bib
@article {Goldfeld1999:holomorphic,
    AUTHOR = {Goldfeld, Dorian and Zhang, Shouwu},
     TITLE = {The holomorphic kernel of the {R}ankin-{S}elberg convolution},
   JOURNAL = {Asian J. Math.},
  FJOURNAL = {Asian Journal of Mathematics},
    VOLUME = {3},
      YEAR = {1999},
    NUMBER = {4},
     PAGES = {729--747},
      ISSN = {1093-6106,1945-0036},
   MRCLASS = {11F66 (11F11 11G40 11G50)},
  MRNUMBER = {1797575},
MRREVIEWER = {Shamita\ Dutta Gupta},
       DOI = {10.4310/AJM.1999.v3.n4.a1},
}

@book {Bateman1953:higher1,
    AUTHOR = {Erd\'elyi, Arthur and Magnus, Wilhelm and Oberhettinger, Fritz
              and Tricomi, Francesco G.},
     TITLE = {Higher transcendental functions. {V}ol. {I}},
      NOTE = {Based on notes left by Harry Bateman,
              With a preface by Mina Rees,
              With a foreword by E. C. Watson,
              Reprint of the 1953 original},
 PUBLISHER = {Robert E. Krieger Publishing Co., Inc., Melbourne, FL},
      YEAR = {1981},
     PAGES = {xiii+302},
      ISBN = {0-89874-069-X},
   MRCLASS = {33-02 (01A75)},
  MRNUMBER = {698779},
}

@book {Bateman1953:higher2,
    AUTHOR = {Erd\'elyi, Arthur and Magnus, Wilhelm and Oberhettinger, Fritz
              and Tricomi, Francesco G.},
     TITLE = {Higher transcendental functions. {V}ol. {II}},
      NOTE = {Based on notes left by Harry Bateman,
              Reprint of the 1953 original},
 PUBLISHER = {Robert E. Krieger Publishing Co., Inc., Melbourne, FL},
      YEAR = {1981},
     PAGES = {xviii+396},
      ISBN = {0-89874-069-X},
   MRCLASS = {33-02 (01A75)},
  MRNUMBER = {698780},
}

@book {Miyake2006:ModularForms,
    AUTHOR = {Miyake, Toshitsune},
     TITLE = {Modular forms},
    SERIES = {Springer Monographs in Mathematics},
   EDITION = {English},
      NOTE = {Translated from the 1976 Japanese original by Yoshitaka Maeda},
 PUBLISHER = {Springer-Verlag, Berlin},
      YEAR = {2006},
     PAGES = {x+335},
      ISBN = {978-3-540-29592-1},
   MRCLASS = {11F11 (11F25 11F72)},
  MRNUMBER = {2194815},
}

@book {Titchmarsh1939:functions,
    AUTHOR = {Titchmarsh, E. C.},
     TITLE = {The theory of functions},
   EDITION = {Second},
 PUBLISHER = {Oxford University Press, Oxford},
      YEAR = {1939},
     PAGES = {x+454},
   MRCLASS = {30-01 (26-01 28-01)},
  MRNUMBER = {3728294},
}

@book {Iwaniec2004:analytic,
    AUTHOR = {Iwaniec, Henryk and Kowalski, Emmanuel},
     TITLE = {Analytic number theory},
    SERIES = {American Mathematical Society Colloquium Publications},
    VOLUME = {53},
 PUBLISHER = {American Mathematical Society, Providence, RI},
      YEAR = {2004},
     PAGES = {xii+615},
      ISBN = {0-8218-3633-1},
   MRCLASS = {11-02 (11Fxx 11Lxx 11Mxx 11Nxx)},
  MRNUMBER = {2061214},
MRREVIEWER = {K.\ Soundararajan},
       DOI = {10.1090/coll/053},
}

@book {Diamond2005:FirstCourse,
    AUTHOR = {Diamond, Fred and Shurman, Jerry},
     TITLE = {A first course in modular forms},
    SERIES = {Graduate Texts in Mathematics},
    VOLUME = {228},
 PUBLISHER = {Springer-Verlag, New York},
      YEAR = {2005},
     PAGES = {xvi+436},
      ISBN = {0-387-23229-X},
   MRCLASS = {11Fxx},
  MRNUMBER = {2112196},
MRREVIEWER = {Henri\ Darmon},
}

@article {Gross1986:Heegner,
    AUTHOR = {Gross, Benedict H. and Zagier, Don B.},
     TITLE = {Heegner points and derivatives of {$L$}-series},
   JOURNAL = {Invent. Math.},
  FJOURNAL = {Inventiones Mathematicae},
    VOLUME = {84},
      YEAR = {1986},
    NUMBER = {2},
     PAGES = {225--320},
      ISSN = {0020-9910,1432-1297},
   MRCLASS = {11G40 (11F11 11G05 14G10)},
  MRNUMBER = {833192},
MRREVIEWER = {Loren\ D.\ Olson},
       DOI = {10.1007/BF01388809},
}

@misc {Lilienfeldt2024:Derivatives,
    AUTHOR = {Lilienfeldt, David T.-B. G. and Shnidman, Ari},
     TITLE = {Derivatives of {R}ankin-{S}elberg {$L$}-functions and heights of generalized {H}eegner cycles},
      YEAR = {2024},
    EPRINT = {2408.04375},
  ARCHIVEPREFIX = {arXiv},
   PRIMARYCLASS = {math.NT},
       URL = {https://arxiv.org/abs/2408.04375},
       NOTE = {Submitted, arXiv:2408.04375}
}

@book {Szego1975:Orthogonal,
    AUTHOR = {Szego, Gabor},
     TITLE = {Orthogonal polynomials},
    SERIES = {American Mathematical Society Colloquium Publications},
    VOLUME = {XXIII},
   EDITION = {Fourth},
 PUBLISHER = {American Mathematical Society, Providence, RI},
      YEAR = {1975},
     PAGES = {xiii+432},
   MRCLASS = {42A52 (33A65)},
  MRNUMBER = {372517},
}

@book {Neukirch1999:Algebraic,
    AUTHOR = {Neukirch, J\"urgen},
     TITLE = {Algebraic number theory},
    SERIES = {Grundlehren der mathematischen Wissenschaften [Fundamental
              Principles of Mathematical Sciences]},
    VOLUME = {322},
      NOTE = {Translated from the 1992 German original and with a note by
              Norbert Schappacher,
              With a foreword by G. Harder},
 PUBLISHER = {Springer-Verlag, Berlin},
      YEAR = {1999},
     PAGES = {xviii+571},
      ISBN = {3-540-65399-6},
   MRCLASS = {11Rxx (11-02 11S15 11S31 14C40)},
  MRNUMBER = {1697859},
MRREVIEWER = {Cornelius\ Greither},
       DOI = {10.1007/978-3-662-03983-0},
}

@article {Li1979:L_series,
    AUTHOR = {Li, Wen Ch'ing Winnie},
     TITLE = {{$L$}-series of {R}ankin type and their functional equations},
   JOURNAL = {Math. Ann.},
  FJOURNAL = {Mathematische Annalen},
    VOLUME = {244},
      YEAR = {1979},
    NUMBER = {2},
     PAGES = {135--166},
      ISSN = {0025-5831,1432-1807},
   MRCLASS = {10D12 (10D24)},
  MRNUMBER = {550843},
MRREVIEWER = {R.\ A.\ Rankin},
       DOI = {10.1007/BF01420487},
}

@article {Nelson2013:Stable,
    AUTHOR = {Nelson, Paul D.},
     TITLE = {Stable averages of central values of {R}ankin-{S}elberg
              {$L$}-functions: some new variants},
   JOURNAL = {J. Number Theory},
  FJOURNAL = {Journal of Number Theory},
    VOLUME = {133},
      YEAR = {2013},
    NUMBER = {8},
     PAGES = {2588--2615},
      ISSN = {0022-314X,1096-1658},
   MRCLASS = {11M06 (11F67)},
  MRNUMBER = {3045204},
MRREVIEWER = {Sheng-Chi\ Liu},
       DOI = {10.1016/j.jnt.2013.01.001},
}

@article {BDP:DukeGHC,
    AUTHOR = {Bertolini, M. and Darmon, H. and Prasanna, K.},
     TITLE = {Generalized {H}eegner cycles and {$p$}-adic {R}ankin
              {$L$}-series},
      NOTE = {With an appendix by Brian Conrad},
   JOURNAL = {Duke Math. J.},
  FJOURNAL = {Duke Mathematical Journal},
    VOLUME = {162},
      YEAR = {2013},
    NUMBER = {6},
     PAGES = {1033--1148}
     }

@manual{sagemath,
  Key          = {SageMath},
  Author       = {{The Sage Developers}},
  Title        = {{S}ageMath, the {S}age {M}athematics {S}oftware {S}ystem ({V}ersion 9.2)},
  note         = {{\tt https://www.sagemath.org}},
  Year         = {2020},
}

@article {Scholl1990:Inventiones,
    AUTHOR = {Scholl, A. J.},
     TITLE = {Motives for modular forms},
   JOURNAL = {Invent. Math.},
  FJOURNAL = {Inventiones Mathematicae},
    VOLUME = {100},
      YEAR = {1990},
    NUMBER = {2},
     PAGES = {419--430}
     }

@inproceedings {Bloch1984:heightpairing,
    AUTHOR = {Bloch, S.},
     TITLE = {Height pairings for algebraic cycles},
 BOOKTITLE = {Proceedings of the {L}uminy conference on algebraic
              {$K$}-theory ({L}uminy, 1983)},
   JOURNAL = {J. Pure Appl. Algebra},
  FJOURNAL = {Journal of Pure and Applied Algebra},
    VOLUME = {34},
      YEAR = {1984},
    NUMBER = {2-3},
     PAGES = {119--145}
     }

@book {Jacquet1972:automorphicfromsII,
    AUTHOR = {Jacquet, Hervé},
     TITLE = {Automorphic forms for $\mathrm{GL}(2)$. Part II},
      SERIES = {Lecture Notes in Mathematics},
 PUBLISHER = {Springer Berlin, Heidelberg},
      YEAR = {1972},
     PAGES = {xvi+148},
      ISBN = {978-3-540-05931-8}
}

@article {Bloch1984:cycle1,
    AUTHOR = {Bloch, S.},
     TITLE = {Algebraic cycles and values of {$L$}-functions},
   JOURNAL = {J. Reine Angew. Math.},
  FJOURNAL = {Journal f\"{u}r die Reine und Angewandte Mathematik. [Crelle's
              Journal]},
    VOLUME = {350},
      YEAR = {1984},
     PAGES = {94--108}
}

@incollection {beilinsonheight,
    AUTHOR = {Beilinson, A.},
     TITLE = {Height pairing between algebraic cycles},
 BOOKTITLE = {Current trends in arithmetical algebraic geometry ({A}rcata,
              {C}alif., 1985)},
    SERIES = {Contemp. Math.},
    VOLUME = {67},
     PAGES = {1--24},
 PUBLISHER = {Amer. Math. Soc., Providence, RI},
      YEAR = {1987},
      ISBN = {0-8218-5070-1},
   MRCLASS = {11G40 (14C99 14G10)},
  MRNUMBER = {902590},
       DOI = {10.1090/conm/067/902590},
       URL = {https://doi.org/10.1090/conm/067/902590},
}

@article {Zhang1997:heightsHC,
    AUTHOR = {Zhang, S.},
     TITLE = {Heights of {H}eegner cycles and derivatives of {$L$}-series},
   JOURNAL = {Invent. Math.},
  FJOURNAL = {Inventiones Mathematicae},
    VOLUME = {130},
      YEAR = {1997},
    NUMBER = {1},
     PAGES = {99--152}
}

@article{Nemchenok1993,
 ISSN = {00029947},
 URL = {http://www.jstor.org/stable/2154465},
 author = {Jacob Nemchenok},
 journal = {Transactions of the American Mathematical Society},
 number = {1},
 pages = {465--478},
 publisher = {American Mathematical Society},
 title = {Imprimitive {G}aussian Sums and Theta Functions Over a Number Field},
 urldate = {2026-09-01},
 volume = {338},
 year = {1993}
}

@article{Li1975,
 ISSN = {00029947},
 URL = {https://doi.org/10.1007/BF01344466},
 author = {Li, Wen Ch'ing Winnie},
 journal = {Math. Ann.},
 pages = {285--315},
 title = {Newforms and functional equations},
 volume = {212},
 year = {1974}
}

@unpublished {IchinoPrasanna2026,
    AUTHOR = {Ichino, Atsushi and Prasanna, Kartik},
     TITLE = {Cycles for {R}ankin-{S}elberg {$L$}-functions, {I}: automorphic periods},
   NOTE={Preprint, arXiv:2608.00807},
      YEAR = {2026}
}

@unpublished {Lawson:thesis,
    AUTHOR = {Lawson, Dominique},
     TITLE = {Derivatives of {R}ankin-{S}elberg {$L$}-functions via the {G}oldfeld-{Z}hang method},
   NOTE={Thesis (MSc)--Leiden University. Available at \href{https://studenttheses.universiteitleiden.nl/nde/fulldisplay?query=lawson%20dominique&tab=Student_Theses&search_scope=Student_Theses&vid=31UKB_LEU:NDE_Student_Theses&lang=en&docid=alma9940675565202711&adaptor=Local%20Search%20Engine&context=L&isFrbr=false&isHighlightedRecord=false&state=}{link}},
      YEAR = {2025}
}

@book {Knightly2013,
    AUTHOR = {Knightly, Andrew and Li, Charles},
     TITLE = {Kuznetsov’s trace formula and the {H}ecke eigenvalues of {M}aass forms},
 PUBLISHER = {Mem. Amer. Math. Soc. 224},
      YEAR = {2013},
     PAGES = {132}
}

@book {JacquetLanglands1970,
    AUTHOR = {Jacquet, H. and Langlands, R. P.},
     TITLE = {Automorphic forms on {${\rm GL}(2)$}},
    SERIES = {Lecture Notes in Mathematics, Vol. 114},
 PUBLISHER = {Springer-Verlag, Berlin-New York},
      YEAR = {1970},
     PAGES = {vii+548}
     }

@article{BBM,
	Author = {Balakrishnan, J. S. and Besser, A. and Muller, S.}}

@article {BDP:CrelleConiveau,
    AUTHOR = {Bertolini, M. and Darmon, H. and Prasanna, K.},
     TITLE = {{$p$}-adic {$L$}-functions and the coniveau filtration on
              {C}how groups},
      NOTE = {With an appendix by Brian Conrad},
   JOURNAL = {J. Reine Angew. Math.},
  FJOURNAL = {Journal f\"{u}r die Reine und Angewandte Mathematik. [Crelle's
              Journal]},
    VOLUME = {731},
      YEAR = {2017},
     PAGES = {21--86}
}
